\documentclass[11pt]{article}
\usepackage[margin=1in]{geometry}
\usepackage{amsmath,amssymb,amsthm,booktabs,hyperref,xurl,enumitem}
\usepackage{tikz}
\usetikzlibrary{arrows.meta,calc,decorations.pathreplacing,positioning,shapes.geometric}
\numberwithin{equation}{section}
\newtheorem{theorem}{Theorem}[section]
\newtheorem{lemma}[theorem]{Lemma}
\newtheorem{auxlemma}{Auxiliary lemma}[section]

\newtheorem{proposition}[theorem]{Proposition}
\newtheorem{corollary}[theorem]{Corollary}
\theoremstyle{definition}
\newtheorem{definition}[theorem]{Definition}

\theoremstyle{remark}
\newtheorem{remark}[theorem]{Remark}

\newcommand{\R}{\mathbb R}
\newcommand{\F}{\mathbb F}
\newcommand{\C}{C_{\rm CG}}
\newcommand{\M}{\operatorname{MST}}
\newcommand{\Smt}{\operatorname{SMT}}
\newcommand{\ip}[2]{\langle #1,#2\rangle}
\newcommand{\abs}[1]{\lvert #1\rvert}
\newcommand{\norm}[1]{\lVert #1\rVert}
\newcommand{\E}{\mathcal E}
\newcommand{\W}{\mathsf W}
\newcommand{\tr}{\operatorname{tr}}
\newcommand{\one}{\mathbf 1}
\newcommand{\dd}{\,dt}
\newcommand{\Wk}{\mathsf W}

\tikzset{term/.style={circle,fill=black,inner sep=1.4pt},
 stp/.style={circle,draw=black,fill=white,inner sep=1.4pt},
 hub/.style={rectangle,draw=black,fill=black!15,inner sep=2pt}}
\title{Improved Upper and Lower Bounds for the Euclidean Steiner Ratio in High Dimensions}
\hypersetup{pdftitle={Improved Upper and Lower Bounds for the Euclidean Steiner Ratio in High Dimensions},pdfauthor={Bin Fu},hidelinks}
\author{Bin Fu\thanks{University of Texas Rio Grande Valley.}}
\date{December 29, 2026 (third reliability revision)}

\begin{document}\maketitle
\begin{abstract}
The Euclidean Steiner ratio $\rho_d$ is the infimum, over finite point sets in $\R^d$, of the length of a Steiner minimal tree divided by the
length of a minimum spanning tree. As $d\to\infty$ it is governed by the Chung--Gilbert constant $\C=\sqrt3/(4-\sqrt2)=0.669835\ldots$. We
study how fast $\rho_d$ approaches this constant and prove polynomial bounds on both sides with the same exponent. For every $d\ge2$,
\[
 \C+\frac{3.85}{10^{6}d^{4/3}}\ \le\ \rho_d\ \le\ \C+\frac{6}{5d^{4/3}},
\]
and the independent estimate $\rho_d\ge\C+3.25\cdot10^{-4}d^{-3/2}$ holds in the same range. Thus every fixed dimension has a positive gap above $\C$ (in dimension one the ratio is one). The two coefficients at exponent $4/3$ differ by a factor of about $3.12\cdot10^5$.
Moreover $\limsup_{d\to\infty}d^{4/3}(\rho_d-\C)\le\C$.
The upper bound packs the graphs of quadratic maps over a finite field, which gives about $q^5$ terminals in dimension about $q^3$; an earlier packing from orthonormal bases gives the exponent $5/4$ with the smaller coefficient $0.94$, which is better for $d\le18$. The lower bound combines a force method of Bardamov with a stability argument, the rank of Gram matrices, an energy inequality, and a cubic trace estimate for vectors near a common centre. All estimates are uniform in the number and the placement of the points.
\end{abstract}

\setcounter{tocdepth}{2}
{\small\tableofcontents}

\section{Introduction}\label{sec:intro}
How much shorter can a network become if we may add new junctions? For a finite set $P\subset\R^d$ with at least two points, let $\M(P)$ be the length of a minimum spanning tree on $P$. This is a shortest network of segments that connects the points of $P$ and has all its vertices in $P$. If additional vertices, called Steiner points, are allowed, the network can become shorter. Let $\Smt(P)$ be the infimum of the lengths of all these networks. Formal definitions are in Section~\ref{sec:prelim}. The \emph{Steiner ratio} of $\R^d$ is
\[
 \rho_d=\inf_P\frac{\Smt(P)}{\M(P)} .
\]
It measures the largest relative saving that new junctions can produce. Its reciprocal is the approximation factor of the simplest algorithm for the Steiner tree problem, which returns a minimum spanning tree.
The sequence $\rho_d$ is nonincreasing, because $\R^d$ is contained in $\R^{d+1}$. We write $\rho_\infty$ for its limit. For $d=1$ we have $\rho_1=1$, because for points on a line both $\M(P)$ and $\Smt(P)$ are the distance of the two outermost points. So we consider $d\ge2$.

This paper is about the high-dimensional case. The limit $\rho_\infty$ is the Chung--Gilbert constant $\C$ defined below; the lower bound $\rho_\infty\ge\C$ was reported in recent preprints, and we give a complete proof. We ask how fast $\rho_d$ approaches it, and whether it is reached in some fixed dimension. We prove that the difference $\rho_d-\rho_\infty$ is positive for every $d$ and lies between two explicit powers of $d$.

\subsection{Background}
\paragraph{The plane.} For the vertices of an equilateral triangle the ratio is $\sqrt3/2=0.866\ldots$. Gilbert and Pollak \cite{GP} conjectured in 1968 that no planar set has a smaller ratio, so that $\rho_2=\sqrt3/2$. A proof announced by Du and Hwang \cite{DH} has a gap, see Ivanov and Tuzhilin \cite{IT}. In December 2026 proofs were announced in preprints by Bardamov \cite{Bardamov26plane} and Zeng \cite{Zeng26}. They are not refereed, and we do not use them.

\paragraph{Fixed dimension $d\ge3$.} Gilbert and Pollak also expected that the regular simplex is extremal in every dimension. This is false for all $d\ge3$. Smith \cite{Smith} disproved it for $3\le d\le9$, and Du and Smith \cite{DS} for all $d\ge3$. Du and Smith also showed that a set that attains $\rho_d$ must have a number of points that grows at least exponentially with $d$. The best known sets in low dimensions are the sausages of \cite{SS,DS}, long chains of regular simplices. The value of $\rho_d$ is not known for any $d\ge3$. For a survey of open problems see \cite{Tep}.

\paragraph{High dimension.} Chung and Gilbert \cite{CG} constructed networks for regular simplices whose ratios approach
\[
 \C=\frac{\sqrt3}{4-\sqrt2}=0.669835\ldots .
\]
So $\rho_\infty\le\C$. Networks of this type were studied further by Fleischmann et al.\ \cite{FGKMP}. Lower bounds that hold in every dimension were given by Graham and Hwang ($1/\sqrt3$, \cite{GH}), Du ($0.615$, \cite{Du}) and Du, Wu, Lu and Xu ($0.62$, \cite{Du11}). Two preprints of December 2026, by Bardamov \cite{Bardamov26} and Eriksson \cite{Eriksson26}, report proofs of the optimal bound $\rho_d\ge\C$ for all $d$, and hence of $\rho_\infty=\C$. These preprints are not refereed. Our results do not depend on them: a complete proof of $\rho_d\ge\C$ is given in Section~\ref{sec:spectral}. In both preprints the gain above $\C$ for a set of $N$ points tends to zero when $N$ grows, and the infimum in a fixed dimension is left open. High-dimensional Steiner trees are also of interest in the theory of approximation: the Euclidean Steiner tree problem is APX-hard if the dimension is of the order of the logarithm of the number of points \cite{Bartlmae}.

\paragraph{A fixed number of points.} One can also fix the number $N$ of points and allow every dimension. Fleischmann et al.\ \cite{FGKMP} conjectured that the regular simplex with $N$ vertices is then optimal. Bardamov \cite{Bardamov26simplex,Bardamov26card} reports a proof if $N$ is a power of two or three times a power of two, counterexamples for infinitely many other $N$, and the formula $\C+\C/N+O(N^{-4/3})$ for the infimum over all sets of $N$ points. These preprints are not refereed either, and our proofs do not use them. For our problem a weaker statement is sufficient, which was also reported in \cite[Corollary 1.2]{Bardamov26} and is proved in Corollary~\ref{cor:baseline}: for every set $P$ of $N\ge2$ points
\[
 \frac{\Smt(P)}{\M(P)}\ge\C+\frac{1-\C}{N-1} .
\]
It shows how large a set must be if its ratio is close to $\C$. A single simplex in $\R^d$ has at most $d+1$ points, so its error is at least $(1-\C)/d$. Similarly, an upper bound $\rho_d\le\C+A\,d^{-3/2}$ with a constant $A>0$ would need sets whose ratio is at most $\C+2A\,d^{-3/2}$, and these have at least $1+(1-\C)d^{3/2}/(2A)$ points.

\paragraph{What was open.} The results reported above determine $\rho_\infty$, but they do not say how fast $\rho_d$ converges. They do not even show $\rho_d>\C$ for a single $d\ge3$. By the inequality above no finite set attains $\C$. This does not suffice, because the additional term tends to zero when $N$ grows, and sets in $\R^d$ with more and more points could have ratios that tend to $\C$. A single regular simplex gives $\rho_d\le\C+O(1/d)$. To our knowledge neither a better rate nor a lower bound $\rho_d>\C$ for fixed $d\ge3$ has been published.

\subsection{Results}
Our main theorem answers both questions. In large dimensions it determines the exponent: the difference $\rho_d-\C$ lies between two multiples of $d^{-4/3}$. In particular the infimum in a fixed dimension is always larger than the infimum over all dimensions.

\begin{theorem}\label{thm:A}
For every $d\ge2$,
\[
 \C+\max\Bigl\{\frac{3.25}{10^4d^{3/2}},\ \frac{3.85}{10^6d^{4/3}}\Bigr\}
 \ \le\ \rho_d\ \le\
 \C+\min\Bigl\{\frac{0.94}{d^{5/4}},\ \frac6{5d^{4/3}}\Bigr\} .
\]
Moreover $\displaystyle\limsup_{d\to\infty}d^{4/3}(\rho_d-\C)\le\C=0.669835\ldots$.
\end{theorem}
\begin{proof}The upper bounds are Theorem~\ref{rectgrid} and Theorem~\ref{thm:norm} with Corollary~\ref{cor:normlimsup}; the lower bounds are Theorem~\ref{ranknew} and Theorem~\ref{thm:cubic}. The direct cubic argument starts at $d_0=1.65\cdot10^{12}$ (Definition~\ref{def:standing}). Below $d_0$ the rank estimate supplies the same coefficient at exponent $4/3$. For $d\ge1000$ the stronger rank coefficient $4.2\cdot10^{-4}$ remains useful up to $d=(420/3.85)^6=1.6855\ldots\cdot10^{12}>d_0$ by comparing the two powers of $d$. In particular there is no uncovered dimension between the rank and cubic arguments.\end{proof}

\paragraph{The upper bound.} One simplex gives an error of order $1/d$. We pack many simplices into nearly the same space, move them apart by short vectors in a few additional dimensions, called offsets, and join them at small extra cost. Two families of packings are used. The first comes from orthonormal bases whose cross inner products are small in absolute value; it gives about $m^{3/2}$ terminals in dimension $m$, hence the exponent $5/4$, and each vector may be used with both signs. The second packs the graphs of quadratic maps over a finite field; it gives about $q^5$ terminals in dimension about $q^3$, hence the exponent $4/3$. Its inner products are controlled on one side only, and Subsection~\ref{sec:nosign} shows that a full doubling by signs cannot preserve the cost of the offset network in this construction. We give complete proofs for both families. Besides standard facts on finite fields, the only external result used for the upper bounds is an explicit bound for prime gaps, used for the large-dimension part of Theorem~\ref{thm:norm} and the limiting coefficient. A weaker bound, $\rho_d\le\C+10d^{-5/4}$, uses only standard finite-field facts and elementary geometry (Theorem~\ref{main}).

\paragraph{The lower bound.} We build on the force method of \cite{Bardamov26}, which gives $\rho_d\ge\C$. The extension step uses Kirszbraun's extension theorem \cite{Kirszbraun}, and this can be avoided (use the energy argument of Section~\ref{sec:energy2}). The new part is the use of the dimension. We show that a network with a ratio close to $\C$ must contain many patterns of complete binary trees, and in such a pattern there are more than $d+1$ clusters of terminals. In $\R^d$ the distances of their points cannot all be equal to the corresponding single-linkage distances (Lemma~\ref{lem:rankslack}). So some distances are larger than the method needs, and an inequality for energies turns the difference into a gain; this gives the exponent $3/2$. For the exponent $4/3$ we go further: if the gain is too small, then many blocks have their tops close together, and a group of them supplies at least $\lceil2.7d\rceil$ terminals that lie near a common centre and whose directions from that centre are subject to a small one-sided upper bound on pairwise inner products. A cubic trace estimate shows that $\R^d$ has no such configuration. Every estimate in this part is uniform in the number of terminals.

\begin{table}[htbp]\centering\small
\begin{tabular}{@{}p{0.22\linewidth}p{0.36\linewidth}p{0.34\linewidth}@{}}\toprule
Quantity & Previous & This paper\\\midrule
$\rho_d$, lower bound & $\C$, reported in \cite{Bardamov26,Eriksson26} & $\C+3.25\cdot10^{-4}d^{-3/2}$, and $\C+3.85\cdot10^{-6}d^{-4/3}$ for $d\ge2$\\[2pt]
$\rho_d$, upper bound & limit $\C$ \cite{CG}; one simplex gives $\C+O(1/d)$ & $\C+\frac65d^{-4/3}$, leading coefficient at most $\C$\\\bottomrule
\end{tabular}
\caption{Comparison with earlier results. The lower bound $\C$ was reported in preprints of December 2026, which are not refereed; a proof is in Section~\ref{sec:spectral}.}\label{tab:cmp}
\end{table}

\paragraph{Low dimensions.} In dimensions three and four, Theorem~\ref{ranknew} uses $m_d=4$ and gives $\rho_d-\C>6.28\cdot10^{-5}$. These bounds remain small. The argument is uniform and makes no assumption about the number of terminals. An earlier version of this manuscript proved the weaker estimate $\rho_d\ge\C+2^{-27}(d+1)^{-3}$ by a test map that enlarges the distances of a simplex in proportion to the slack; Theorem~\ref{ranknew} supersedes it in every dimension, by four orders of magnitude at $d=3$, and that argument is not reproduced here.

\subsection{Organization}
After this introduction we summarize the methods. Section~\ref{sec:prelim} contains the definitions and basic facts. Sections~\ref{sec:haar}--\ref{sec:normgraphs} give the upper bounds: a network for one simplex (Section~\ref{sec:haar}), a first packing of many simplices (Section~\ref{sec:selfcontained}), a rectangular grid with signs, which yields the uniform coefficient at the exponent $5/4$ (Section~\ref{sec:rectgrid}), and the graphs of quadratic maps, which yield the exponent $4/3$ (Section~\ref{sec:normgraphs}). Section~\ref{sec:spectral} develops the force method and proves $\rho_d\ge\C$. Sections~\ref{sec:refinedrank}--\ref{sec:ranknew} prove the lower bound with the exponent $3/2$, and Sections~\ref{sec:connect}--\ref{sec:cubic} improve it to $4/3$ in large dimensions. The lower bounds use Sections~\ref{sec:prelim} and~\ref{sec:spectral} but not the upper bounds. Section~\ref{sec:open} lists open problems. An index of notation, an audit of the constants and a certificate for the upper bound are given at the end. The parameters that index a number of points or a dimension, such as $k$ in $n=2^k$, are always integers. Longer proofs begin with a plan or are preceded by a description of the idea.

\subsection{Scope of verification}
The lower bounds use analytic estimates. Appendix~\ref{app:audit} gives arithmetic checks for the final parameters. Appendix~\ref{app:cert} contains a finite certificate for the upper bound. The strengthened arguments have not been independently refereed or verified end to end in a proof assistant. The numerical scripts verify scalar inequalities, not the geometric reductions, the hypotheses of lemmas, or the validity of the full proof.

\section*{Summary of the methods}
This section describes the methods of the paper informally. Precise definitions are given later, and no proof depends on this section. Table~\ref{tab:methods} shows where the methods are used.

\begin{table}[htbp]\centering\small
\begin{tabular}{@{}p{0.43\linewidth}p{0.13\linewidth}p{0.36\linewidth}@{}}\toprule
Method & Section & Result\\\midrule
binary tree network for one simplex & \ref{sec:haar} & length less than $\C$ times the number of vertices\\[2pt]
many simplices from unbiased bases, moved apart by short offsets & \ref{sec:selfcontained} & $\rho_d\le\C+10d^{-5/4}$\\[2pt]
signed packings on rectangular grids & \ref{sec:rectgrid} & $\rho_d\le\C+0.94d^{-5/4}$\\[2pt]
graphs of quadratic maps over a finite field & \ref{sec:normgraphs} & $\rho_d\le\C+\frac65d^{-4/3}$, leading coefficient at most $\C$\\[2pt]
forces on the terminals, regular simplices at all thresholds & \ref{sec:spectral} & $\rho_d\ge\C$\\[2pt]
a partition into blocks, a weighted rank test on both halves & \ref{sec:ranknew} & $\rho_d\ge\C+3.25\cdot10^{-4}d^{-3/2}$\\[2pt]
tops near a common centre, a cubic trace estimate & \ref{sec:cubic} & $\rho_d\ge\C+3.85\cdot10^{-6}d^{-4/3}$ for $d\ge2$\\\bottomrule
\end{tabular}
\caption{The methods of the paper.}\label{tab:methods}
\end{table}

\paragraph{Upper bounds: many simplices in nearly the same space.} An upper bound for $\rho_d$ needs a set of points and a short network for it. Our building block is a regular simplex with $n=2^k$ vertices and edge length one. Its minimum spanning tree has length $n-1$, and Chung and Gilbert joined its vertices by a network in the pattern of a binary tree, of length less than $\C n$. So one simplex has a ratio less than $\C+\C/(n-1)$. In $\R^d$ a simplex has at most $d+1$ vertices, and this gives only an error of order $1/d$.

To get a smaller error we need more terminals in the same dimension. An orthonormal basis of $\R^m$, divided by $\sqrt2$, is the set of vertices of a regular simplex with edge length one. If the inner products between vectors of different bases are small, then the simplices of different bases have distances that are only slightly smaller than one. We translate each simplex by a short vector in a few additional dimensions, and then all distances are at least one. As these vectors are short, it costs little to join the networks of the simplices. We use several versions of this construction. First we use $\sqrt m$ bases in special dimensions. On rectangular grids we can use both signs of each vector, obtaining the uniform coefficient $0.94$ at exponent $5/4$. To reach exponent $4/3$ we instead use the graphs of quadratic maps. Centering their indicator vectors and adding auxiliary coordinates makes the vectors within a group orthonormal. Two levels of offsets compensate for positive inner products between groups.

\paragraph{Lower bounds: the force method.} Consider a shortest network for a set $P$ as a tree whose leaves are the terminals and whose other vertices have degree three. We attach a unit vector to every edge, such that the three vectors at each vertex of degree three, directed away from it, have sum zero. This gives a force at each terminal. If a map moves the terminals and does not increase their distances, then the sum of the inner products of the forces with the new positions, called the work, is at most the length of the network.

The map is constructed as follows. For a number $t>0$ join two terminals if their distance is at most $t$. The connected components of this graph are clusters of terminals. We place the clusters at the vertices of a regular simplex and integrate over all $t$. If there are $k(t)$ clusters, then the integral of $k(t)-1$ is the length of the minimum spanning tree. So it suffices to show that the work at the threshold $t$ is at least $\C(k(t)-1)$. The largest possible work of a regular simplex is $\frac1{\sqrt2}\operatorname{tr}\sqrt K$, where $K$ is the matrix of the inner products of the forces of the clusters. A matrix inequality shows that we may delete terminals until every cluster has only one terminal. Then the work can be computed along the tree. This method is due to Bardamov \cite{Bardamov26}, and it gives $\rho_d\ge\C$.

The formula for the work can be improved. If the tree is irregular, that is, if some branching vertex has two very different branches, then the planes in which the forces split can be rotated, and this increases the work. We use this in the next step.

\paragraph{The gap in a fixed dimension.} Here we have to use the dimension. The property of $\R^d$ that we need is that the matrix of inner products of points in $\R^d$, taken from their centroid, has rank at most $d$. For a regular simplex with $m$ vertices the rank is $m-1$, and the same is true for $m$ points whose distances are all equal to their single-linkage distances, even if these distances are not equal to each other. So in $\R^d$ this is impossible for $m>d+1$. At a fixed threshold call each component a color. Keeping one leaf per color gives a smaller tree. The cost of deleting the other leaves bounds how many colors fail to form entire branches and how many edges of the smaller tree hide extra branching in the original tree. Together with the gains from rotating the force axes, these estimates control the number of colors lost when extracting complete binary branches. In such a branch we measure the slack of two terminals by their squared distance minus their squared single-linkage distance.

\paragraph{Using the slack directly.} The proof of the exponent $3/2$ estimates how much conductance must join pairs of colors in most blocks. It then applies rank to the weighted slack already present in the energy of the original terminals. A count of partially merged pairs makes the two threshold scales compatible.

\paragraph{The exponent $4/3$.} A short tree through the tops allows us to group blocks into balls of radius $0.324d^{-1/3}$. A count across groups yields at least $\lceil2.7d\rceil$ representatives in one ball with the radial allowance of Proposition~\ref{prop:select}. Their normalized directions have pairwise inner products at most $0.54d^{-2/3}$. A cubic trace estimate rules this out.

\section{Preliminaries}\label{sec:prelim}
The purpose of this section is to fix the notation and to collect the definitions and elementary facts that are used in several places. We define Steiner trees, the Steiner ratio and full trees, describe how the terminals form clusters when a distance threshold grows, and list the facts about matrices that we need. When the terminal set is fixed, we suppress the argument $P$ in $\M(P)$ and $\Smt(P)$. We write $x_+=\max(x,0)$. A dyadic size is a number $2^j$ with integer $j\ge0$.

\subsection{Points, networks and the Steiner ratio}
We write $\ip xy$ for the standard inner product of $\R^d$ and $\norm x=\abs x=\ip xx^{1/2}$ for the Euclidean norm. The segment between $x$ and $y$ is $[x,y]$. The
vector $\mathbf1$ has all coordinates equal to one, and $e_1,e_2,\dots$ are the standard basis vectors. The \emph{centroid} of a finite set $S$ of points is
$\frac1{\abs S}\sum_{x\in S}x$.

\begin{definition}[Steiner trees and spanning trees]\label{def:smt}
An \emph{embedded tree} in $\R^d$ is a finite tree $T=(V,E)$ in the sense of graph theory whose vertices are points of $\R^d$. We identify the edge $xy$ with the segment
$[x,y]$. The \emph{length} of $T$ is $L(T)=\sum_{xy\in E}\abs{x-y}$.

Let $P\subset\R^d$ be a finite set with at least two points, called \emph{terminals}.
\begin{enumerate}
\item A \emph{Steiner tree for $P$} is an embedded tree whose vertex set contains $P$. Its vertices outside $P$ are called \emph{Steiner points}.
\item A \emph{spanning tree of $P$} is an embedded tree whose vertex set is exactly $P$.
\item $\Smt(P)$ is the infimum of $L(T)$ over all Steiner trees $T$ for $P$, and $\M(P)$ is the minimum of $L(T)$ over all spanning trees $T$ of $P$.
\end{enumerate}
A Steiner tree of length $\Smt(P)$ is called a \emph{Steiner minimal tree}.
\end{definition}

\begin{definition}[Steiner ratio]\label{def:ratio}
For $d\ge1$ the \emph{Steiner ratio} of $\R^d$ is
\[
 \rho_d=\inf\Bigl\{\frac{\Smt(P)}{\M(P)}:\ P\subset\R^d\text{ finite},\ \abs P\ge2\Bigr\},
\]
and $\rho_\infty=\lim_{d\to\infty}\rho_d$.
\end{definition}
The limit exists by Proposition~\ref{prop:basic} below. Figure~\ref{fig:ratio} shows the simplest example.

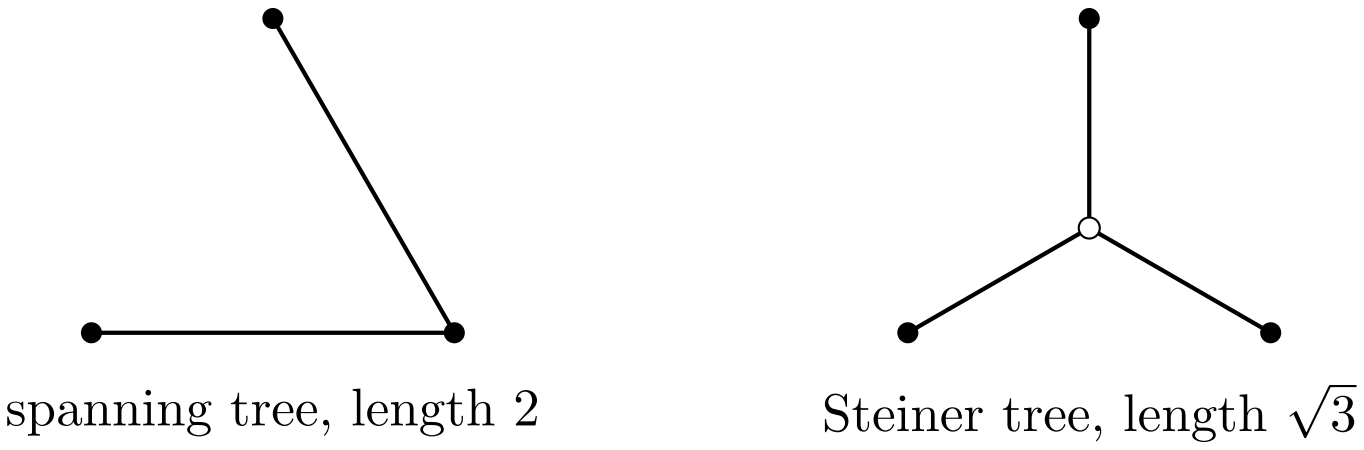
\begin{figure}[htbp]\centering
\begin{tikzpicture}[scale=1.5]
 \begin{scope}
  \coordinate (a) at (0,0); \coordinate (b) at (1.6,0); \coordinate (c) at (0.8,1.3856);
  \draw[thick] (a)--(b)--(c);
  \foreach \p in {a,b,c}{\node[term] at (\p) {};}
  \node at (0.8,-0.35) {\small spanning tree, length $2$};
 \end{scope}
 \begin{scope}[xshift=3.6cm]
  \coordinate (a) at (0,0); \coordinate (b) at (1.6,0); \coordinate (c) at (0.8,1.3856); \coordinate (s) at (0.8,0.4619);
  \draw[thick] (a)--(s)--(b) (s)--(c);
  \foreach \p in {a,b,c}{\node[term] at (\p) {};}
  \node[stp] at (s) {};
  \node at (0.8,-0.35) {\small Steiner tree, length $\sqrt3$};
 \end{scope}
\end{tikzpicture}
\caption{Three points with mutual distances one. Black dots are terminals and white dots are Steiner points. The ratio is $\sqrt3/2$.}\label{fig:ratio}
\end{figure}

The next lemma simplifies all our constructions. In a construction it is convenient to give a list of segments that may cross or overlap, and such a list need not be a tree. The lemma says that this does no harm: every connected union of segments that contains $P$ gives an upper bound for $\Smt(P)$.

\begin{lemma}[Connected networks]\label{rem:union}
Let $S_1,\dots,S_m$ be segments whose union is connected and contains $P$. Then $\Smt(P)$ is at most the sum of the lengths of $S_1,\dots,S_m$.
\end{lemma}
\begin{proof}
Subdivide the segments at all their endpoints, at all points where two of them cross, at the endpoints of overlaps, and at the points of $P$. This gives a finite graph $\mathcal G$ whose
vertices are points and whose edges are segments that meet only at common endpoints. We list each edge once, even if it lies in several of the $S_i$. So the total length of
$\mathcal G$ is at most the sum of the lengths of the $S_i$. A segment of length zero is a point and gives no edge. The graph $\mathcal G$ is connected and its vertex set contains $P$. Choose a spanning tree of the graph $\mathcal G$. It is a Steiner tree for $P$, and it is not longer than
$\mathcal G$.
\end{proof}

The next proposition collects four elementary facts about the Steiner ratio. Part~(2) allows us to pass from special dimensions to all dimensions in the upper bounds. Part~(3) shows that the limit $\rho_\infty$ exists. Part~(4) is our only tool for estimating minimum spanning trees from below.
\begin{proposition}[Basic properties]\label{prop:basic}
Let $d\ge1$.
\begin{enumerate}
\item $\Smt(P)\le\M(P)$, hence $\rho_d\le1$.
\item $\rho_{d+1}\le\rho_d$.
\item If $\abs P=N\ge2$, then $\M(P)\le2(1-1/N)\,\Smt(P)$. In particular $\rho_d\ge1/2$, and $\rho_\infty$ exists.
\item If $N$ terminals have pairwise distances at least one, then $\M(P)\ge N-1$.
\end{enumerate}
\end{proposition}
\begin{proof}
(1) Every spanning tree of $P$ is a Steiner tree for $P$ without Steiner points.

(2) Identify $\R^d$ with the subspace $\R^d\times\{0\}$ of $\R^{d+1}$. Let $P\subset\R^d$. The number $\M(P)$ depends only on the distances of the terminals, so it is the same in both spaces. Every
Steiner tree in $\R^d$ is also a Steiner tree in $\R^{d+1}$, so $\Smt(P)$ computed in $\R^{d+1}$ is at most $\Smt(P)$ computed in $\R^d$. Hence every ratio that occurs in the definition of $\rho_d$ is at least
some ratio that occurs in the definition of $\rho_{d+1}$.

(3) Let $T$ be a Steiner tree for $P$. Replace every edge by two parallel copies. Then every vertex has even degree, so there is a closed walk of length $2L(T)$ that uses every copy once. This walk visits
every terminal. List the terminals in the order of their first visits, and join consecutive terminals, also the last and the first one, by segments. By the triangle inequality each segment is at most as long as the
part of the walk between its endpoints. So we obtain a closed polygon $Z$ on the terminals, with $N$ edges and length at most $2L(T)$. Its longest edge has length at least $L(Z)/N$. Remove this edge. The remaining path is a
spanning tree of $P$ of length at most $(1-1/N)L(Z)\le2(1-1/N)L(T)$. Taking the infimum over $T$ proves the inequality. It implies $\rho_d\ge\frac12$. By~(2) the sequence $\rho_d$ is nonincreasing, and it is bounded below, so it converges.

(4) A spanning tree on $N$ points has $N-1$ edges, and each of them has length at least one.
\end{proof}

\subsection{Full trees}
\begin{definition}[Full trees and realizations]\label{def:fulltree}
\begin{enumerate}
\item An (abstract) \emph{full tree} is a finite tree with at least two vertices in which every vertex has degree one or three. The vertices of degree one are the \emph{leaves}, and
the vertices of degree three are the \emph{forks}. The tree with two leaves and no fork, which is a single edge, is included.
\item Let $T$ be a full tree. For leaves $i,j$ let $d_T(i,j)$ be the number of edges of the path between $i$ and $j$.
\item A \emph{realization of $T$ on $P$} is a map $x$ from the vertices of $T$ to $\R^m$, for some $m$, that maps the leaves bijectively onto $P$. Its \emph{length} is $\sum_{ab}\abs{x_a-x_b}$, where the sum runs over the edges
$ab$ of $T$. Different vertices may be mapped to the same point, so edges of length zero are allowed.
\end{enumerate}
\end{definition}
A full tree with $k$ leaves has $k-2$ forks. Indeed, if it has $f$ forks, then it has $k+f-1$ edges, and the sum of the degrees gives $k+3f=2(k+f-1)$.

The next proposition describes the shape of the shortest networks. We need it for the lower bounds, because it shows that we only have to consider trees in which every Steiner point has degree three. The facts are classical \cite{GP}. We include a proof.
\begin{proposition}[Structure of minimal trees]\label{prop:structure}
Let $P\subset\R^d$ be finite with $\abs P\ge2$. A Steiner minimal tree for $P$ exists, and it can be chosen \emph{reduced}, which means that it has no Steiner point of degree one or two. In a reduced Steiner minimal tree every Steiner point has degree three, its
three edges lie in a plane and meet at angles of $120^\circ$, and every terminal has degree at most three.
\end{proposition}
\begin{proof}
Let $N=\abs P$.

\emph{Plan.} We first show that only finitely many tree structures have to be considered (Step~1). So a shortest network exists by compactness (Step~2). The angles and the degrees follow, because otherwise a small change would make the network shorter (Steps~3 and~4).

\emph{Step 1: placements.} A \emph{placement} is an abstract tree whose vertex set consists of $P$ and a finite set $X$ of further vertices, together with a point of $\R^d$ for each vertex in $X$. Different vertices may have the same position. Its length is the sum of the lengths of its edges. Every Steiner tree for $P$ is a placement. Conversely, the edges of a placement form a connected network that contains $P$. So by Lemma~\ref{rem:union} $\Smt(P)$ is the infimum of the lengths of all placements.

If a vertex in $X$ has degree one, we delete it together with its edge. If it has degree two, we delete it and join its two neighbors by an edge. The result is again a placement, and by the triangle inequality it is not longer. After finitely many steps all vertices in $X$ have degree at least three. Let $m$ be their number. The tree has $N+m-1$ edges, and the sum of the degrees gives $3m+N\le2(N+m-1)$. So $m\le N-2$.

\emph{Step 2: existence.} By Step~1 it suffices to consider the finitely many abstract trees with at most $N-2$ further vertices. The nearest-point projection onto the convex hull of $P$ fixes $P$ and does not increase distances. So we may also restrict the positions to this compact set. The length is a continuous function of the positions, hence it attains its minimum for every tree. The smallest of these finitely many minima is $\Smt(P)$. By Lemma~\ref{rem:union} there is a Steiner tree for $P$ that is not longer than this placement, so it is a Steiner minimal tree.

Among all Steiner minimal trees choose one with the smallest number of vertices. It has no Steiner point of degree one, because its deletion would make the tree shorter, and no Steiner point of degree two, because the step described above would give a Steiner minimal tree with fewer vertices. So it is reduced.

\emph{No edges of length zero.} The placements in Steps~1 and~2 may have edges of length zero, because different vertices may have the same position. A Steiner minimal tree has no such edge: by Definition~\ref{def:smt} it is an embedded tree, its vertices are different points of $\R^d$, and an edge joins two different vertices. The passage from a placement to an embedded tree is made by Lemma~\ref{rem:union}. There a segment of length zero is a point, and it gives no edge of the graph $\mathcal G$. In other words, two adjacent vertices of a placement with the same position are merged; at most one of them is a terminal, since the points of $P$ are different. So every edge of a Steiner minimal tree has a positive length and a direction. Edges of length zero appear again in Lemma~\ref{lem:fullreal}, but there they belong to a realization of an abstract tree, and no directions are used for them.

\emph{Step 3: angles.} Let $T$ be a Steiner minimal tree, and let $wa$ and $wb$ be two edges at a vertex $w$, with unit directions $n_a$ and $n_b$ from $w$. We claim that $\ip{n_a}{n_b}\le-\frac12$. Suppose that this is false. Then $\norm{n_a+n_b}^2=2+2\ip{n_a}{n_b}>1$. Let $n=(n_a+n_b)/\norm{n_a+n_b}$ and $w'=w+\tau n$ with small $\tau>0$. We replace the edges $wa$, $wb$ by $ww'$, $w'a$, $w'b$. The result is a connected network that contains $P$. The derivative of its length with respect to $\tau$ at $\tau=0$ is
\[
 1-\ip{n_a}n-\ip{n_b}n=1-\norm{n_a+n_b}<0 .
\]
So for small $\tau$ it is shorter than $T$. By Lemma~\ref{rem:union} this contradicts the minimality of $T$.

\emph{Step 4: degrees.} Let $w$ be a vertex of degree $m$ with unit directions $n_1,\dots,n_m$. By Step~3
\[
 0\le\Bigl\|\sum_in_i\Bigr\|^2\le m-2\binom m2\frac12=\frac{m(3-m)}2 .
\]
Hence $m\le3$. In a reduced tree a Steiner point has degree at least three, so its degree is three. Then equality holds everywhere: all inner products are $-\frac12$, so the angles are $120^\circ$, and $n_1+n_2+n_3=0$, so the three edges lie in a plane.
\end{proof}

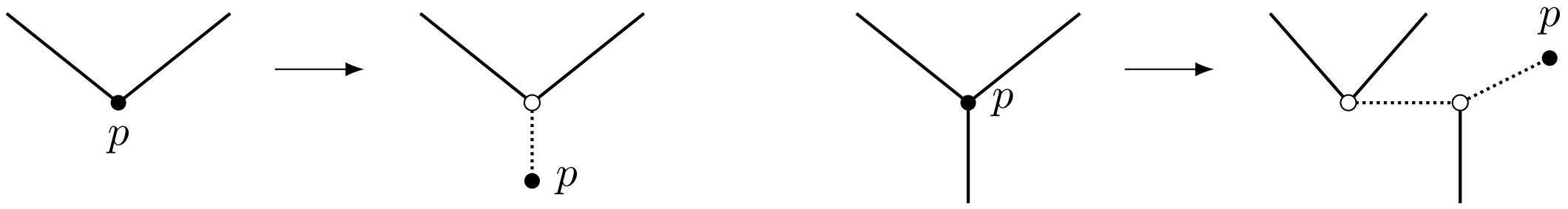
\begin{figure}[htbp]\centering
\begin{tikzpicture}[scale=1.0]
 \begin{scope}
  \draw[thick] (-1,0.8)--(0,0)--(1,0.8); \node[term,label=below:{$p$}] at (0,0) {};
  \draw[-{Latex}] (1.4,0.3)--(2.2,0.3);
  \draw[thick] (2.7,0.8)--(3.7,0)--(4.7,0.8); \draw[densely dotted,thick] (3.7,0)--(3.7,-0.7);
  \node[stp] at (3.7,0) {}; \node[term,label=right:{$p$}] at (3.7,-0.7) {};
 \end{scope}
 \begin{scope}[xshift=7.6cm]
  \draw[thick] (-1,0.8)--(0,0)--(1,0.8) (0,0)--(0,-0.9); \node[term,label=right:{$p$}] at (0,0) {};
  \draw[-{Latex}] (1.4,0.3)--(2.2,0.3);
  \draw[thick] (2.7,0.8)--(3.4,0)--(4.1,0.8); \draw[densely dotted,thick] (3.4,0)--(4.4,0)--(5.2,0.4); \draw[thick] (4.4,0)--(4.4,-0.9);
  \node[stp] at (3.4,0) {}; \node[stp] at (4.4,0) {}; \node[term,label=above:{$p$}] at (5.2,0.4) {};
 \end{scope}
\end{tikzpicture}
\caption{Making a terminal $p$ of degree two or three a leaf (Lemma~\ref{lem:fullreal}). Dotted edges have length zero; they are drawn with positive length to show the combinatorial structure.}\label{fig:fullreal}
\end{figure}

In the lower bounds it is convenient that all terminals are leaves of the tree. In a Steiner minimal tree a terminal may also have degree two or three. The next lemma removes this difficulty with edges of length zero. All lower bounds in Sections~\ref{sec:spectral}--\ref{sec:cubic} begin with this lemma.
\begin{lemma}[Every minimal tree is a realization of a full tree]\label{lem:fullreal}
For every finite $P$ with $\abs P\ge2$ there are a full tree $T$ and a realization of $T$ on $P$ of length $\Smt(P)$.
\end{lemma}
\begin{proof}
Take a reduced Steiner minimal tree $T_0$ (Proposition~\ref{prop:structure}). Its Steiner points have degree three, and its terminals have degree one, two or three. A terminal of degree one is already a leaf. We change $T_0$ at every terminal $p$ of degree two or three, as in Figure~\ref{fig:fullreal}.
\begin{itemize}
\item If $p$ has two edges, replace $p$ by a new fork at the same position, which is incident to these two edges and to a new edge of length zero that ends at the leaf $p$.
\item If $p$ has three edges, replace $p$ by two new forks at the same position. The first is incident to two of the three edges, the second to the third edge and to a new edge of length zero that ends at the leaf $p$.
The two new forks are joined by an edge of length zero.
\end{itemize}
Afterwards all terminals are leaves and all other vertices have degree three, so the new abstract tree $T$ is a full tree. The positions of its vertices define a realization of $T$ on $P$. All new edges have length zero, so the length has not changed.
\end{proof}

\subsection{Thresholds and the single-linkage distance}
The lower bounds use the way in which the terminals cluster when a distance threshold grows. This is single-linkage clustering, and its connection with minimum spanning trees is well known \cite{Kruskal,GR}.

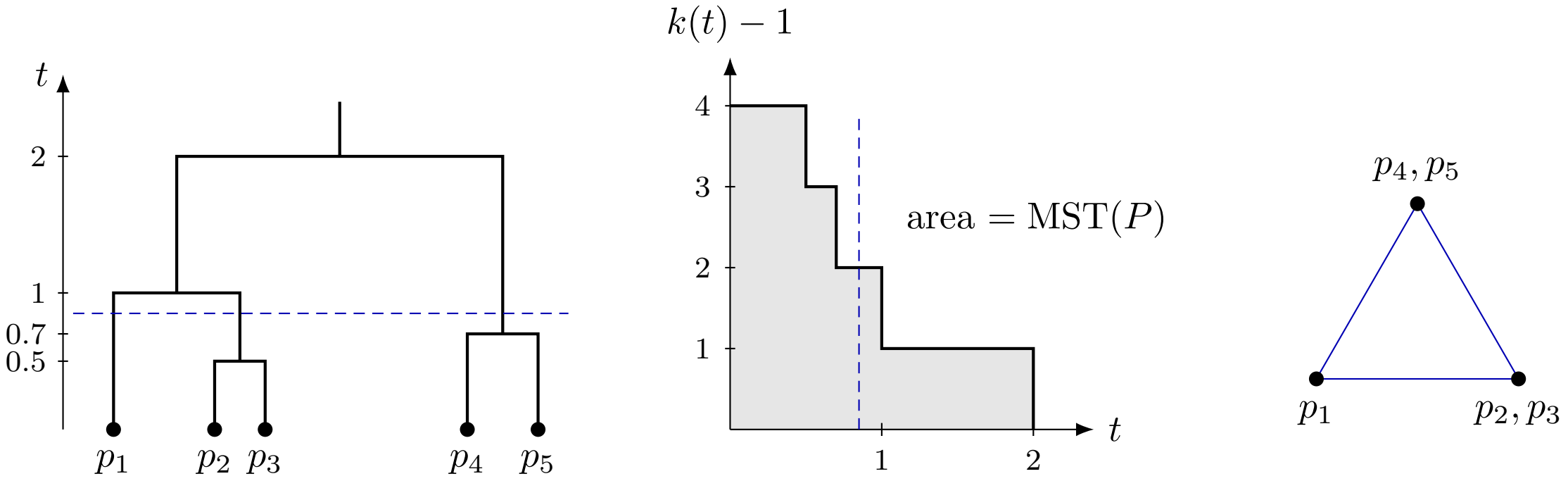
\begin{figure}[htbp]\centering
\begin{tikzpicture}[scale=0.95]
 \begin{scope}[yscale=1.35]
  \draw[-{Latex}] (-0.5,0)--(-0.5,2.6) node[left]{\small $t$};
  \foreach \y/\l in {0.5/0.5,0.7/0.7,1/1,2/2}{\draw (-0.55,\y)--(-0.45,\y) node[left=2pt]{\scriptsize $\l$};}
  \foreach \x/\n in {0/1,1/2,1.5/3,3.5/4,4.2/5}{\node[term] at (\x,0) {}; \node at (\x,-0.24) {\small $p_\n$};}
  \draw[thick] (1,0)--(1,0.5)--(1.5,0.5)--(1.5,0) (3.5,0)--(3.5,0.7)--(4.2,0.7)--(4.2,0);
  \draw[thick] (0,0)--(0,1)--(1.25,1)--(1.25,0.5) (0.625,1)--(0.625,2)--(3.85,2)--(3.85,0.7) (2.2375,2)--(2.2375,2.4);
  \draw[densely dashed,blue!70!black] (-0.4,0.85)--(4.5,0.85);
 \end{scope}
 \begin{scope}[xshift=6.1cm,yscale=0.8]
  \fill[black!10] (0,0) rectangle (0.75,4); \fill[black!10] (0.75,0) rectangle (1.05,3); \fill[black!10] (1.05,0) rectangle (1.5,2); \fill[black!10] (1.5,0) rectangle (3,1);
  \draw[thick] (0,4)--(0.75,4)--(0.75,3)--(1.05,3)--(1.05,2)--(1.5,2)--(1.5,1)--(3,1)--(3,0);
  \draw[-{Latex}] (0,0)--(3.6,0) node[right]{\small $t$}; \draw[-{Latex}] (0,0)--(0,4.6) node[above]{\small $k(t)-1$};
  \foreach \y in {1,2,3,4}{\draw (0.05,\y)--(-0.05,\y) node[left]{\scriptsize $\y$};}
  \foreach \x/\l in {1.5/1,3/2}{\draw (\x,0.08)--(\x,-0.08) node[below]{\scriptsize $\l$};}
  \draw[densely dashed,blue!70!black] (1.275,0)--(1.275,3.9);
  \node[right] at (1.6,2.6) {\small area $=\M(P)$};
 \end{scope}
 \begin{scope}[xshift=11.9cm,yshift=0.5cm]
  \draw[blue!70!black] (0,0)--(2,0)--(1,1.732)--cycle;
  \node[term,label=below:{\small $p_1$}] at (0,0) {}; \node[term,label=below:{\small $p_2,p_3$}] at (2,0) {}; \node[term,label=above:{\small $p_4,p_5$}] at (1,1.732) {};
 \end{scope}
\end{tikzpicture}
\caption{Thresholds, for five points on a line with the consecutive distances $1,\ 0.5,\ 2,\ 0.7$. Left: the components merge when $t$ grows. The single-linkage distance of two points is the height at which they are joined, for example $\delta(p_1,p_3)=1$ and $\delta(p_3,p_4)=2$. Middle: the function $k(t)-1$; the area below it is $1+0.5+2+0.7=\M(P)$. Right: in Section~\ref{sec:spectral} we place the components at the vertices of a unit regular simplex, for every $t$. At the dashed threshold there are three components, so we use a triangle.}\label{fig:threshold}
\end{figure}

\begin{definition}[Threshold partition]\label{def:threshold}
Let $P$ be finite and $t\ge0$. The \emph{threshold graph} at $t$ has vertex set $P$ and an edge between $p$ and $q$ if $0<\abs{p-q}\le t$. The vertex sets of its connected components are called the \emph{components at threshold $t$}, and $k(t)$ is
their number. For $p,q\in P$ the \emph{single-linkage distance} $\delta(p,q)$ is the smallest $t\ge0$ such that $p$ and $q$ lie in the same component at threshold $t$.
\end{definition}
So $k(0)=\abs P$, the partition into components becomes coarser when $t$ grows, it changes only if $t$ is one of the finitely many distances $\abs{p-q}$, and $k(t)=1$ for large $t$. It is constant on each of the finitely many half-open intervals between consecutive distances; the values at the endpoints do not matter in the integrals below. The points of $P$ are different by definition, since $P$ is a set. Figure~\ref{fig:threshold} shows an example.

The next lemma connects the threshold partitions with minimum spanning trees. Part~(2) writes $\M(P)$ as an integral over the thresholds. This is the reason why it suffices in the lower bounds to consider one threshold at a time. Part~(3) is used to show that our maps do not increase distances.
\begin{lemma}[Thresholds and spanning trees]\label{lem:kruskal}
Let $a_1\ge a_2\ge\dots\ge a_{N-1}$ be the edge lengths of a minimum spanning tree of $P$, $N=\abs P$.
\begin{enumerate}
\item For every $t\ge0$, $k(t)-1$ is the number of indices $j$ with $a_j>t$.
\item $\displaystyle\int_0^\infty(k(t)-1)\,dt=\M(P)$.
\item $\delta(p,q)\le\abs{p-q}$, and $\delta(p,r)\le\max\{\delta(p,q),\delta(q,r)\}$ for all $p,q,r\in P$.
\end{enumerate}
\end{lemma}
\begin{proof}
(1) Let $M$ be the minimum spanning tree and let $M_t$ consist of its edges of length at most $t$. We claim that $M_t$ has the same connected components as the threshold graph at $t$. Clearly every component of $M_t$ is contained in
a component of the threshold graph. Conversely let $\abs{p-q}\le t$. If the path in $M$ from $p$ to $q$ had an edge longer than $\abs{p-q}$, we could replace this edge by $pq$ and get a shorter spanning tree. So all edges of the path have length at most $t$, and
$p,q$ lie in one component of $M_t$. This proves the claim. A tree from which $m$ edges are deleted has $m+1$ components. We delete exactly the edges longer than $t$.

(2) Let $\mathbf1\{a_j>t\}$ be $1$ if $a_j>t$ and $0$ otherwise. By~(1) $k(t)-1=\sum_j\mathbf1\{a_j>t\}$. Integrate over $t$. As $\int_0^\infty\mathbf1\{a_j>t\}\,dt=a_j$, the result is $\sum_ja_j=\M(P)$.

(3) For $p=q$ we have $\delta(p,p)=0$, and the first inequality is clear. If $p\ne q$, the points $p$ and $q$ are adjacent in the threshold graph at $t=\abs{p-q}$, which gives the first inequality. At the threshold $\max\{\delta(p,q),\delta(q,r)\}$ all three points lie in one component, which gives the second one.
\end{proof}

A function $\delta$ on pairs with $\delta(p,p)=0$, $\delta(p,q)=\delta(q,p)>0$ for $p\ne q$ and the second inequality in~(3) is called an \emph{ultrametric}. The single-linkage distance is an ultrametric: for $p\ne q$ it is positive, because at the threshold $0$ every point is a component.

\subsection{Matrices}\label{sec:matrices}
Unless a different field is specified, matrices are real. For a positive semidefinite matrix $A$ we write $A^+$ for the inverse on its range extended by zero on its kernel. For a symmetric matrix $A$ we write $A\succeq0$ if $A$ is positive semidefinite, and $A\succeq A'$ if $A-A'\succeq0$. The operator norm of a matrix $A$ is $\norm A$; if $A$ is symmetric, it is the largest absolute value of an eigenvalue. For every matrix $A$, also if it is not square,
$\norm A_F=(\operatorname{tr}A^{\mathsf T}A)^{1/2}$ is the Frobenius norm. If $A$ is symmetric with eigenvectors $v_l$ (orthonormal) and eigenvalues $\lambda_l$, and $f$ is a real function defined on the eigenvalues, then $f(A)=\sum_lf(\lambda_l)v_lv_l^{\mathsf T}$. In particular $\sqrt A$ is defined for
$A\succeq0$. Matrices of the form $f(A)$ commute with $A$. We use the following standard facts.
\begin{itemize}
\item If $A\succeq0$ and $A'\succeq0$, then $\operatorname{tr}(AA')\ge0$. Hence $A\succeq A'$ implies $\operatorname{tr}(DA)\ge\operatorname{tr}(DA')$ for $D\succeq0$.
\item $\abs{\operatorname{tr}(AA')}\le\norm A\operatorname{tr}A'$ if $A$ is symmetric and $A'\succeq0$, and $\norm{AA'}_F\le\norm A\,\norm{A'}_F$.
\item (Cauchy--Schwarz) $\abs{\operatorname{tr}(A^{\mathsf T}A')}\le\norm A_F\norm{A'}_F$.
\end{itemize}
For a fixed number $k$ let $J=I-\frac1k\mathbf1\mathbf1^{\mathsf T}$, the orthogonal projection of $\R^k$ onto $\mathbf1^\perp$. The size $k$ is always clear from the context: usually it is the number of colors, but in Lemma~\ref{lem:rankslack} it is the number $m$ of points.

\begin{definition}[Centered Gram matrix]\label{def:gram}
Let $y_1,\dots,y_k$ be points of a Euclidean space with centroid $c$. Their \emph{centered Gram matrix} is the matrix with entries $\ip{y_a-c}{y_b-c}$.
\end{definition}
Let $A$ be the centered Gram matrix. Then $A\mathbf1=0$ and $\norm{y_a-y_b}^2=A_{aa}+A_{bb}-2A_{ab}$. Write this as $\bigl(\norm{y_a-y_b}^2\bigr)_{a,b}=\alpha\mathbf1^{\mathsf T}+\mathbf1\alpha^{\mathsf T}-2A$, where $\alpha$ is the vector of the diagonal entries of $A$. Multiply by $J$ from both sides. Since $J\mathbf1=0$ and $JAJ=A$, we get $A=-\frac12J\bigl(\norm{y_a-y_b}^2\bigr)_{a,b}J$. If the points lie in $\R^d$, then $A$ has rank at most $d$, because $A=YY^{\mathsf T}$, where the matrix $Y$ with the rows $y_a-c$ has $d$ columns. Conversely every $A\succeq0$ with
$A\mathbf1=0$ is a centered Gram matrix. For example, the centered Gram matrix of $k$ points with all mutual distances equal to one (a unit regular simplex, Definition~\ref{def:simplex}) is $J/2$.

\section{The dyadic simplex network}\label{sec:haar}
The purpose of this section is to construct the network that is the building block of all upper bounds in this paper. It joins the $2^k$ vertices of a regular simplex to the centroid, and we compute its exact length. The network goes back to Chung and Gilbert \cite{CG}; a similar construction by repeated doubling is in \cite{FGKMP}. Recent preprints of Bardamov \cite{Bardamov26simplex,Bardamov26card}, which are not refereed, report the length of the shortest networks for the vertices of these simplices: for $n=2^k$ it is $\C n-(2\C-1)\sqrt{2/n}$ \cite[Theorem 1.1]{Bardamov26simplex}. We mention this only for comparison. No proof in this paper uses it, and all networks in our upper bounds are given explicitly. For $n=2$ our network has this length. For $n=4$ it is longer by $\sqrt5-\sqrt3-\frac12=0.0040\ldots$, and for large $n$ the difference is of order $n^{-1/2}$, which does not matter for our results. We use our network because all edge lengths are explicit. In Sections~\ref{sec:selfcontained}--\ref{sec:normgraphs} we use many copies of it.

\paragraph{Idea.} Let the simplex have $2^k$ vertices. Join the vertices in pairs, then join pairs of pairs, and so on, in the pattern of a complete binary tree with $k$ levels, until everything is joined at the centroid. The junctions are not placed at the centroids of the groups. They are moved from there toward the centroid of the whole simplex, such that the edges meet at angles close to $120^\circ$. This makes the edges at the leaves a little longer and the other edges shorter. We give explicit
positions and compute all edge lengths. The total length is slightly smaller than $\C\,2^k$ (Lemma~\ref{haar}).

\begin{definition}[Unit regular simplex]\label{def:simplex}
A \emph{unit regular simplex} with $n$ vertices is a set of $n$ points with all pairwise distances equal to one. If $x_1,\dots,x_n$ are orthonormal vectors, the points $y_i=x_i/\sqrt2$ form a unit regular simplex, because $\abs{y_i-y_j}^2=\frac12(\abs{x_i}^2+\abs{x_j}^2)=1$ for $i\ne j$. Its \emph{centroid} is $\frac1n\sum_iy_i$.
\end{definition}

For $n=2^k$ we index the vertices by $\{0,1,\dots,n-1\}$ and use the dyadic hierarchy of index blocks.

\begin{definition}[Dyadic groups]\label{def:dyadic}
For $0\le j\le k$ and $0\le i<2^{k-j}$, the \emph{group} $G_{j,i}=\{i2^j,\dots,(i+1)2^j-1\}$ has \emph{level} $j$ and $2^j$ elements. The level-$k$ group $R=G_{k,0}$ is the \emph{root group}. For $j<k$ the \emph{parent} of $G_{j,i}$ is $G_{j+1,\lfloor i/2\rfloor}$. For a group $G$ at level $j$ and $j\le l\le k$, $A_l(G)$ denotes its unique ancestor at level $l$, so $A_j(G)=G$. For a group $G$ we write
\[
 u_G=\frac1{\abs G}\sum_{i\in G}y_i\qquad\text{and, if $G\ne R$,}\qquad \delta_G=u_G-u_{A_{j+1}(G)} .
\]
\end{definition}

The edges of our network will be combinations of the differences $\delta_G$ along a chain of ancestors. We show below that these differences are orthogonal. We first explain an algebraic convention.

\paragraph{Coordinate support (an algebraic convention).}
The points $y_i=x_i/\sqrt2$ were defined using an orthonormal basis
$x_0,\dots,x_{n-1}$ of $\R^n$. For an index set
$H\subseteq\{0,\dots,n-1\}$ and a vector
$z=\sum_{i=0}^{n-1}z_i x_i$, say that $z$ is \emph{supported on $H$}
if $z_i=0$ for every $i\notin H$. Equivalently,
$z\in\operatorname{span}\{x_i:i\in H\}$. A vector is
\emph{constant on $H$} if all its coordinates $z_i$ for $i\in H$
are equal (its other coordinates need not vanish).
The \emph{coordinate sum on $H$} is $\sum_{i\in H}z_i$.
This is only a convention about coordinates in the fixed basis $x_0,\dots,x_{n-1}$; it is not a condition on the network.
If $z$ is supported on $H$ and
its coordinate sum on $H$ is zero, then
$\ip z w=0$ for every $w$ constant on $H$, since
$\ip z w=c\sum_{i\in H}z_i$ for the common coordinate $c$ of $w$ on $H$.

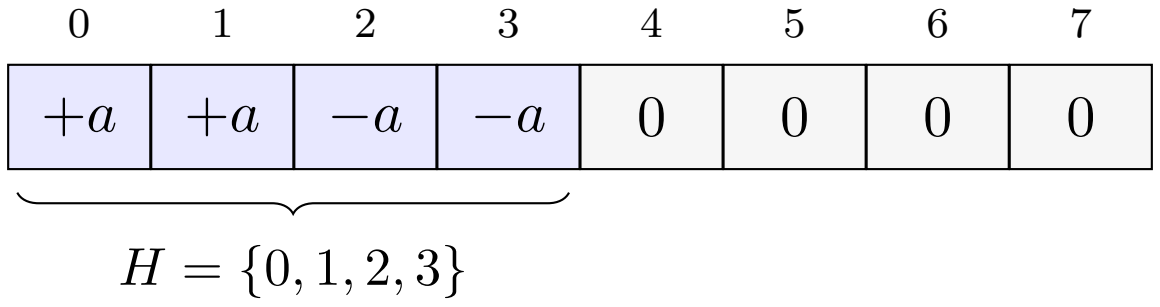
\begin{figure}[htbp]\centering
\begin{tikzpicture}[scale=0.91]
  \foreach \i in {0,...,7} {
    \pgfmathsetmacro{\xx}{1.04*\i}
    \node[draw,minimum width=0.94cm,minimum height=0.69cm,
      fill=\ifnum\i<4 blue!9\else gray!7\fi] (b\i) at (\xx,0) {};
    \node at (\xx,0.68) {\scriptsize $\i$};
  }
  \foreach \i in {0,1}{\node at (b\i.center) {$+a$};}
  \foreach \i in {2,3}{\node at (b\i.center) {$-a$};}
  \foreach \i in {4,5,6,7}{\node at (b\i.center) {$0$};}
  \draw[decorate,decoration={brace,mirror,amplitude=4pt}]
    (-0.45,-0.55)--(3.56,-0.55)
    node[midway,below=6pt] {\small $H=\{0,1,2,3\}$};
\end{tikzpicture}
\caption{Coordinate support for a dyadic difference in $n=8$ coordinates. For $G=\{0,1\}$ and parent $H=\{0,1,2,3\}$, the vector $\delta_G=u_G-u_H$ has coordinates $(a,a,-a,-a,0,0,0,0)$, where $a=1/(4\sqrt2)$. It is supported on $H$ and its coordinate sum vanishes, making it orthogonal to vectors constant on $H$.}\label{fig:coordsupport}
\end{figure}

The purpose of the next lemma is to make the edge lengths of the network computable. It gives the lengths of the vectors $\delta_G$ and shows that those along a chain of ancestors are orthogonal. So the length of a combination of them follows from the theorem of Pythagoras.
\begin{lemma}[Orthogonality of the dyadic differences]\label{lem:dyadicorth}
Let $G$ be a group at level $j<k$.
\begin{enumerate}
\item $\norm{u_G}^2=1/(2\cdot2^{j})$ and $\norm{\delta_G}^2=1/(4\cdot2^j)$.
\item The vectors $\delta_{A_j(G)},\delta_{A_{j+1}(G)},\dots,\delta_{A_{k-1}(G)}$ are pairwise orthogonal.
\item $u_G=u_R+\sum_{l=j}^{k-1}\delta_{A_l(G)}$.
\end{enumerate}
\end{lemma}
\begin{proof}
Write $c_{G}=\abs G^{-1}2^{-1/2}$. In the basis $x_0,\dots,x_{n-1}$, $u_G$ has coordinate $c_G$ at each index of $G$ and $0$ elsewhere.

(1) $\norm{u_G}^2=\abs G c_G^2=1/(2\abs G)=1/(2\cdot2^j)$. Let $H=A_{j+1}(G)$. The vector $\delta_G=u_G-u_H$ is supported on $H$ because both summands vanish outside $H$; its coordinate sum on $H$ is $\abs Gc_G-\abs Hc_H=2^{-1/2}-2^{-1/2}=0$. The vector $u_H$ has the constant coordinate $c_H$ on $H$. By the coordinate-support convention above, $\ip{\delta_G}{u_H}=c_H\sum_{i\in H}(\delta_G)_i=0$. The identity $u_G=u_H+\delta_G$ and Pythagoras now give $\norm{\delta_G}^2=\norm{u_G}^2-\norm{u_H}^2=\frac1{2\cdot2^j}-\frac1{4\cdot2^j}=\frac1{4\cdot2^j}$.

(2) Let $j\le l<l'\le k-1$. The vector $\delta_{A_l(G)}$ is supported on $A_{l+1}(G)$ and has coordinate sum zero there, by the same reasoning as in~(1). Since $l'>l$, the vector $\delta_{A_{l'}(G)}=u_{A_{l'}(G)}-u_{A_{l'+1}(G)}$ has a constant coordinate on $A_{l'}(G)$, and this set contains $A_{l+1}(G)$. Their inner product is that constant multiplied by the zero coordinate sum of $\delta_{A_l(G)}$, so it vanishes.

(3) The sum telescopes: $\sum_{l=j}^{k-1}(u_{A_l(G)}-u_{A_{l+1}(G)})=u_G-u_R$.
\end{proof}

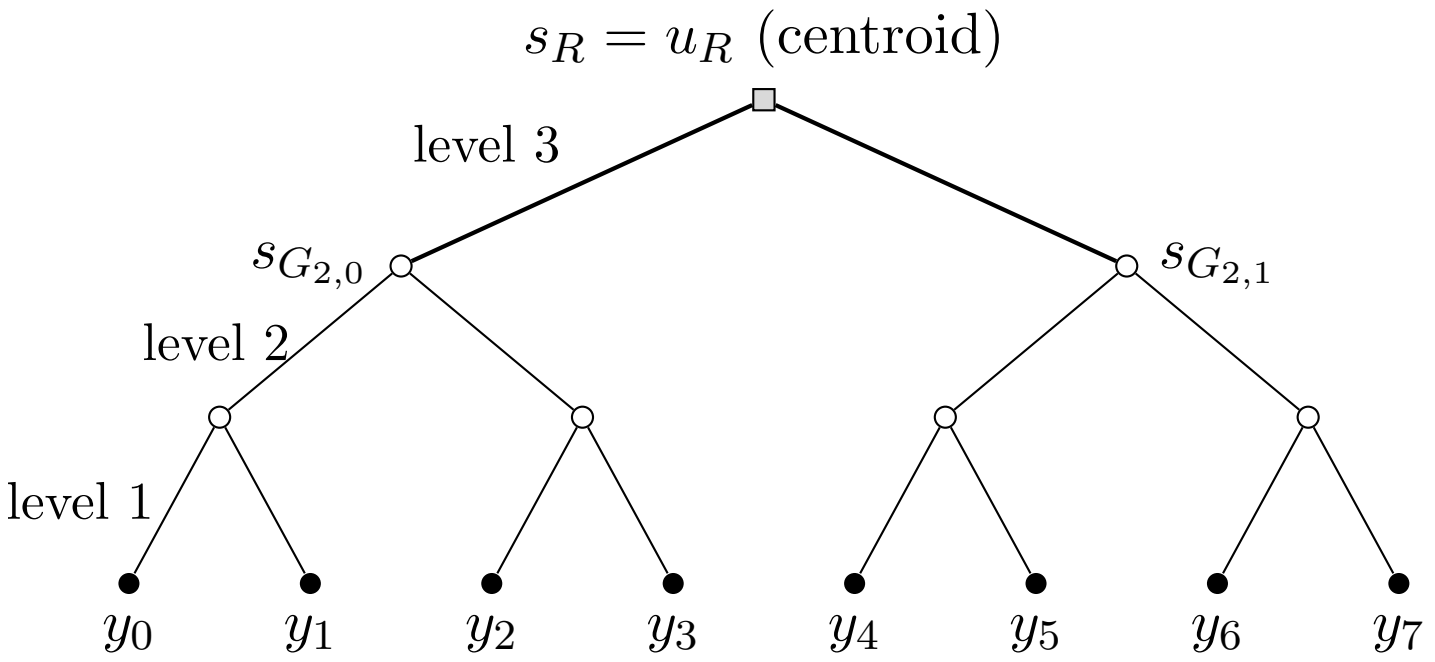
\begin{figure}[t]\centering
\begin{tikzpicture}[scale=1.0]
\node[hub,label=above:{$s_R=u_R$ (centroid)}] (R) at (0,2.6) {};
\node[stp,label=left:{$s_{G_{2,0}}$}] (g20) at (-2.4,1.5) {}; \node[stp,label=right:{$s_{G_{2,1}}$}] (g21) at (2.4,1.5) {};
\draw[thick] (R)--(g20) node[midway,above left]{\small level 3}; \draw[thick] (R)--(g21);
\foreach \x/\nm in {-3.6/0,-1.2/1,1.2/2,3.6/3}{\node[stp] (h\nm) at (\x,0.5) {};}
\draw (g20)--(h0) node[midway,left]{\small level 2}; \draw (g20)--(h1); \draw (g21)--(h2); \draw (g21)--(h3);
\foreach \x/\i in {-4.2/0,-3.0/1,-1.8/2,-0.6/3,0.6/4,1.8/5,3.0/6,4.2/7}{\node[term,label=below:{$y_{\i}$}] (y\i) at (\x,-0.6) {};}
\draw (h0)--(y0) node[midway,left]{\small level 1}; \draw (h0)--(y1); \draw (h1)--(y2); \draw (h1)--(y3);
\draw (h2)--(y4); \draw (h2)--(y5); \draw (h3)--(y6); \draw (h3)--(y7);
\end{tikzpicture}
\caption{The combinatorial structure of the dyadic network $\mathcal H_3$ on $n=8$ simplex vertices (Definition~\ref{def:haarnet}). Edges of level $j$ join a level-$(j-1)$ node to its level-$j$ parent; there are $N_j=n/2^{j-1}$ of them. The junctions are not at the group centroids $u_G$ but are moved from there toward the centroid $u_R$ by the correction terms in $s_G$; this makes all edges at one level equally long and shorter in total.}\label{fig:haar}
\end{figure}

\begin{definition}[The dyadic network]\label{def:haarnet}
For each group $G$ at level $j$ define the point
\[
 s_G=\begin{cases} y_i, & j=0,\ G=\{i\},\\[2pt]
 u_G-\displaystyle\sum_{l=j}^{k-1}2^{-(l-j+1)/2}\,\delta_{A_l(G)}, & 1\le j\le k .\end{cases}
\]
In particular $s_R=u_R$ is the centroid of the simplex. The \emph{dyadic network} $\mathcal H_k$ is the embedded tree with vertices $s_G$ and an edge from $s_G$ to $s_{A_{j+1}(G)}$ for every non-root group $G$ (Figure~\ref{fig:haar}). The points $s_G$ are different from each other; this is shown in Step~4 of the proof of Lemma~\ref{haar}.
\end{definition}
We use this network for every unit regular simplex with $2^k$ vertices, $k\ge1$, in a Euclidean space. Such a simplex is the image of $\{y_0,\dots,y_{n-1}\}$ under an isometry between the affine spans, and we transport $\mathcal H_k$ by this isometry. All points $s_G$ are affine combinations of the $y_i$, so the network lies in the affine span of the simplex and needs no additional dimension. For a regular simplex with another edge length we scale the network.

The next lemma is the main result of this section. It gives the exact length $\Lambda_k$ of the dyadic network and the estimate $\Lambda_k<\C\,2^k$, which is the source of the constant $\C$ in all upper bounds. The lengths of the single edges are needed in Lemma~\ref{attach}.

\begin{lemma}[Dyadic network]\label{haar}
For $n=2^k$ with an integer $k\ge1$, the dyadic network $\mathcal H_k$ is a Steiner tree for the unit regular simplex $\{y_0,\dots,y_{n-1}\}$ together with its centroid. Its length $\Lambda_k=L(\mathcal H_k)$ satisfies
\begin{equation}\label{eq:Lambda}
 \Lambda_k=\frac n{\sqrt3}\sqrt{1-4^{-k}}+\frac{1-2^{-1/2}}{\sqrt3}\sum_{j=2}^k2^{k-j+1}\,2^{-(j-1)/2}\sqrt{1-4^{-(k-j+1)}}<\C n .
\end{equation}
More precisely, the $N_j=n/2^{j-1}$ edges of level $j$ all have length $\ell_j=b_j\sqrt{1-N_j^{-2}}$, where $b_1=1/\sqrt3$ and $b_j=(1-2^{-1/2})/\sqrt{3\cdot2^{j-1}}$ for $j\ge2$.
\end{lemma}
\begin{proof}
\emph{Step 1: leaf edges (level 1).} Let $G_0=\{i\}$ be a singleton and $G_1=A_1(G_0)$. By Lemma~\ref{lem:dyadicorth}(3),
\[
 y_i=u_{G_0}=u_R+\sum_{l=0}^{k-1}\delta_{A_l(G_0)},\qquad s_{G_1}=u_{G_1}-\sum_{l=1}^{k-1}2^{-l/2}\delta_{A_l(G_0)}=u_R+\sum_{l=1}^{k-1}(1-2^{-l/2})\delta_{A_l(G_0)} .
\]
Subtracting,
\[
 y_i-s_{G_1}=\delta_{A_0(G_0)}+\sum_{l=1}^{k-1}2^{-l/2}\delta_{A_l(G_0)}=\sum_{l=0}^{k-1}2^{-l/2}\delta_{A_l(G_0)} .
\]
By Lemma~\ref{lem:dyadicorth}(1)--(2) the summands are orthogonal and $\norm{\delta_{A_l(G_0)}}^2=1/(4\cdot2^l)$. Hence
\[
 \abs{y_i-s_{G_1}}^2=\sum_{l=0}^{k-1}2^{-l}\cdot\frac1{4\cdot2^l}=\frac14\sum_{l=0}^{k-1}4^{-l}=\frac13(1-4^{-k}) .
\]
There are $n=N_1$ such edges, each of length $\frac1{\sqrt3}\sqrt{1-4^{-k}}=b_1\sqrt{1-N_1^{-2}}$.

\emph{Step 2: internal edges (level $j\ge2$).} Let $H$ be a group at level $j-1\ge1$ and $G=A_j(H)$ its parent, so $A_l(H)=A_l(G)$ for $l\ge j$ and $u_H=u_G+\delta_H$. From Definition~\ref{def:haarnet},
\[
 s_H=u_G+\delta_H-2^{-1/2}\delta_H-\sum_{l=j}^{k-1}2^{-(l-j+2)/2}\delta_{A_l(G)},\qquad s_G=u_G-\sum_{l=j}^{k-1}2^{-(l-j+1)/2}\delta_{A_l(G)} .
\]
Subtracting, and using $2^{-(l-j+1)/2}-2^{-(l-j+2)/2}=(1-2^{-1/2})2^{-(l-j+1)/2}$,
\[
 s_H-s_G=(1-2^{-1/2})\Bigl(\delta_H+\sum_{l=j}^{k-1}2^{-(l-j+1)/2}\delta_{A_l(G)}\Bigr).
\]
The vectors $\delta_H,\delta_{A_j(G)},\dots,\delta_{A_{k-1}(G)}$ form part of one ancestor chain, so they are orthogonal. Therefore
\[
 \abs{s_H-s_G}^2=(1-2^{-1/2})^2\Bigl(\frac1{4\cdot2^{j-1}}+\sum_{l=j}^{k-1}\frac{2^{-(l-j+1)}}{4\cdot2^l}\Bigr)=\frac{(1-2^{-1/2})^2}{4\cdot2^{j-1}}\sum_{i=0}^{k-j}4^{-i},
\]
because $2^{-(l-j+1)}2^{j-1}2^{-l}=4^{-(l-j+1)}$. Summing the geometric series,
\[
 \abs{s_H-s_G}^2=\frac{(1-2^{-1/2})^2}{3\cdot2^{j-1}}\bigl(1-4^{-(k-j+1)}\bigr).
\]
There are $2^{k-j+1}=N_j$ groups at level $j-1$, and $4^{-(k-j+1)}=N_j^{-2}$. So each of the $N_j$ level-$j$ edges has length $b_j\sqrt{1-N_j^{-2}}$.

\emph{Step 3: the total length.} Adding the edge lengths of Steps~1 and~2 gives~\eqref{eq:Lambda}. Write $r=j-1$. Then $2^{k-j+1}2^{-(j-1)/2}=n2^{-3r/2}$, and each square root is less than one. Hence
\[
 \Lambda_k<\frac n{\sqrt3}\Bigl(1+(1-2^{-1/2})\sum_{r=1}^{\infty}2^{-3r/2}\Bigr).
\]
The series equals $1/(2\sqrt2-1)$, and
\[
 1+\frac{1-2^{-1/2}}{2\sqrt2-1}=\frac{\sqrt2(2\sqrt2-1)+\sqrt2-1}{\sqrt2(2\sqrt2-1)}=\frac{3}{4-\sqrt2},
\]
so the right side is $\frac{n}{\sqrt3}\cdot\frac3{4-\sqrt2}=\C n$.

\emph{Step 4: the network connects the points.} The graph of $\mathcal H_k$ is a tree (each non-root node has exactly one parent edge), its leaves are the $n$ terminals, and its root is the centroid $u_R$. The points $s_G$ are different. Indeed, for a group $G$ at level $j$ Lemma~\ref{lem:dyadicorth}(3) gives $s_G-u_R=\sum_{l=j}^{k-1}c_l\,\delta_{A_l(G)}$ with $c_l=1$ for $j=0$ and $c_l=1-2^{-(l-j+1)/2}$ for $j\ge1$, so all $c_l$ are positive. If $G'$ and $G''$ are the two groups with the same parent, then $\delta_{G''}=-\delta_{G'}$. Choose one of the two vectors for each such pair. The chosen vectors are orthogonal: if the parents are nested, this is Lemma~\ref{lem:dyadicorth}(2), up to sign, and otherwise their supports are disjoint. So the coefficients of $s_G-u_R$ in this orthogonal family are determined by $s_G$. They show which pairs of groups occur and, by their signs, which group of each pair is an ancestor of $G$ or $G$ itself. So $s_G$ determines $G$. Hence $\mathcal H_k$ is an embedded tree in the sense of Definition~\ref{def:smt}. By Lemma~\ref{rem:union}, possible overlaps of segments only reduce the length of the union.
\end{proof}

\paragraph{Example with four vertices.} Let $n=4$, so $k=2$, and put $u=2^{-1/2}$. The leaves are joined in the two groups $G=\{0,1\}$ and $G'=\{2,3\}$, and then at the centroid $u_R$. By Definition~\ref{def:haarnet}
\[
 s_G=u_G-u\,\delta_G=u_R+(1-u)\,\delta_G ,\qquad y_0=u_R+\delta_G+\delta_{\{0\}} .
\]
So the junction $s_G$ lies on the segment from the centroid $u_R$ of the simplex to the centroid $u_G$ of the group, at the proportion $1-u=0.292\ldots$ of the way. The two differences are orthogonal, with $\norm{\delta_{\{0\}}}^2=\frac14$ and $\norm{\delta_G}^2=\frac18$. Hence
\begin{align*}
 \text{leaf edges:}\quad y_0-s_G&=\delta_{\{0\}}+u\,\delta_G, & \ell_1^2&=\tfrac14+\tfrac12\cdot\tfrac18=\tfrac5{16}, & \ell_1&=\tfrac{\sqrt5}4,\\
 \text{upper edges:}\quad s_G-u_R&=(1-u)\,\delta_G, & \ell_2^2&=\tfrac{(1-u)^2}8, & \ell_2&=\tfrac{1-u}{2\sqrt2}.
\end{align*}
There are four leaf edges and two upper edges, so $\Lambda_2=\sqrt5+\frac{1-u}{\sqrt2}=2.4431\ldots<4\C=2.6793\ldots$. The network is not the shortest one for the four vertices: the formula at the beginning of this section gives $\sqrt3+\frac1{\sqrt2}=2.4391\ldots$. We only need an upper bound. In general the coefficient $2^{-(l-j+1)/2}$ in Definition~\ref{def:haarnet} says by which part of $\delta_{A_l(G)}$ the junction of level $j$ is moved from $u_G$ back toward the centroid $u_R$. For $l=j$ this part is $u$, and it decreases by the factor $u$ for each higher level.

\begin{remark}\label{rem:lambda1}
For $k=1$ the network is the segment $[y_0,y_1]$ through its midpoint, and $\Lambda_1=1$.
\end{remark}

\section{Explicit unbiased bases and the self-contained rate}\label{sec:selfcontained}

The purpose of this section is to prove a first upper bound with the exponent $5/4$, namely $\rho_d\le\C+10d^{-5/4}$ (Theorem~\ref{main}). We combine many copies of the dyadic network in a shared Euclidean space. The proof is complete in itself: it uses only an explicit construction with finite fields. The next two sections improve the constant.

\begin{figure}[htbp]\centering
\begin{tikzpicture}[scale=1.0]
 \draw[gray!60] (-0.3,0)--(5.2,0) node[right,black]{\small $\R^m$, offset $z_a$}; \draw[gray!60] (-0.3,1.5)--(5.2,1.5) node[right,black]{\small $\R^m$, offset $z_b$};
 \node[term,label=above left:{$\frac{v_i}{\sqrt2}+z_a$}] (p) at (1,0) {}; \node[term,label=above:{$\frac{v'_j}{\sqrt2}+z_b$}] (q) at (4.2,1.5) {};
 \draw[thick] (p)--(q) node[midway,above left]{\small $\ge1$};
 \draw[densely dashed] (p)--(4.2,0) node[midway,below]{\small squared length $1-\ip{v_i}{v_j'}$}; \draw[densely dashed] (4.2,0)--(q) node[midway,right]{\small $\abs{z_a-z_b}^2$};
\end{tikzpicture}
\caption{Why offsets work. The squared distance is the sum of the two dashed squares. If $\abs{z_a-z_b}^2$ is at least the largest inner product between the two bases, the distance is at least one.}\label{fig:offset}
\end{figure}
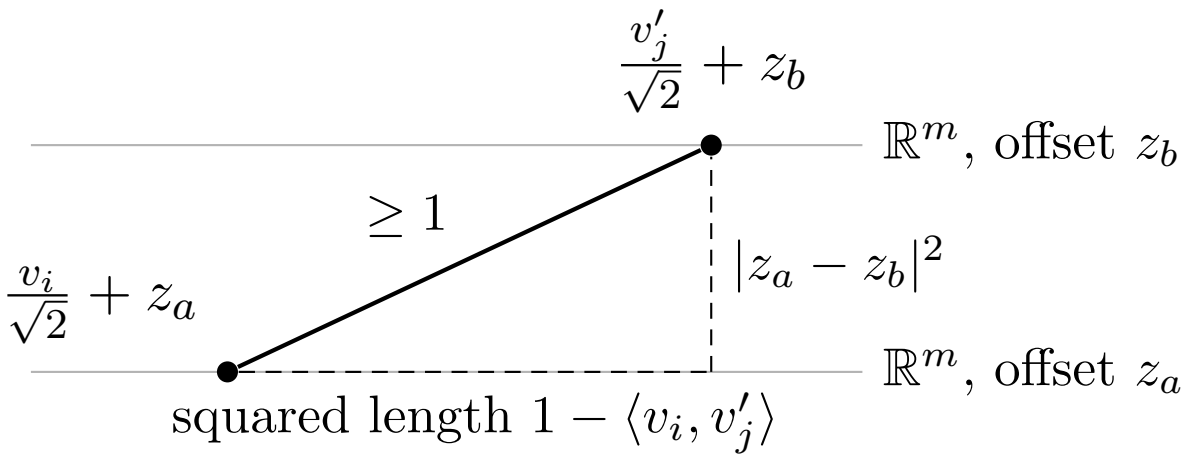

\paragraph{Idea.} Let $v_1,\dots,v_m$ be an orthonormal basis of $\R^m$. The points $v_i/\sqrt2$ form a unit regular simplex. For a second basis $v_1',\dots,v_m'$ we get a second simplex in the same space. The squared distance of two points of different simplices is $1-\ip{v_i}{v_j'}$. This may be less than one, but only a little if all inner products between the bases are small. We repair this by moving the
simplices apart in a few additional dimensions: the simplex number $a$ is translated by a short vector $z_a$, its \emph{offset}, that is orthogonal to $\R^m$ (Figure~\ref{fig:offset}). So we get many unit simplices with mutual distances at least one, in a space whose dimension is only slightly larger than $m$. Since the offsets are short, it costs little to join the centroids of the simplices.

\subsection{Mutually unbiased bases from finite fields}
Real bases of this type were first constructed from quadratic forms by Cameron and Seidel \cite{CS}; see also \cite{CCKS}. We give a simple construction with a complete proof.

\begin{definition}[Mutually unbiased bases]\label{def:mub}
Two orthonormal bases $\{v_i\}$ and $\{v'_j\}$ of $\R^m$ are \emph{unbiased} if $\abs{\ip{v_i}{v'_j}}=m^{-1/2}$ for all $i,j$. The \emph{centroid} of a basis is $\frac1m\sum_iv_i$.
\end{definition}

For a prime power $q$, write $\F_q$ for a field of order $q$. Let $q=2^k$ and fix an identification of the field $\F_q$ with the vector space $\F_2^k$. For $a\in\F_q$ let $M_a\in\F_2^{k\times k}$ be the matrix of the $\F_2$-linear map $y\mapsto ay$. Then $M_a+M_b=M_{a+b}$, $M_0=0$, and $M_a$ is invertible for $a\ne0$. For $x,y\in\F_2^k$ let $x\cdot y=\sum_ix_iy_i\in\F_2$. Index the coordinates of $\R^{q^2}$ by $z=(x,y)\in\F_2^k\times\F_2^k$, and let $e_0$ be the coordinate vector of the index $z=0$. For $a\in\F_q$ and $w\in\F_2^{2k}$ define $v_{a,w}\in\R^{q^2}$ by
\[
 v_{a,w}(z)=q^{-1}(-1)^{x\cdot M_ay+w\cdot z},\qquad z=(x,y).
\]

The next lemma shows that the vectors $v_{a,w}$ have the properties that the construction needs. For each $a$ they form an orthonormal basis, so we get a regular simplex. The inner products between different bases are small, so the simplices nearly have distance one. All bases have the same centroid, so the centroids of the simplices differ only by the offsets.
\begin{lemma}[Unbiased bases]\label{lem:mub}
For each $a\in\F_q$, the $q^2$ vectors $v_{a,w}$, $w\in\F_2^{2k}$, form an orthonormal basis of $\R^{q^2}$. For $a\ne b$ and all $w,w'$, $\abs{\ip{v_{a,w}}{v_{b,w'}}}=1/q$. Every basis has centroid $e_0/q$.
\end{lemma}
\begin{proof}
We use the character identity $\sum_{z\in\F_2^m}(-1)^{\alpha\cdot z}=2^m$ if $\alpha=0$ and $0$ otherwise.

\emph{Orthonormality.} For fixed $a$, the quadratic sign $(-1)^{x\cdot M_ay}$ appears in both factors and cancels, so
\[
 \ip{v_{a,w}}{v_{a,w'}}=q^{-2}\sum_z(-1)^{(w+w')\cdot z},
\]
which is $q^{-2}\cdot q^2=1$ if $w=w'$ and $0$ otherwise. So the $q^2$ vectors are orthonormal in $\R^{q^2}$, hence a basis.

\emph{Cross inner products.} Let $a\ne b$, put $N=M_a+M_b=M_{a+b}$, which is invertible, and write $w+w'=(\alpha,\beta)$ with $\alpha,\beta\in\F_2^k$. Then
\[
 q^2\ip{v_{a,w}}{v_{b,w'}}=\sum_{x,y}(-1)^{x\cdot Ny+\alpha\cdot x+\beta\cdot y}=\sum_y(-1)^{\beta\cdot y}\sum_x(-1)^{x\cdot(Ny+\alpha)} .
\]
The inner sum equals $q$ if $Ny=\alpha$ and $0$ otherwise. Exactly one $y$, namely $y=N^{-1}\alpha$, survives, so the double sum is $q(-1)^{\beta\cdot N^{-1}\alpha}$. Dividing by $q^2$ gives absolute value $1/q$.

\emph{Centroid.} For each coordinate $z=(x,y)$,
\[
 \frac1{q^2}\sum_wv_{a,w}(z)=q^{-3}(-1)^{x\cdot M_ay}\sum_w(-1)^{w\cdot z}=\begin{cases}q^{-3}\cdot q^2=q^{-1},&z=0,\\0,&z\ne0,\end{cases}
\]
since $x\cdot M_ay=0$ at $z=0$. So the centroid is $e_0/q$ for every $a$.
\end{proof}

\subsection{The block construction}

\begin{definition}[Block configuration]\label{def:blocks}
Let $q=2^k$ with an integer $k\ge1$. In $\R^{q^2}\oplus\R^q$ let $W=\{w\in\R^q:\ip w{\mathbf 1}=0\}$, a $(q-1)$-dimensional subspace. Write $\F_q=\{a_1,\dots,a_q\}$ and define the \emph{offsets}
\[
 z_a=\frac{e_a-q^{-1}\mathbf1}{\sqrt{2q}}\in W\qquad(a\in\F_q),
\]
where $e_a$ is the coordinate vector of $\R^q$ indexed by $a$. The \emph{terminals} are
\[
 p_{a,w}=\tfrac1{\sqrt2}v_{a,w}+z_a\in\R^{q^2}\oplus W,\qquad a\in\F_q,\ w\in\F_2^{2k}.
\]
The set $B_a=\{p_{a,w}:w\in\F_2^{2k}\}$ is the \emph{block} of $a$. We also put $c=e_0/(q\sqrt2)\in\R^{q^2}$, with $e_0$ as in Lemma~\ref{lem:mub}. By that lemma the points $v_{a,w}/\sqrt2$, $w\in\F_2^{2k}$, have the centroid $c$ for every $a$. All terminals lie in the affine space $\R^{q^2}\oplus W$ of dimension $d_q=q^2+q-1$.
\end{definition}

\begin{figure}[t]\centering
\begin{tikzpicture}[scale=1.05]
\foreach \ang/\lab in {90/1,210/2,330/3}{
 \begin{scope}[shift={(\ang:2.6)}]
  \node[term] (a1) at (-0.55,-0.32) {}; \node[term] (a2) at (0.55,-0.32) {}; \node[term] (a3) at (0,0.63) {};
  \draw[black!35] (a1)--(a2)--(a3)--cycle;
  \node[stp] (cc) at (0,0) {};
  \draw (cc)--(a1); \draw (cc)--(a2); \draw (cc)--(a3);
  \ifnum\lab=1 \node[right] at (0.62,0.1) {\small block $B_{a_1}$};\else \node at (0,-0.72) {\small block $B_{a_\lab}$};\fi
 \end{scope}}
\node[hub,label={[yshift=-2pt]below:{\small center}}] (H) at (0,0) {};
\foreach \ang in {90,210,330}{\draw[thick,densely dashed] (H)--(\ang:2.6);}
\end{tikzpicture}
\caption{Schematic of the block construction (Definition~\ref{def:blocks}). Each block is a unit regular simplex of $q^2$ terminals with its own copy of the dyadic network (solid). The block centroids $c+z_a$ form a small regular simplex of side $q^{-1/2}$ in the offset space $W$, joined by a scaled dyadic network (dashed). Only $q=3$ blocks are drawn for legibility; the construction uses $q=2^k$ blocks.}\label{fig:blocks}
\end{figure}
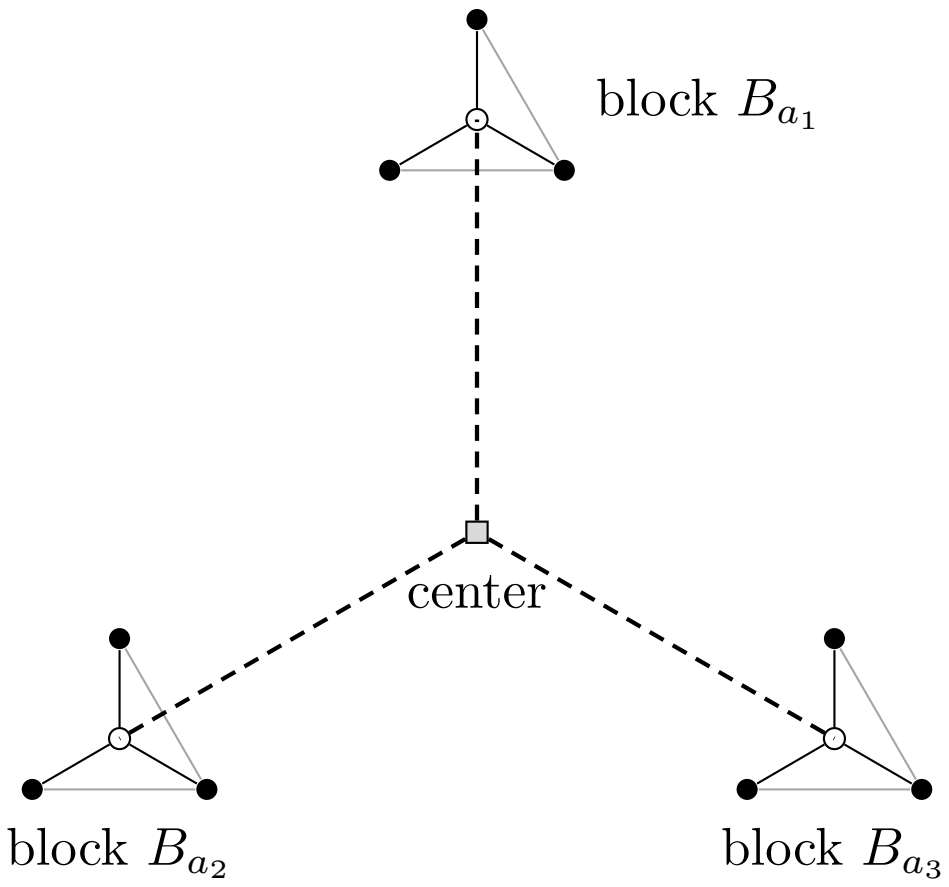

The offsets have to compensate for the positive inner products between vectors of different bases. The purpose of the next lemma is to verify this: all distances between terminals are at least one, which gives a lower bound for the minimum spanning tree. The lemma also describes the simplex formed by the centroids, which is needed to join the blocks.

\begin{lemma}[Separation]\label{lem:separation}
In the configuration of Definition~\ref{def:blocks}:
\begin{enumerate}
\item $\abs{z_a-z_b}^2=1/q$ for $a\ne b$;
\item distinct terminals of one block are at distance exactly one;
\item terminals of different blocks are at distance at least one;
\item each block $B_a$ is a unit regular simplex with centroid $c+z_a$.
\end{enumerate}
\end{lemma}
\begin{proof}
(1) $z_a-z_b=(e_a-e_b)/\sqrt{2q}$, so $\abs{z_a-z_b}^2=2/(2q)=1/q$.

(2) Two terminals of $B_a$ differ by $(v_{a,w}-v_{a,w'})/\sqrt2$, whose squared norm is $\frac12(1+1-0)=1$ by orthonormality.

(3) For $a\ne b$ the difference $p_{a,w}-p_{b,w'}$ has the component $(v_{a,w}-v_{b,w'})/\sqrt2$ in $\R^{q^2}$ and $z_a-z_b$ in $W$; these are orthogonal. Hence, by Lemma~\ref{lem:mub},
\[
 \abs{p_{a,w}-p_{b,w'}}^2=\tfrac12\bigl(2-2\ip{v_{a,w}}{v_{b,w'}}\bigr)+\frac1q=1-\ip{v_{a,w}}{v_{b,w'}}+\frac1q\ge1-\frac1q+\frac1q=1 .
\]

(4) By~(2) the block is a unit regular simplex. Its centroid is $\frac1{\sqrt2}\cdot\frac{e_0}q+z_a=c+z_a$ by Lemma~\ref{lem:mub}.
\end{proof}

The next theorem is the result of this section. It combines the lower bound for the minimum spanning tree with the length of the dyadic networks, first in the special dimensions $d_q$ and then, by monotonicity, in all dimensions.
\begin{theorem}[Self-contained bound]\label{main}
For every integer $d\ge1$, $\rho_d\le\C+10d^{-5/4}$. More precisely, for $q=2^k$ with an integer $k\ge1$ and $d_q=q^2+q-1$,
\[
 \rho_{d_q}<\C+\frac{\C(1+\sqrt q)}{q^3-1}.
\]
\end{theorem}
\begin{proof}
\emph{Step 1: the minimum spanning tree.} There are $q\cdot q^2=q^3$ terminals with pairwise distances at least one (Lemma~\ref{lem:separation}). By Proposition~\ref{prop:basic}(4), $\M\ge q^3-1$.

\emph{Step 2: a Steiner tree.} Each block is a unit regular simplex with $q^2=2^{2k}$ vertices. By Lemma~\ref{haar} a copy of $\mathcal H_{2k}$ connects it to its centroid $c+z_a$ with length $\Lambda_{2k}$. The $q$ centroids $c+z_a$ form a regular simplex of side $q^{-1/2}$ by Lemma~\ref{lem:separation}(1). Scaling Lemma~\ref{haar} by $q^{-1/2}$, a copy of $q^{-1/2}\mathcal H_k$ connects all centroids with length $q^{-1/2}\Lambda_k$. The union of these $q+1$ trees is connected and contains all terminals. By Lemma~\ref{rem:union} $\Smt$ is at most the sum of their lengths, and by Lemma~\ref{haar}
\[
 \Smt\le q\Lambda_{2k}+q^{-1/2}\Lambda_k<\C\bigl(q\cdot q^2+q^{-1/2}q\bigr)=\C(q^3+\sqrt q).
\]

\emph{Step 3: the ratio in dimension $d_q$.}
\[
 \rho_{d_q}\le\frac{\Smt}{\M}<\frac{\C(q^3+\sqrt q)}{q^3-1}=\C+\frac{\C(1+\sqrt q)}{q^3-1}.
\]

\emph{Step 4: all dimensions $d\ge5$.} Let $q$ be the largest power of two with $d_q\le d$; since $d_2=5$, $q\ge2$. (The first dimensions are $d_2=5$, $d_4=19$, $d_8=71$, $d_{16}=271$. For $d$ between two of them we use the smaller one.) The next power gives $d_{2q}=4q^2+2q-1>d$, so $d<4q^2+2q-1\le5q^2$ (as $2q-1\le q^2$), that is, $q>(d/5)^{1/2}$. Moreover $q^3-1\ge\frac78q^3$ and $1\le\sqrt q/\sqrt2$, so $1+\sqrt q\le(1+2^{-1/2})\sqrt q$. By Proposition~\ref{prop:basic}(2) and Step~3,
\begin{align*}
 \rho_d-\C\le\rho_{d_q}-\C&\le\frac{8\C(1+2^{-1/2})}{7}\,q^{-5/2}\\
 &<\frac{8\C(1+2^{-1/2})}{7}\Bigl(\frac5d\Bigr)^{5/4}=\frac{8\C(1+2^{-1/2})5^{5/4}}{7}\,d^{-5/4}.
\end{align*}
The constant equals $9.7708\ldots<10$.

\emph{Step 5: $d\le4$.} Here $\C+10d^{-5/4}\ge\C+10\cdot4^{-5/4}>1\ge\rho_d$ by Proposition~\ref{prop:basic}(1).
\end{proof}

\section{A uniform bound from rectangular grids}\label{sec:rectgrid}
The constructions above improve in large dimensions. We now give an explicit uniform coefficient by allowing the two sides of the grid to have different lengths. The proof uses the attachment identity and a small table of parameters. For clarity, a Hadamard matrix of order $m$ is a matrix of signs $H$ satisfying $HH^{\mathsf T}=mI$.

\subsection{Two tools}
The proofs below use an attachment identity for the dyadic network and a supply of Hadamard matrices. Both are elementary and we prove them here.

\begin{figure}[t]\centering
\begin{tikzpicture}[scale=1.0]
\draw[black!30] (-4.2,0)--(4.2,0); \node[black!50,left] at (-4.3,0) {\small simplex};
\foreach \x in {-3.6,-2.4,-1.2,0,1.2,2.4,3.6}{}
\foreach \x/\i in {-3.9/0,-2.7/1,-1.5/2,-0.3/3,0.3/4,1.5/5,2.7/6,3.9/7}{\node[term] (y\i) at (\x,0) {};}
\node[stp] (h0) at (-3.3,0.45) {}; \node[stp] (h1) at (-0.9,0.45) {}; \node[stp] (h2) at (0.9,0.45) {}; \node[stp] (h3) at (3.3,0.45) {};
\draw (y0)--(h0)--(y1); \draw (y2)--(h1)--(y3); \draw (y4)--(h2)--(y5); \draw (y6)--(h3)--(y7);
\node[stp] (g0) at (-2.1,1.1) {}; \node[stp] (g1) at (2.1,1.1) {};
\draw (h0)--(g0)--(h1); \draw (h2)--(g1)--(h3);
\node[stp] (r) at (0,1.9) {};
\draw (g0)--(r)--(g1);
\node[hub,label=right:{hub $H$ at height $L$}] (H) at (0,3.6) {};
\draw[thick] (r)--(H);
\draw[-{Latex[length=2mm]}] (6.4,0)--(6.4,3.6) node[pos=0.75,right]{$\nu$};
\draw[dotted] (4.2,0.45)--(5.4,0.45) node[right]{\small $s_1$};
\draw[dotted] (4.2,1.1)--(5.4,1.1) node[right]{\small $s_2$};
\draw[dotted] (4.2,1.9)--(5.4,1.9) node[right]{\small $s_3$};
\end{tikzpicture}
\caption{The attachment identity (Lemma~\ref{attach}), drawn for $n=8$. The vertical direction is $\nu$, orthogonal to the simplex. Level-$j$ junctions are lifted to height $s_j$, the root is joined to the hub at height $L$, and the optimal increments are $x_j=s_j-s_{j-1}=b_j/N_j$.}\label{fig:attach}
\end{figure}
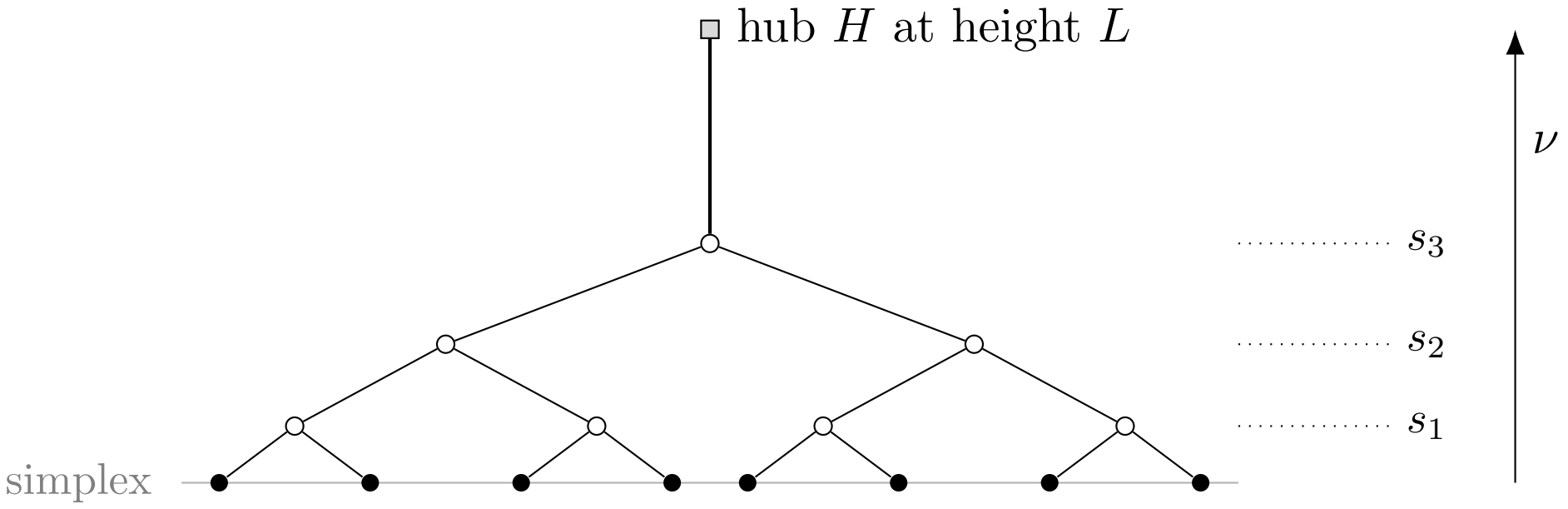

\begin{lemma}[Attachment identity]\label{attach}
Let a point $H$ (the \emph{hub}) lie at distance $L\ge1/\sqrt{6n}$ from the centroid of a unit regular simplex with $n=2^k$ vertices, where $k\ge1$ is an integer, in a direction orthogonal to the affine span of the simplex. Then there is a Steiner tree for the simplex vertices together with $H$ of length
\[
 \C(n-n^{-1/2})+L .
\]
\end{lemma}
\begin{proof}
\emph{Plan.} We lift the junctions of $\mathcal H_k$ toward the hub. The heights are free parameters, and the length splits into one summand for each level. So we can choose the best height difference for each level separately.

Let $\nu$ be the unit vector from the centroid toward $H$. The network $\mathcal H_k$ lies in the affine span of the simplex, so $\nu$ is orthogonal to all its edges.

\emph{Step 1: the lifted network.} Fix numbers $0=s_0\le s_1\le\dots\le s_k\le L$. Move every level-$j$ node of $\mathcal H_k$ by $s_j\nu$ (leaves, at level $0$, stay fixed), and add the segment from the moved root $u_R+s_k\nu$ to $H=u_R+L\nu$ (Figure~\ref{fig:attach}). A level-$j$ edge joins a level-$(j-1)$ node to a level-$j$ node; after the move its horizontal component (orthogonal to $\nu$) is unchanged, of length $\ell_j$, and its component along $\nu$ is $x_j=s_j-s_{j-1}$. By orthogonality its length is $\sqrt{\ell_j^2+x_j^2}$. The final segment has length $L-s_k=L-\sum_jx_j$. So the total length is
\[
 \Lambda(x_1,\dots,x_k)=L+\sum_{j=1}^k\Bigl(N_j\sqrt{\ell_j^2+x_j^2}-x_j\Bigr),
\]
valid whenever $x_j\ge0$ and $\sum_jx_j\le L$. So each unit of height that is gained at level $j$ makes the $N_j$ edges of this level steeper and longer, and makes the single last segment shorter. The summand of level $j$ contains only $x_j$. The levels are connected only by the condition $\sum_jx_j\le L$. So we minimize each summand separately, and check afterwards that this condition holds. The moved nodes are different points, because their projections to the affine span are the different points $s_G$. If $s_k=L$, the moved root is $H$ itself, and the last segment is omitted.

\emph{Step 2: optimizing each level.} Each summand $\phi_j(x)=N_j\sqrt{\ell_j^2+x^2}-x$ has the derivative $N_jx/\sqrt{\ell_j^2+x^2}-1$ and the second derivative $N_j\ell_j^2(\ell_j^2+x^2)^{-3/2}>0$. So it is strictly convex, and it has its minimum where the derivative vanishes. Here $N_j\ge N_k=2$ for all $j\le k$. The derivative vanishes at $x_j=\ell_j/\sqrt{N_j^2-1}$. Since $\ell_j=b_j\sqrt{1-N_j^{-2}}=b_j\sqrt{N_j^2-1}/N_j$, this is $x_j=b_j/N_j$. At this point $\ell_j^2+x_j^2=b_j^2(1-N_j^{-2})+b_j^2N_j^{-2}=b_j^2$, so $\phi_j(x_j)=b_jN_j-b_j/N_j$.

\emph{Step 3: feasibility.} Using $(1-2^{-1/2})=(\sqrt2-1)/\sqrt2$ and $\sum_{r=1}^{k-1}2^{r/2}=\sqrt2(2^{(k-1)/2}-1)/(\sqrt2-1)$,
\[
 \sum_{j=1}^kx_j=\sum_j\frac{b_j}{N_j}=\frac1{\sqrt3\,n}\Bigl(1+(1-2^{-1/2})\sum_{r=1}^{k-1}2^{r/2}\Bigr)=\frac1{\sqrt3\,n}\Bigl(1+\sqrt{n/2}-1\Bigr)=\frac1{\sqrt{6n}} .
\]
Here $r=j-1$, and we used $b_j/N_j=\frac{1-2^{-1/2}}{\sqrt3\,n}\,2^{r/2}$ for $j\ge2$ and $n=2^k$. Since $L\ge1/\sqrt{6n}$, the choice $x_j=b_j/N_j$ is feasible for all $j$ at the same time.

\emph{Step 4: the value.} The total is $L+\sum_jb_jN_j-\sum_jb_j/N_j$. As in Step~3 of Lemma~\ref{haar},
\[
 \sum_jb_jN_j=\frac n{\sqrt3}\Bigl(1+(1-2^{-1/2})\sum_{r=1}^{k-1}2^{-3r/2}\Bigr)=\C n-\frac n{\sqrt3}(1-2^{-1/2})\sum_{r\ge k}2^{-3r/2}.
\]
The sum in the last term is a geometric series, and with $n=2^k$ it equals $n^{-3/2}\frac{2\sqrt2}{2\sqrt2-1}$. We compute the coefficient. By Step~3 of Lemma~\ref{haar}, $\C=\frac1{\sqrt3}\bigl(1+\frac{1-2^{-1/2}}{2\sqrt2-1}\bigr)$, that is,
$\frac{1-2^{-1/2}}{\sqrt3(2\sqrt2-1)}=\C-\frac1{\sqrt3}$. Writing $2\sqrt2=(2\sqrt2-1)+1$ we get
\[
 \frac{(1-2^{-1/2})\,2\sqrt2}{\sqrt3\,(2\sqrt2-1)}=\frac{1-2^{-1/2}}{\sqrt3}+\C-\frac1{\sqrt3}=\C-\frac1{\sqrt6}.
\]
Hence $\sum_jb_jN_j=\C n-(\C-1/\sqrt6)n^{-1/2}$. Subtracting $\sum_jb_j/N_j=1/\sqrt{6n}$ gives total length $L+\C n-\C n^{-1/2}$, as claimed. The optimization concerns this particular network only; global optimality is not needed.
\end{proof}

\paragraph{Example.} For $n=2$ the simplex is a segment of length one with the midpoint $u_R$, and there is one level with $N_1=2$ and $\ell_1=\frac12$. The junction is lifted from the midpoint by $x_1=\frac{1}{2\sqrt3}$. Then the two lifted edges have the length $\frac1{\sqrt3}$ and meet at an angle of $120^\circ$. If $L>\frac1{2\sqrt3}$, there is also the segment from the junction to the hub, and all three angles are $120^\circ$. If $L=\frac1{2\sqrt3}$, the junction is the hub itself and there is no third edge. In both cases the total length is
\[
 \tfrac2{\sqrt3}+L-\tfrac1{2\sqrt3}=L+\tfrac{\sqrt3}2=L+\C\bigl(2-2^{-1/2}\bigr).
\]
Without the lift the length is $1+L$.

We need the following construction over prime powers because the order test in Appendix~\ref{app:cert} allows composite field orders such as $27$.

\begin{lemma}[A sign matrix]\label{lem:sign}
Let $q\equiv3\pmod4$ be a prime power. There is a $(q+1)\times(q+1)$ matrix $H$ with entries $\pm1$ such that $HH^{\mathsf T}=(q+1)I$.
\end{lemma}
\begin{proof}
Define $\chi(0)=0$ and $\chi(g^j)=(-1)^j$ for a generator $g$ of the cyclic group $\F_q^\times$. This is well defined since $q-1$ is even. It is multiplicative and sums to zero since even and odd exponents occur equally often. Moreover $-1=g^{(q-1)/2}$, so $\chi(-1)=-1$ because $(q-1)/2$ is odd.

Index rows and columns by $\{\infty\}\cup\F_q$. Let all entries of the row $\infty$ be $1$. For $y\in\F_q$ put
\[
 H_{y,\infty}=-1,\qquad H_{y,x}=\begin{cases}1,&x=y,\\ \chi(x-y),&x\ne y,\end{cases}\qquad(x\in\F_q).
\]
All entries are $\pm1$, so every row has squared norm $q+1$. We check that different rows are orthogonal.

\emph{Row $\infty$ and row $y$.} The inner product is $-1+1+\sum_{x\ne y}\chi(x-y)=0$.

\emph{Rows $y\ne z$ in $\F_q$.} The column $\infty$ contributes $1$. The columns $x=y$ and $x=z$ contribute $\chi(y-z)$ and $\chi(z-y)=\chi(-1)\chi(y-z)=-\chi(y-z)$, which cancel. It remains to show
\[
 \sum_{x\ne y,z}\chi(x-y)\chi(x-z)=-1 .
\]
For $x\ne z$ we have $\chi(x-z)=\chi\bigl((x-z)^{-1}\bigr)$, so the summand equals $\chi(\xi)$ with $\xi=(x-y)/(x-z)=1+(z-y)/(x-z)$. When $x$ runs through $\F_q\setminus\{z\}$, $\xi$ runs through $\F_q\setminus\{1\}$, and $x=y$ corresponds to $\xi=0$. Hence the sum is
$\sum_{\xi\ne0,1}\chi(\xi)=0-\chi(1)=-1$.
\end{proof}

We first describe the cost of joining points within one group. We then construct the bases on a rectangular grid.

\begin{lemma}[Joining orthonormal points to the origin]\label{lem:tozero}
Let $u=1/\sqrt2$, $A_0=u-\C$ and let $S(n)=\sum_aa^{-1/2}$ run over the distinct powers of two in the binary expansion of $n$. For $n$ orthonormal vectors $v_i$ the points $uv_i$ can be joined to the origin by a network of length at most $\C n+A_0S(n)$. Consequently a regular simplex with $r$ vertices and edge length $h$ can be joined to its centroid at cost at most $h(\C r+A_0S(r))$, and for small $r$ at cost at most $hH(r)$, where
\[
 H(2)=1,\quad H(3)=\sqrt3,\quad H(4)=\sqrt5+1/\sqrt2-1/2,\qquad H(r)=\C r+A_0S(r)\ (r\ge5).
\]
\end{lemma}
\begin{proof}
On each dyadic part of size $a\ge2$ apply Lemma~\ref{attach} with $L=u/\sqrt a$, and use one segment for a part of size one. Summing over the parts gives $\C n+A_0S(n)$. Orthogonal projection onto the affine span of the points does not increase lengths and sends the origin to the centroid, which gives the statement for a regular simplex after scaling by $h$. The three special values use a segment, the equilateral star and the four-leaf tree of Section~\ref{sec:haar}; in that tree the four leaf edges have total length $\sqrt5$ and the two edges to the root contribute $1/\sqrt2-1/2$.
\end{proof}

\begin{lemma}[Grid bases]\label{lem:grid}
Let $p$ be a prime power and let $1\le k\le p$ be an order for which a Hadamard matrix exists. Then $\R^{pk}$ has $p$ orthonormal bases whose cross inner products have absolute value at most $1/k$.
\end{lemma}
\begin{proof}
Take $X\subseteq\F_p$ with $\abs X=k$ and use the coordinates $X\times\F_p$. For each slope $a\in\F_p$ partition the grid into the $p$ lines $y=ax+b$, and on each line place the rows of an orthogonal sign matrix with entries $\pm1/\sqrt k$. Each slope gives an orthonormal basis of $\R^{pk}$. Lines of different slopes meet in at most one coordinate, so the absolute inner product of two vectors from different bases is at most $1/k$, since only one coordinate can contribute and that product has absolute value $1/k$. Orders that are powers of two come from tensoring with $2^{-1/2}\bigl(\begin{smallmatrix}1&1\\1&-1\end{smallmatrix}\bigr)$, and order $t+1$ for a prime power $t\equiv3\pmod 4$ from Lemma~\ref{lem:sign}.
\end{proof}

\subsection{The bound}
\begin{theorem}\label{rectgrid}
For every integer $d\ge2$ we have $\rho_d-\C\le0.94d^{-5/4}$.
\end{theorem}
\begin{proof}
Use $u,A_0,S(n),H(r)$ from Lemma~\ref{lem:tozero}. For a prime power $p$, an available Hadamard order $1\le k\le p$ and $2\le r\le p$, take $r$ of the orthonormal bases supplied by Lemma~\ref{lem:grid} in $\R^{pk}$. Their cross inner products have absolute value at most $1/k$.

Choose $n\le pk$ vectors per basis. For basis $a$ take terminals $o_a\pm uv$, where the $o_a$ form a regular simplex of edge $1/\sqrt k$ orthogonal to the grid space. Within one basis distances are one or $\sqrt2$. Across bases squared distances are at least $1+1/k-1/k=1$. Join each sign separately to its offset, then connect the offsets. The minimum spanning tree has length at least $2rn-1$, so
\begin{equation}\label{rectestimate}
 \rho_d-\C\le\frac{\C+H(r)/\sqrt k+2rA_0 S(n)}{2rn-1}
 \qquad(d\ge pk+r-1).
\end{equation}

\emph{The range $d\ge2111$.}
For successive powers of two $p\ge64$, use $r=p$, $k=cp$ for $c=1/2,3/4,1$ in this order, and $n=pk$. The orders are dyadic or $12$ times a power of two, available by tensor doubling and Lemma~\ref{lem:sign} with prime $11$. The first starting dimension is $64\cdot32+63=2111$. Each choice covers all dimensions from its starting dimension up to the next starting dimension minus one. In these three ranges $d/n$ is at most
\[
 3/2+2/p,\qquad 4/3+4/(3p),\qquad 2+2/p
\]
respectively, the last range ending just before the first choice for $2p$. Put $b_c=1,3,1$ respectively. Then $S(n)\le b_c/\sqrt n$, since in the middle case the binary parts are $2n/3,n/3$ and $\sqrt{3/2}+\sqrt3<3$. Substituting $H(p)=\C p+A_0/\sqrt p$ in \eqref{rectestimate} gives
\[
 d^{5/4}(\rho_d-\C)\le
 \left(\frac dn\right)^{5/4}
 \frac{c^{1/4}}{2-1/(cp^3)}
 \left(\frac{0.67}{\sqrt p}+
 \frac{0.67+0.038/p^{3/2}}{\sqrt c}
 +\frac{0.076 b_c}{\sqrt{cp}}\right).
\]
For each fixed $c$ substitute the indicated upper bound on $d/n$. Every factor is then positive and nonincreasing for $p\ge64$: the $d/n$ bounds decrease, the denominator $2-1/(cp^3)$ increases, and every nonconstant term in the last parenthesis is a positive multiple of a negative power of $p$. Hence evaluating at $p=64$ suffices; the three bounds are less than $0.75,0.61,0.93$ respectively. These comparisons can be checked with rational enclosures and fourth powers.

\emph{The remaining dimensions.}
Table~\ref{tab:rectcert} gives a finite verification. For each interval $[a,b]$ the last column bounds $10^{10}(\rho_d-\C)$ from above. The first two rows use the triangle and tetrahedron, with gaps at most $\sqrt3/2-\C$ and $H(4)/3-\C$. In each other row $pk+r-1\le a$, $k$ is dyadic and $p$ is a prime power. For an integer check put $T=10^{10}$ and replace each square root $\sqrt{x/y}$ by
\[
 R(x,y)=\frac{1+\lfloor\sqrt{\lfloor xT^2/y\rfloor}\rfloor}{T}.
\]
Use $\C<0.66984$, $A_0<0.03728$, $H(3)<1.73206$ and $H(4)<2.4432$. Use $R(1,k)$ for the reciprocal root and $R(1,h)$ on each binary part $h$ in $S$. Multiply the resulting right side of \eqref{rectestimate} by $T$ and round up to get $E$. The final check for every row is $(50E)^4 b^5\le(47T)^4$. This proves the estimate up to the upper endpoint of each interval.
\end{proof}

\begin{table}[htbp]
\centering\small
\caption{Parameters certifying the uniform estimate. The first two rows use single simplices.}\label{tab:rectcert}
\begin{tabular}{@{}rrrrrrr@{}}\toprule
$a$ & $b$ & $p$ & $k$ & $r$ & $n$ & $E$\\\midrule
2 & 3 & -- & -- & -- & -- & 2000000000\\
4 & 4 & -- & -- & -- & -- & 1500000000\\
5 & 6 & 2 & 2 & 2 & 4 & 967671188\\
7 & 8 & 3 & 2 & 2 & 6 & 676935020\\
9 & 11 & 4 & 2 & 2 & 8 & 461183440\\
12 & 12 & 5 & 2 & 2 & 10 & 393618571\\
13 & 14 & 5 & 2 & 4 & 10 & 343515770\\
15 & 16 & 7 & 2 & 2 & 14 & 292667714\\
17 & 22 & 4 & 4 & 2 & 16 & 191606350\\
23 & 30 & 5 & 4 & 4 & 20 & 133026416\\
31 & 38 & 7 & 4 & 4 & 28 & 99576851\\
39 & 51 & 8 & 4 & 8 & 32 & 67734521\\
52 & 59 & 11 & 4 & 8 & 44 & 56477405\\
60 & 69 & 13 & 4 & 8 & 52 & 47034826\\
70 & 97 & 8 & 8 & 4 & 64 & 30742107\\
98 & 136 & 11 & 8 & 11 & 88 & 20152957\\
137 & 196 & 16 & 8 & 8 & 128 & 12808088\\
197 & 246 & 23 & 8 & 11 & 176 & 9621764\\
247 & 316 & 29 & 8 & 14 & 224 & 7037505\\
317 & 483 & 17 & 16 & 17 & 256 & 4145157\\
484 & 699 & 27 & 16 & 27 & 416 & 2614266\\
700 & 1081 & 41 & 16 & 41 & 640 & 1515895\\
1082 & 2025 & 32 & 32 & 32 & 1024 & 691959\\
2026 & 2111 & 61 & 32 & 61 & 1920 & 381551\\
\bottomrule
\end{tabular}
\end{table}

\section{Packing the graphs of quadratic maps}\label{sec:normgraphs}
The purpose of this section is to prove the upper bound with the exponent $4/3$ (Theorem~\ref{thm:norm}). The packings of Sections~\ref{sec:selfcontained} and~\ref{sec:rectgrid} use orthonormal bases whose cross inner products are small in absolute value. In dimension $m$ they provide about $m^{3/2}$ terminals, which gives the exponent $5/4$. We now use a different family of unit vectors, built from the graphs of quadratic maps over a finite field. In dimension about $q^3$ it provides about $q^5$ terminals, which gives the exponent $4/3$. The price is that its inner products are controlled on one side only; Subsection~\ref{sec:nosign} shows that direct signing cannot halve the upper coefficient.

\subsection{Idea of the construction}
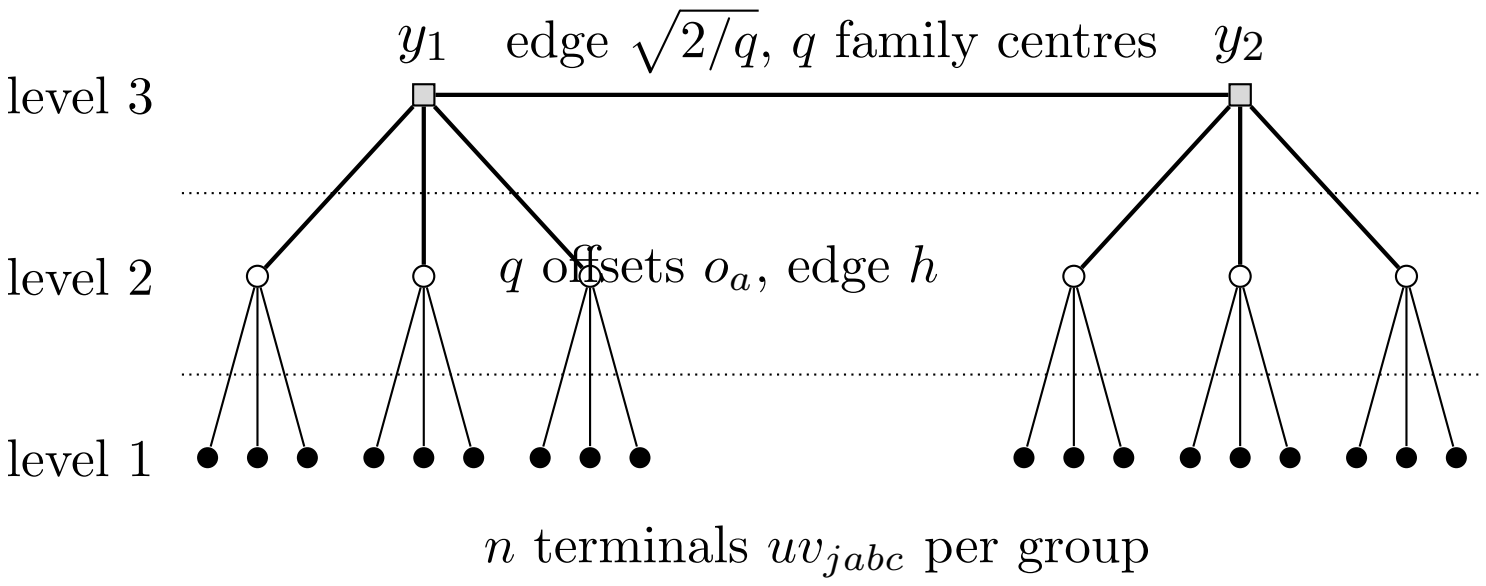
\begin{figure}[htbp]\centering
\begin{tikzpicture}[scale=1.0]
 \node[hub,label=above:{$y_1$}] (y1) at (0,2.4) {};
 \node[hub,label=above:{$y_2$}] (y2) at (5.4,2.4) {};
 \draw[thick] (y1)--(y2) node[midway,above]{\small edge $\sqrt{2/q}$, $q$ family centres};
 \foreach \x/\nm in {-1.1/a,0/b,1.1/c}{
   \node[stp] (o\nm) at (\x,1.2) {};
   \draw[thick] (y1)--(o\nm);}
 \node at (1.95,1.25) {\small $q$ offsets $o_a$, edge $h$};
 \foreach \x/\nm in {4.3/d,5.4/e,6.5/f}{
   \node[stp] (o\nm) at (\x,1.2) {};
   \draw[thick] (y2)--(o\nm);}
 \foreach \c/\dx in {oa/-1.1,ob/0,oc/1.1,od/4.3,oe/5.4,of/6.5}{
   \foreach \k in {-0.33,0,0.33}{
     \node[term] (t) at ({\dx+\k},0) {};
     \draw (\c)--(t);}}
 \node at (2.6,-0.62) {\small $n$ terminals $uv_{jabc}$ per group};
 \draw[densely dotted] (-1.6,0.55)--(7.0,0.55);
 \draw[densely dotted] (-1.6,1.75)--(7.0,1.75);
 \node[left] at (-1.65,0.0) {\small level 1};
 \node[left] at (-1.65,1.2) {\small level 2};
 \node[left] at (-1.65,2.4) {\small level 3};
\end{tikzpicture}
\caption{The three levels of the packing, drawn for $q=2$ families, $q=3$ offsets per family and $n=3$ terminals per group. Black dots are terminals, white dots are the offsets $o_a$ and grey squares the family centres $y_j$. The three levels live in mutually orthogonal subspaces, so the squared distance of two terminals is the sum of the three squared differences.}\label{fig:threelevel}
\end{figure}

The terminals are arranged in three levels, as in Figure~\ref{fig:threelevel}.

At the bottom, a \emph{group} consists of $n$ points $uv$, where the $v$ are orthonormal; such a group is a part of a unit regular simplex, and by Lemma~\ref{lem:tozero} it can be joined to its own centre at cost a little more than $\C n$. There are $q^2$ groups, indexed by a pair $(j,a)$ of elements of $\F_q$.

In the middle, the $q$ groups with the same $j$ are moved apart by \emph{offsets} $o_a$, which form a regular simplex with the small edge length $h=\sqrt{1+q/l}/q$ in a space orthogonal to all the vectors $v$. The offsets are needed because two vectors $v$ from groups with the same $j$ and different $a$ may have inner product as large as $h^2$; after the translation the corresponding terminals are again at distance at least one. Joining the $q$ offsets of one family costs about $\C qh$, which is about $\C$, and there are $q$ families.

At the top, the $q$ families are moved apart by a second set of offsets $y_j$, with the larger edge length $\sqrt{2/q}$, because vectors from different families may have inner product as large as $2/q$. Joining the $q$ points $y_j$ costs about $\C q\sqrt{2/q}=\C\sqrt{2q}$, which is small compared with the $\C q$ paid in the middle level.

So the whole network costs about $\C$ times the number of terminals, plus about $\C q$ for the middle level, while the minimum spanning tree has length at least the number of terminals minus one. With $q^2n$ terminals, $n$ close to $q^3$ and $d$ close to $q^3$, the quotient of the excess $\C q$ by the number $q^5$ of terminals is of the order $q^{-4}$, that is, $d^{-4/3}$.

\subsection{Graphs of quadratic maps}
Throughout this section $q$ is a prime power, $F=\F_q$ and $E=\F_{q^2}$. We use the norm and the trace of the extension,
\[
 N(x)=x^{q+1},\qquad \operatorname{Tr}(x)=x+x^q\qquad(x\in E),
\]
which both take their values in $F$, because $N(x)^q=N(x)$ and $\operatorname{Tr}(x)^q=\operatorname{Tr}(x)$ by $x^{q^2}=x$. We fix once and for all an $F$-basis $e_1,e_2$ of $E$ and write $x=x_1e_1+x_2e_2$ with $x_1,x_2\in F$.

\begin{definition}[The family of graphs]\label{def:normgraph}
For $j,a,c\in F$ and $b\in E$ let $f_{jabc}\colon E\to F$ be the map
\[
 f_{jabc}(x)=jx_1^2+aN(x)+\operatorname{Tr}(bx)+c ,
\]
and let
\[
 G_{jabc}=\{(x,f_{jabc}(x)):x\in E\}\subseteq E\times F
\]
be its graph. We call $j$ the \emph{family} of the graph. The set $E\times F$ has $q^3$ elements and each graph has $q^2$ of them, one in each \emph{fibre} $\{x\}\times F$.
\end{definition}

There are $q^5$ tuples since $b$ ranges over $q^2$ values. The intersection bounds below imply distinct maps when $q>2$. When $q=2$ the maps may coincide across families, but the family offsets still distinguish the terminals.

\begin{lemma}[Intersections]\label{lem:normint}
Let $(j,a,b,c)\ne(j',a',b',c')$ and put $I=\abs{G_{jabc}\cap G_{j'a'b'c'}}$, the number of $x\in E$ with $f_{jabc}(x)=f_{j'a'b'c'}(x)$.
\begin{enumerate}
\item If $j=j'$, $a=a'$ and $b=b'$, then $I=0$.
\item If $j=j'$, $a=a'$ and $b\ne b'$, then $I=q$.
\item If $j=j'$ and $a\ne a'$, then $I=1$ or $I=q+1$. Both values occur: for fixed $j,a,a',b,b'$ there is exactly one value of $c-c'$ with $I=1$.
\item If $j\ne j'$, then $I\le2q$.
\end{enumerate}
\end{lemma}
\begin{proof}
Write $\alpha=a-a'$, $\beta=b-b'$, $\gamma=c-c'$ and $\mu=j-j'$, so that
\begin{equation}\label{eq:normdiff}
 f_{jabc}(x)-f_{j'a'b'c'}(x)=\mu x_1^2+\alpha N(x)+\operatorname{Tr}(\beta x)+\gamma .
\end{equation}
In each part $I$ is the number of zeros of this function on $E$.

(1) Here $\mu=\alpha=\beta=0$ and $\gamma\ne0$, so the function is the nonzero constant $\gamma$ and has no zero.

(2) Here $\mu=\alpha=0$ and $\beta\ne0$, so the function is $x\mapsto\operatorname{Tr}(\beta x)+\gamma$. The map $x\mapsto\operatorname{Tr}(\beta x)$ is $F$-linear from the two-dimensional $F$-space $E$ to $F$. It is not the zero map: multiplication by $\beta$ is a bijection of $E$, and $\operatorname{Tr}$ is not identically zero because it is given by a polynomial of degree $q$, which has at most $q<q^2$ roots. A nonzero $F$-linear map $E\to F$ is surjective and its fibres are the cosets of its kernel, a one-dimensional $F$-space. So every value, in particular $-\gamma$, is attained exactly $q$ times.

(3) Here $\alpha\ne0$ and $\mu=0$. Dividing~\eqref{eq:normdiff} by $\alpha$ does not change the set of zeros, so we may assume $\alpha=1$ and have to count the solutions of $N(x)+\operatorname{Tr}(\beta x)+\gamma=0$. For all $x,h\in E$,
\begin{equation}\label{eq:normshift}
 N(x+h)=(x+h)^q(x+h)=(x^q+h^q)(x+h)=N(x)+\bigl(h^qx+(h^qx)^q\bigr)+N(h)
 =N(x)+\operatorname{Tr}(h^qx)+N(h),
\end{equation}
where we used $x^qh=(h^qx)^q$, which holds because $(h^qx)^q=h^{q^2}x^q=hx^q$. The Frobenius map $h\mapsto h^q$ is a bijection of $E$, so we may choose $h$ with $h^q=\beta$. By~\eqref{eq:normshift} the equation becomes
\[
 N(x+h)=N(h)-\gamma=:z\in F .
\]
As $x$ runs through $E$, so does $x+h$. Now $N(x)=0$ only for $x=0$, and $N$ maps $E^\times$ onto $F^\times$ with all fibres of the same size: $E^\times$ is cyclic of order $q^2-1$ and $N$ is the homomorphism $x\mapsto x^{q+1}$ on it, so its image has order $(q^2-1)/\gcd(q+1,q^2-1)=(q^2-1)/(q+1)=q-1=\abs{F^\times}$, and each fibre has $q+1$ elements. Hence the number of solutions is $1$ if $z=0$ and $q+1$ otherwise. Finally $z=N(h)-\gamma$ runs through all of $F$ as $\gamma$ does, so exactly one value of $\gamma=c-c'$ gives $z=0$.

(4) Here $\mu\ne0$. Expanding the norm in the basis $e_1,e_2$,
\[
 N(x)=(x_1e_1+x_2e_2)^q(x_1e_1+x_2e_2)
 =x_1^2N(e_1)+x_1x_2\operatorname{Tr}(e_1^qe_2)+x_2^2N(e_2),
\]
a quadratic form in $(x_1,x_2)$ with coefficients in $F$, and $\operatorname{Tr}(\beta x)$ is an $F$-linear form in $(x_1,x_2)$. So the right side of~\eqref{eq:normdiff} is a polynomial in $x_1,x_2$ over $F$ of degree at most two. If $\alpha\ne0$, fix $x_1\in F$: the resulting polynomial in $x_2$ has leading coefficient $\alpha N(e_2)\ne0$, since $e_2\ne0$, so it is a nonzero polynomial of degree two and has at most two roots. Summing over the $q$ values of $x_1$ gives $I\le2q$. If $\alpha=0$, fix $x_2\in F$ instead: the resulting polynomial in $x_1$ has leading coefficient $\mu\ne0$ and again at most two roots, so $I\le2q$. Both arguments are valid in characteristic two, where a polynomial of degree two may fail to be separable but still has at most two roots.
\end{proof}

\subsection{The unit vectors}
We now turn the graphs into unit vectors. Two graphs in one family and with the same $a$ meet in $0$ or $q$ points, and it will turn out that their vectors are orthogonal. All other pairs meet in more points or in fewer, and their inner products are controlled by Lemma~\ref{lem:normint}. A second block of coordinates, taken from the grid bases of Lemma~\ref{lem:grid}, makes the first case exactly orthogonal.

\begin{definition}[The vectors]\label{def:normvec}
Let $l\ge q$ be a power of two. By Lemma~\ref{lem:grid} with $p=k=l$ there are $l$ orthonormal bases of $\R^{l^2}$ whose cross inner products are at most $1/l$ in absolute value. Choose $q$ of them, one for each $a\in F$, and in the basis belonging to $a$ choose $q^2$ distinct members $w_{ab}$, one for each $b\in E$; this is possible because $q\le l$ and $q^2\le l^2$. The same vectors $w_{ab}$ are used in every family.

For $j,a,c\in F$ and $b\in E$ put
\[
 v_{jabc}=q^{-1}\bigl(\one_{G_{jabc}}-q^{-1}\one\bigr)\oplus q^{-1/2}w_{ab}
 \ \in\ \R^{E\times F}\oplus\R^{l^2},
\]
where $\one_S$ is the indicator vector of a subset $S$ of $E\times F$ and $\one$ is the all-ones vector.
\end{definition}

\begin{lemma}[Inner products]\label{lem:norminner}
All $v_{jabc}$ are unit vectors, and for two different parameter tuples with intersection size $I$,
\begin{equation}\label{eq:norminner}
 \ip{v_{jabc}}{v_{j'a'b'c'}}=\frac{I-q}{q^2}+\frac1q\ip{w_{ab}}{w_{a'b'}} .
\end{equation}
Consequently
\begin{enumerate}
\item for fixed $(j,a)$ the $q^3$ vectors $v_{jabc}$ are orthonormal;
\item if $j=j'$ and $a\ne a'$, then $\ip{v_{jabc}}{v_{j'a'b'c'}}\le(1+q/l)/q^2$;
\item if $j\ne j'$, then $\ip{v_{jabc}}{v_{j'a'b'c'}}\le2/q$.
\end{enumerate}
All these vectors lie in a subspace of dimension $q^3-q^2+l^2$.
\end{lemma}
\begin{proof}
Each graph has $q^2$ points, so for two graphs $G,G'$ with $\abs{G\cap G'}=I$,
\[
 \ip{\one_G-q^{-1}\one}{\one_{G'}-q^{-1}\one}
 =I-\frac1q\abs{G'}-\frac1q\abs G+\frac1{q^2}\abs{E\times F}
 =I-q-q+q=I-q .
\]
Multiplying by $q^{-2}$ and adding the contribution $q^{-1}\ip{w_{ab}}{w_{a'b'}}$ of the second block gives~\eqref{eq:norminner}. For $G=G'$ we get $I=q^2$, so the squared norm is $(q^2-q)/q^2+q^{-1}=1$.

(1) Let $j,a$ be fixed and $(b,c)\ne(b',c')$. If $b=b'$ then $I=0$ by Lemma~\ref{lem:normint}(1) and $\ip{w_{ab}}{w_{ab'}}=1$, so~\eqref{eq:norminner} gives $-1/q+1/q=0$. If $b\ne b'$ then $I=q$ by Lemma~\ref{lem:normint}(2) and $\ip{w_{ab}}{w_{ab'}}=0$, because $w_{ab}$ and $w_{ab'}$ are different members of one orthonormal basis; so the inner product is $0$ again. There are $q^2$ choices of $b$ and $q$ of $c$, hence $q^3$ vectors.

(2) By Lemma~\ref{lem:normint}(3) we have $I\le q+1$, so the first term of~\eqref{eq:norminner} is at most $1/q^2$. The two vectors $w_{ab}$ and $w_{a'b'}$ belong to different bases, so the second term is at most $1/(ql)$. The sum is $(1+q/l)/q^2$.

(3) By Lemma~\ref{lem:normint}(4) we have $I\le2q$, so the first term is at most $1/q$. The second term is at most $1/q$, with equality possible when $(a,b)=(a',b')$, in which case the two $w$ coincide. The sum is $2/q$.

For the last statement, the vector $\one_G-q^{-1}\one$ has, in each of the $q^2$ fibres $\{x\}\times F$, one entry $1-q^{-1}$ and $q-1$ entries $-q^{-1}$, which sum to zero. So the first block lies in the subspace of $\R^{E\times F}$ on which every fibre sums to zero; that subspace has dimension $q^3-q^2$.
\end{proof}

\subsection{The terminals and the network}
\begin{definition}[The terminal set]\label{def:normterm}
Let $1\le n\le q^3$ and choose for every pair $(j,a)\in F^2$ a set $B_{ja}$ of $n$ pairs $(b,c)$. Let $(o_a)_{a\in F}$ be the vertices of a regular simplex with edge length $h=\sqrt{1+q/l}/q$ and centroid $0$, and let $(y_j)_{j\in F}$ be the vertices of a regular simplex with edge length $\sqrt{2/q}$ and centroid $0$, both in spaces of dimension $q-1$ that are orthogonal to each other and to the space of Lemma~\ref{lem:norminner}. The terminal set is
\[
 P=\bigl\{\,y_j+o_a+uv_{jabc}\ :\ j,a\in F,\ (b,c)\in B_{ja}\,\bigr\},\qquad u=1/\sqrt2 .
\]
It has $q^2n$ elements and lies in a space of dimension $q^3-q^2+l^2+2q-2$.
\end{definition}

\begin{lemma}[Separation]\label{lem:normsep}
Any two different terminals of Definition~\ref{def:normterm} have distance at least one. Consequently $\M(P)\ge q^2n-1$.
\end{lemma}
\begin{proof}
The three summands of a terminal lie in mutually orthogonal subspaces, so for two terminals
\[
 \abs{p-p'}^2=\abs{y_j-y_{j'}}^2+\abs{o_a-o_{a'}}^2+u^2\abs{v-v'}^2 .
\]
Both $v$ and $v'$ are unit vectors by Lemma~\ref{lem:norminner}, so $u^2\abs{v-v'}^2=\frac12(2-2\ip v{v'})=1-\ip v{v'}$. We distinguish the three cases of Lemma~\ref{lem:norminner}.

If $j=j'$ and $a=a'$, the first two terms vanish and $\ip v{v'}=0$, so $\abs{p-p'}^2=1$.

If $j=j'$ and $a\ne a'$, the first term vanishes, the second is $h^2=(1+q/l)/q^2$, and $\ip v{v'}\le(1+q/l)/q^2$, so $\abs{p-p'}^2\ge h^2+1-h^2=1$.

If $j\ne j'$, the first term is $2/q$, the second is nonnegative, and $\ip v{v'}\le2/q$, so $\abs{p-p'}^2\ge2/q+1-2/q=1$.

In particular different parameter tuples give different terminals, so $\abs P=q^2n$, and $\M(P)\ge q^2n-1$ by Proposition~\ref{prop:basic}(4).
\end{proof}

\begin{lemma}[The network]\label{lem:normnet}
With the notation of Definition~\ref{def:normterm},
\[
 \Smt(P)\le\C q^2n+q^2A_0S(n)+\Bigl(\sqrt{1+q/l}+\sqrt{2/q}\Bigr)\bigl(\C q+A_0S(q)\bigr).
\]
\end{lemma}
\begin{proof}
We describe three families of segments whose union is connected and contains $P$, and apply Lemma~\ref{rem:union}.

\emph{Level 1.} Fix $(j,a)$. The $n$ vectors $v_{jabc}$ with $(b,c)\in B_{ja}$ are orthonormal by Lemma~\ref{lem:norminner}(1). By Lemma~\ref{lem:tozero}, after the translation by $y_j+o_a$, the $n$ terminals of this group can be joined to the point $y_j+o_a$ by a network of length at most $\C n+A_0S(n)$. There are $q^2$ groups, which gives the first two terms.

\emph{Level 2.} Fix $j$. The $q$ points $y_j+o_a$, $a\in F$, are the vertices of a regular simplex with edge length $h$ and centroid $y_j$. By Lemma~\ref{lem:tozero} they can be joined to $y_j$ at cost at most $h(\C q+A_0S(q))$. Summing over the $q$ families gives $qh(\C q+A_0S(q))=\sqrt{1+q/l}\,(\C q+A_0S(q))$.

\emph{Level 3.} The $q$ points $y_j$ are the vertices of a regular simplex with edge length $\sqrt{2/q}$ and centroid $0$, so by Lemma~\ref{lem:tozero} they can be joined to $0$ at cost at most $\sqrt{2/q}\,(\C q+A_0S(q))$.

Every terminal is joined to its $y_j+o_a$, every such point to its $y_j$, and all the $y_j$ to the origin, so the union is connected and contains $P$.
\end{proof}

\begin{proposition}[The basic estimate]\label{prop:normbasic}
Let $q$ be a prime power, let $l\ge q$ be a power of two and let $1\le n\le q^3$. Then
\begin{equation}\label{upperone}
 \rho_d-\C \le
 \frac{\C+\bigl(\sqrt{1+q/l}+\sqrt{2/q}\bigr)\bigl(\C q+A_0S(q)\bigr)+q^2 A_0S(n)}
 {q^2n-1}
\end{equation}
for every $d\ge q^3-q^2+l^2+2q-2$.
\end{proposition}
\begin{proof}
Let $P$ be the terminal set of Definition~\ref{def:normterm}, in the dimension stated there; by Proposition~\ref{prop:basic}(2) it is enough to prove the estimate in that dimension. Write $L$ for the bound of Lemma~\ref{lem:normnet} and $M_0=q^2n-1$, so that $\Smt(P)\le L$ and $\M(P)\ge M_0$ by Lemma~\ref{lem:normsep}. The function $M\mapsto L/M-\C$ is decreasing, hence
\[
 \rho_d-\C\le\frac{\Smt(P)}{\M(P)}-\C\le\frac L{M_0}-\C=\frac{L-\C M_0}{M_0},
\]
and $L-\C M_0=\C+q^2A_0S(n)+(\sqrt{1+q/l}+\sqrt{2/q})(\C q+A_0S(q))$, because the term $\C q^2n$ of $L$ cancels against $\C(q^2n-1)$ up to the single $\C$.
\end{proof}

The constant term $\C$ in the numerator is the price of the one edge that the minimum spanning tree does not have; it is paid once, however many terminals there are. The dominant term of the numerator is $\C q$, from the $q$ families of level 2.

\subsection{Why the signed packing does not apply to the norm graphs}
\label{sec:nosign}
In the packing of Section~\ref{sec:rectgrid} each vector is used with both signs, which doubles the number of terminals at no extra cost in the offsets. That step uses the absolute bound $1/k$ on cross inner products of the grid bases (Lemma~\ref{lem:grid}). The norm graphs admit no such bound, and the following shows that the full signed construction requires larger offsets. The reason is that the estimates of Section~\ref{sec:normgraphs} are one-sided: within one family the positive inner products are at most $(1+q/l)/q^2$, while some are close to $-1/q$.

\begin{lemma}[A negative pair in every family]\label{lem:negpair}
Let $q\ge4$ be a prime power and $l\ge4q$ dyadic. Fix $j$ and two distinct $a,a'\in F$. Then there are $b,c,b',c'$ with
\[
 \ip{v_{jabc}}{v_{ja'b'c'}}\le\frac1{q^2}-\frac1q+\frac1{ql}\le-\frac{0.68}q .
\]
\end{lemma}
\begin{proof}
Take $b=b'$ arbitrary. As shown above, the difference equation for the two graphs reduces, after division by $a-a'$, to $N(x+h)=z$ with $h$ determined by $a,a',b$ and with $z$ an affine function of $c-c'$ whose linear coefficient is $-(a-a')^{-1}\ne0$. So exactly one value of $c-c'$ gives $z=0$, and then the two graphs meet in the single point with $x=-h$. For that choice the intersection size is $I=1$, so the inner product is $(1-q)/q^2+q^{-1}\ip{w_{ab}}{w_{a'b}}\le1/q^2-1/q+1/(ql)$. Finally $1/q+1/l\le1/4+1/16$ for $q\ge4$.
\end{proof}

\begin{lemma}[The signed variant loses]\label{lem:signloss}
Assume $l\ge4q$, take all $q^3$ pairs in each group, and keep the orthogonal family offsets $y_j$ while allowing the $o_a$ to change in their own subspace. Suppose the terminals of Section~\ref{sec:normgraphs} are replaced by $y_j+o_a\pm uv_{jabc}$, with all pairwise distances at least one. Then for $q\ge4$ the offsets of one family satisfy $\lvert o_a-o_{a'}\rvert\ge0.82q^{-1/2}$ for all $a\ne a'$, and any network joining the offsets of all $q$ families has length at least $0.41\,q^{3/2}$.
\end{lemma}
\begin{proof}
For the pair of Lemma~\ref{lem:negpair} the two terminals with opposite signs have squared distance $1+\ip{v}{v'}+\lvert o_a-o_{a'}\rvert^2$, since the two simplex offsets $y_j$ agree. Distance at least one forces $\lvert o_a-o_{a'}\rvert^2\ge-\ip{v}{v'}\ge0.68/q$. A connected network containing $q$ points with pairwise distances at least $s$ has length at least $qs/2$: doubling a spanning tree gives a closed walk through all of them of length at most twice the network, and a closed tour on $q$ such points has length at least $qs$. The $q^2$ centers $y_j+o_a$ in different families are separated by at least $\sqrt{2/q}$ by orthogonality. Applying this tour estimate once to all $q^2$ centers with $s=0.82q^{-1/2}$ proves the assertion.
\end{proof}

Thus the full signed construction cannot retain the original order of cost for the network through all centers. This comparison concerns only that particular method of joining the groups. A two-sided bound of order $q^{-2}$ is in any case impossible for $q^4$ vectors in dimension about $q^3$. Indeed, let $v_1,\dots,v_M$ be unit vectors spanning at most $D$ dimensions and let $S=\sum_iv_iv_i^T$. Then $\tr S=M$ and $S$ has at most $D$ nonzero eigenvalues, so
$\sum_{i,j}\ip{v_i}{v_j}^2=\tr S^2\ge(\tr S)^2/D=M^2/D$ by Cauchy--Schwarz. The diagonal contributes $M$, so some pair has
$\lvert\ip{v_i}{v_j}\rvert\ge\bigl((M-D)/(D(M-1))\bigr)^{1/2}$. With $M=q^4$ and $D\le q^3+64q^2$ this is of order $q^{-3/2}$, larger than $q^{-2}$.

\subsection{All dimensions}
\begin{auxlemma}[Parameters for the uniform upper estimate]\label{aux:upperparameters}
For every integer $d\ge3400^3$ there exist a prime $q>3275$, a dyadic
integer $l$ with $4q\le l<8q$, a dyadic integer $h\ge q^3/128$ and a
multiple $n$ of $h$ with $63q^3/64\le n\le q^3$ such that
\[
 q^3-q^2+l^2+2q-2\le d,\qquad
 d^{4/3}<1.02^{4/3}1.008^4q^4,\qquad S(n)<4/\sqrt h.
\]
\end{auxlemma}
\begin{proof}
Put $x=(d/1.02)^{1/3}/1.008>3275$. We use Dusart's prime interval bound for $x\ge3275$, as quoted in \href{https://math.colgate.edu/~integers/q22/q22.pdf}{\emph{Integers} 16 (2016), A22, Section 4, before Proposition 4.3}. There is a prime $x<q\le x(1+1/(2\log^2 x))\le1.008x$ since $\log x>8$. Take the smallest dyadic $l\ge4q$. Then $l<8q$ and the dimension required by \eqref{upperone} is at most $q^3+63q^2+2q-2\le1.02q^3\le d$. The middle inequality follows from $63/q+2/q^2\le63/3275+2/3275^2<0.02$. The last follows from $q\le1.008x$. In the opposite direction $q>x$ gives $d^{4/3}<1.02^{4/3}1.008^4q^4$. Use a separate dyadic rounding scale $h$ (unrelated to the offset length in Definition~\ref{def:normterm}). Take the smallest dyadic $h\ge q^3/128$ and round $q^3$ down to a multiple $n$ of $h$. As $h<q^3/64$, $n>q^3-h\ge63q^3/64$ and $S(n)<4/\sqrt h$ by a geometric sum.
\end{proof}

\begin{theorem}[Quadratic-map packing]\label{thm:norm}
For every integer $d\ge2$ we have $\rho_d-\C\le\frac65d^{-4/3}$, and $\rho_d-\C\le0.9\,d^{-4/3}$ for $d\ge3400^3$.
\end{theorem}
\begin{proof}
\emph{Finite range.} For $d<3400^3$ this is the finite certificate of Appendix~\ref{app:cert}, which evaluates \eqref{upperone} and \eqref{rectestimate} at a list of admissible parameters and checks the resulting bound against $\frac65d^{-4/3}$ in integer arithmetic.

\emph{Large dimensions.} Choose the parameters of Auxiliary
Lemma~\ref{aux:upperparameters}. In the basic estimate \eqref{upperone},
$\sqrt{1+q/l}\le\sqrt{1.25}<1.119$, $\sqrt{2/q}<.025$,
$q S(n)<4\sqrt{128/q}$ and $S(q)<4$. Using $\C<.67$ and
$A_0<.038$, divide the numerator by $q$ and the denominator by $q^5$.
The dimension factor in the auxiliary lemma gives
\[
 d^{4/3}(\rho_d-\C)\le
 \frac{1.02^{4/3}1.008^4}{63/64-3275^{-5}}
 \Bigl(\tfrac{.67}{3275}+(1.119+.025)\bigl(.67+\tfrac{.152}{3275}\bigr)
 +.152\sqrt{\tfrac{128}{3275}}\Bigr)<0.9 .
\]
\end{proof}

\begin{corollary}[Asymptotic coefficient]\label{cor:normlimsup}
$\displaystyle\limsup_{d\to\infty}d^{4/3}(\rho_d-\C)\le\C$.
\end{corollary}
\begin{proof}
For this limit use a different parameter regime from Auxiliary
Lemma~\ref{aux:upperparameters}. Take the unique positive $z$ solving
$z^3+4z^{5/2}=d$. For $z\ge6550$ put $x_z=z(1-1/\log z)$.
Since $\log z>8>2$ (as $z\ge6550>3275$), we have $x_z>z/2\ge3275$ and
$\log x_z>\log z-\log 2\ge(\log z)/2$.
Consequently $1/(2\log^2 x_z)<2/(\log z)^2<1/\log z$.
The same explicit prime interval estimate gives a prime
\[
 x_z<q\le x_z(1+1/(2\log^2 x_z))<z .
\]
The last inequality follows from
$(1-1/\log z)(1+1/\log z)<1$. As $z\to\infty$, $x_z/z\to1$,
so $q/z\to1$.

Round $q^{5/4}$ and $q^{5/2}$ up to the least dyadic integers $l,h$
respectively, and round $q^3$ down to a multiple $n$ of $h$. In particular
$l\ge q$, $l^2<4q^{5/2}$, and for sufficiently large $q$, $1\le n\le q^3$.
The construction fits because
$q^3-q^2+l^2+2q-2<q^3+4q^{5/2}<d$.
Moreover $q/l\to0$, $qS(n)<4q/\sqrt h\to0$, and $n/q^3\to1$
since $h<2q^{5/2}$. We have $d^{4/3}/q^4\to1$. In \eqref{upperone}
the numerator is $(\C+o(1))q$ and the denominator is asymptotic to $q^5$.
Multiplying by $d^{4/3}$ proves the asserted limit superior.
\end{proof}

\section{The force method and finite terminal sets}\label{sec:spectral}
The purpose of this section is to prove lower bounds for $\Smt(P)$ that hold in every dimension. We develop the force method and prove $\Smt(P)\ge\C\,\M(P)$. At the end of the section we show how the estimate can be improved for irregular trees. The tools of this section are the basis of Section~\ref{sec:refinedrank}. The method is due to Bardamov \cite{Bardamov26}. That preprint is recent and unrefereed, so we prove everything that we use. The main facts taken from \cite{Bardamov26} are the canonical forces
(Lemma~\ref{lem:forces}), the work bound (Lemma~\ref{lem:workbound}) and the trace comparison (Lemma~\ref{lem:trace}).

\subsection{Idea of the method}
Let $x$ be a realization of a full tree on $P$, with length $L$. Suppose that a unit vector is attached to every edge of the tree, such that at every fork the three vectors, directed away from the fork, have sum zero. Such a system behaves like a tension of size one in every edge. Let
$f_p$ be the force at the leaf $p$. If the terminals are moved to new places $\varphi(p)$ by a map that does not increase distances, then the \emph{work} $\sum_p\ip{f_p}{\varphi(p)}$ is at most $L$ (Lemma~\ref{lem:workbound}). So every choice of forces and of $\varphi$ gives a lower bound for the length of the
network.

We choose forces that depend only on the combinatorial tree. The map $\varphi$ is assembled from regular simplices: while the distance threshold $t$ grows, the components at threshold $t$ are placed at the vertices of a regular simplex, and we integrate over $t$. For this choice the work can be computed.

\subsection{Canonical forces}
\begin{definition}[Branches]\label{def:branch}
Let $T$ be a full tree.
\begin{enumerate}
\item Let $ab$ be an edge. If it is deleted, two subtrees remain. The one that contains $b$, with $b$ as its root, is the \emph{branch at $b$ away from $a$}. We often identify a branch $D$ with the set of leaves of $T$ in it, and write $i\in D$ for such a leaf.
\item If the root $b$ of a branch $D$ is a leaf, then $D$ consists of $b$ only. Otherwise $b$ is a fork with two further neighbors $b',b''$, and the branches $U$ at $b'$ and $V$ at $b''$, away from $b$, are the \emph{children} of $D$, and also of the fork $b$. As sets of leaves, $D=U\cup V$ is a disjoint union.
\item To \emph{root $T$ at an edge $e$} means to regard $T$ as the edge $e$ together with its two branches, called the \emph{sides} of $e$. Then every fork of $T$ is the root of exactly one branch that lies in one of the two sides. We denote this branch by $D_v$ if $v$ is the fork. A vertex $w$ lies \emph{above} a vertex or an edge if $w$ lies on the path from it to $e$; then the other one lies \emph{below} $w$. \emph{Strictly above} excludes the vertex itself.
\item For a vertex $w$ in a branch $D$ the \emph{depth} of $w$ in $D$ is the number of edges of the path from the root of $D$ to $w$. If $w$ has depth $a$ in $D$, the branch at $w$ that is contained in $D$ is called a \emph{branch at depth $a$ in $D$}. So there are at most $2^a$ branches at depth $a$.
\end{enumerate}
\end{definition}

The next lemma is a simple identity about the depths of the leaves in a branch. It is used at many places, for instance to show that certain vectors have length one and that certain weights have sum one.
\begin{lemma}[Kraft identity]\label{lem:kraft}
Let $\operatorname{dep}(i)$ be the depth of the leaf $i$ in the branch $D$. Then $\sum_{i\in D}2^{-\operatorname{dep}(i)}=1$.
\end{lemma}
\begin{proof}
This is clear if $D$ is a single leaf. Otherwise the depth of a leaf in $D$ is one more than its depth in the child that contains it. By induction the sum is $\frac12+\frac12$.
\end{proof}

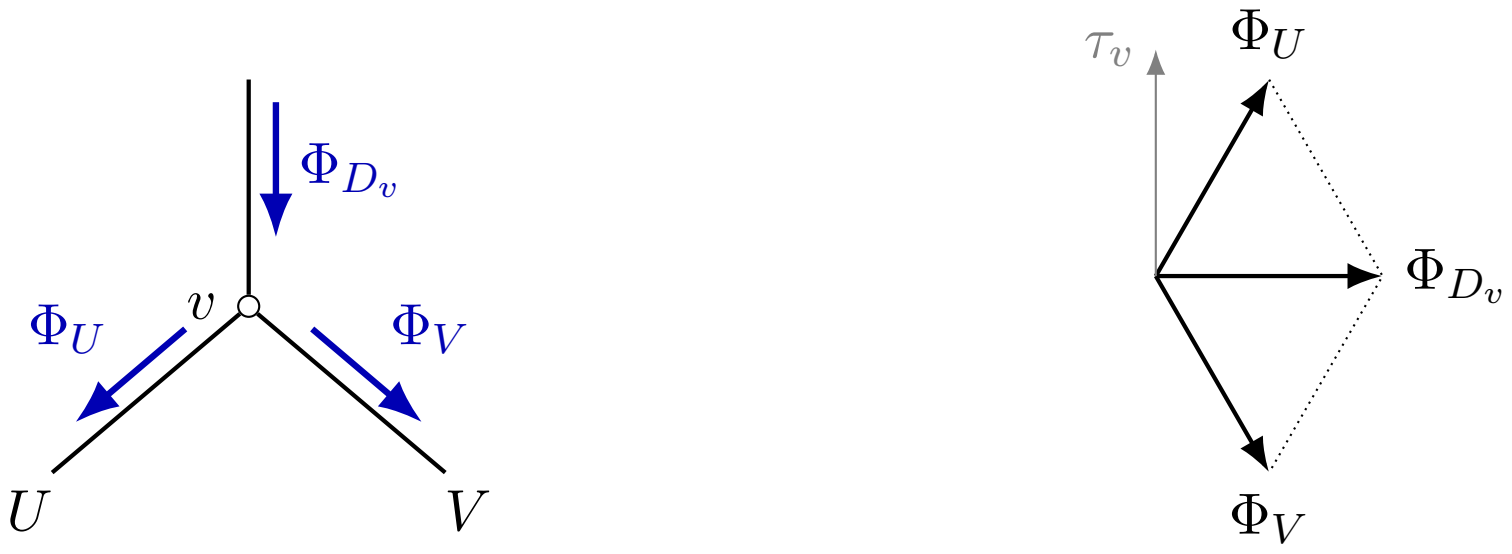
\begin{figure}[htbp]\centering
\begin{tikzpicture}[scale=1.0]
 \begin{scope}
  \node[stp,label=left:{$v$}] (v) at (0,0) {};
  \draw[thick] (0,1.5)--(v); \draw[thick] (v)--(-1.3,-1.1); \draw[thick] (v)--(1.3,-1.1);
  \draw[very thick,blue!70!black,-{Latex}] (0.18,1.35)--(0.18,0.45) node[midway,right]{$\Phi_{D_v}$};
  \draw[very thick,blue!70!black,-{Latex}] (-0.42,-0.15)--(-1.15,-0.77) node[midway,above left]{$\Phi_U$};
  \draw[very thick,blue!70!black,-{Latex}] (0.42,-0.15)--(1.15,-0.77) node[midway,above right]{$\Phi_V$};
  \node at (-1.45,-1.35) {$U$}; \node at (1.45,-1.35) {$V$};
 \end{scope}
 \begin{scope}[xshift=6cm,yshift=0.2cm,scale=1.5]
  \draw[-{Latex},thick] (0,0)--(1,0) node[right]{$\Phi_{D_v}$};
  \draw[-{Latex},thick] (0,0)--(0.5,0.866) node[above]{$\Phi_U$};
  \draw[-{Latex},thick] (0,0)--(0.5,-0.866) node[below]{$\Phi_V$};
  \draw[densely dotted] (0.5,0.866)--(1,0)--(0.5,-0.866);
  \draw[-{Latex},gray] (0,0)--(0,1) node[left]{$\tau_v$};
 \end{scope}
\end{tikzpicture}
\caption{The splitting rule~\eqref{eq:split}. The three unit vectors $\Phi_{D_v},-\Phi_U,-\Phi_V$ have sum zero and make angles of $120^\circ$, like the edges at a Steiner point. The plane of the splitting is spanned by $\Phi_{D_v}$ and a new direction $\tau_v$.}\label{fig:forces}
\end{figure}

The next lemma constructs the forces. Its most important part is~(3): the inner products of the forces depend only on the distances of the leaves in the tree. So the forces are described by the combinatorial tree alone, and the orthonormal vectors in the construction can be chosen later as we need them.
\begin{lemma}[Canonical forces, after \cite{Bardamov26}]\label{lem:forces}
Let $T$ be a full tree rooted at an edge $e$. Let $g$ and $\tau_v$, one vector for each fork $v$, be orthonormal vectors of a Euclidean space. There are vectors $\Phi_D$, one for each branch $D$ contained in a side of $e$, with the following properties. For the two sides, $\Phi=g$ and $\Phi=-g$. If a fork $v$ has the children $U,V$, then
\begin{equation}\label{eq:split}
 \Phi_U=\tfrac12\Phi_{D_v}+\tfrac{\sqrt3}2\tau_v,\qquad \Phi_V=\tfrac12\Phi_{D_v}-\tfrac{\sqrt3}2\tau_v .
\end{equation}
Let $f_i$ be the vector of the branch that consists of the leaf $i$. Then
\begin{enumerate}
\item all $\Phi_D$ are unit vectors, and $\Phi_D=\sum_{i\in D}f_i$; moreover $\sum_if_i=0$, where the sum is over all leaves;
\item $\ip{f_i}{\Phi_D}=2^{-\operatorname{dep}(i)}$ for a leaf $i\in D$ of depth $\operatorname{dep}(i)$ in $D$;
\item $\ip{f_i}{f_j}=-2^{1-d_T(i,j)}$ for leaves $i\ne j$.
\end{enumerate}
\end{lemma}
\begin{proof}
Equation~\eqref{eq:split} defines the vectors recursively, starting from the edge $e$ (Figure~\ref{fig:forces}). By construction $\Phi_{D}$ is a linear combination of $g$ and of the vectors $\tau_w$ for forks $w$ that lie strictly above the root of $D$, that is, between $e$ and the root of $D$.

(1) The vector $\Phi_{D_v}$ is a combination of $g$ and of axes $\tau_w$ with $w\ne v$, so $\tau_v$ is orthogonal to $\Phi_{D_v}$. Hence $\norm{\Phi_U}^2=\frac14\norm{\Phi_{D_v}}^2+\frac34$, and the same holds for $\Phi_V$. We start with the unit vectors $\pm g$ and go down from $e$. By induction all $\Phi_D$ are unit vectors. Adding the two equations in~\eqref{eq:split} we get $\Phi_U+\Phi_V=\Phi_{D_v}$. If $D$ is a single leaf $i$, then $\Phi_D=f_i$ by definition. If $D$ has the children $U,V$ and the claim holds for them, then $\Phi_D=\Phi_U+\Phi_V=\sum_{i\in U}f_i+\sum_{i\in V}f_i=\sum_{i\in D}f_i$. The sum of all forces is the sum of the vectors of the two sides, which is $g+(-g)=0$.

(2) Let $W$ be a vector that is orthogonal to $\tau_v$ for all forks $v$ in $D$. We claim
\begin{equation}\label{eq:halving}
 \ip{f_i}{W}=2^{-\operatorname{dep}(i)}\ip{\Phi_D}W\qquad(i\in D).
\end{equation}
Indeed, let $v$ be a fork in $D$ with the children $U,V$. As $\ip{\tau_v}W=0$, \eqref{eq:split} gives $\ip{\Phi_U}W=\ip{\Phi_V}W=\frac12\ip{\Phi_{D_v}}W$. So each step from a branch to a child halves the inner product with $W$, and there are $\operatorname{dep}(i)$ steps from $D$ to the leaf $i$. The vector $W=\Phi_D$ is allowed, because it involves only axes of forks strictly above the root of $D$. With $\norm{\Phi_D}=1$ we get~(2).

(3) First let $i$ and $j$ lie on different sides $D,D'$ of $e$, with depths $l$ and $l'$. Then $d_T(i,j)=l+l'+1$. The vector $f_j$ involves only $g$ and vectors $\tau_w$ with $w$ in $D'$, so~\eqref{eq:halving} applies with $W=f_j$, and then again with the roles exchanged:
\[
 \ip{f_i}{f_j}=2^{-l}\ip{\Phi_D}{f_j}=2^{-l-l'}\ip{\Phi_D}{\Phi_{D'}}=-2^{-l-l'}=-2^{1-d_T(i,j)} .
\]
Now let $i,j$ lie on the same side. Let $v$ be the fork at which the paths from $e$ to $i$ and to $j$ separate, with children $U\ni i$ and $V\ni j$. Let $l,l'$ be the depths of $i$ in $U$ and of $j$ in $V$. The path from $i$ to $j$ has $l$ edges in $U$, the two edges at $v$, and $l'$ edges in $V$. So $d_T(i,j)=l+l'+2$. By~\eqref{eq:split}, $\ip{\Phi_U}{\Phi_V}=\frac14-\frac34=-\frac12$. The vector $f_j$ involves only $g$ and axes of forks that lie in $V$ or above $U$ and $V$, and none of a fork in $U$. So~\eqref{eq:halving} applies to $D=U$ and $W=f_j$. In the same way it applies to $D=V$ and $W=\Phi_U$, because $\Phi_U$ involves only $g$ and axes of $v$ and of forks above $v$. We get
\[
 \ip{f_i}{f_j}=2^{-l}\ip{\Phi_U}{f_j}=2^{-l-l'}\ip{\Phi_U}{\Phi_V}=-2^{-l-l'-1}=-2^{1-d_T(i,j)}.\qedhere
\]
\end{proof}
For example, let $T$ have three leaves and one fork. All leaves have the distance two, so the inner products are $-\frac12$. The three forces are unit vectors in a plane with angles of $120^\circ$, as at a Steiner point. If two leaves are far from each other in the tree, their forces are nearly orthogonal.

\begin{definition}\label{def:canonical}
The vectors $f_i$ of Lemma~\ref{lem:forces} are called \emph{canonical forces} of $T$. We write $w_{ij}=2^{1-d_T(i,j)}$ for leaves $i\ne j$.
\end{definition}
By Lemma~\ref{lem:forces}(3) the inner products of the canonical forces do not depend on the edge $e$ and the orthonormal vectors. Taking the inner product of $\sum_jf_j=0$ with $f_i$ gives
\begin{equation}\label{eq:wsum}
 \sum_{j\ne i}w_{ij}=1\qquad\text{for every leaf }i .
\end{equation}

\paragraph{One system of forces.} The forces belong to the edges and leaves of the abstract tree. They are not the directions of the segments of a realization. So they are also defined if some edges of the realization have length zero, as in Lemma~\ref{lem:fullreal}. For a given tree $T$ we fix one system of canonical forces. The partitions at different thresholds give different colorings of the same tree, and the forces of all these colors are sums of the same vectors $f_i$. This is important in Lemma~\ref{lem:integration}, where positions that belong to different thresholds are added. In Lemmas~\ref{lem:workformula} and~\ref{lem:tworot} we choose other axes. There we only estimate the number $\Wk(K)$ defined below, and it depends only on the inner products of the forces.

\subsection{The work bound}

The next lemma is the basis of the force method. It says that the work of a map that does not increase distances is a lower bound for the length of the network. So every such map gives a lower bound for $\Smt(P)$.
\begin{lemma}[Work bound]\label{lem:workbound}
Let $x$ be a realization of the full tree $T$ on $P$, of length $L$, and let $p_i$ be the terminal at the leaf $i$. Let $\varphi$ be a map from $P$ to the Euclidean space $E$ that contains the canonical forces, with $\abs{\varphi(p)-\varphi(q)}\le\abs{p-q}$ for all $p,q\in P$. Then
\[
 \sum_i\ip{f_i}{\varphi(p_i)}\le L .
\]
\end{lemma}
\begin{proof}
Kirszbraun's theorem \cite{Kirszbraun} says that a map from a subset of a Euclidean space to a Euclidean space that does not increase distances extends to the whole space with the same property. Let $\widetilde\varphi$ be such an extension of $\varphi$. So $\widetilde\varphi$ is also defined at the positions $x_a$ of the forks.

For an edge $ab$ let $F_{ab}$ be the sum of the forces of the leaves in the component of $T-ab$ that contains $a$. We show that $F_{ab}$ is a unit vector and $F_{ba}=-F_{ab}$. The second statement holds because the sum of all forces is zero. For the first one recall that $T$ is rooted at an edge $e$. One of the two components of $T-ab$ is a branch $D$ that is contained in a side of $e$ (if $ab=e$, it is a side itself). By Lemma~\ref{lem:forces}(1) the sum of the forces in $D$ is the unit vector $\Phi_D$. So $F_{ab}=\pm \Phi_D$. The following identity is summation by parts on the tree: it expresses the
work on the leaves as the sum, over edges, of the force on one side paired
with the displacement across that edge. We claim
\begin{equation}\label{eq:parts}
 \sum_i\ip{f_i}{\widetilde\varphi(p_i)}=\sum_{ab}\ip{F_{ab}}{\widetilde\varphi(x_a)-\widetilde\varphi(x_b)},
\end{equation}
where the right side is a sum over the edges. Each summand on the right does not change if $a$ and $b$ are exchanged, because $F_{ba}=-F_{ab}$. We collect on the right all terms that contain $\widetilde\varphi(x_a)$ for a fixed vertex $a$. An edge $ab$ contributes $\ip{F_{ab}}{\widetilde\varphi(x_a)}$ to its endpoint $a$ and $\ip{F_{ba}}{\widetilde\varphi(x_b)}$ to its endpoint $b$. So
\[
 \sum_{ab}\ip{F_{ab}}{\widetilde\varphi(x_a)-\widetilde\varphi(x_b)}=\sum_a\Bigl\langle\sum_{b\sim a}F_{ab},\,\widetilde\varphi(x_a)\Bigr\rangle ,
\]
where $a$ runs over all vertices and $b\sim a$ means that $b$ is a neighbor of $a$. We compute the inner sum. If $a$ is a leaf, this is $f_a$. If $a$ is a fork with neighbors $b_1,b_2,b_3$, then
$F_{ab_l}=-F_{b_la}$, and $F_{b_la}$ is the sum of the forces in the branch at $b_l$ away from $a$. The three branches contain every leaf once, so the sum is minus the sum of all forces, which is zero. This proves~\eqref{eq:parts}. By the Cauchy--Schwarz inequality each term on the right side is at most $\norm{F_{ab}}\,\abs{\widetilde\varphi(x_a)-\widetilde\varphi(x_b)}\le\abs{x_a-x_b}$. The sum of these numbers over all edges is $L$. (An edge of length zero contributes zero, because then $\widetilde\varphi(x_a)=\widetilde\varphi(x_b)$.)
\end{proof}

\subsection{Colored trees}
In the application several terminals are moved to the same place, namely all terminals of one component at threshold $t$. We describe this by a coloring.

\begin{definition}[Colored tree]\label{def:colored}
A \emph{coloring} of a full tree $T$ with $k\ge2$ colors is a surjective map $c$ from the leaves to $\{1,\dots,k\}$. The \emph{force of the color} $a$ is $G_a=\sum_{c(i)=a}f_i$. The \emph{force matrix} of the colored tree is the $k\times k$ matrix $K$ with $K_{ab}=\ip{G_a}{G_b}$. If points $y_1,\dots,y_k$ are
assigned to the colors, the \emph{work} is $\sum_a\ip{G_a}{y_a}$.
\end{definition}

For $a\ne b$ let $L_{ab}=(e_a-e_b)(e_a-e_b)^{\mathsf T}$, and $L_{aa}=0$. We call a symmetric matrix a \emph{positive Laplacian} if its row sums are zero and all entries outside the diagonal are negative.

The purpose of the next lemma is to collect the properties of $K$ and $\sqrt K$ that we need. The most important one is that the entries of both matrices outside the diagonal are negative. We use this for the trace comparison (Lemma~\ref{lem:trace}) and in the two stages of deletion in Section~\ref{sec:refinedrank}.
\begin{lemma}[The matrices $K$, $\sqrt K$]\label{lem:laplacian}
\begin{enumerate}
\item $K=\sum_{i<j}w_{ij}L_{c(i)c(j)}$. Hence $K$ is a positive Laplacian, $K\succeq0$, and the kernel of $K$ is spanned by $\mathbf1$.
\item $B=\sqrt K$ is a positive Laplacian too.
\item If $A$ is a positive Laplacian, $y\in\R^k$, and $z=\max_ay_a$ is attained at $a_0$ but $y$ is not constant, then $(Ay)_{a_0}>0$. Moreover $y^{\mathsf T}Ay\le2\sum_aA_{aa}y_a^2$.
\end{enumerate}
\end{lemma}
\begin{proof}
(1) Let $y\in\R^k$ and put $y_{(i)}=y_{c(i)}$ for a leaf $i$. By Lemma~\ref{lem:forces}(3),
\[
 y^{\mathsf T}Ky=\Bigl\|\sum_iy_{(i)}f_i\Bigr\|^2=\sum_iy_{(i)}^2-2\sum_{i<j}w_{ij}y_{(i)}y_{(j)} .
\]
By~\eqref{eq:wsum}, $\sum_iy_{(i)}^2=\sum_{i<j}w_{ij}(y_{(i)}^2+y_{(j)}^2)$. So $y^{\mathsf T}Ky=\sum_{i<j}w_{ij}(y_{(i)}-y_{(j)})^2$, which is the claimed formula. In particular $K\succeq0$ and $K\mathbf1=0$. All weights are positive and all colors occur. So the entry $K_{ab}$, $a\ne b$, is minus a nonempty sum of weights, and $y^{\mathsf T}Ky=0$ only if $y$ is constant.

(2) Let $\gamma_0$ be larger than all eigenvalues of $K$ and larger than all $K_{aa}$, and put $Z=I-K/\gamma_0$. All entries of $Z$ are positive: for $a\ne b$ we have $K_{ab}<0$ by~(1), and $K_{aa}<\gamma_0$. The eigenvalues of $Z$ are $1-\lambda/\gamma_0$, where $\lambda\ge0$ runs through the eigenvalues of $K$, so they lie in $(0,1]$. For $\abs\xi\le1$ we have the binomial series $\sqrt{1-\xi}=1-\sum_{l\ge1}c_l\xi^l$ with $c_l>0$. For $0\le\xi<1$ it gives $\sum_lc_l\xi^l=1-\sqrt{1-\xi}$, and with $\xi\to1$ we get $\sum_lc_l=1$, since all terms are nonnegative and increase with $\xi$. So the series also converges for $\abs\xi=1$. We insert the eigenvalues of $Z$ for $\xi$. As $K=\gamma_0(I-Z)$,
\[
 B=\sqrt{\gamma_0}\,\sqrt{I-Z}=\sqrt{\gamma_0}\Bigl(I-\sum_{l\ge1}c_lZ^l\Bigr).
\]
The series converges, since $\norm{Z^l}\le1$ and $\sum_lc_l=1$. A product of matrices with positive entries has positive entries, so all entries of $Z^l$ are positive. For $a\ne b$ the identity matrix has the entry $0$, so $B_{ab}=-\sqrt{\gamma_0}\sum_lc_l(Z^l)_{ab}<0$. So the entries of $B$ outside the diagonal are negative. From $K\mathbf1=0$ we get $\norm{B\mathbf1}^2=\mathbf1^{\mathsf T}K\mathbf1=0$, so the row sums of $B$ are zero. (Square roots of matrices of this kind, the so-called M-matrices, are studied in general in \cite{AS82}.)

(3) As the row sums are zero, $A_{aa}=\sum_{b\ne a}(-A_{ab})$. Hence $(Ay)_{a}=\sum_{b\ne a}(-A_{ab})(y_a-y_b)$. For $a=a_0$ all terms are nonnegative and at least one is positive. For the second statement we use $(y_a-y_b)^2\le2y_a^2+2y_b^2$:
\[
 y^{\mathsf T}Ay=\sum_{a<b}(-A_{ab})(y_a-y_b)^2\le\sum_{a<b}(-A_{ab})(2y_a^2+2y_b^2)=2\sum_ay_a^2\sum_{b\ne a}(-A_{ab})=2\sum_aA_{aa}y_a^2 .\qedhere
\]
\end{proof}

From now on let $u=1/\sqrt2$. For a colored tree with force matrix $K$ we put
\[
 B=\sqrt K,\qquad \Wk(K)=u\operatorname{tr}\sqrt K,
\]
and let $B^+$ be the inverse of $B$ on $\mathbf1^\perp$, that is, the symmetric matrix with $B^+\mathbf1=0$ and $BB^+=B^+B=J$.

The next lemma computes the work of a placement of the colors. It shows that $\Wk(K)$ is the largest possible work of a unit regular simplex. Part~(1) also allows small deviations from the regular simplex, though we need only $X=0$ for the integration argument. Part~(2) is used in the opposite direction: every explicit simplex gives a lower bound for $\Wk(K)$.
\begin{lemma}[Work of a placement]\label{lem:placement}
Let $K$ be the force matrix of a tree with $k$ colors.
\begin{enumerate}
\item Let $X$ be a symmetric matrix with $X\mathbf1=0$ and $\norm X\le\frac12$. There are points $y_1,\dots,y_k$ in the span of the forces with centered Gram matrix $\frac12(J-X)$ and work $u\operatorname{tr}(B\sqrt{J-X})$. In particular there is a unit regular simplex with work $\Wk(K)$.
\item The work of every unit regular simplex is at most $\Wk(K)$.
\end{enumerate}
\end{lemma}
\begin{proof}
\emph{Idea.} The matrix $G$ of the forces is written as $BQ$, where the rows of $Q$ are the centered vertices of a regular simplex, up to a factor. This is the polar decomposition of $G$. The simplex with the vertices $uQ$ fits best to the forces, and its work is $u\operatorname{tr}B$.

Let $G$ be the matrix whose rows are the vectors $G_1,\dots,G_k$ in coordinates of the span of the forces. Then $GG^{\mathsf T}=K=B^2$ and $\mathbf1^{\mathsf T}G=0$. Put $Q=B^+G$. From $\mathbf1^{\mathsf T}G=0$ we get $JG=G$. Then
\[
 QQ^{\mathsf T}=B^+B^2B^+=J,\qquad BQ=BB^+G=JG=G .
\]

(1) The matrix $J-X$ has the eigenvector $\mathbf1$ with eigenvalue $0$. On $\mathbf1^\perp$ it is $I-X$, so its other eigenvalues are at least $\frac12$, and the square root is defined. Let the points $y_a$ be the rows of $Y=u\sqrt{J-X}\,Q$. As $\sqrt{J-X}$ and $J$ commute and $\sqrt{J-X}\,\mathbf1=0$, we get $\mathbf1^{\mathsf T}Y=0$ and $YY^{\mathsf T}=\frac12\sqrt{J-X}\,J\sqrt{J-X}=\frac12(J-X)$. The
work is
\[
 \sum_a\ip{G_a}{y_a}=\operatorname{tr}(GY^{\mathsf T})=u\operatorname{tr}(BQQ^{\mathsf T}\sqrt{J-X})=u\operatorname{tr}(BJ\sqrt{J-X})=u\operatorname{tr}(B\sqrt{J-X}).
\]
In the last two steps we used $QQ^{\mathsf T}=J$ and $BJ=B$. The rows of $Y$ are combinations of the rows of $G$, so they lie in the span of the forces. For $X=0$ the Gram matrix is $J/2$, so we get a unit regular simplex. Its work is $u\operatorname{tr}(BJ)=u\operatorname{tr}B=\Wk(K)$, because $\sqrt J=J$ and $BJ=B$.

(2) Let the rows of $Y$ be the vertices of a unit regular simplex. The work does not change under translations, because $\sum_aG_a=0$. So we may assume that the centroid is zero. (If the simplex does not lie in the span of the forces, replace the space by a larger one.) Then $YY^{\mathsf T}=J/2$, so $\norm{Y^{\mathsf T}\eta}\le u\norm\eta$ for all $\eta\in\R^k$, because $\norm{Y^{\mathsf T}\eta}^2=\eta^{\mathsf T}YY^{\mathsf T}\eta=\frac12\eta^{\mathsf T}J\eta$. In the same way $QQ^{\mathsf T}=J$ gives $\norm{Q^{\mathsf T}\eta}\le\norm\eta$. Let $v_l$ be orthonormal eigenvectors of $B$ with eigenvalues $\lambda_l\ge0$. We compute the trace in this basis and use $v_l^{\mathsf T}B=\lambda_lv_l^{\mathsf T}$. By the Cauchy--Schwarz inequality each inner product below is at most $\norm{Q^{\mathsf T}v_l}\,\norm{Y^{\mathsf T}v_l}\le1\cdot u$. So the work is
\[
 \operatorname{tr}(GY^{\mathsf T})=\operatorname{tr}(BQY^{\mathsf T})=\sum_lv_l^{\mathsf T}BQY^{\mathsf T}v_l=\sum_l\lambda_l\ip{Q^{\mathsf T}v_l}{Y^{\mathsf T}v_l}\le u\sum_l\lambda_l=\Wk(K).\qedhere
\]
\end{proof}

The next lemma combines the placements at all thresholds into one map $\varphi$ and applies the work bound to it. Its purpose is to reduce the lower bound for the length of a network to a statement about one colored tree, that is, about one threshold. The right part of Figure~\ref{fig:threshold} shows the placement at one threshold. The point $\varphi(p)$ is the integral over $t$ of the positions of the component of $p$. Two points $p,q$ are at different vertices exactly for $t<\delta(p,q)$, so their images have at most the distance $\delta(p,q)$.
\begin{lemma}[Integration over thresholds]\label{lem:integration}
Let $T$ be a full tree with a realization on $P$ of length $L$. For $t\ge0$ with $k(t)\ge2$ let $K_t$ be the force matrix of $T$, colored by the components at threshold $t$. Then
\[
 L\ge\int_{\{t:\,k(t)\ge2\}}\Wk(K_t)\,dt .
\]
\end{lemma}
\begin{proof}
For each such $t$ let $y^{(t)}_a$, where $a$ runs over the components at threshold $t$, be the vertices of a unit regular simplex with work $\Wk(K_t)$. We choose them constant on intervals on which the partition does not change. For $k(t)=1$ let the only point be zero. Let $C_t(p)$ be the component of $p$, and define
\[
 \varphi(p)=\int_0^\infty y^{(t)}_{C_t(p)}\,dt .
\]
The integral runs over a bounded interval, because $k(t)=1$ for large $t$, and the integrand is piecewise constant. All points $y^{(t)}_a$ lie in the space $E$ that is spanned by the canonical forces $f_i$ of $T$, because the forces of the colors are sums of the $f_i$. For $p,q\in P$ the two integrands are at distance $1$ if $t<\delta(p,q)$, and they agree if $t\ge\delta(p,q)$. The norm of an integral is at most the integral of the norm. So
\[
 \abs{\varphi(p)-\varphi(q)}\le\int_0^\infty\bigl|y^{(t)}_{C_t(p)}-y^{(t)}_{C_t(q)}\bigr|\,dt=\int_0^{\delta(p,q)}1\,dt=\delta(p,q)\le\abs{p-q}
\]
by Lemma~\ref{lem:kruskal}(3). Hence $\varphi$ does not increase distances, and Lemma~\ref{lem:workbound} gives
\[
 L\ge\sum_i\ip{f_i}{\varphi(p_i)}=\int_0^\infty\sum_i\ip{f_i}{y^{(t)}_{C_t(p_i)}}\,dt=\int\Wk(K_t)\,dt,
\]
because $\sum_i\ip{f_i}{y^{(t)}_{C_t(p_i)}}=\sum_a\ip{G_a^{(t)}}{y_a^{(t)}}$, where $G^{(t)}_a$ are the forces of the colors.
\end{proof}
Together with Lemma~\ref{lem:fullreal} this reduces lower bounds for $\Smt(P)$ to lower bounds for $\Wk(K_t)$ in terms of the number of colors.

\subsection{Trace comparison: one leaf per color}
We show that $\Wk(K)$ does not increase if we delete leaves until each color occurs only once.

\begin{figure}[htbp]\centering
\begin{tikzpicture}[scale=1.0]
 \begin{scope}
  \node[stp,label=above right:{$o$}] (o) at (0,0) {}; \node[term,label=right:{$\ell$}] (l) at (0,1.1) {};
  \node[stp] (a) at (-1.2,0) {}; \node[stp] (b) at (1.2,0) {};
  \draw[thick] (l)--(o) (a)--(o)--(b) (a)--(-2,0.6) (a)--(-2,-0.6) (b)--(2,0.6) (b)--(2,-0.6);
  \node at (-2.4,0) {$U$}; \node at (2.4,0) {$V$};
 \end{scope}
 \draw[-{Latex},thick] (3.1,0)--(4.1,0);
 \begin{scope}[xshift=6.7cm]
  \node[stp] (a) at (-0.6,0) {}; \node[stp] (b) at (0.6,0) {};
  \draw[thick] (a)--(b) (a)--(-1.4,0.6) (a)--(-1.4,-0.6) (b)--(1.4,0.6) (b)--(1.4,-0.6);
  \node at (-1.8,0) {$U$}; \node at (1.8,0) {$V$};
 \end{scope}
\end{tikzpicture}
\caption{Deleting the leaf $\ell$. Paths between $U$ and $V$ become shorter by one edge, so their weights $w_{ij}$ double. Paths inside $U$ and inside $V$ do not change.}\label{fig:delete}
\end{figure}
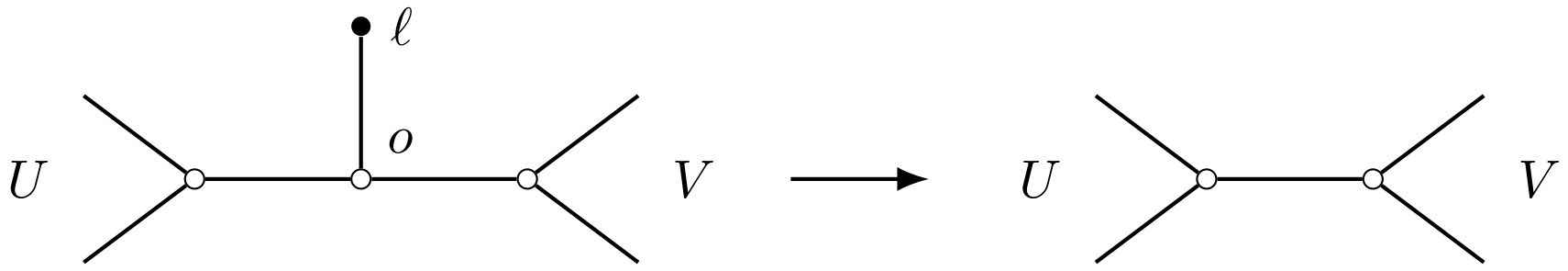

\begin{definition}[Deleting a leaf]\label{def:delete}
Let $\ell$ be a leaf of a full tree $T$ with at least three leaves, and let $o$ be the fork adjacent to $\ell$. \emph{Deleting $\ell$} means to remove $\ell$ and $o$ with their three edges and to join the two other neighbors of $o$ by a new edge. The result is a full tree (Figure~\ref{fig:delete}).
\end{definition}

The purpose of the next lemma is to reduce the general case to trees in which every color occurs at only one leaf. For such trees the work can be computed explicitly. The inequality~\eqref{eq:quadtrace} says more than $\Wk(K')\le\Wk(K)$: if the works of the two trees are nearly equal, then the matrices $B$ and $B'$ are close to each other. We need this stronger form in Section~\ref{sec:refinedrank}.
\begin{lemma}[Trace comparison, after \cite{Bardamov26}]\label{lem:trace}
Let $T$ be a colored full tree with force matrix $K$. As long as some color occurs at more than one leaf, delete a leaf with such a color. Let $T'$ be the final tree, in which every color occurs once, and $K'$ its force matrix. Put $B=\sqrt K$ and $B'=\sqrt{K'}$. Then
\begin{equation}\label{eq:quadtrace}
 0\le\operatorname{tr}\bigl((B-B')B^+(B-B')\bigr)\le2\operatorname{tr}(B-B').
\end{equation}
In particular $\Wk(K')\le\Wk(K)$.
\end{lemma}
\begin{proof}
\emph{Why the matrix $B^+$ occurs.} We want to compare $\operatorname{tr}\sqrt{K'}$ with $\operatorname{tr}\sqrt K$, but we only know how $K$ changes, not how $\sqrt K$ changes. All our matrices vanish on $\mathbf1$ and are positive definite on $\mathbf1^\perp$. On the positive definite matrices of this space the function $K\mapsto\operatorname{tr}\sqrt K$ is concave, and its derivative at $K=B^2$ is given by $\frac12B^+$. So its graph lies below the tangent plane, that is, $\operatorname{tr}B'\le\operatorname{tr}B+\frac12\operatorname{tr}\bigl(B^+(K'-K)\bigr)$. Therefore it suffices to show $\operatorname{tr}(B^+K')\le\operatorname{tr}(B^+K)$, with the same matrix $B^+$ for all deletions. The proof below does not use this remark; Step~4 gives a direct computation.

\emph{Plan.} One deletion changes $K$ by an explicit matrix (Step~1). Its product with $B^+$ has a nonnegative trace (Step~2). It is important that $B^+$ is not changed during the deletions, so that all these inequalities can be added (Step~3). The rest is algebra (Step~4).

If a color occurs at two leaves, then the current tree has at least three leaves, since there are $k\ge2$ colors. So the deletion is defined. No color disappears.

\emph{Step 1: one deletion.} Let $K_1$ and $K_2$ be the force matrices before and after the deletion of a leaf $\ell$ of color $x$. Let $U$ and $V$ be the two other branches at $o$, as in Figure~\ref{fig:delete}. For $i\in U$ put $\alpha_i=2^{1-d(o,i)}$ and for $j\in V$ put $\beta_j=2^{1-d(o,j)}$, where $d$ counts edges in the old tree. The depth of $i$ in $U$ is $d(o,i)-1$, so by
Lemma~\ref{lem:kraft} $\sum_i\alpha_i=\sum_j\beta_j=1$. The old weights are
\[
 w_{\ell i}=2^{1-(1+d(o,i))}=\tfrac12\alpha_i,\qquad w_{\ell j}=\tfrac12\beta_j,\qquad w_{ij}=2^{1-d(o,i)-d(o,j)}=\tfrac12\alpha_i\beta_j .
\]
The deletion has the following effect.
\begin{itemize}
\item The weights $w_{\ell i}$ and $w_{\ell j}$ disappear.
\item For $i\in U$ and $j\in V$ the path from $i$ to $j$ becomes shorter by one edge. So $w_{ij}$ is doubled, that is, it increases by $\frac12\alpha_i\beta_j$.
\item The path between two leaves in $U$, or between two leaves in $V$, does not pass through $o$. So these weights do not change.
\end{itemize}
By Lemma~\ref{lem:laplacian}(1) $K_1$ and $K_2$ are the sums of the matrices $L_{c(i)c(j)}$ with these weights. Hence
\[
 K_1-K_2=\frac12\sum_{i\in U}\alpha_iL_{x,c(i)}+\frac12\sum_{j\in V}\beta_jL_{x,c(j)}-\frac12\sum_{i\in U,\,j\in V}\alpha_i\beta_jL_{c(i),c(j)} .
\]
Insert the factor $\sum_j\beta_j=1$ in the first sum and $\sum_i\alpha_i=1$ in the second one. This gives
\[
 K_1-K_2=\frac12\sum_{i\in U,\,j\in V}\alpha_i\beta_j\bigl(L_{x,c(i)}+L_{x,c(j)}-L_{c(i),c(j)}\bigr).
\]

\emph{Step 2: a sign.} Fix $i\in U$, $j\in V$, and put $\xi=e_x-e_{c(i)}$, $\eta=e_x-e_{c(j)}$. Then $e_{c(j)}-e_{c(i)}=\xi-\eta$, and
\[
 L_{x,c(i)}+L_{x,c(j)}-L_{c(i),c(j)}=\xi\xi^{\mathsf T}+\eta\eta^{\mathsf T}-(\xi-\eta)(\xi-\eta)^{\mathsf T}=\xi\eta^{\mathsf T}+\eta\xi^{\mathsf T}.
\]
Let $B^+$ be the matrix that belongs to the \emph{original} colored tree $T$. We claim
\begin{equation}\label{eq:sign}
 \operatorname{tr}\bigl(B^+(\xi\eta^{\mathsf T}+\eta\xi^{\mathsf T})\bigr)=2\,\xi^{\mathsf T}B^+\eta\ge0 .
\end{equation}
If $c(j)=x$ then $\eta=0$. Otherwise put $z=B^+\eta$. Then $Bz=BB^+\eta=J\eta=\eta=e_x-e_{c(j)}$. This is not zero, whereas $B\mathbf1=0$, so $z$ is not constant. Let $a_0$ be a color at which $z$ is maximal. By Lemma~\ref{lem:laplacian}(3), $(Bz)_{a_0}>0$. But $e_x-e_{c(j)}$ has only one positive coordinate, so $a_0=x$. Hence $z_x$ is the largest coordinate of $z$, and $\xi^{\mathsf T}z=z_x-z_{c(i)}\ge0$.

Steps~1 and~2 show $\operatorname{tr}(B^+K_2)\le\operatorname{tr}(B^+K_1)$.

\emph{Step 3: all deletions.} In Step~2 the matrix $B^+$ is fixed; only the weights of the current tree enter. Let $K=K^{(0)},K^{(1)},\dots,K^{(r)}=K'$ be the force matrices after $0,1,\dots,r$ deletions. We apply Steps~1 and~2 to each deletion and get
\[
 \operatorname{tr}(B^+K')=\operatorname{tr}(B^+K^{(r)})\le\dots\le\operatorname{tr}(B^+K^{(1)})\le\operatorname{tr}(B^+K^{(0)})=\operatorname{tr}(B^+B^2)=\operatorname{tr}(JB)=\operatorname{tr}B .
\]

\emph{Step 4: conclusion.} We have $BB^+B=BJ=B$. From $B'\mathbf1=0$ we get $JB'=B'$, so $\operatorname{tr}(BB^+B')=\operatorname{tr}(JB')=\operatorname{tr}B'$. The trace is invariant under cyclic permutations, so $\operatorname{tr}(B'B^+B)$ has the same value, and $\operatorname{tr}(B'B^+B')=\operatorname{tr}(B^+B'^2)=\operatorname{tr}(B^+K')$. Hence
\begin{align*}
 \operatorname{tr}\bigl((B-B')B^+(B-B')\bigr)
 &=\operatorname{tr}(BB^+B)-2\operatorname{tr}(BB^+B')+\operatorname{tr}(B^+K')\\
 &=\operatorname{tr}B-2\operatorname{tr}B'+\operatorname{tr}(B^+K')\le2\operatorname{tr}B-2\operatorname{tr}B' .
\end{align*}
The last inequality is Step~3. The left side is nonnegative, since $B^+\succeq0$. So $\operatorname{tr}B'\le\operatorname{tr}B$, which is the last claim.
\end{proof}

\paragraph{Prerequisites.} The proof uses three facts about $B=\sqrt K$ for a colored tree in which colors may repeat: $B\mathbf1=0$, the kernel of $B$ is spanned by $\mathbf1$, so that $BB^+=J$, and all entries of $B$ outside the diagonal are negative. They are Lemma~\ref{lem:laplacian}(1) and~(2). There the rows and columns belong to the colors, and every color occurs. Two different colors have at least one pair of leaves, with a positive weight. So $K_{ab}<0$ for all $a\ne b$, no matter how often the colors occur. The matrix $\xi\eta^{\mathsf T}+\eta\xi^{\mathsf T}$ in Step~2 is in general not positive semidefinite, and we do not claim $K'\preceq K$. Such an inequality between matrices is not needed; only the trace with the fixed matrix $B^+$ is compared.

\paragraph{Only the first and the last tree enter.} The lemma contains $B$ and $B^+$ of the original tree and $B'$ of the final tree. The square roots of the force matrices of the trees in between never occur. Step~2 holds for every tree in between without any assumption on it, because the matrix $B^+$ in~\eqref{eq:sign} is always the one of $T$. So there is no error that could grow with the number of deletions, and no estimate has to be repeated during the deletions. This also holds for the applications of~\eqref{eq:quadtrace} in Section~\ref{sec:refinedrank}.

\subsection{Work of a tree with one leaf per color}
\begin{definition}[Branch value]\label{def:value}
The \emph{value} of a branch $D$ is $q_D=\sum_{i\in D}(u/2)^{\operatorname{dep}(i)}$, where $\operatorname{dep}(i)$ is the depth of $i$ in $D$.
\end{definition}
So a single leaf has the value $1$, and a branch with children $U,V$ has the value
\begin{equation}\label{eq:qrec}
 q_D=\tfrac u2\,(q_U+q_V).
\end{equation}
In particular $0<q_D\le1$, by induction, because $u<1$.

The next lemma gives an explicit lower bound for the work of a tree with one leaf per color. This is the place where the constant $\C$ appears in the lower bounds. The error term contains only the values of the two sides of an edge $e$ that we can choose. In Section~\ref{sec:refinedrank} we take for $e$ the edge at a given leaf.
\begin{lemma}[Work formula]\label{lem:workformula}
Let $T$ be a full tree with $k$ leaves of different colors, rooted at an edge $e$ with sides $D,D'$. There is a unit regular simplex with work
\begin{equation}\label{eq:workformula}
 \C k-\Bigl(\C-\frac12\Bigr)(q_D+q_{D'}) .
\end{equation}
Consequently $\Wk(K)\ge\C k-(\C-\frac12)(q_D+q_{D'})\ge\C(k-1)+(1-\C)$.
\end{lemma}
\begin{proof}
\emph{Plan.} The canonical forces contain free orthonormal vectors $g$ and $\tau_v$. We place the leaves at the points $ue_i$ with orthonormal $e_i$, and we choose $g$ and $\tau_v$ as explicit combinations of the $e_i$ that fit to this placement. Then the work can be written in terms of the branch values.

\emph{Step 1: orthonormal vectors.} Let $e_i$, one for each leaf $i$, be orthonormal vectors. For a branch $D$ (in one of the sides) define
\[
 \omega_D=\sum_{i\in D}u^{\operatorname{dep}(i)}e_i,\qquad \mu_D=\sum_{i\in D}2^{-\operatorname{dep}(i)}e_i .
\]
If $U,V$ are the children, then $\omega_D=u(\omega_U+\omega_V)$ and $\mu_D=\frac12(\mu_U+\mu_V)$. By Lemma~\ref{lem:kraft} $\omega_D$ is a unit vector. Moreover $\ip{\omega_D}{\mu_D}=\sum_i(u/2)^{\operatorname{dep}(i)}=q_D$. Put
\[
 g=u(\omega_D-\omega_{D'})\ \text{for the two sides of $e$},\qquad t_v=u(\omega_U-\omega_V)\ \text{for a fork $v$ with children $U,V$}.
\]
We claim that $g$ and the vectors $t_v$ are orthonormal. They are unit vectors, because $\omega_U$ and $\omega_V$ are orthogonal unit vectors. The vector $t_v$ is a combination of the $e_i$ with $i\in D_v$ and is orthogonal to $\omega_{D_v}$. Consider another vector $t_{v'}$ of the list. If $D_{v'}$ is disjoint from $D_v$, then $t_v\perp t_{v'}$. If
$v$ lies in $D_{v'}$, and $v\ne v'$, then $D_v$ is contained in a child $U'$ of $D_{v'}$. For $i\in D_v$ the depth of $i$ in $U'$ is the depth of $i$ in $D_v$ plus a constant $a$. So the part of $\omega_{U'}$ with indices in $D_v$ is $u^a\omega_{D_v}$, and the part of $t_{v'}$ with these indices is a multiple of $\omega_{D_v}$. Again $t_v\perp t_{v'}$. Otherwise exchange $v$ and $v'$. The same argument applies to $g$, with a side of $e$ in place of $U'$.

\emph{Step 2: the placement.} We use the canonical forces of Lemma~\ref{lem:forces} with $g$ and $\tau_v=t_v$, and place the leaf $i$ at $ue_i$. These points form a unit regular simplex. We need the coefficients of $f_i$ with respect to the axes. By~\eqref{eq:split} the coefficient of an axis is halved in each step from a branch to a child, and at the fork $v$ the new axis $t_v$ enters with the coefficient $\pm\frac{\sqrt3}2$. So the coefficient of $g$ in $f_i$ is $\pm2^{-\operatorname{dep}(i)}$, with depth in the side of $e$ and sign $+$ for $D$ and $-$ for $D'$. If $v$ is a fork
above $i$ with children $U,V$, the coefficient of $t_v$ in $f_i$ is $\pm\frac{\sqrt3}22^{-\operatorname{dep}(i)}$, with depth in the child that contains $i$, and sign $+$ for $U$ and $-$ for $V$. The other coefficients are zero. We multiply by $u$, take the inner product with $e_i$, and sum over $i$. For fixed $v$ the leaves $i\in U$ contribute $\frac{u\sqrt3}2\ip{t_v}{\mu_U}$ and the leaves $i\in V$ contribute $-\frac{u\sqrt3}2\ip{t_v}{\mu_V}$. Therefore
\begin{equation}\label{eq:workaxes}
 \sum_i\ip{f_i}{ue_i}=u\ip g{\mu_D-\mu_{D'}}+\frac{u\sqrt3}2\sum_v\ip{t_v}{\mu_U-\mu_V},
\end{equation}
where $U,V$ are the children of $v$ in each summand.

\emph{Step 3: evaluation.} We have $\ip{\omega_U}{\mu_U}=q_U$ and $\ip{\omega_V}{\mu_V}=q_V$, and $\ip{\omega_U}{\mu_V}=\ip{\omega_V}{\mu_U}=0$, because $U$ and $V$ are disjoint. So $\ip{t_v}{\mu_U-\mu_V}=u\ip{\omega_U-\omega_V}{\mu_U-\mu_V}=u(q_U+q_V)$, and in the same way $\ip g{\mu_D-\mu_{D'}}=u(q_D+q_{D'})$. As $u^2=\frac12$, the work is
\[
 \frac12(q_D+q_{D'})+\frac{\sqrt3}4\sum_v(q_U+q_V).
\]
By the definition of $\C$, $\C(1-u/2)=\frac{\sqrt3}{4-\sqrt2}\cdot\frac{4-\sqrt2}4=\frac{\sqrt3}4$. With~\eqref{eq:qrec} we obtain $\frac{\sqrt3}4(q_U+q_V)=\C(q_U+q_V-q_{D_v})$. In the sum over all forks every branch except the two sides $D,D'$ of $e$ occurs once as a child, and every branch with more than one leaf occurs once as $D_v$. So most terms cancel:
\[
 \sum_v(q_U+q_V-q_{D_v})=\Bigl(\sum_{\text{all branches }A}q_A-q_D-q_{D'}\Bigr)-\sum_{\abs A\ge2}q_A=\sum_{\abs A=1}q_A-q_D-q_{D'}=k-q_D-q_{D'} ,
\]
because the $k$ single leaves have the value one. Hence the work is
\[
 \tfrac12(q_D+q_{D'})+\C(k-q_D-q_{D'})=\C k-\bigl(\C-\tfrac12\bigr)(q_D+q_{D'}),
\]
which is~\eqref{eq:workformula}.

The first inequality of the last claim is Lemma~\ref{lem:placement}(2). The second one uses $q_D,q_{D'}\le1$ and $\C>\frac12$: the bound is at least $\C k-(2\C-1)=\C(k-1)+(1-\C)$.
\end{proof}

\paragraph{The smallest case.} Let $T$ be a single edge with two leaves of different colors. Both sides have the value $1$, and~\eqref{eq:workformula} is $2\C-2(\C-\frac12)=1$. This is the length of the segment between two points at distance one. Here $K$ has the eigenvalues $0$ and $2$, so $\Wk(K)=u\sqrt2=1$ as well.

\paragraph{Example.} Let $T$ be the tree with four leaves $1,2,3,4$ of different colors, in which $1,2$ are adjacent to one fork and $3,4$ to the other one. The leaves $1,2$ have distance $2$, and so have $3,4$. All other pairs have distance $3$. By Lemma~\ref{lem:forces}(3)
\[
 K=\begin{pmatrix}1&-\frac12&-\frac14&-\frac14\\[2pt]-\frac12&1&-\frac14&-\frac14\\[2pt]-\frac14&-\frac14&1&-\frac12\\[2pt]-\frac14&-\frac14&-\frac12&1\end{pmatrix}.
\]
The rows have sum zero. The vectors $(1,-1,0,0)$ and $(0,0,1,-1)$ are eigenvectors with the eigenvalue $\frac32$, and $(1,1,-1,-1)$ is one with the eigenvalue $1$. So $\Wk(K)=\frac1{\sqrt2}\bigl(2\sqrt{3/2}+1\bigr)=\sqrt3+\frac1{\sqrt2}=2.4391\ldots$. We compare this with Lemma~\ref{lem:workformula}. Let $e$ be the edge between the two forks. Both sides are branches with two leaves, and, writing $s=u/2$, their value is $2s=\frac1{\sqrt2}$. The bound of the lemma is $4\C-(\C-\frac12)\sqrt2=2.4391\ldots$, so here it is sharp. The cancellation in Step~3 of the proof is also easy to see: each of the two forks has two leaves as children, so $\sum_v(q_U+q_V-q_{D_v})=2(1+1-2s)=4-2\cdot2s$, which is $k$ minus the values of the two sides. If we take for $e$ the edge at a leaf, the sides have the values $1$ and $s(1+2s)=0.603\ldots$, and the bound is only $2.407\ldots$. This shows why the choice of $e$ is important.

The next corollary combines the lemmas of this section. It gives the dimension-free lower bound $\rho_d\ge\C$, which is the starting point for all improvements below.
\begin{corollary}[{After \cite[Theorem 1.1 and Corollary 1.2]{Bardamov26}}]\label{cor:baseline}
For every colored full tree with $k\ge2$ colors, $\Wk(K)\ge\Wk(K')\ge\C(k-1)+(1-\C)$. Consequently every finite set $P$ with $N\ge2$ points satisfies
\[
 \Smt(P)\ge\C\,\M(P)+(1-\C)\,a_1\qquad\text{and}\qquad\frac{\Smt(P)}{\M(P)}\ge\C+\frac{1-\C}{N-1},
\]
where $a_1$ is the length of the longest edge of a minimum spanning tree of $P$. In particular $\rho_d\ge\C$ for all $d$, and no finite set attains $\C$.
\end{corollary}
\begin{proof}
The first statement is Lemma~\ref{lem:trace} together with Lemma~\ref{lem:workformula} for $T'$. For the second one take a full tree $T$ and a realization on $P$ of length $\Smt(P)$ (Lemma~\ref{lem:fullreal}). By Lemma~\ref{lem:kruskal}(1) we have $k(t)\ge2$ exactly for $0\le t<a_1$. So Lemma~\ref{lem:integration}, the first statement and Lemma~\ref{lem:kruskal}(2) give
\[
 \Smt(P)\ge\int_0^{a_1}\Wk(K_t)\,dt\ge\int_0^{a_1}\bigl(\C(k(t)-1)+(1-\C)\bigr)\,dt=\C\,\M(P)+(1-\C)\,a_1 .
\]
A minimum spanning tree has $N-1$ edges, and none is longer than $a_1$. Hence $\M(P)\le(N-1)a_1$. We insert $a_1\ge\M(P)/(N-1)$ and divide by $\M(P)>0$.
\end{proof}

Both inequalities were reported in \cite{Bardamov26}, the first one even with a further term for the second longest edge, which we do not need. For two points both are equalities. The additional term $1-\C$ in the corollary does not give a gap in a fixed dimension, because the number of points is not bounded. It is a fixed amount for each threshold, and compared with $\C(k(t)-1)$ it becomes arbitrarily small if the number of components is large. Section~\ref{sec:refinedrank} deals with this case.

\subsection{A gain for irregular trees}\label{sec:rotation}
The constant $\C$ in Corollary~\ref{cor:baseline} cannot be improved for all trees, but for many trees the work is larger. The placement in Lemma~\ref{lem:workformula} uses the axes $\tau_v=t_v$, but the canonical forces allow every choice of orthonormal axes. If the two children of a fork have different values, then the choice $\tau_v=t_v$ is not optimal, and we gain by a rotation of the axes.

The purpose of the next lemma is to show that the placement in Lemma~\ref{lem:workformula} can be improved if the two children of some fork have different values. A rotation for one special tree was used for a similar purpose in \cite{Bardamov26simplex}. The gain is proportional to the square of the difference. The lemma is used in Section~\ref{sec:refinedrank} to show that trees without a gain contain many perfect binary branches.
\begin{lemma}[Rotating two axes]\label{lem:tworot}
Let $T$ be a full tree with different colors at all leaves, rooted at an edge. Let $v$ be a fork, let $v'$ be a fork that is the root of a child of $D_v$, and let $\Delta$ be the difference of the values of the two children of $D_{v'}$. Replace in the proof of Lemma~\ref{lem:workformula} the two axes $\tau_v=t_v$, $\tau_{v'}=t_{v'}$ by suitable other orthonormal vectors in the same plane. Then the work increases by at least $\beta\Delta^2$, where
\[
 \beta=\frac{\gamma^2}4>0.0020,\qquad\gamma=\frac{\sqrt3}{4\sqrt2}\bigl(1-u\bigr)=0.0896\ldots .
\]
For disjoint pairs $\{v,v'\}$ of this kind the rotations can be made at the same time, and the gains add.
\end{lemma}
\begin{proof}
\emph{Step 1: the two axes.} Let $D_v$ have the children $U,V$, and let $v'$ be the root of $U$ (if it is the root of $V$, exchange the names, which changes the signs of $t_v$ and of $\mu_U-\mu_V$ below and has no effect). Let $U_1,U_2$ be the children of $U$. Write $\kappa=u\sqrt3/2$, $\nu_v=\mu_U-\mu_V$ and $\nu_{v'}=\mu_{U_1}-\mu_{U_2}$. By~\eqref{eq:workaxes} the part of the work that involves the two axes is $\kappa\bigl(\ip{\tau_v}{\nu_v}+\ip{\tau_{v'}}{\nu_{v'}}\bigr)$. Consider the four numbers
\[
 \alpha_{11}=\kappa\ip{t_v}{\nu_v},\quad \alpha_{22}=\kappa\ip{t_{v'}}{\nu_{v'}},\quad\alpha_{12}=\kappa\ip{t_v}{\nu_{v'}},\quad\alpha_{21}=\kappa\ip{t_{v'}}{\nu_v}.
\]
As in Step~3 of the proof of Lemma~\ref{lem:workformula}, $\alpha_{11}=\frac{\sqrt3}4(q_U+q_V)$ and $\alpha_{22}=\frac{\sqrt3}4(q_{U_1}+q_{U_2})$. The part of $t_v$ with indices in $U$ is $u\omega_U=u^2(\omega_{U_1}+\omega_{U_2})$, so $\ip{t_v}{\nu_{v'}}=u^2(q_{U_1}-q_{U_2})=u^2\Delta$. The part of $\nu_v$ with indices in $U$ is $\mu_U=\frac12(\mu_{U_1}+\mu_{U_2})$, so
$\ip{t_{v'}}{\nu_v}=\frac u2(q_{U_1}-q_{U_2})=\frac u2\Delta$. Hence
\[
 \alpha_{12}-\alpha_{21}=\kappa\Bigl(u^2-\frac u2\Bigr)\Delta=\gamma\Delta .
\]
This number is not zero if $\Delta\ne0$, and this is the reason why a rotation helps.

\emph{Step 2: the rotation.} Now rotate by an angle $\theta$: $\tau_v=\cos\theta\,t_v-\sin\theta\,t_{v'}$ and $\tau_{v'}=\sin\theta\,t_v+\cos\theta\,t_{v'}$. The two new vectors are orthonormal and span the same plane as $t_v$ and $t_{v'}$. So all axes together remain orthonormal, Lemma~\ref{lem:forces} still gives canonical forces, and~\eqref{eq:workaxes} holds with the new axes in place of the $t_v$. The two terms of the work become
\[
 \cos\theta\,(\alpha_{11}+\alpha_{22})+\sin\theta\,(\alpha_{12}-\alpha_{21}).
\]
Put $\alpha=\alpha_{11}+\alpha_{22}$. The maximum of $\cos\theta\,\alpha+\sin\theta\,\gamma\Delta$ over $\theta$ is $\sqrt{\alpha^2+\gamma^2\Delta^2}$, and the value before the rotation ($\theta=0$) was $\alpha$. Since all branch values are at most one, $\alpha\le\sqrt3$ and $\abs\Delta\le1$. So the gain is
\[
 \sqrt{\alpha^2+\gamma^2\Delta^2}-\alpha=\frac{\gamma^2\Delta^2}{\sqrt{\alpha^2+\gamma^2\Delta^2}+\alpha}\ge\frac{\gamma^2\Delta^2}4 .
\]
\emph{Step 3: several rotations.} The other terms of~\eqref{eq:workaxes} do not change. So rotations for disjoint pairs of forks do not influence each other.
\end{proof}

\section{The partition into blocks}\label{sec:refinedrank}
Sections~\ref{sec:refinedrank}--\ref{sec:ranknew} prove the lower bound with the exponent $3/2$, and Sections~\ref{sec:connect}--\ref{sec:cubic} improve it to $4/3$ in large dimensions. Both use the force method of Section~\ref{sec:spectral} and nothing from the upper bounds. The starting point is a full tree with a realization on $P$ of length $L=\Smt(P)$, and we write $M=\M(P)$. In particular $w_{ab}$ below is a conductance, while the negative off-diagonal force inner products are written directly in terms of graph distance.

The proof has three steps. First, control the total cost of the small pieces in a partition, using an inverse square root weight. Next, compare a simplex placement at different thresholds and estimate the error of a second test, which maximizes work minus half the energy at each threshold. Finally, in blocks where these errors are small, apply the rank argument to sampled terminals.

\subsection{Notation and quantitative rotation}
Use $G$ as in Lemma~\ref{lem:placement} for the matrix of color forces, $K=GG^T$, $B=\sqrt K$, $J=I-\one\one^T/k$, $Q=B^+G$, $\W(K)=u\tr B$, and $n=k-1$. Here $QQ^T=J$, $B Q=G$. In the binomial expansion $1-\sqrt{1-z}=\sum_{j\ge1}a_jz^j$ all coefficients are positive. Letting $z$ increase to one gives $\sum_j a_j=1$ by monotone convergence. Fix one original leaf $\varrho$ once and for all. Root at its incident edge and keep $\varrho$ when deleting repeated colors, writing primes for the final tree. By Lemma~\ref{lem:trace},
\begin{equation}\label{kappa}
 S=B-B',\qquad \kappa_a=(SB^+S)_{aa}\ge0,\qquad \sum_a\kappa_a\le2\tr S .
\end{equation}
By Corollary~\ref{cor:baseline},
\begin{equation}\label{base}
 \W(K)\ge\W(K')\ge \C n+1-\C .
\end{equation}
We use $q$ from Definition~\ref{def:value}, with $\omega,\mu$ and the axes defined in the proof of Lemma~\ref{lem:workformula}.
\subsection{Choosing the axes from the leaves upward}
For the remainder of the lower bound put
\[
 H_1=\W(K')-\C n,\qquad H_2=\W(K)-\W(K'),\qquad H=H_1+H_2.
\]
We now choose a different orthonormal frame for $T'$. The placement of the leaves stays $ue_i$. We choose the angle at each fork after both of its child branches have been processed. This allows all levels of the tree to contribute in the same placement.

\begin{definition}[The upward frame]\label{def:upframe}
Root at a leaf edge. For a directed branch $D$ put $\mu_D=\sum_{i\in D}2^{-h_i}e_i$, the depths $h_i$ being measured from the root of that branch. Define a unit vector $\omega_D$ supported on $D$ and the \emph{local value} $q_D=\ip{\omega_D}{\mu_D}$ by induction from the leaves upward: at a leaf, $\omega_D=e_i$ and $q_D=1$; at a fork $v$ with children $U,V$,
\[
 \omega_v=\cos\theta\,\omega_U+\sin\theta\,\omega_V,\qquad
 t_v=\sin\theta\,\omega_U-\cos\theta\,\omega_V ,
\]
with the angle $\theta=\theta_v$ chosen below. The vector $t_v$ is the \emph{fork axis} at $v$, with its positive sign given to $U$.
\end{definition}
These vectors and values refer to this new construction throughout the partition proof. By induction, $\omega_v$ is a unit vector supported on the branch of $v$ and orthogonal to every fork axis inside it, the two children having disjoint supports.

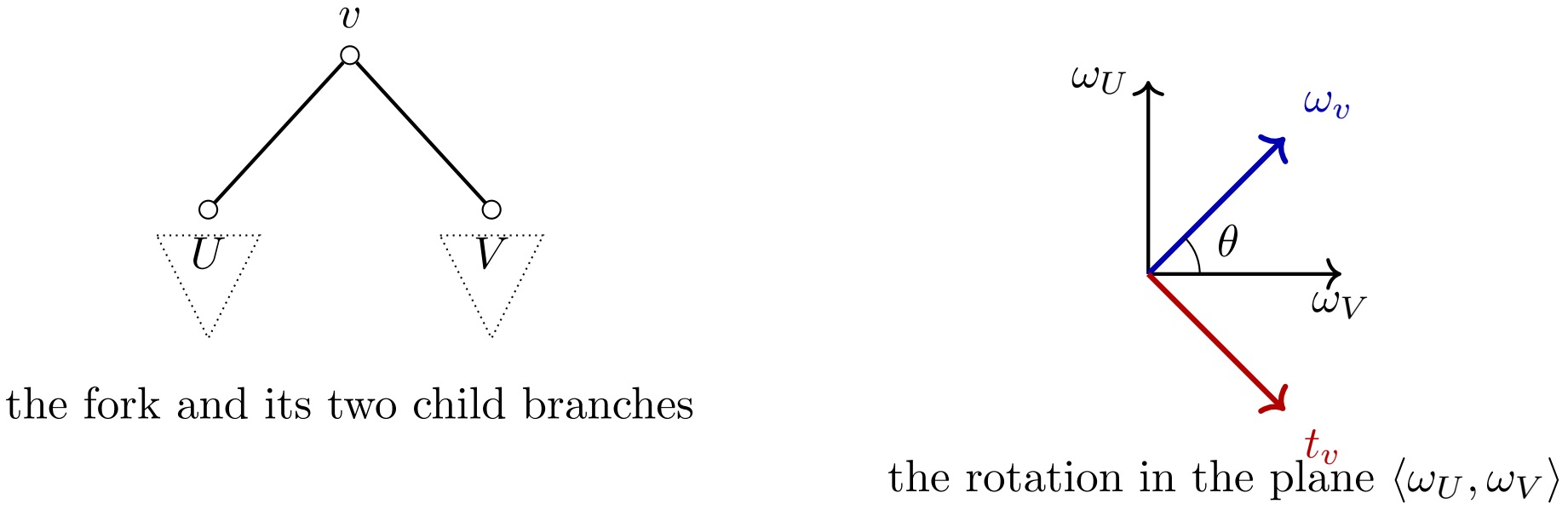
\begin{figure}[htbp]\centering
\begin{tikzpicture}[scale=1.0]
 \begin{scope}
  \node[stp] (v) at (0,1.7) {}; \node[above] at (0,1.78) {\small $v$};
  \draw[thick] (v)--(-1.1,0.5); \draw[thick] (v)--(1.1,0.5);
  \node[stp] at (-1.1,0.5) {}; \node[stp] at (1.1,0.5) {};
  \node[below] at (-1.1,0.42) {\small $U$}; \node[below] at (1.1,0.42) {\small $V$};
  \draw[densely dotted] (-1.5,0.3)--(-0.7,0.3)--(-1.1,-0.5)--cycle;
  \draw[densely dotted] (0.7,0.3)--(1.5,0.3)--(1.1,-0.5)--cycle;
  \node at (0,-1.0) {\small the fork and its two child branches};
 \end{scope}
 \begin{scope}[xshift=6.2cm]
  \draw[->,thick] (0,0)--(0,1.5) node[left] {\small $\omega_U$};
  \draw[->,thick] (0,0)--(1.5,0) node[below] {\small $\omega_V$};
  \draw[->,very thick,blue!70!black] (0,0)--(1.06,1.06) node[above right] {\small $\omega_v$};
  \draw[->,very thick,red!70!black] (0,0)--(1.06,-1.06) node[below right] {\small $t_v$};
  \draw (0.4,0) arc (0:45:0.4); \node at (0.62,0.26) {\small $\theta$};
  \node at (0.6,-1.6) {\small the rotation in the plane $\langle\omega_U,\omega_V\rangle$};
 \end{scope}
\end{tikzpicture}
\caption{Choosing the axis at a fork. The two child vectors $\omega_U,\omega_V$ have disjoint supports, hence are orthonormal. The new vector $\omega_v$ is their rotation by $\theta$, and the fork axis $t_v$ is the orthogonal complement of $\omega_v$ in their plane. Because the angle is chosen after both children are processed, every level of the tree contributes to the same placement.}\label{fig:upframe}
\end{figure} The orthogonality assertions follow by induction using disjoint supports. For the final root-edge axis take $u$ times the difference of the two side vectors. All force inner products are unchanged since the axes are orthonormal.

Let $w_v$ be the work contributed by the axis $t_v$. Descending one more edge halves the coefficient of an earlier axis. Since $\mu_v=(\mu_U+\mu_V)/2$, we obtain
\[
 q_v=\tfrac12(q_U\cos\theta+q_V\sin\theta),\qquad
 w_v=\tfrac{u\sqrt3}{2}(q_U\sin\theta+q_V\cos\theta).
\]
\begin{definition}[The angle]\label{def:angle}
At the fork $v$ let $(\cos\theta,\sin\theta)$ be the normalization of the positive vector
\[
 \bigl(\C q_U+u\sqrt3\,q_V,\ \C q_V+u\sqrt3\,q_U\bigr),
\]
which is the choice that maximizes $w_v+\C q_v$.
\end{definition}
Write $s_v=q_U+q_V$, $x_v=|q_U-q_V|/s_v$, and $\gamma=(u\sqrt3-\C)/(2\sqrt2)$. Adding and subtracting the two coordinates and using $(u\sqrt3+\C)/(2\sqrt2)=\C$ gives
\begin{align}
 w_v+\C q_v&=s_v\sqrt{\C^2+\gamma^2x_v^2}=\C s_v+g_v,\notag\\
 g_v&=\frac{s_v\gamma^2 x_v^2}{\sqrt{\C^2+\gamma^2x_v^2}+\C}
       \ge0.0281s_v x_v^2 .\label{angle}
\end{align}
For the numerical inequality use $0\le x_v\le1$ and $\gamma^2/(\sqrt{\C^2+\gamma^2}+\C)>0.0281$. Moreover $0<q_v\le s_v/(2\sqrt2)$, since the larger child value is multiplied by the smaller trigonometric factor and $\sin\theta+\cos\theta\le\sqrt2$. In particular $q_v\le1$. On complete binary branches with all leaves at the same depth the angles are all $\pi/4$ and the value is the inverse square root of the number of leaves.

Summing the identities for $w_v$ and adding the root-edge contribution $(q_{\rm left}+q_{\rm right})/2$ gives exactly
\[
 \C k-(\C-1/2)(q_{\rm left}+q_{\rm right})+\sum_v g_v.
\]
This work cannot exceed $\W(K')$. Since $k=n+1$, we obtain
\begin{equation}\label{rotcost}
 H_1\ge 1-\C+\sum_v g_v .
\end{equation}
The angles are used only in this comparison of work on $T'$. On $T$ fix the axes at the edge incident to $\varrho$ by Lemma~\ref{lem:forces}. For every threshold express all color forces and simplex rows in this same ambient frame, even when the dimension of their span changes. Indeed left multiplication by $B^+$ forms linear combinations of those rows without changing the ambient coordinates. This convention is essential when comparing two thresholds.

\subsection{A partition with controlled total cost}\label{sec:part}
\begin{definition}[Perfect branches and genuine blocks]\label{def:block}
A branch of $T'$ is \emph{perfect} if all of its leaves have the same depth. A \emph{genuine block} of size $s=2^j$ in $T$ consists of a complete binary branch down to the depth $j$ in which each bottom subtree contains precisely all the leaves of one color, these colors being distinct for distinct subtrees; the \emph{top} of the block is the root of that branch. A block of size one is thus a color forming a side of an edge, and a block of size two is called a \emph{cherry}.
\end{definition} Root consistently at a fixed original leaf edge, retaining that representative. We allow the one exceptional root color to be omitted.

We first work on the tree $T'$ with one representative per color. A perfect piece there need not be a branch of $T$. One color may occur on both sides of an edge, or a single edge in $T'$ may stand for a path with extra branches in $T$. We bound these losses separately. The comparison tree $T'$ has exactly one leaf for each of the original colors, so the matrices $K,K',B,B'$ have the same index set even though the underlying trees differ. There are three distinct operations: the angle construction on $T'$ charges imperfect branching to $H_1$; deletion of repeated leaves charges nonside colors and suppressed edges to $H_2$; and partitioning the surviving perfect branches into pieces of size at most $m$ does not affect either matrix. In particular, a color omitted from the final partition is not deleted from the matrix index set in the trace comparison.

We isolate the five estimates used to construct the partition. Throughout, $T'$ is
the reduced tree on the fixed representatives, and a \emph{side color} is one whose
complete leaf set is a component on one side of an edge of $T$; every other color is
called \emph{nonside}. Write $r$ for the number of nonside colors.

\subsubsection{Imperfect branching and repeated colors}

For any subbranch $D$ of $T'$, let $P_D$ be the sum of the inverse square roots
of the sizes of its maximal perfect pieces and $G_D$ the sum of $g_v$ over its forks.
A maximal perfect piece is a perfect subbranch that is not contained in a larger
perfect subbranch of $D$. These pieces partition the leaves of $D$.
\begin{auxlemma}[Cost of imperfect branching]\label{aux:imperfect}
For every nonperfect subbranch $D$ of $T'$ we have
\begin{equation}\label{amort}
 P_D+3.6q_D\le2750G_D.
\end{equation}
\end{auxlemma}
\begin{proof}
We use induction on the number of leaves of $D$. For a perfect branch $P_D=q_D$ by the definition of the upward frame. There are no nonperfect branches with one leaf. For a nonperfect branch every child has fewer leaves, so the induction hypothesis applies to each nonperfect child. With $U,V$ the children at its top, let $s=s_v$, $x=x_v$. It suffices to pay for the terms not already covered by the two inductive bounds. A nonperfect child contributes $-3.6$ times its value, a perfect one contributes its value, and the top contributes at most $3.6s/(2\sqrt2)$. By \eqref{angle} the available amount at the top is at least $2750\cdot0.0281sx^2$.

If both children are perfect their heights differ, so $x\ge(1-u)/(1+u)=3-2\sqrt2$. In this case
\[
 1+3.6/(2\sqrt2)<2750\cdot0.0281(3-2\sqrt2)^2.
\]
If exactly one is perfect, assign it the larger value for an upper bound. After division by $s$ the amount needed is at most
\[
 -1.3+2.3x+3.6/(2\sqrt2)\le2750\cdot0.0281x^2 ,
\]
as follows by completing the square. If neither is perfect the amount needed is nonpositive. This proves \eqref{amort}.
\end{proof}

\begin{auxlemma}[Recognizing nonside colors]\label{aux:nonside}
For every nonside color $i$ of $T$, $K_{ii}\ge3/2$.
\end{auxlemma}
\begin{proof}
Fix one such color $i$. Temporarily classify each leaf as belonging to $i$ or to its complement. A branch is mixed if both types occur.

Some edge has two mixed sides. Otherwise every edge has exactly one mixed side, since two pure sides would separate the types. Orient each edge toward its mixed side. Following arrows in a finite tree must lead to a sink. No leaf is a sink, so at the sink fork the three branches pointing away from it are pure. Both types occur, and the type occurring in just one branch is separated by its incident edge. This contradicts the choice of $i$.

Root temporarily at an edge with two mixed sides. In each side choose a deepest mixed fork. Its children are pure and of opposite types. By \eqref{eq:split}, the child of type $i$ contributes $\pm\sqrt3/2$ along that fork axis to $G_i$, and all other leaves of type $i$ are outside the fork and have zero component there. The two axes are orthogonal. Thus $K_{ii}=\norm{G_i}^2\ge 2(3/4)=3/2$. Rerooting is permissible here because only the Gram matrix enters this conclusion.
\end{proof}

\begin{auxlemma}[Paying for nonside colors by deletion]\label{aux:deletion}
With $r$ as above, the original and representative Gram matrices satisfy
\begin{equation}\label{nonside}
 r\le21(\tr B-\tr B')\le30H_2 .
\end{equation}
\end{auxlemma}
\begin{proof}
\emph{The general deletion identity.} We use deletion in two stages. Distinguish deleting a leaf from deleting a color. The number of colors remains fixed. In one step delete a redundant leaf of color $x$ and suppress its adjacent fork. With $i,j$ independent colors from the two remaining branches, drawn with weights $2^{-\mathrm{depth}}$ within each branch, write $\xi=e_x-e_i$, $\eta=e_x-e_j$. The decrease of the color Gram matrix is the expectation of $(\xi\eta^T+\eta\xi^T)/2$. Indeed the cross weights between the two branches double, and the deleted leaf had weights equal to half of the corresponding branch probabilities. Every diagonal decrease is nonnegative. A sample with $i=x$ or $j=x$ contributes zero. Otherwise the diagonal decreases by one at $x$ and also by one at $i$ if $i=j$.

For any stage starting at $K_0$ and ending at $K_1$ write $B_j=\sqrt{K_j}$ locally. The following identity is obtained by expanding the square on $\one^\perp$:
\begin{align}
 2\tr(B_0-B_1)={}&
 \tr\big((B_0-B_1)B_0^+(B_0-B_1)\big)\notag\\
 &+\tr\big(B_0^+(K_0-K_1)\big).
 \label{twostage}
\end{align}
Both terms are nonnegative. In the second one each sample has pairing $\xi^TB_0^+\eta\ge0$, by the maximum principle for the complete Laplacian $B_0$. Indeed if $\eta\ne0$, $B_0^+\eta$ has maximum at $x$ since at a maximum of a nonconstant vector the Laplacian is strictly positive. We keep $B_0^+$ fixed throughout this stage.

\emph{First stage.} Set $M_0=15/4$ and $Z=\{i:K_{ii}>M_0\}$. Reduce each color of $Z$ to its chosen representative, leaving all other leaves in place. Write $\widehat K,\widehat B$ for the resulting matrices. Each $i\in Z$ has $\widehat K_{ii}=1$ and $\widehat B_{ii}\le1$. Also $K_{ii}\le2B_{ii}^2$ by the Laplacian row sum of $B$, so $B_{ii}>\sqrt{15/8}$. The first trace on the right of \eqref{twostage} with $B_0=B$ contributes at least
\[
 \sum_{i\in Z}\frac{(B_{ii}-\widehat B_{ii})^2}{B_{ii}}\ge 2|Z|/21 .
\]
To justify the first inequality, put $S_1=B-\widehat B$. Since $S_1\one=0$, we have $S_1e_i\in\one^\perp$. Therefore
\[
 (S_1)_{ii}=\ip{B^{1/2}e_i}{(B^+)^{1/2}S_1e_i},\qquad
 |(S_1)_{ii}|^2\le B_{ii}(S_1 B^+ S_1)_{ii}.
\]
Division is legitimate because $B_{ii}>0$, and summing only over $Z$ is legitimate because every diagonal entry of $S_1B^+S_1$ is nonnegative. For the second inequality use $\widehat B_{ii}\le1$ and $B_{ii}>\sqrt{15/8}>1$: the function $(x-1)^2/x=x-2+1/x$ is increasing for $x>1$ and its value at $\sqrt{15/8}$ exceeds $2/21$. In the second trace a diagonal loss at $i\notin Z$ requires both sampled colors to equal $i$. Its pairing is
\[
 (e_x-e_i)^TB^+(e_x-e_i)\ge1/B_{ii}\ge1/\sqrt{M_0},
\]
by the same inequality against $e_i$. Hence
\[
 21\tr(B-\widehat B)\ge |Z|+2\sum_{i\notin Z}(K_{ii}-\widehat K_{ii}).
\]

\emph{Second stage.} Finish the deletions. All diagonal entries of $\widehat K$ are at most $M_0$, by monotonicity. We claim each nonzero sample satisfies
\[
 \xi^T\widehat B^+\eta\ge\tfrac4{21}\,\xi^T\eta .
\]
If $i=j$ this follows from $\|\widehat K\|\le 2M_0$ using the Laplacian quadratic form. Suppose $x,i,j$ are distinct. Write $\Theta_z=(\widehat K+zI)^{-1}$ for $z>0$. Its entries are nonnegative by the minimum principle: if $(\widehat K+zI)v\ge0$ and $v_b<0$ is a smallest coordinate, then the $b$th coordinate of the product is
\[
 z v_b+\sum_{c\ne b}(-\widehat K_{bc})(v_b-v_c)<0,
\]
which is impossible. Apply this to each column of the inverse, which exists since $z>0$. The $x$th equation of column $x$ then gives $(z+\widehat K_{xx})(\Theta_z)_{xx}=1+\sum_{b\ne x}(-\widehat K_{xb})(\Theta_z)_{bx}\ge1$, so $(\Theta_z)_{xx}\ge1/(z+M_0)$. The maximum of this column occurs at $x$. At any $b\ne x$ the equation gives
\[
 0\le (\Theta_z)_{bx}\le\frac{\widehat K_{bb}}{z+\widehat K_{bb}}(\Theta_z)_{xx}
 \le\frac{M_0}{z+M_0}(\Theta_z)_{xx}.
\]
Also the Schur-complement comparison gives
\[
 (\Theta_z)_{ij}\ge\frac{(\Theta_z)_{ix}(\Theta_z)_{xj}}{(\Theta_z)_{xx}}.
\] In fact the Schur complement of $(\Theta_z)_{xx}$ in $\Theta_z$ is the inverse of the principal submatrix of $\widehat K+zI$ obtained by removing $x$, and the same minimum principle applies. Hence
\[
 \xi^T \Theta_z\eta\ge (\Theta_z)_{xx}
 (1-(\Theta_z)_{ix}/(\Theta_z)_{xx})(1-(\Theta_z)_{xj}/(\Theta_z)_{xx})
 \ge z^2/(z+M_0)^3 .
\]
On $\one^\perp$, the inverse square root is the operator integral
\[
 \widehat B^+=\frac1\pi\int_0^\infty(\widehat K+zI)^{-1}z^{-1/2}\,dz .
\]
Indeed on an eigenvector with eigenvalue $\lambda>0$ the integral is $\pi^{-1}\int_0^\infty z^{-1/2}/(\lambda+z)\,dz=\lambda^{-1/2}$, using $z=\lambda\tan^2\theta$. The integral is restricted to $\one^\perp$; the constant eigenvector is excluded. Our vectors $\xi,\eta$ are in that subspace. Applying the same substitution with $M_0$ in place of $\lambda$, the lower bound integrates to
\[
 \frac{1}{\pi}\int_0^\infty\frac{z^{3/2}\,dz}{(z+M_0)^3}
 =\frac{2}{\pi\sqrt{M_0}}\int_0^{\pi/2}\sin^4\theta\,d\theta
 =\frac{3}{8\sqrt{M_0}}>\frac4{21}.
\]
Here $\xi^T\eta=1$. \emph{Combining both stages.} Apply \eqref{twostage} to obtain
$21\tr(\widehat B-B')\ge2\tr(\widehat K-K')$. For clarity, let $\Delta_i=K_{ii}-K'_{ii}$ denote the total diagonal loss. The second stage has nonnegative losses on every coordinate. Adding the two estimates and retaining only losses outside $Z$ gives
\[
 21\tr(B-B')\ge |Z|+2\sum_{i\notin Z}\Delta_i
 \ge |Z|+\#\{i\notin Z:i\text{ is nonside}\}\ge r .
\]
Indeed $K'_{ii}=1$ and Auxiliary Lemma~\ref{aux:nonside} gives $\Delta_i\ge1/2$ for each nonside color. This proves \eqref{nonside} since $H_2=u\tr(B-B')$.
\end{proof}

\subsubsection{Side colors and lost closed walks}

For the following contraction and marked-split construction assume $k\ge4$; the partition for $k\le3$ will be handled separately. Contract each monochromatic side to a single leaf,
keeping the selected representative as its label. Distinct monochromatic sides are
disjoint as subtrees: two full components on sides of cuts can only intersect if
one contains the other or their union covers the tree. The first option would
give a common leaf, and the second is ruled out because at least one other color
exists. Equivalently, rooting at a leaf of a third color puts both components
among descendant branches, which are disjoint unless nested.

These contractions preserve the colored Gram matrix. For one side, temporarily
root at its cut edge. The sum of its leaf forces is the incoming unit force;
replacing that branch by a leaf with this force leaves all other canonical forces
unchanged, using the same axes outside the contracted branch. The inner products
of the color sums are therefore unchanged. The same argument applies successively
to every side. Denote the contracted tree by $\widetilde T$.

Now delete the other redundant leaves and suppress degree-two vertices. The final
tree is $T'$: the minimal subtree spanning the selected representatives, with
degree-two vertices suppressed, depends only on those representatives, not on
deletion order. This also describes the paths of $\widetilde T$ that become edges
of $T'$. At least $k$ leaves remain at every stage.

Let $\mathcal I$ denote the set of all side colors; use the principal submatrices
on this one index set and define
\[
 K_{\mathcal I\mathcal I}=I-\Omega,\qquad
 K'_{\mathcal I\mathcal I}=I-\Omega'.
\]
Here $I$ is the identity on the restricted coordinates. The matrices $\Omega$
and $\Omega'$ are the negatives of the off-diagonal entries of the respective restricted
Gram matrices; their diagonal entries are zero since the side forces are unit
vectors. If $\mathcal I$ is empty, all restricted traces below are zero.

\begin{auxlemma}[Restricted trace loss on side colors]\label{aux:sideloss}
In the setting above, $0\le\Omega\le\Omega'$ entrywise. Both matrices are
symmetric and substochastic. With $a_j$ the coefficients of
$1-\sqrt{1-z}$, their closed-walk trace loss satisfies
\[
 0\le\sum_{j\ge1}a_j\tr((\Omega')^j-\Omega^j)
 =\tr\sqrt{K_{\mathcal I\mathcal I}}-\tr\sqrt{K'_{\mathcal I\mathcal I}}
 \le18.5H_2.
\]
\end{auxlemma}
\begin{proof}
Between two such colors graph distances in the contracted tree can only shorten upon deletion and suppression, so $0\le\Omega\le\Omega'$ entrywise. Both matrices are symmetric with zero diagonal. \emph{The series representation.} The row sum of $\Omega$ is at most one because $K\one=0$ and the off-diagonal entries contributed by colors outside $\mathcal I$ are nonpositive. The same argument applies to $\Omega'$. Hence their spectra lie in $[-1,1]$ (use the maximum absolute row sum bound for symmetric matrices), justifying the power series even if one of the restricted matrices is singular. We can keep part of the cost of the discarded rows in the trace comparison. Let $a_j$ be the coefficients of $f(x)=1-\sqrt{1-x}=\sum_{j\ge1}a_j x^j$. Then
\[
 \sum_{j\ge1}a_j\tr((\Omega')^j-\Omega^j)
 =\tr\sqrt{K_{\mathcal I\mathcal I}}-\tr\sqrt{K'_{\mathcal I\mathcal I}}\ge0 .
\]

\emph{Comparing full and restricted traces.} Use the color force matrix $G$ and put $A=G^TG$, $L=G_{\mathcal I}^TG_{\mathcal I}$ on the range of $G^T$. There $A$ is positive definite. All inverses in this step are on that range, and all trace identities below can equivalently be taken there. In particular $L\succeq0$ but need not be invertible. Expanding the squared Frobenius norm of $A^{1/4}-A^{-1/4}L^{1/2}$ gives
\[
 0\le\tr\sqrt A-2\tr\sqrt L+\tr(A^{-1/2}L),
\]
where the cross term uses $A^{1/4}A^{-1/4}=I$ on the range; the equality in the last term follows by cyclicity of the trace. Rearranging gives
\[
 \tr\sqrt L\le\tr\sqrt A-\tfrac12\tr(A^{-1/2}(A-L)).
\]
The last trace equals $\sum_{i\notin\mathcal I}B_{ii}$ since $GA^{-1/2}G^T=B$ by singular value decomposition. By Auxiliary Lemma~\ref{aux:nonside}, a nonside color has $B_{ii}\ge\sqrt{K_{ii}/2}\ge\sqrt3/2$. Indeed $B\one=0$, because $\one^{\mathsf T}B^2\one=\one^{\mathsf T}K\one=0$, and the off-diagonal entries of $B$ are nonpositive by Lemma~\ref{lem:laplacian}(2); hence $B_{ii}=\sum_{j\ne i}\abs{B_{ij}}\ge\bigl(\sum_{j\ne i}B_{ij}^2\bigr)^{1/2}=(K_{ii}-B_{ii}^2)^{1/2}$, which gives $2B_{ii}^2\ge K_{ii}$. For the primed matrix, restoring the discarded $r$ rows increases the sum of singular values by at most $r$ by the triangle inequality, since each restored row is a unit vector. In detail, the nonzero singular values of $G_{\mathcal I}$ are the square roots of the nonzero eigenvalues of $K_{\mathcal I\mathcal I}$. Thus
\begin{align*}
 \tr\sqrt{K_{\mathcal I\mathcal I}}&\le \tr B-r\sqrt3/4,\\
 \tr\sqrt{K'_{\mathcal I\mathcal I}}&\ge \tr B'-r .
\end{align*}
The square roots here are taken \emph{after} restricting the Gram matrices. To distinguish the two operations, note that $\sqrt{K_{\mathcal I\mathcal I}}$ is generally not the principal submatrix $B_{\mathcal I\mathcal I}$. The comparison uses the former, via singular values, and the diagonal bound for discarded colors uses the latter, via the full row sum. The row-sum and sign structure is essential: for the rank-one projection $K=vv^{\mathsf T}$ with $v=(1/10,\sqrt{99}/10)$, $\sqrt K=K$ and $K_{11}=1/100$, so the claimed diagonal inequality fails for a general positive semidefinite matrix. If $\mathcal I$ is empty the restricted traces are zero, so the estimate is automatic. Subtracting and applying \eqref{nonside} bounds the difference by
$H_2/u+(1-\sqrt3/4)r\le18.5H_2$. The power series is valid on $[-1,1]$ by absolute convergence, and each difference counts lost nonnegative closed-walk weights.
\end{proof}

In a perfect piece of $T'$ whose leaves all have side colors, mark the parent of any child edge that represents a path of two or more edges in $\widetilde T$. Count a parent once even when both child edges are affected. Write $s$ for the number of descendant colors of a marked parent. 

\begin{auxlemma}[Loss charged to marked splits]\label{aux:markloss}
In any collection of disjoint perfect pieces of $T'$ containing only side colors,
each marked split of size $s$ accounts for a loss of at least $(14\sqrt s)^{-1}$
in the series of Auxiliary Lemma~\ref{aux:sideloss}. The contributions for all
marked splits are disjoint, so $\sum_{\rm marks}s^{-1/2}\le14\cdot18.5H_2$.
\end{auxlemma}
\begin{proof}
For a marked split of size $s$, each path between its two halves uses the affected edge. Hence the corresponding entry of $\Omega$ is at most half the entry of $\Omega'$, by the formula $2^{1-d_T(i,j)}$ for the weight. Figure~\ref{fig:markloss} shows the case $s=4$.

\begin{figure}[htbp]\centering
\begin{tikzpicture}[font=\small,line width=.7pt]
\foreach \x/\name in {0/{Contracted tree},7/{Representative tree $T'$}}{
 \begin{scope}[xshift=\x cm]
 \node[font=\small\bfseries] at (0,3.05) {\name};
 \draw (0,2.68)--(0,2.3)--(1.35,1.05)--(2,0) (1.35,1.05)--(.7,0)
 (-2,0)--(-1.35,1.05)--(-.7,0);
 \draw[blue!65!black,very thick] (0,2.3)--(-1.35,1.05);
 \foreach \a/\b in {-2/i,-.7/{i'},.7/j,2/{j'}}{\node[term,label=below:{$\b$}] at (\a,0) {};}
 \foreach \a in {-1.35,1.35}{\node[stp] at (\a,1.05) {};}
 \node[stp,label=right:{$v$}] at (0,2.3) {};
 \end{scope}}
\draw[dashed,thick,red!70!black] (-.675,1.675)--(-2.35,1.675);
\node[stp] at (-.675,1.675) {};
\node[term,label=above:{\footnotesize deleted leaf}] at (-2.35,1.675) {};
\draw[-{Stealth},gray] (2.35,1.4)--node[above,black,font=\footnotesize]{suppress}(4.65,1.4);
\node at (0,-.92) {$d(i,j)=5,\quad \Omega_{ij}=1/16$};
\node at (7,-.92) {$d(i,j)=4,\quad \Omega'_{ij}=1/8$};
\end{tikzpicture}
\caption{A marked split at $v$. Restoring the extra fork on the left child edge halves every weight between the two halves. A closed walk that crosses and returns loses at least three quarters of its weight. The dashed leaf has a representative elsewhere in the tree.}\label{fig:markloss}
\end{figure}
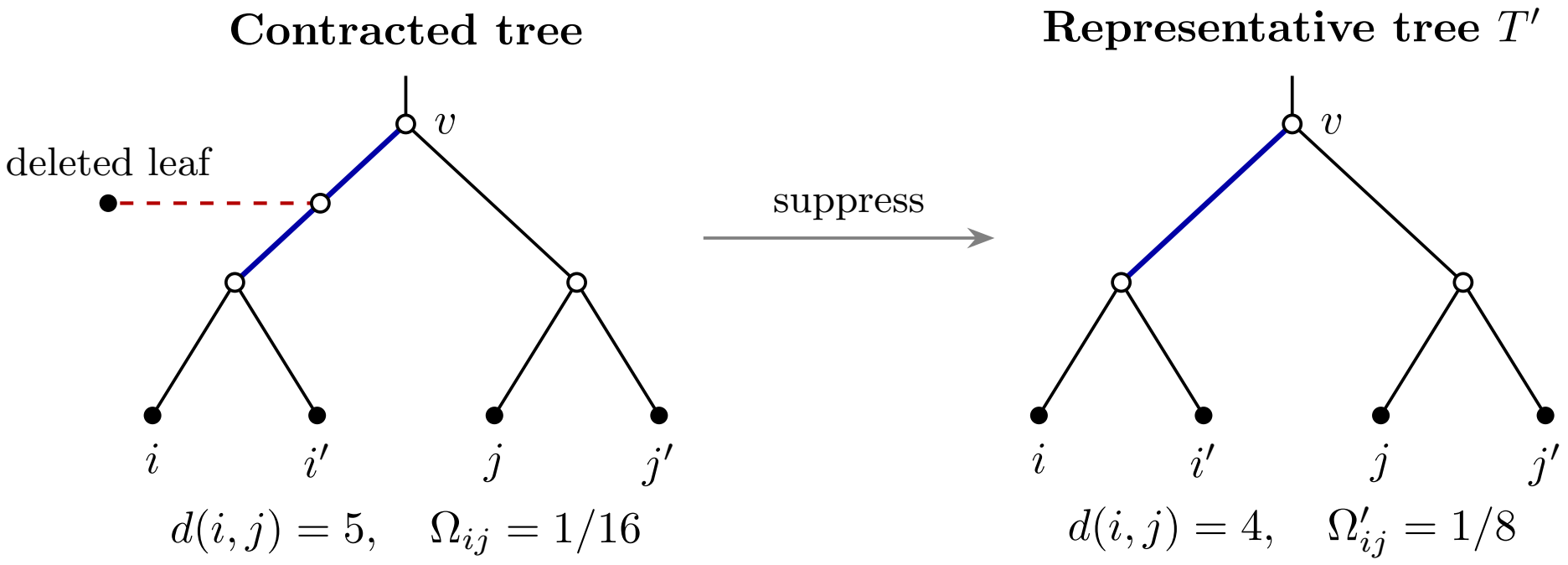

In $\Omega'$ the cross entry is $2/s^2$, since the path has $2\log_2 s$ edges. The row sum within one half is $1-2/s$. Indeed its $s/2$ leaves have a total force of squared norm one, and the internal row sums of the Gram matrix coincide by symmetry.

For a matrix $\Omega'$ the trace of its $j$th power is the sum of
$\Omega'_{i_1i_2}\cdots \Omega'_{i_ji_1}$ over ordered lists of $j$ indices. The same lists occur for $\Omega$, each with a weakly smaller product.
Count every closed walk confined to this split that crosses between the halves. It crosses at least twice, so at least three quarters of its weight disappears. For the exact count in $\Omega'$, compare the principal matrix on the split with the matrix obtained by erasing only the crossing entries. They agree on the subspace of vectors summing to zero in each half. On the two normalized half indicators the full matrix has diagonal entries $1-2/s$ and off-diagonal entries $1/s$. The two-dimensional restrictions, in the orthonormal basis of half indicators, are
\[
 \begin{pmatrix}1-2/s&1/s\\1/s&1-2/s\end{pmatrix},
 \qquad (1-2/s)I_2.
\]
The first has eigenvalues $1-1/s$ and $1-3/s$, the second has both eigenvalues $1-2/s$. The matrices agree on the orthogonal complement by the constant cross entries, so those eigenvalues cancel in the trace difference. Substituting $f(x)=1-\sqrt{1-x}$ gives
$2\sqrt{2/s}-\sqrt{1/s}-\sqrt{3/s}$. Thus applying $f$ and subtracting the traces counts precisely the crossing walks, with the series coefficients included. The loss is at least
\[
 \tfrac34\big[f(1-1/s)+f(1-3/s)-2f(1-2/s)\big]
 =\frac{3(2\sqrt2-\sqrt3-1)}{4\sqrt s}>\frac{1}{14\sqrt s}.
\]
Every counted walk has indices in both children of this split and no index outside it. The deepest dyadic branch containing all those indices is therefore exactly this split. Hence no walk is used twice, including at nested marked splits. By Auxiliary Lemma~\ref{aux:sideloss}, the sum of $s^{-1/2}$ over all marks is therefore at most $14\cdot18.5H_2$.
\end{proof}

\subsubsection{Assembly of the genuine-block partition}

\begin{lemma}[Partition into genuine blocks]\label{partition}
For every dyadic cap $m\ge2$ we can choose disjoint genuine blocks $U$ of sizes $\abs U\le m$ so that
\[
 \#\{\text{omitted colors}\}+\sum_{\abs U<m}\abs U^{-1/2}
 \le 2800H_1+1800H_2 ,
\]
where the sum runs over the chosen blocks of size below the cap.
\end{lemma}
\begin{proof}
\emph{Small number of colors.}
If $k\le3$, omit every color. The cost is at most three, which is below
$2800H_1$ by \eqref{rotcost} and $1-\C>0.33$. Hence assume $k\ge4$.

\medskip\noindent\textbf{1. Initial perfect pieces.}
Partition the branch of $T'$ opposite the chosen root leaf into maximal perfect
pieces. If that branch is perfect its cost is at most one; otherwise Auxiliary
Lemma~\ref{aux:imperfect} bounds its cost by $2750\sum_v g_v$.
Thus the initial cost is at most $1+2750\sum_v g_v$. Omit the root color at
cost one. Here and throughout the construction we initially charge all pieces
by their inverse square root, even those above the eventual cap.

\medskip\noindent\textbf{2. Removing nonside colors.}
For each nonside color still in a piece, split that piece downward along the
unique path to its leaf, discarding the leaf when reached. Each sibling exposed
along this path is again a perfect piece. Its size is one of $1,2,4,\ldots$,
with at most one exposed sibling of each size in this operation. Accordingly
the increase in unrestricted piece cost is no more than
$\sum_{j\ge0}2^{-j/2}$ per removed leaf (we may ignore the cost of the split
parent that disappears). Adding the omitted leaf costs one. If a nonside color
was already omitted, no additional operation is needed. After all removals the
remaining disjoint pieces consist entirely of side colors.
Since $1+\sum_{j\ge0}2^{-j/2}<5$, Auxiliary Lemma~\ref{aux:deletion}
bounds this extra charge by $5r\le5\cdot30H_2$.

\medskip\noindent\textbf{3. Repairing subdivided edges.}
Mark the splits in the remaining perfect pieces as in Auxiliary
Lemma~\ref{aux:markloss}. Recursively split pieces at every marked split and
at every ancestor of a marked split within its piece, processing each split
only once. A split of size $a$ increases the cost by
$2(a/2)^{-1/2}-a^{-1/2}=(2\sqrt2-1)/\sqrt a$. Assign any split made in this
operation to one marked descendant (possibly itself). For a mark of size $s$,
the sizes of its ancestors in the piece are $s,2s,4s,\ldots$. Consequently
the total charge assigned to it is at most
\[
 \frac{2\sqrt2-1}{(1-u)\sqrt s}<\frac{6.25}{\sqrt s}.
\]
Using the disjoint crossing-walk losses in Auxiliary Lemma~\ref{aux:markloss},
the cost of all these splits is at most $6.25\cdot14\cdot18.5H_2$.

\medskip\noindent\textbf{4. Lifting to the original tree.}
Inside each surviving piece, no child edge represents a subdivided path in
$\widetilde T$: otherwise its parent would have been marked and split. Each
internal fork already uses its three incident edges in $\widetilde T$,
including the incoming edge at the top, so an extra branch cannot attach to a
fork inside the piece. The bottom vertices are leaves of $\widetilde T$ because
they are side colors. Thus deleted branches can attach only outside the piece
(including above its top). Undoing the side contractions restores precisely the
complete monochromatic sides at the bottom vertices. This is a genuine block
as in Definition~\ref{def:block}; a surviving singleton lifts to its
monochromatic side directly. Disjoint pieces lift to disjoint blocks.

\medskip\noindent\textbf{5. Cost and cap.}
The charges accumulated so far are:
\begin{center}
\begin{tabular}{@{}ll@{}}
\toprule
Charge & Operation\\
\midrule
$1+2750\sum_vg_v$ & Initial perfect pieces\\
$1$ & Omit the root color\\
$5\cdot30H_2$ & Omit nonside colors and expose siblings\\
$6.25\cdot14\cdot18.5H_2$ & Split at marks and their ancestors\\
\bottomrule
\end{tabular}
\end{center}
Their sum is
\[
 2+2750\sum_v g_v+(150+1618.75)H_2\le2800H_1+1800H_2.
\]
Indeed $H_1\ge1-\C+\sum_v g_v$ by \eqref{rotcost}, and $2800(1-\C)>2$.
Finally subdivide any block larger than $m$ into size-$m$ descendants
(which are genuine blocks). Since $m$ is dyadic, this introduces no smaller
blocks and no omissions. Although the unrestricted sum increases by at most
$(n+1)m^{-3/2}$, the sum in the statement excludes blocks of size $m$, so
the stated cost cannot increase. All smaller blocks and omitted colors are
therefore covered by the preceding inequality.
\end{proof}

\begin{lemma}[Counting colors below a cutoff]\label{countcut}
Use the same partition, now with cap $2m$, where $m\ge2$ is dyadic. Write $N_{<}$ for the number of colors omitted or lying in blocks smaller than $2m$. Then
\[
 \frac{N_{<}}{m^{3/2}}\le 2+1100\sum_v g_v+780H_2 .
\]
\end{lemma}
\begin{proof}
If $k\le3$, then $N_{<}\le3$ and $m\ge2$ imply
$N_{<}/m^{3/2}\le3/2^{3/2}<2$. Hence the claimed bound holds.
In the following assume $k\ge4$, so the contraction and marked-split
lemmas apply.

\emph{Plan.} First estimate the original maximal perfect pieces by a potential inequality at each fork. Then count the candidates lost during repair. The potential is an accounting device: it reserves part of the work gain for descendants. Its constants are fixed numerical choices, not optimal ones.
The role of $2.6$ and $1.4$ can be seen in the two-perfect-children case below:
the unequal dyadic sizes force a relative imbalance of at least $3-2\sqrt2$,
and the available gain at that imbalance covers the potential and direct costs.\par\medskip\noindent\textbf{Part I: the potential inequality.} The cost of a perfect piece of size $a$ before repairs is $a/m$ if $a\le m$ and zero otherwise, in units of $m$ colors. With $y=\sqrt m\,q_D=\sqrt{m/a}$ this cost is $p(y)=y^{-2}\one_{y\ge1}$. Put
\[
 f(y)=(2.6-1.4/y^2)_+ .
\]
For a nonperfect branch $D$ let $L_D$ be the sum of these costs over its maximal perfect pieces. We prove
\begin{equation}\label{cutpot}
 L_D+f(\sqrt m\,q_D)\le1100\sqrt m\,G_D.
\end{equation}
Write $y,z$ for the scaled values of its children, $w=(y+z)/(2\sqrt2)$. The scaled parent value is at most $w$. By \eqref{angle} the gain at this fork, after multiplication by $1100\sqrt m$, is at least
\[
 A(y,z)=30.9(y-z)^2/(y+z).
\]
Thus we must bound $f(w)$ plus $p$ for each perfect child and minus $f$ for each nonperfect child by $A(y,z)$. The three possibilities are summarized by the following table (interchange $y,z$ if the perfect child is the second):\[
\begin{array}{c|l}
\text{perfect children}&\text{quantity to be bounded by } A(y,z)\\\hline
0&f(w)-f(y)-f(z)\\
1&f(w)+p(y)-f(z)\\
2&f(w)+p(y)+p(z)
\end{array}
\]
Indeed, a nonperfect child already paid for its own descendants and reserved $f$ by the induction hypothesis; a perfect child contributes its direct cost $p$. The parent potential is at most $f(w)$ because $f$ is nondecreasing. If neither is perfect, monotonicity and $w\le\max(y,z)$ suffice.

\emph{Two perfect children.} Order them so $y<z$. If $z<1$ every term vanishes. If $y<1\le z$, then $y\le1/\sqrt2$. For $z=1$ we have $f(w)=0$ and $A(y,1)>1$. For $z\ge\sqrt2$ we have $A(y,z)\ge30.9 z/6>3.6$. For $1\le y<z$ with $z\ge2y$, $A(y,z)\ge30.9y/3$ suffices. The remaining case has $z=\sqrt2 y$, where the required inequality is
\[
 1.5/y^2+f((1+\sqrt2)y/(2\sqrt2))
 \le 30.9y(\sqrt2-1)^2/(1+\sqrt2).
\]
For $y=1,\sqrt2$ the left sides are below $2.18,2.40$ respectively and the right sides exceed $2.19,3.10$. For $y\ge2$ the left side is at most $2.975$ and the right side exceeds $4$.

\emph{One perfect child.} Let $y$ be its scaled value. If $y<1$, then $y\le1/\sqrt2$ and $f(y)=0$, so monotonicity suffices. Otherwise put $v=z/y$. For $v\le0.55$ the cost is at most $3.6<A(y,z)$. For $v\ge0.55$ we have $w\le z$, so the cost is at most one. This suffices outside $[0.75,1.3]$ since $30.9(1-v)^2/(1+v)\ge1$ there.

On this interval $f(z)>0$. If $f(w)>0$, the cost multiplied by $y^2$ is
\[
 1+1.4/v^2-11.2/(1+v)^2<0 .
\]
Its derivative can change sign only from negative to positive, since $(v/(1+v))^3$ increases, and both endpoint values are negative. If $f(w)=0$, the scaled cost is at most $1.4/v^2-1.6$. It suffices to show
\[
 P(v)=30.9v^2(1-v)^2-(1+v)(1.4-1.6v^2)>0 .
\]
Expand $P(v)=30.9v^4-60.2v^3+32.5v^2-1.4v-1.4$. Thus $P^{\prime\prime}(v)=370.8v^2-361.2v+65$ is increasing on this interval since $741.6v-361.2>0$ there. Its value at $0.75$ is $2.675$. Direct rational substitution gives $P(7/8)>0.041$ and $|P'(7/8)|<0.006$. The tangent is at least $0.041-0.006\max(7/8-0.75,1.3-7/8)>0$. The tangent at $7/8$ is positive throughout, so convexity gives $P(v)>0$. Figure~\ref{fig:cutofftangent} illustrates this comparison. The rational
bounds and convexity, not the plot, certify the claim. This completes the induction.

\begin{figure}[htbp]\centering
\begin{tikzpicture}[font=\small]
\begin{scope}[x=7.1cm,y=.38cm,shift={(-.75,0)}]
\draw[->] (.73,0)--(1.34,0) node[right] {$v$};
\draw[->] (.75,-.35)--(.75,8.2) node[above] {$P$};
\foreach \v in {.75,1,1.3}{\draw (\v,0)--(\v,-.25) node[below] {$\v$};}
\foreach \Y in {2,4,6}{\draw (.75,\Y)--(.743,\Y) node[left] {$\Y$};}
\draw[blue!70!black,thick,domain=.75:1.3,samples=101]
 plot (\x,{30.9*\x^2*(1-\x)^2-(1+\x)*(1.4-1.6*\x^2)});
\draw[red!70!black,thick,dashed,domain=.75:1.3]
 plot (\x,{.0415283203125+.00546875*(\x-.875)});
\node[blue!70!black] at (1.16,5.65) {$P(v)$};
\node[red!70!black] at (.855,1.15) {tangent};
\node at (1.01,-1.6) {Full interval};
\end{scope}
\begin{scope}[xshift=6cm,x=22cm,y=18cm,shift={(-.80,0)}]
\draw[->] (.793,.03)--(.958,.03) node[right] {$v$};
\draw[->] (.80,.028)--(.80,.18) node[above] {$P$};
\foreach \v in {.80,.875,.95}{\draw (\v,.03)--(\v,.027) node[below] {$\v$};}
\foreach \Y in {.04,.10,.16}{\draw (.80,\Y)--(.798,\Y) node[left] {$\Y$};}
\draw[blue!70!black,thick,domain=.80:.95,samples=101]
 plot (\x,{30.9*\x^2*(1-\x)^2-(1+\x)*(1.4-1.6*\x^2)});
\draw[red!70!black,thick,dashed,domain=.80:.95]
 plot (\x,{.0415283203125+.00546875*(\x-.875)});
\fill[blue!70!black] (.875,{.0415283203125}) circle[radius=1.4pt];
\node[blue!70!black] at (.906,.148) {$P(v)$};
\node at (.875,-.013) {Near the minimum};
\end{scope}
\end{tikzpicture}
\caption{The cutoff polynomial (solid) and its tangent at $v=7/8$ (dashed).
The right panel magnifies the neighborhood of the minimum; its vertical scale
starts at $0.03$. The exact tangent stays strictly positive on $[0.75,1.3]$,
as shown in the proof.}\label{fig:cutofftangent}
\end{figure}
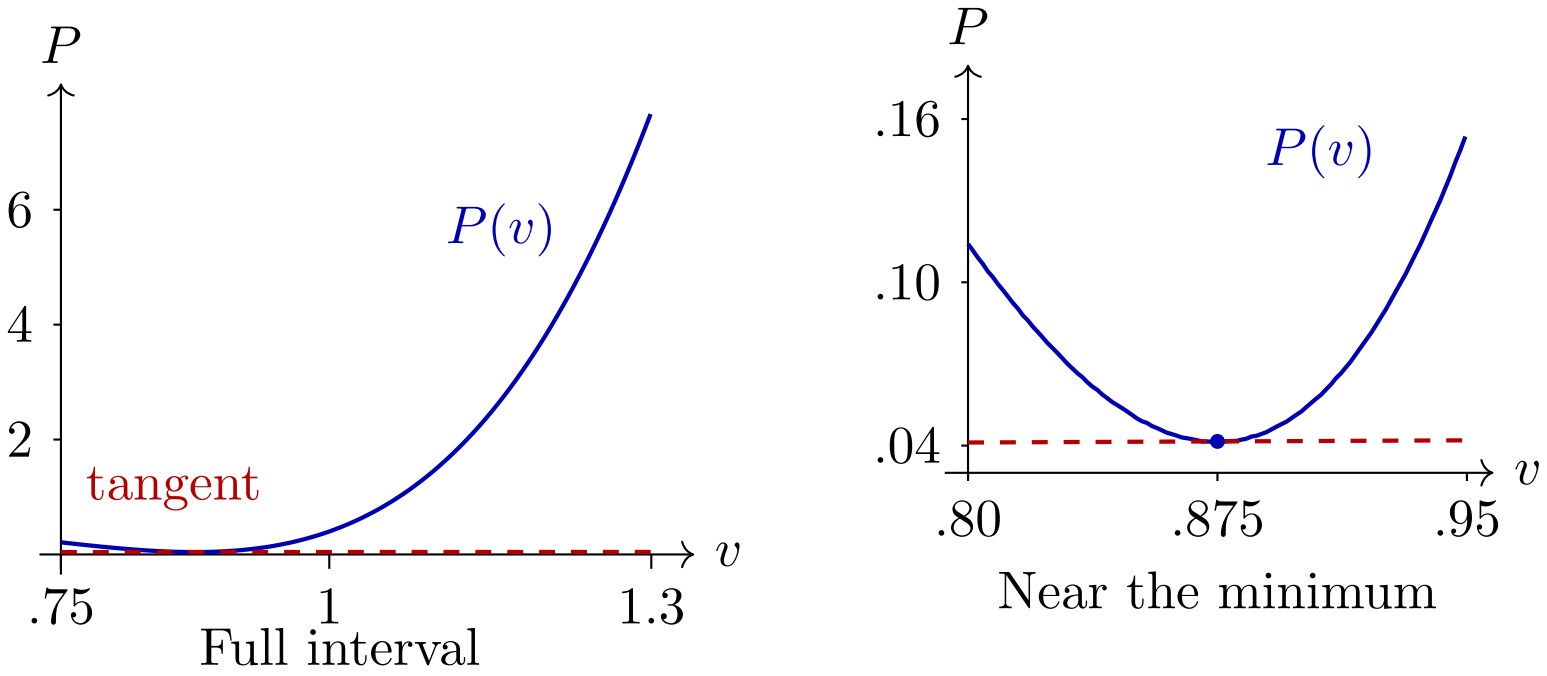

\medskip\noindent\textbf{Part II: counting lost candidates.} Divide \eqref{cutpot} by $\sqrt m$ and allow two units for a perfect top branch and the root color. For the repairs in Lemma~\ref{partition}, first subdivide the initial perfect pieces into blocks of size $2m$ whenever possible. A nonside color can spoil at most one full block. A subdivided edge inside a surviving full block marks a split of size $a\le2m$. The cost of losing that block is $2/\sqrt m\le2\sqrt2/\sqrt a$. A mark strictly above it causes no loss. To check the order of the two operations, fix a candidate subtree of exactly $2m$ leaves. Splitting any strict ancestor preserves the entire candidate. A nonside leaf inside it forces a split at its root on the way to that leaf. If it has no nonside leaf, an affected child edge at or below its root also forces such a split. In the absence of both events the whole candidate survives. These alternatives characterize the surviving full blocks in either order. For each spoiled candidate charge just one offending leaf or split. Distinct candidates are disjoint. By \eqref{nonside} and Auxiliary Lemma~\ref{aux:markloss} the additional cost is at most
\[
 \left(60/\sqrt m+2\sqrt2\cdot14\cdot18.5\right)H_2\le780H_2 .
\]

In both partition estimates, all omissions and newly exposed pieces are paid for before the subsequent choice of the second threshold. Subdividing a genuine block later preserves genuineness of every descendant block; it never cuts through a color. This is why the same partition can be used in the label and energy arguments.
\end{proof}

\subsection{The force kernel on a genuine block}\label{sec:kernel}
\begin{lemma}[Cross entries of the square root]\label{lem:blockkernel}
For a split of size $s$ in a genuine block and colors $i,j$ in opposite children,
\begin{equation}\label{kernel}
 -B_{ij}\ge(\sqrt3-1)s^{-3/2}.
\end{equation}
\end{lemma}
\begin{proof}
Contract the bottom colors as in Lemma~\ref{partition}. Two leaves in opposite halves have graph distance $2\log_2 s$, so their force weight is $2/s^2$. In a child of size $s/2$ the total force has squared norm one. The internal row sums of the corresponding principal Gram matrix are equal by symmetry of that perfect child, so each equals $2/s$. Every exterior leaf is at the same graph distance from every leaf of the split, and summing over an exterior color preserves this equality. In the colored matrix $K$ the normalized difference of the two halves is an eigenvector of eigenvalue $3/s$, since the opposite row mass is $1/s$, within-half mass is $1-2/s$, and entries to any outside color cancel. The same applies to all descendant differences. Each difference is supported on its split and is orthogonal to its constant vector. Differences on disjoint splits are orthogonal by their supports. For nested splits,
the larger difference is constant on the support of the smaller, which sums to
zero, so they are orthogonal as well. There is one normalized difference for
each internal fork of the perfect binary branch on $s$ bottom colors. Such a
branch has $s-1$ internal forks (count its $2(s-1)$ child edges, or use induction).
Thus there are $s-1$ orthonormal differences in the $(s-1)$-dimensional zero-sum
subspace; they form a basis there. Adjoining the unit constant gives a basis of
the full $s$-dimensional coordinate space. The unit constant on this split has quadratic form $1/s$ for $K$ by the side force, hence at most $1/\sqrt s$ for $B$ by Cauchy--Schwarz. Write $c$ for the unit constant on the split and $b$ for its normalized half difference, positive on the half containing $i$. With $z_i,z_j$ combinations of descendant differences in their respective halves,
\[
 e_i=(c+b)/\sqrt s+z_i,\qquad e_j=(c-b)/\sqrt s+z_j .
\]
The two descendant spaces are orthogonal and invariant under $B$. Both are perpendicular to $c$ and $b$. Thus, although $c$ need not itself be an eigenvector,
\[
 B_{ij}=\frac{c^{\mathsf T}Bc-b^{\mathsf T}Bb}{s}
 \le\frac{s^{-1/2}-\sqrt{3/s}}s .
\]
\end{proof}

\paragraph{The axis of a cherry.}
For a cherry $i,j$ with fork $v$, equation~\eqref{eq:split} gives $G_i-G_j=\pm\sqrt3\,\tau_v$. The difference $e_i-e_j$ is a $B$-eigenvector of eigenvalue $\sqrt{3/2}$. Therefore
\[
 u(Q_i-Q_j)=u\sqrt{2/3}\,(G_i-G_j)=\pm\tau_v .
\]
Distinct disjoint cherries use orthogonal axes. The two color forces have opposite components on $\tau_v$, and every force outside this branch has zero component on it. Once $i,j$ merge, each new color contains either both entire old colors or neither. All subsequent color forces, and hence all subsequent rows of $Q$, are perpendicular to $\tau_v$. This uses the fixed frame of $T$ throughout.

\section{Thresholds and two energy estimates}\label{sec:energy2}
This section sets up the machinery that converts the force method into inequalities for a \emph{fixed} realization. There are three ingredients: a one-parameter family of partitions of the terminals into colors, indexed by a threshold $t$; an electrical energy attached to the tree, with the duality between work and energy that makes the force method applicable to a finite set; and two concrete choices of placement, giving the two estimates~\eqref{variance} and~\eqref{resid} that drive all later sections.

\paragraph{Plan.} We first define the single-linkage ultrametric and the colors at a threshold (Subsection~\ref{sec:ultra}), then the conductances and the energy (Subsection~\ref{sec:cond}), then the duality (Lemma~\ref{lem:duality}) and the passage from one placement to a family of placements (Lemma~\ref{lem:threshold}). Subsections~\ref{sec:var} and~\ref{sec:materr} derive the two estimates, and Subsection~\ref{sec:cutsvol} collects the three bounds on the Laplacian weights of a set of colors that the partition argument needs.

\subsection{The ultrametric and the colors}\label{sec:ultra}
\begin{definition}[Single-linkage ultrametric]\label{def:ultra}
For distinct leaves $i,j$ put $\delta_{ij}=\delta(p_i,p_j)$ as in Definition~\ref{def:threshold}. Explicitly, using paths in the complete Euclidean graph on the terminals,
\[
 \delta_{ij}=\min_{v_0=p_i,\dots,v_k=p_j,\ v_h\in P}\max_{1\le h\le k}\norm{v_h-v_{h-1}},\qquad\delta_{ii}=0.
\]
For $t>0$ the \emph{colors at the threshold $t$} are the classes of the relation $\delta_{ij}\le t$, and $C_t(i)$ denotes the class of $i$. We write $n(t)$ for the number of classes minus one.
\end{definition}
Since $\delta_{ij}\le\max(\delta_{il},\delta_{lj})$, the relation is an equivalence and $\delta$ is an ultrametric; consequently $\delta_{ij}$ is constant on the product of two distinct classes, and we write $\delta_{ab}$ for that common value. Also $\delta_{ij}\le\abs{p_i-p_j}$, by the direct terminal edge. Kruskal's algorithm shows that $n(t)$ is the number of edges of a minimum spanning tree of the terminals longer than $t$, so
\begin{equation}\label{kruskalint}
 \int n(t)\dd=\M .
\end{equation}
All unqualified threshold integrals run from zero to infinity. In a finite terminal set there are only finitely many merge distances. Away from these distances the partition is constant, so every matrix defined solely from the partition is constant on each such interval. At a merge distance we take the convention $\delta_{ij}\le t$ in the definition; isolated endpoints do not affect any integral. The canonical frame is fixed for all thresholds, so vector differences at two thresholds belong to the same Euclidean space.

\subsection{Conductances and the energy}\label{sec:cond}
\begin{definition}[Resistances and energy]\label{def:energy}
Write $\ell_e=\ell(vw)=\abs{x_v-x_w}$ for the realized length of $e=vw$. Fix $\zeta>0$, give the edge $vw$ the resistance $r_{vw}=\ell(vw)+\zeta$, and put $R_0=L+\zeta\abs{E(T)}$, the total resistance. For values $X_i$ at the leaves let
\[
 \E(X)=\min_{\widehat X}\sum_{vw}\frac{\abs{\widehat X_v-\widehat X_w}^2}{r_{vw}}
\]
be the minimum energy of an extension $\widehat X$ to all vertices of the tree.
\end{definition}

\begin{lemma}[Leaf conductances]\label{lem:cond}
There are $c_{ij}>0$ with $\E(X)=\sum_{i<j}c_{ij}\abs{X_i-X_j}^2$ for all $X$. Moreover, if $U$ and $V$ are disjoint sides, then $c_{ij}=w_{UV}\pi_U(i)\pi_V(j)$ for $i\in U$, $j\in V$, where $w_{UV}$ is the total conductance between them and $\pi_U,\pi_V$ are probability distributions on $U$ and $V$ that do not depend on the other side.
\end{lemma}
\begin{proof}
Eliminate the internal vertices one at a time. At a vertex with incident conductances $h_1,\dots,h_k$ the minimizing value is the weighted mean of the neighbors, and substituting it adds $h_ih_j/\sum_lh_l$ to the conductance of each pair of neighbors; this is the star--mesh transform, and it preserves the quadratic form. Every path between two leaves has only internal vertices strictly inside, so each pair of leaves ends with a positive conductance.

For a side $U$ with at least two leaves, eliminate its boundary fork last. Let $h_i$ be the conductance from the fork to leaf $i\in U$ immediately before that step, and put $h=\sum_{i\in U}h_i$. These conductances depend only on the subtree inside $U$, since the fork separates it from the exterior. With $h'_j$ the corresponding exterior conductances, the elimination gives
\[
 c_{ij}=\frac{h_i h'_j}{h+\sum_{b\notin U}h'_b},\qquad
 \pi_U(i)=\frac{h_i}{h}.
\]
Thus each exterior column restricted to $U$ is a multiple of $\pi_U$. For a singleton use mass one. Applying the same argument to $V$ fixes the normalized rows of the cross matrix. Its total mass $w_{UV}$ now gives the asserted product, also for complementary sides. Uniqueness follows by reading the cross coefficients of the scalar energy.
\end{proof}

\begin{lemma}[Work--energy duality]\label{lem:duality}
For every placement $X$ of the leaves,
\begin{equation}\label{duality}
 2\sum_i\ip{f_i}{X_i}\le R_0+\E(X).
\end{equation}
\end{lemma}
\begin{proof}
Let $\widehat X$ be a minimizing extension. For an edge $e$ of the tree let $\Phi_e$ be the sum of the canonical forces $f_i$ over the leaves below $e$, which is a unit vector by Lemma~\ref{lem:forces}. Summation by parts along the tree gives
\[
 \sum_i\ip{f_i}{X_i}=\sum_e\ip{\Phi_e}{\Delta_e\widehat X},
\]
where $\Delta_e\widehat X$ is the difference of $\widehat X$ across $e$. Since $\abs{\Phi_e}=1$, each term is at most $\abs{\Delta_e\widehat X}$, and by $2ab\le a^2+b^2$ with $a=\sqrt{r_e}$ and $b=\abs{\Delta_e\widehat X}/\sqrt{r_e}$,
\[
 2\sum_e\abs{\Delta_e\widehat X}\le\sum_er_e+\sum_e\frac{\abs{\Delta_e\widehat X}^2}{r_e}=R_0+\E(X).\qedhere
\]
\end{proof}

\begin{definition}[The deficit and the excess]\label{def:deficit}
The \emph{deficit} of the realization, the \emph{slack} of a pair of leaves and the total \emph{excess} are
\[
 D=L-\C\M+\zeta\abs{E(T)},\qquad
 \Delta_{ij}=\abs{p_i-p_j}^2-\delta_{ij}^2,\qquad
 S_0=\sum_{i<j}c_{ij}\Delta_{ij}\ \ (\ge0).
\]
\end{definition}
All edges have strictly positive resistance, including the abstract zero-length edges of the full realization. Thus minimization in the energy definition is well-defined for prescribed leaf data: on the internal variables the quadratic form with zero boundary values is positive definite, because the tree is connected. The minimizing extension is unique and is computed coordinatewise. The realization is itself an extension, and on each edge its squared difference is $\ell_e^2\le\ell_er_e$, so $\E(P)\le L$. Since $\E(P)=\sum c_{ij}\abs{p_i-p_j}^2$ by Lemma~\ref{lem:cond}, this gives
\begin{equation}\label{deltabound}
 \sum_{i<j}c_{ij}\delta_{ij}^2+S_0=\E(P)\le L .
\end{equation}

\begin{definition}[The threshold Laplacian]\label{def:tlap}
At the threshold $t$ let $w_{ab}=\sum_{i\in a,j\in b}c_{ij}$ for distinct colors $a,b$, and let $A=A_t$ be the Laplacian of the weights $w_{ab}\delta_{ab}$ on the colors. Let $G=G_t$ have the rows $\sum_{i\in a}f_i$, let $K=GG^{\mathsf T}$, $B=\sqrt K$ and $Q=B^+G$ as in Section~\ref{sec:spectral}. When only one color remains, all these matrices are zero. At such thresholds set $H_1,H_2,H$ and all partition costs to zero, without constructing $T'$. For $U,V$ disjoint color sets, $w_{UV}$ denotes the sum of $w_{ij}$ over $i\in U,j\in V$. Thus $w_{UV}$ measures conductance, while $-e_U^{\mathsf T}Ae_V$ includes distance factors, with $e_U$ the indicator of $U$.
\end{definition}

For $k(t)\ge2$, every off-diagonal weight $w_{ab}\delta_{ab}$ is positive, so $A_t$ is positive definite on $\one^\perp$ and has kernel exactly $\operatorname{span}\{\one\}$. We write $A^+$ for its inverse there extended by zero on the constants (and for the zero matrix when $k(t)=1$). The same convention applies to $B^+$. In particular, $AA^+=A^+A=J$ and $R\one=0$ whenever $R=B-uA$ is introduced below. The symbol $w_{ab}$ now denotes conductance, not the combinatorial force weight of Section~\ref{sec:spectral}.

\begin{lemma}[From a family of placements to one placement]\label{lem:threshold}
Let $Y=Y(t)$ assign a vector to each color at each threshold, piecewise constant in $t$ on finitely many intervals and zero beyond the last merge. Define the placement $X_i=\int Y_{C_t(i)}\dd$. Then
\[
 \E(X)\le\int\tr(Y^{\mathsf T}A_tY)\dd,\qquad
 \sum_i\ip{f_i}{X_i}=\int\tr(G_t^{\mathsf T}Y)\dd .
\]
\end{lemma}
\begin{proof}
For $i\ne j$ the integrand of $X_i-X_j$ vanishes for $t\ge\delta_{ij}$, so by Cauchy--Schwarz
\[
 \abs{X_i-X_j}^2\le\delta_{ij}\int_0^{\delta_{ij}}\abs{Y_{C_t(i)}-Y_{C_t(j)}}^2\dd .
\]
Multiply by $c_{ij}$, sum over pairs, and group the pairs by their colors, using that $\delta_{ij}=\delta_{ab}$ for $i\in a$, $j\in b$: the result is $\int\sum_{a<b}w_{ab}\delta_{ab}\abs{Y_a-Y_b}^2\dd=\int\tr(Y^{\mathsf T}A_tY)\dd$. The identity for the work follows by exchanging the sum and the integral and grouping the leaves by color. All force axes are fixed on the original tree once and for all, independently of $t$.
\end{proof}

\subsection{The variance estimate}\label{sec:var}
\begin{lemma}[Variance]\label{lem:variance}
Let $H(t)=\W(K_t)-\C n(t)$ and
\[
 V=\sum_{i<j}c_{ij}\int\!\!\int_{0<t<s<\delta_{ij}}\abs{z_{ij}(t)-z_{ij}(s)}^2\,dt\,ds ,
\]
where $z_{ij}(t)$ is the difference of the rows of $uQ_t$ at the colors of $i$ and $j$. Then
\begin{equation}\label{variance}
 2\int H(t)\dd+S_0+V\le2D .
\end{equation}
\end{lemma}
\begin{proof}
Take $Y=uQ_t$ in Lemma~\ref{lem:threshold}. For $t<\delta_{ij}$ the two colors are distinct and $\abs{z_{ij}(t)}=1$, because $QQ^{\mathsf T}=J$ gives $\norm{Q_a-Q_b}^2=2$ for distinct colors and $u^2=1/2$. Hence, writing $X_i-X_j=\int_0^{\delta_{ij}}z_{ij}(t)\dd$ and expanding the square,
\[
 \abs{X_i-X_j}^2=\int\!\!\int_{(0,\delta_{ij})^2}\ip{z_{ij}(t)}{z_{ij}(s)}\,dt\,ds
 =\delta_{ij}^2-\int\!\!\int_{t<s}\abs{z_{ij}(t)-z_{ij}(s)}^2\,dt\,ds ,
\]
since $\ip{z(t)}{z(s)}=1-\frac12\abs{z(t)-z(s)}^2$. Multiplying by $c_{ij}$ and summing,
\[
 \E(X)=\sum_{i<j}c_{ij}\delta_{ij}^2-V .
\]
The work of this placement is $\int\tr(G^{\mathsf T}uQ)\dd=u\int\tr(B^+K)\dd=u\int\tr B\dd=\int\W(K_t)\dd$, because $B^+K=B^+B^2=B$ on the range. By~\eqref{kruskalint} this equals $\C\M+\int H\dd$. Now apply~\eqref{duality} and~\eqref{deltabound}:
\[
 2\C\M+2\int H\dd\le R_0+\sum c_{ij}\delta_{ij}^2-V\le L+\zeta\abs{E(T)}+L-S_0-V .
\]
Rearranging gives $2\int H\dd+S_0+V\le2(L-\C\M)+\zeta\abs{E(T)}\le2D$.
\end{proof}

\subsection{The matrix error}\label{sec:materr}
\begin{lemma}[Matrix error]\label{lem:resid}
Put
\[
 R=B-uA,\qquad F(t)=\tr(RA^+R)\ \ (\ge0).
\]
Then, with $I_0=\int\tr(A^+K)\dd$, we have $I_0\le R_0$ and
\begin{equation}\label{resid}
 \int F(t)\dd=I_0-2\int\W(K_t)\dd+\sum_{i<j}c_{ij}\delta_{ij}^2
 \le2D-2\int H(t)\dd-S_0 .
\end{equation}
\end{lemma}
\begin{proof}
\emph{The bound on $I_0$.} Take $Y=A^+G$ in Lemma~\ref{lem:threshold}. Its energy and its work at each threshold are both equal to $\tr(G^{\mathsf T}A^+G)=\tr(A^+K)$, since $A^+AA^+=A^+$. So~\eqref{duality} gives $2I_0\le R_0+\E(X)\le R_0+I_0$, whence $I_0\le R_0=L+\zeta\abs{E(T)}$.

\emph{The identity.} Expanding $R=B-uA$ and using $B^2=K$ and $u^2=1/2$,
\[
 \tr(RA^+R)=\tr(A^+K)-2u\tr(BA^+A)+u^2\tr A=\tr(A^+K)-2\W(K_t)+\tfrac12\tr A ,
\]
because $A^+A$ acts as the identity on the range of $B$ and $u\tr B=\W(K_t)$. Next, $\tr A_t=2\sum_{a<b}w_{ab}\delta_{ab}$, and a pair $i<j$ contributes to this sum exactly for $t<\delta_{ij}$, so $\int\tr A_t\dd=2\sum_{i<j}c_{ij}\delta_{ij}^2$. Integrating the display gives the asserted identity.

\emph{The inequality.} Insert $I_0\le L+\zeta\abs{E(T)}$, $\int\W(K_t)\dd=\C\M+\int H\dd$ and $\sum c_{ij}\delta_{ij}^2\le L-S_0$ from~\eqref{deltabound}:
\[
 \int F\dd\le L+\zeta\abs{E(T)}-2\C\M-2\int H\dd+L-S_0\le2D-2\int H\dd-S_0 .
\]
For later use, put $I_j=\int H_j(t)\dd$ for $j=1,2$ and $I=I_1+I_2$. The two placements give separate bounds
\[
 V\le 2(D-I)-S_0,\qquad \int F(t)\dd\le 2(D-I)-S_0.
\]
In particular $D-I\ge0$. A linear combination with nonnegative coefficients $b,c$ gives a bound of $(b+c)(2(D-I)-S_0)$ on $bV+c\int F(t)\dd$. This accounts for both uses of the same deficit in Sections~\ref{sec:ranknew} and~\ref{sec:connect}.
\end{proof}

\subsection{Three bounds for a set of colors}\label{sec:cutsvol}
For a set $U$ of colors let $e_U$ be its indicator, $a_U=e_U^{\mathsf T}Ae_U$ its total boundary weight, and $r_U=\norm{Re_U}$.

\begin{lemma}[Cuts]\label{lem:cuts}
For pairwise disjoint sets $U$,
\begin{equation}\label{cuts}
 \sum_Ur_U^2/a_U\le2F(t),
\end{equation}
where the terms with $a_U=0$ are omitted.
\end{lemma}
\begin{proof}
Let $N$ be the matrix with the columns $e_U/\sqrt{a_U}$. For a unit vector $c$ the function $\phi=Nc$ takes the value $c_U/\sqrt{a_U}$ on $U$ and vanishes elsewhere, so by $(x-y)^2\le2x^2+2y^2$ on each edge and the disjointness,
\[
 \norm{A^{1/2}Nc}^2=\sum_{a<b}w_{ab}\delta_{ab}(\phi_a-\phi_b)^2\le2\sum_U\frac{c_U^2}{a_U}\,a_U=2 .
\]
Thus $\norm{A^{1/2}N}^2\le2$ as an operator norm. Since $R\one=0$, the rows of $R$ lie in the range of $A$, so $R=R(A^+)^{1/2}A^{1/2}$ and
\[
 \sum_U\frac{r_U^2}{a_U}=\norm{RN}_F^2=\norm{R(A^+)^{1/2}\,A^{1/2}N}_F^2
 \le\norm{R(A^+)^{1/2}}_F^2\,\norm{A^{1/2}N}^2\le2F(t).\qedhere
\]
\end{proof}

\begin{lemma}[Volume]\label{lem:volume}
Let $U$ be a nonempty proper set of colors such that the union of their entire leaf sets is one side of an edge. Then $a_U>0$ by positivity of all cross conductances, and
\begin{equation}\label{volume}
 u\,a_U\le\sqrt{\abs U}\,(1+r_U),\qquad
 \frac{a_U}{\abs U}\le\frac{1.45}{\sqrt{\abs U}}+\frac{32\,r_U^2}{a_U} .
\end{equation}
\end{lemma}
\begin{proof}
\emph{First inequality.} The hypothesis on whole colors matters. On a four-leaf tree with cherries $(1,2),(3,4)$, give leaves $1,3$ one color and the other leaves distinct colors. The color seen below the pendant edge at $1$ has total squared force $2-2\cdot2^{-2}=3/2$, even though the pendant force has norm one. In the present lemma every color meeting the side is contained in it. This holds in particular for each genuine block and every descendant half or child by Definition~\ref{def:block}.

We have $u\,a_U=e_U^{\mathsf T}Be_U-e_U^{\mathsf T}Re_U$. The identity $\norm{Be_U}^2=e_U^{\mathsf T}Ke_U=\norm{G^{\mathsf T}e_U}^2$ gives $\norm{Be_U}=\abs{f_U}$, where $f_U$ is the total canonical force of the leaves below the edge, hence $\norm{Be_U}=1$. Cauchy--Schwarz with $\norm{e_U}=\sqrt{\abs U}$ bounds the first term by $\sqrt{\abs U}$ and the second by $\sqrt{\abs U}\,r_U$.

\emph{Second inequality.} Put $x=a_U/\sqrt{\abs U}$, so $x\le\sqrt2(1+r_U)$ by the first part. We claim $x(x-1.45)\le32r_U^2$. The left side is increasing in $x$ for $x\ge0.725$ and negative below, so it suffices to verify the claim at $x=\sqrt2(1+r_U)$, that is,
\[
 30r_U^2-(4-1.45\sqrt2)\,r_U-(2-1.45\sqrt2)\ge0 .
\]
This quadratic has no real root, because $(4-1.45\sqrt2)^2<3.81<6.07<120(1.45\sqrt2-2)$, and it is positive at $r_U=0$; hence it is positive everywhere. Dividing $x(x-1.45)\le32r_U^2$ by $a_U$ gives the second inequality.

The first estimate also holds with $r_U$ replaced by $\norm{(Re_U)|_U}$: the scalar pairing $e_U^{\mathsf T}Re_U$ uses only rows indexed by $U$. More generally a restriction to any set containing $U$ is sufficient. This is the version used for singleton cherries, halves and children in Sections~\ref{sec:select} and~\ref{sec:ranknew}. It is not valid to replace the side hypothesis by an arbitrary subset of leaves; for arbitrary color sets we instead use the cut bound and, for singletons, Lemma~\ref{lem:bad}.
\end{proof}

\begin{lemma}[Singletons]\label{lem:bad}
For any set $Z_0$ of colors, each counted once irrespective of its number of leaves or whether it forms a side,
\begin{equation}\label{bad}
 \sum_{i\in Z_0}a_{\{i\}}\le2\abs{Z_0}+16\bigl(H+F(t)\bigr).
\end{equation}
\end{lemma}
\begin{proof}
Write $a_i=a_{\{i\}}$ and $z_i=(RA^+R)_{ii}$, and recall $S=B-B'$ and $\kappa_i=(SB^+S)_{ii}$ from~\eqref{kappa}, where the columns of the comparison matrix satisfy $\norm{B'e_i}=1$.

First, $B_{ii}=(B')_{ii}+S_{ii}$ with $(B')_{ii}\le\norm{B'e_i}\norm{e_i}=1$, and, by Cauchy--Schwarz with the factors $(B^+)^{1/2}S e_i$ and $B^{1/2}e_i$,
$S_{ii}\le\sqrt{\kappa_i}\sqrt{B_{ii}}\le B_{ii}/9+9\kappa_i/4$. Hence $B_{ii}\le\frac98(1+\frac94\kappa_i)\le1.125+2.54\,\kappa_i$.

Second, $u\,a_i=B_{ii}-R_{ii}$ and, by the same argument with $A$ in place of $B$, $\abs{R_{ii}}\le\sqrt{a_iz_i}\le a_i/10+2.5\,z_i$. Therefore $(u-0.1)a_i\le B_{ii}+2.5z_i$, and since $u-0.1>0.607$,
\[
 a_i\le1.648\,(B_{ii}+2.5\,z_i)\le1.854+4.19\,\kappa_i+4.12\,z_i .
\]
Summing over $i\in Z_0$ and using $\sum_i\kappa_i\le2H_2/u<2.83\,H_2$ from~\eqref{kappa} and $\sum_iz_i=F(t)$, the three coefficients are at most $2$, $4.19\cdot2.83<11.9<16$ and $4.12<16$, which gives~\eqref{bad} because $H_2\le H$.
\end{proof}

\section{Finding a scale with little interaction between classes}\label{sec:select}
The estimates of Section~\ref{sec:energy2} hold at every threshold. This section converts them into a statement about \emph{one} well-chosen pair of thresholds $t<s$. The point of the second threshold is to give the colors at $t$ a label: a color is labelled positively when it has merged with another one by the time $s$, and these are the colors we can group into blocks.

\paragraph{Plan.} Subsection~\ref{sec:cherries} introduces the cherries of the tree and the time each of them spends in the damaged state in which it has met a third color but has not yet closed; Lemma~\ref{time} shows that this time is short on average. Subsection~\ref{sec:labels} chooses $s$ at random and shows that many colors get a positive label. Subsection~\ref{sec:boundary} bounds the two error terms that the random choice of $s$ creates. Subsections~\ref{sec:rows}--\ref{sec:blocksize} then build the blocks and pay for them, and Subsections~\ref{sec:testing}--\ref{sec:halves} set up the two tests that Sections~\ref{sec:connect}--\ref{sec:cubic} use.

Throughout this section $K_s=5/2$ is a fixed scalar, independent of $s$, and $g_0=(\sqrt3-1)2^{-3/2}$. We abbreviate $F(t)$ to $F$ at a fixed threshold.

\subsection{Cherries and relative durations}\label{sec:cherries}
\begin{definition}[Local variance and excess]\label{def:VS}
With $\alpha,\beta$ ranging over the original leaves and $z_{\alpha\beta}$ as in Lemma~\ref{lem:variance}, put
\[
 V_t=\sum_{\alpha<\beta:\,\delta_{\alpha\beta}>t}c_{\alpha\beta}
 \int_t^{\delta_{\alpha\beta}}\abs{z_{\alpha\beta}(t)-z_{\alpha\beta}(r)}^2\,dr,
 \qquad
 S_t=\sum_{\alpha<\beta:\,t<\delta_{\alpha\beta}\le K_st}c_{\alpha\beta}\Delta_{\alpha\beta}/t .
\]
\end{definition}
Integrating in $t$ gives $\int V_t\dd=V$ and $\int S_t\dd=\log(K_s)S_0$, the second because a pair contributes on the interval $[\delta_{\alpha\beta}/K_s,\delta_{\alpha\beta})$ with weight $1/t$.

\begin{definition}[Cherries]\label{def:cherry}
At the threshold $t$ take all genuine cherries directed away from the fixed root leaf. For $i$ in a cherry $e=\{i,j\}$ put $\tau_i=\tau_e=\delta_{ij}$ and $\sigma_i=\min_{l\ne i}\delta_{il}$, and write $\sigma_e=\min(\sigma_i,\sigma_j)$. The cherry is \emph{partial} at $r$ when $r\in[\sigma_e,\tau_e)$, that is, when it has met a third color but its two members are still distinct. Its \emph{relative duration} is $(\tau_e-\sigma_e)/\tau_e$, and
\[
 W(t)=\sum_e\frac{\tau_e-\sigma_e}{\tau_e} .
\]
\end{definition}
A bottom color has a unique incoming edge, so the cherries are pairwise disjoint. For a single color we take $H_1,H_2,H$ and all error terms and counts to be zero. Choices on a finite tree can be ordered deterministically, so all the counts and integrals below are measurable.

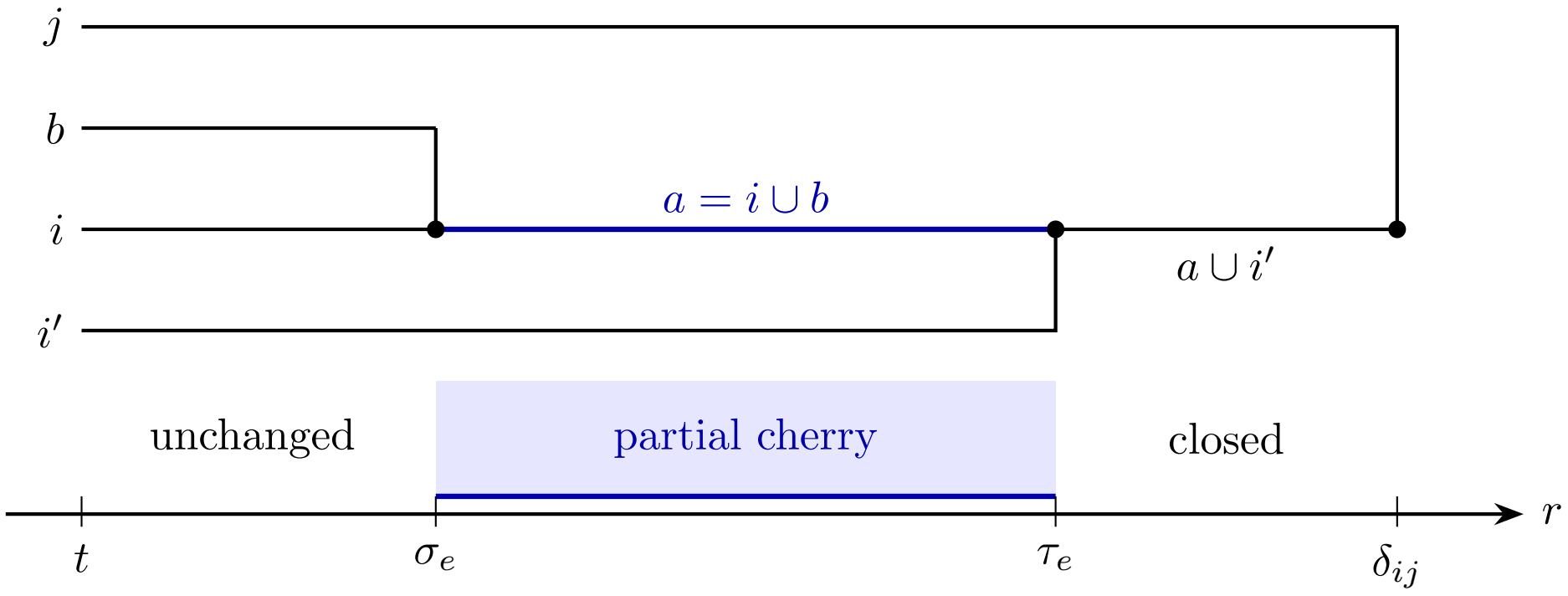
\begin{figure}[htbp]\centering
\begin{tikzpicture}[font=\small]
\draw[-{Stealth},thick] (0,0)--(12,0) node[right] {$r$};
\fill[blue!10] (3.4,.14) rectangle (8.3,1.05);
\draw[blue!65!black,very thick] (3.4,.14)--(8.3,.14);
\foreach \x/\v in {.6/t,3.4/{\sigma_e},8.3/{\tau_e},11/{\delta_{ij}}}{
 \draw (\x,-.10)--(\x,.14) node[below=7pt] {$\v$};}
\node at (1.95,.6) {unchanged};
\node[blue!65!black] at (5.85,.6) {partial cherry};
\node at (9.65,.6) {closed};
\draw[thick] (.6,1.45)--(8.3,1.45)--(8.3,2.25)--(11,2.25)
 (.6,2.25)--(3.4,2.25)--(3.4,3.05)
 (.6,3.05)--(3.4,3.05) (.6,3.85)--(11,3.85)--(11,3.05);
\draw[thick] (11,3.05)--(11,2.25);
\draw[blue!65!black,very thick] (3.4,2.25)--(8.3,2.25);
\foreach \y/\v in {1.45/{i'},2.25/i,3.05/b,3.85/j}{\node[left] at (.6,\y) {$\v$};}
\foreach \x/\y in {3.4/2.25,8.3/2.25,11/2.25}{\node[term] at (\x,\y) {};}
\node[above,blue!65!black] at (5.85,2.25) {$a=i\cup b$};
\node[below] at (9.65,2.25) {$a\cup i'$};
\end{tikzpicture}
\caption{A cherry $e=\{i,i'\}$ at threshold $t$. Color $i$ first joins an outside color $b$. Until the cherry closes, $a$ contains $i$ but misses its sibling. After closure the cherry axis disappears, while $j$ remains separate until $\delta_{ij}$. The two intervals enter different estimates.}\label{fig:cherrytime}
\end{figure}

\begin{lemma}[Total duration of partial cherries]\label{time}
The relative durations satisfy
\[
 \int W(t)\dd\le\int\bigl(16H_1+120H_2+27F+18V_t\bigr)\dd .
\]
\end{lemma}
\begin{proof}
\emph{A pointwise bound for one cherry.} For a cherry $e=\{i,j\}$ put $x_e=w_{ij}\tau_e$ and let $b_e$ be the average of $\norm{(Re_{\{i\}})|_e}^2/a_{\{i\}}$ and $\norm{(Re_{\{j\}})|_e}^2/a_{\{j\}}$, where the subscript after the bar restricts a vector to the displayed rows. The bound $ua_{\{i\}}\le1+\norm{(Re_{\{i\}})|_e}$ of Lemma~\ref{lem:volume} still holds when only the diagonal entry is used. We claim
\begin{equation}\label{eq:cherrytest}
 1\le27\,b_e+4.5\,x_e .
\end{equation}
Put $g_0=(\sqrt3-1)2^{-3/2}>0.2588$ and $z=(g_0-ux_e)_+$. By~\eqref{kernel} the restricted residual norms at both endpoints are at least $z$, so by the diagonal estimate and the monotonicity of $x\mapsto x^2/(1+x)$,
\[
 27b_e+4.5x_e\ge\frac{27u\,z^2}{1+z}+\frac{4.5(g_0-z)}u>1 .
\]
For the strict inequality replace $u$ in the first term by $0.707$, the factor $4.5/u$ by $6.36$, and $g_0$ by $0.2588$; multiplying by $1+z$ turns the comparison into a quadratic with positive leading coefficient and negative discriminant on $0\le z\le0.2588$, while for larger $z$ the first term alone exceeds one. By~\eqref{cuts} applied to the disjoint singleton sets, the sum of the $b_e$ is at most $F$ because each cherry averages two terms.

\emph{Choosing a witness.} Fix $t<r$ as in Figure~\ref{fig:cherrytime}. In each cherry partial at $r$ choose one endpoint that has strictly enlarged by $r$, and let $a$ be the late color of that endpoint. It cannot be a descendant branch directed away from the root, because any larger descendant branch containing the early endpoint also contains its sibling, which would contradict that the cherry is still open. Hence $a$ is either a nonside color or contains the root leaf, and Auxiliary Lemma~\ref{aux:deletion} leaves at most $30H_2(r)+1$ possibilities.

\emph{Comparing the early and late differences.} Orient the early simplex difference toward the chosen endpoint. Up to the time $\tau_e$ all pairs of original leaves across the two early colors give the same ordered difference, because classes only coarsen. These early unit differences are orthonormal by~\eqref{kernel} and the axis description after it. The late difference is $u(Q_a(r)-Q_b(r))$ for some other late color $b$, and $\ip{Q_a(r)-Q_b(r)}{Q_a(r)}=1$ since $QQ^{\mathsf T}=J$, so its inner product with $Q_a(r)$ equals $u$. Writing $\psi,\psi'$ for the early and late unit differences and using $u^2=1/2$ and $\norm{Q_a(r)}\le1$,
\[
 1\le4\abs{\ip\psi{Q_a(r)}}^2+4\norm{\psi'-\psi}^2 .
\]

\emph{Integration.} Put $m_e=\min(1,4.5x_e)$ and $J_e=[\sigma_e,\tau_e)$. Equation~\eqref{eq:cherrytest} says $1-m_e\le27b_e$. For $r\in J_e$ we therefore have
\[
 1\le 27b_e+4m_e\abs{\ip{\psi_e}{Q_{a(e,r)}(r)}}^2
             +4m_e\norm{\psi'_e-\psi_e}^2 .
\]
Integrate with measure $dr/\tau_e$ on $J_e$, sum over the cherries at $t$, then integrate in $t$. The left side is $\int W(t)\dd$. We estimate the three terms in order.

\begin{enumerate}
\item Since $|J_e|\le\tau_e$, the first term costs at most $27\int F(t)\dd$.
\item At fixed $t,r$ group cherries by the chosen late color $a$. Bessel's inequality bounds the sum of the squared projections in each group by $\norm{Q_a(r)}^2\le1$. As $m_e/\tau_e\le1/r$, Tonelli's theorem gives the upper bound
\[
 4\int_{n(r)>0}\int_0^r\frac{30H_2(r)+1}{r}\,dt\,dr
 \le\int(120H_2+16H_1)\dd .
\]
Here the inner interval has length $r$, and $H_1\ge1-\C>1/4$ when at least two colors remain.
\item For the last term keep the multiplier. Since $m_e/\tau_e\le4.5w_{ij}$, the contribution at fixed $t$ is at most
\[
 18\sum_{e=\{i,j\}}\sum_{\alpha\in i,\,\gamma\in j}c_{\alpha\gamma}
 \int_{J_e}\norm{z_{\alpha\gamma}(r)-z_{\alpha\gamma}(t)}^2\,dr
 \le18V_t .
\]
Indeed $J_e\subset(t,\delta_{\alpha\gamma})$ and each unordered leaf pair occurs at most once. Reversing both differences leaves the squared norm unchanged.
\end{enumerate}
Adding these bounds proves the lemma.
\end{proof}

\subsection{The second threshold and the labels}\label{sec:labels}
\begin{definition}[Labels]\label{def:labels}
Let $0<h\le1$, $l=K_s-h$, and choose $s$ uniformly in $[lt,K_st]$. Give every class at $s$ that contains at least two colors of the threshold $t$ its own positive label, and give all remaining colors at $t$ the label zero. Let $N=N(t,s)$ be the number of positively labelled colors at $t$.
\end{definition}

\begin{lemma}[Many colors are labelled]\label{lem:mass}
\begin{equation}\label{mass}
 \int\mathbb E_sN\dd\ge\mu_hM,\qquad \mu_h=1-\frac1h\log\frac{K_s}l ,
\end{equation}
and $\mu_h$ exceeds the value in the following table.
\[
 \begin{array}{c|rrrr}
 h&1&3/4&1/2&1/20\\ \hline
 \mu_h>&0.489&0.524&0.553&0.595
 \end{array}
\]
\end{lemma}
\begin{proof}
A color at $t$ fails to be labelled only if it is alone in its class at $s$, so the unlabelled colors inject into the classes at $s$ and $N\ge(n(t)+1)-(n(s)+1)=n(t)-n(s)$. Substituting $s=xt$ in~\eqref{kruskalint} gives $\int n(xt)\dd=\M/x$, so averaging over $x\in[l,K_s]$ with the density $1/h$,
\[
 \int\mathbb E_sN\dd\ge\M-\frac1h\int_l^{K_s}\frac{\M}x\,dx=\M\Bigl(1-\frac1h\log\frac{K_s}l\Bigr).
\]
For the table put $v=h/(2K_s-h)$, so that $(1+v)/(1-v)=K_s/(K_s-h)=K_s/l$ and $v\le1/4$ for $h\le1$. Then
\[
 \log\frac{K_s}l=2\sum_{j\ge0}\frac{v^{2j+1}}{2j+1}
 \le2\sum_{j=0}^{9}\frac{v^{2j+1}}{2j+1}+\frac{2v^{21}}{1-v^2},
\]
the tail being bounded by a geometric series. Evaluating the right side at $v=1/4$, $3/17$, $1/9$ and $1/99$ gives the four entries.
\end{proof}

\subsection{Two boundary estimates}\label{sec:boundary}
\begin{definition}\label{def:boundaryterms}
For each cherry at $t$ put $d_e=(1-27b_e)_+$ with $b_e$ as in Lemma~\ref{time}. Let $D_p$ be the sum of $d_e$ over the cherries partial at $s$, and let $J_*$ be the sum of $w_{ij}\delta_{ij}$ over the ordered pairs with $i$ in a cherry and $\tau_i\le s<\delta_{ij}$. Write $T_0=\int\one_{n(t)>0}\dd$.
\end{definition}

\begin{lemma}[Hitting an interval]\label{lem:hit}
For $0<r_1<r_2$ the probability that $s$ lies in $[r_1,r_2)$ is at most $2.5(r_2-r_1)/(h\,r_2)$.
\end{lemma}
\begin{proof}
The density of $s$ is $1/(ht)$ on $[lt,K_st]$. If $r_2\le K_st$, the probability is at most
\[
 \frac{r_2-r_1}{ht}=\frac{r_2-r_1}{r_2}\cdot\frac{r_2}{ht}\le\frac{r_2-r_1}{r_2}\cdot\frac{K_st}{ht}
 =\frac{2.5\,(r_2-r_1)}{h\,r_2}.
\]
If $r_2>K_st$ and the interval meets the window, then $r_1<K_st$ and the probability is at most $(K_st-r_1)/(ht)$; since $x\mapsto(x-r_1)/x$ increases, $(K_st-r_1)/(K_st)\le(r_2-r_1)/r_2$, and the same bound follows.
\end{proof}

\begin{lemma}[Boundary terms]\label{lem:boundary}
\begin{align}
 \int\mathbb E_sD_p\dd
 &\le\frac{2.5}h\Bigl(\frac{120I_2+4T_0}l+18V\Bigr),
 \qquad
 \mathbb E_sJ_*\le\frac{18.7}hV_t .\label{boundary}
\end{align}
\end{lemma}
\begin{proof}
\emph{First inequality.} Intervals with $\tau_e\le\max(\sigma_e,lt)$ have zero probability and may be discarded. Otherwise a cherry is partial at $s$ exactly when $s\in[\max(\sigma_e,lt),\tau_e)$, so Lemma~\ref{lem:hit} with $r_1=\max(\sigma_e,lt)$ and $r_2=\tau_e$ bounds the probability of this by $2.5/h$ times the relative length of that interval. Since $d_e\le\min(1,4.5x_e)$ by~\eqref{eq:cherrytest}, the projection and variance argument of Lemma~\ref{time} applies verbatim without the term $27b_e$: integrate its two terms with the weight $d_e/\tau_e$ over the truncated interval. For the projection term at a fixed $r$ use $1/\tau_e\le1/r$ and $0<t\le r/l$, so that Bessel's inequality now costs at most $(120I_2+4T_0)/l$. The variance term costs at most $18V$ as before.

\emph{Second inequality.} Let $\delta_{ij}>\tau_i$ with $i$ in a cherry. Write $i'$ for the sibling of $i$. At the fixed early threshold $t$, the difference toward $j$ has projection
\[
 \ip{u(Q_i-Q_j)}{u(Q_i-Q_{i'})}
 =u^2(e_i-e_j)^{\mathsf T}J(e_i-e_{i'})=1/2
\]
on the oriented cherry axis, since $j$ is distinct from $i,i'$. At every $r\ge\tau_i$ the component vanishes by Subsection~\ref{sec:kernel}. We need no assertion on the intermediate thresholds $t<r<\tau_i$. Both differences are unit vectors, so their inner product is at most $\sqrt3/2$ and the squared change is at least $2-\sqrt3$ throughout $\tau_i\le r<\delta_{ij}$. Hence the pair contributes at least $(2-\sqrt3)w_{ij}(\delta_{ij}-\tau_i)$ to $V_t$. Apply Lemma~\ref{lem:hit} to $[\tau_i,\delta_{ij})$ and allow the two orientations: the constant is $2\cdot2.5/(2-\sqrt3)<18.7$.
\end{proof}

We shall use the joint consequences of~\eqref{variance} and~\eqref{resid},
\begin{equation}\label{joint}
 \int F\dd+S_0\le2(D-I),\qquad V+S_0\le2(D-I),
\end{equation}
and in particular $\int S_t\dd=\log(5/2)S_0\le S_0$.

\subsection{Charging errors to disjoint sets of rows}\label{sec:rows}
\begin{definition}\label{def:localF}
For a set $U$ of colors put $F_U=\sum_{i\in U}(RA^+R)_{ii}$, the \emph{local error} on the rows of $U$.
\end{definition}

\begin{lemma}[Row cut]\label{lem:rowcut}
For any sets $X$ and $U$ of colors,
\begin{equation}\label{rowcut}
 \norm{(Re_X)|_U}^2\le a_X\,F_U .
\end{equation}
\end{lemma}
\begin{proof}
Pair each row of $R(A^+)^{1/2}$ indexed by $U$ with the vector $A^{1/2}e_X$ and apply Cauchy--Schwarz: the $i$-th entry of $Re_X$ is at most $\sqrt{(RA^+R)_{ii}}\cdot\sqrt{a_X}$ in absolute value. Summing the squares over $i\in U$ gives~\eqref{rowcut}.
\end{proof}
This permits a different cut $X$ for each member of a family of disjoint row sets, since $\sum_UF_U\le F$ for disjoint $U$. For a cherry $e$ we get $b_e\le F_e$ by applying~\eqref{rowcut} to each of the two rows and averaging.

\subsection{Blocks at a prescribed size}\label{sec:blocksize}
Fix a dyadic integer $m\ge2$, apply Lemma~\ref{partition} with the cap $2m$, and subdivide each block until every block has a constant label. Call a split \emph{mixed} if the parent contains more than one label, and \emph{minimal mixed} if in addition no proper descendant split is mixed. At a minimal mixed split of size two at least one color has a positive label but has not merged with its sibling, so the pair is a partial cherry. In every other minimal mixed split both children are monochromatic with distinct labels and have size at least two. At least one label is positive, because the labels differ. Every color in that positively labelled child has its bottom-cherry sibling in the same child (the child is a complete binary branch of size at least two). Thus $\tau_i\le s$ for each such color $i$, whereas any color $j$ in the opposite child has $\delta_{ij}>s$ by the definition of labels. Consequently every edge between the two children is counted by $J_*$ in the orientation from the positive child. The two sides of a minimal mixed split consist of whole colors, which also permits the volume estimate and the kernel estimate to be applied to them.

\begin{lemma}[Cost of a minimal mixed split]\label{lem:minimal}
Let $\mathcal P$ be a minimal mixed split of size $a\ge4$ with children $U,V$ and put $w=-e_V^{\mathsf T}Ae_U$. Then
\begin{equation}\label{minimal}
 \frac1{\sqrt a}\le\frac5a\,w+16\,F_{\mathcal P} .
\end{equation}
\end{lemma}
\begin{proof}
By~\eqref{kernel}, $-e_V^{\mathsf T}Be_U\ge(\sqrt3-1)\sqrt a/4$, so with $g_0=(\sqrt3-1)2^{-3/2}$ and $z=(g_0-w/\sqrt a)_+$ both $(Re_U)|_V$ and $(Re_V)|_U$ have norm at least $z$, by Cauchy--Schwarz applied to the difference $B-uA=R$.

If $\sqrt aF_{\mathcal P}\ge1/16$ we are done, so assume the contrary and put $x=a_U/\sqrt a$. By the diagonal part of the cut, $\norm{Be_U}=1$ and $\abs U=a/2$,
\[
 x\le1+\norm{(Re_U)|_U}\le1+\sqrt{x/16},
\]
using~\eqref{rowcut} with $X=U$ for the second step. Hence $x<1.3$, and the same holds for $V$. Applying~\eqref{rowcut} on the two opposite row sets, which are disjoint, gives $\sqrt aF_{\mathcal P}\ge2z^2/1.3$. Therefore
\[
 \frac{5w}{\sqrt a}+16\sqrt aF_{\mathcal P}\ge5(g_0-z)+24z^2\ge5\cdot0.2588-\frac{25}{96}>1 ,
\]
the middle step by minimizing the quadratic in $z$. Dividing by $\sqrt a$ gives~\eqref{minimal}.
\end{proof}
For a minimal mixed cherry $e$ the corresponding statement is $1\le27F_e+d_e$, by the definition of $d_e$ and $b_e\le F_e$. In~\eqref{minimal} we have $5/a\le1.25$, and all the cross weights occur in $J_*$. All minimal mixed splits are disjoint, being incomparable in the tree.

\begin{lemma}[The cost of the partition]\label{lem:choice}
Put
\begin{equation}\label{choice}
 Z_1=2800H_1+1800H_2+4.5\,D_p+8\,J_*+122\,F .
\end{equation}
Then the number of omitted colors plus the partition cost below the cap is at most $Z_1$. Moreover, with $h=3/4$ and $l=7/4$,
\begin{equation}\label{total}
 \int\mathbb E_sZ_1\dd\le2940I_1+2830I_2+122\int F\dd+470V .
\end{equation}
\end{lemma}
\begin{proof}
Every mixed split other than a minimal one is an ancestor of a minimal one. Charge each minimal split together with its ancestors up to the initial piece. Splitting a piece of size $a$ increases the cost by $(2\sqrt2-1)/\sqrt a$, except at the cap, where the increase is $2\sqrt2/\sqrt a$; the extra $1/\sqrt a$ there is covered by the unused tail of the geometric series, because $(2\sqrt2-1)u/(1-u)>1$. Summing the geometric series in the sizes, the multiplier accumulated along a chain of ancestors is at most $(2\sqrt2-1)/(1-u)<6.25$. A cherry therefore costs at most $4.5(27F_e+d_e)$ after this multiplication, and a larger minimal split at most $8w+100F_{\mathcal P}$ by~\eqref{minimal}. By disjointness the total is bounded by the right side of~\eqref{choice}, the first two terms paying for the omissions of Lemma~\ref{partition}.

For~\eqref{total} insert~\eqref{boundary} with $h=3/4$, $l=7/4$ and $T_0\le4I_1$. The additions to the multipliers of $I_1$ and $I_2$ are at most $4.5\cdot2.5\cdot16/(hl)=180/(hl)$ and $4.5\cdot2.5\cdot120/(hl)=1350/(hl)$, both below $140$ and $1030$, and the multiplier of $V$ is at most $(4.5\cdot45+8\cdot18.7)/h<470$. The partition itself is valid for every averaging window in~\eqref{mass}.
\end{proof}

\subsection{Counting the blocks}\label{sec:counting}
Keep the positively labelled blocks of size at least two in a family $\mathcal B$, without splitting them again, and let $O$ count the positive colors outside this family, including the positive singleton blocks.

\begin{lemma}[Counting positive colors]\label{lem:cost}
\begin{equation}\label{cost}
 P_{<}=\sum_{\substack{U\in\mathcal B\\ \abs U<2m}}\abs U^{-1/2},
 \qquad O+P_{<}\le Z_1,\qquad
 P_*=\sum_{U\in\mathcal B}\abs U^{-1/2}\le\frac N{(2m)^{3/2}}+P_{<} .
\end{equation}
\end{lemma}
\begin{proof}
An omitted positive color or a positive singleton carries a unit cost in Lemma~\ref{lem:choice}, and a block of size $\abs U<2m$ arose from a split that was charged at least $\abs U^{-1/2}$, so the second bound follows. For the third, a block of the full size $2m$ accounts for $2m$ positive colors, so there are at most $N/(2m)$ such blocks, each contributing $(2m)^{-1/2}$.
\end{proof}

\subsection{Testing a block and its two halves}\label{sec:testing}
\begin{definition}[Good block]\label{def:good}
Let $U$ be a genuine block of size $2a\ge4$ all of whose colors have the same positive label. Thus every two distinct colors in $U$ satisfy $t<\delta_{ij}\le s\le K_st$. Write its two halves as $L_1,L_2$, and choose one child $W_i$ of each $L_i$ in advance. For $X\subseteq U$ put $r_{X,U}=\norm{(Re_X)|_U}$. The block is \emph{good} if
\[
 r_{L_i,U}\le0.148\ \ (i=1,2),\qquad r_{W_i,U}\le0.188\ \ (i=1,2),\qquad
 -u\,e_{L_2}^{\mathsf T}Ae_{L_1}\ge(g_0-0.105)\sqrt a .
\]
\end{definition}
The last condition is a single test for the pair of halves. A common zero label would give no upper bound on the merge distances. In the remainder of this section the goodness tests are used only with the positive-label hypothesis.

\begin{lemma}[Cost of a failed block]\label{lem:lost}
If a genuine block $U$ of size $2a\ge4$ has a constant positive label but is not good in the sense of Definition~\ref{def:good}, then
\begin{equation}\label{lost}
 2a\le150\,a^{3/2}F_U .
\end{equation}
\end{lemma}
\begin{proof}
For a half or a child $X$, restricting to its own rows as in Lemma~\ref{lem:volume} gives $u\,a_X\le\sqrt{\abs X}(1+r_{X,U})$. Suppose a half fails. Then by~\eqref{rowcut} and the monotonicity of $x\mapsto x^2/(1+x)$,
\[
 \sqrt aF_U\ge\frac{r_{L_i,U}^2}{a_{L_i}/\sqrt a}\ge\frac{0.148^2}{\sqrt2\,(1+0.148)}>\frac1{75},
\]
and if a child fails the same computation gives $\sqrt aF_U\ge0.188^2/1.188>1/75$. Finally suppose the first two tests pass and the third fails. As in Lemma~\ref{lem:minimal}, both residuals restricted to the opposite half then have norm greater than $0.105$; the two row sets are disjoint, so
\[
 \sqrt aF_U\ge\frac{2\,(0.105)^2}{\sqrt2\,(1+0.148)}>\frac1{75} .
\]
In each case $2a\le150a^{3/2}F_U$, whatever the number of failures in the block.
\end{proof}

\subsection{Conductance on both halves of a good block}\label{sec:halves}
Fix a good block $U$ and one half $L$ of it throughout this subsection. Each color is wholly contained on its side of the cut. Write $L^c$ for the complement among all colors at $t$, including those outside $U$.

\begin{definition}[Exit probabilities]\label{def:exitprob}
For a leaf $\alpha$ of a half $L$ let $\lambda_\alpha$ be its exit probability from $L$, that is, the value $\pi_L(\alpha)$ of Lemma~\ref{lem:cond}, and let $\lambda_i=\sum_{\alpha\in i}\lambda_\alpha$ for a color $i$ of $L$. These weights sum to one separately on each half.
\end{definition}

\begin{lemma}[The cut of a half]\label{lem:halfcut}
Write $b_i=u(Ae_L)_i$ for $i\in L$. The entries $(Be_L)_i$ are constant on $L$, say equal to $g$, and $g\sqrt a\ge\sqrt{3/8}$.
\end{lemma}
\begin{proof}
The difference modes inside $L$ are eigenvectors of $B$ orthogonal to $e_L$, which forces $Be_L$ to be constant on $L$. For the size of $g$, write the normalized indicator of $L$ as the sum of the unit constant vector on $U$ and the signed half difference on $U$, each divided by $\sqrt2$ with the appropriate sign. The signed half difference is an eigenvector of $B$ with eigenvalue $\sqrt{3/(2a)}$ by~\eqref{kernel}, and the constant vector has a nonnegative quadratic form, so evaluating $e_L^{\mathsf T}Be_L/a=g$ gives $g\ge\frac12\sqrt{3/(2a)}=\sqrt{3/(8a)}$.
\end{proof}

\begin{lemma}[Exit weights]\label{lem:exit}
Put $x_i=b_i/\bar b$, where $\bar b$ is the mean of $b$ on $L$, and let $\eta_L=\norm{(Re_L)|_L}$. Then
\begin{equation}\label{exit}
 \frac1a\sum_{i\in L}(x_i-1)^2\le\frac{\eta_L^2}{3/8-\eta_L^2},
 \qquad
 \frac{x_i}{2.5\,a}\le\lambda_i\le\frac{2.5\,x_i}a .
\end{equation}
\end{lemma}
\begin{proof}
\emph{First bound.} Denote the left side by $v$. Since $b=u(Ae_L)|_L$ and $(Be_L)|_L=g\one$, the vector $(Re_L)|_L$ equals $g\one-b$, so splitting it into its mean and its fluctuation,
\[
 \eta_L^2/a=(\bar b-g)^2+\bar b^2v\ge\frac{g^2v}{1+v},
\]
the last step by minimizing the left side over $\bar b$. With $g^2\ge3/(8a)$ this rearranges to the first bound.

\emph{Second bound.} By the factorization of Lemma~\ref{lem:cond}, $b_i=u\,w_{L,L^c}\lambda_iD_i$, where $D_i$ is the average of $\delta_{ij}$ over the exterior under the conductance distribution $\pi_{L^c}$, which does not depend on $i$. More explicitly, with $\pi_{L^c}(j)$ denoting the total mass of color $j$, we have
\[
 D_i=\sum_{j\notin L}\pi_{L^c}(j)\delta_{ij},\qquad
 \lambda_i=\frac{b_i/D_i}{\sum_{j\in L}b_j/D_j}.
\]
All terms in these denominators are positive. For an exterior color $j$ with the same label all the distances $\delta_{ij}$ lie in $(t,2.5t]$, and for every other $j$ they do not depend on $i$ at all, by the ultrametric inequality, since they exceed $s$. Hence $\max_iD_i\le2.5\min_iD_i$, even if some exterior distances are arbitrarily large. Normalizing $b_i/D_i$ gives the second bound.
\end{proof}

\begin{lemma}[Conductance inside a good block]\label{lem:pi}
For all distinct leaves $\alpha,\gamma$ of a good block $U$,
\begin{equation}\label{pi}
 c_{\alpha\gamma}\ge\frac{\sqrt a}{\chi t}\,\lambda_\alpha\lambda_\gamma,\qquad\chi=11.5 .
\end{equation}
Moreover the total downward conductance at the top of $U$ is at least $4\sqrt a/(\chi t)$.
\end{lemma}
\begin{proof}
\emph{Sibling sides.} For two sibling sides $W,W'$ of equal size $h_0$ inside $U$, all cross distances are at most $K_st$, so~\eqref{kernel} gives
\[
 u\,K_st\,w_{WW'}\ge-u\,e_{W'}^{\mathsf T}Ae_W\ge(g_0-r_{W,U})\sqrt{h_0} .
\]

\emph{Across the halves.} Here $h_0=a$ and the third goodness test gives $w_{L_1L_2}\ge\sqrt a/(\chi t)$, because $(g_0-0.105)/(2.5u)>1/11.5$. The factorization of Lemma~\ref{lem:cond} then gives~\eqref{pi} for any pair of leaves in different halves.

\emph{Inside a half.} For $W=W_i$ of size $a/2$ the display gives $4w_{WW'}\ge\sqrt a/(\chi t)$, since $4(g_0-0.188)/(2.5u\sqrt2)>1/11.5$. To see that this suffices, eliminate the top of $L_i$ last, writing $h_1,h_2$ for the total conductances incident to its two children, $h=h_1+h_2$, and $h'$ for the conductance to the exterior. The conductance incident to a leaf $\alpha$ of $L_i$ at that moment is $h\lambda_\alpha$. Before the elimination the two children have no mutual edges, so $w_{WW'}=h_1h_2/(h+h')$, and the single elimination step alone produces, for any two distinct leaves of $L_i$, including two of the same color, the conductance
\[
 \frac{h^2}{h+h'}\lambda_\alpha\lambda_\gamma\ge4\,w_{WW'}\,\lambda_\alpha\lambda_\gamma ,
\]
using $h^2\ge4h_1h_2$. This gives~\eqref{pi} inside a half.

\emph{At the top.} The same elimination performed at the top of the whole block shows that the total downward conductance there is at least $4w_{L_1L_2}\ge4\sqrt a/(\chi t)$.
\end{proof}

\section{A dimension bound from rank}\label{sec:ranknew}
The following lemma is the first dimension-dependent obstruction in the lower-bound argument. The weighted rank proof below uses the same obstruction, and Section~\ref{sec:cubic} uses a second one. It says that more than $d+1$ points of $\R^d$ cannot have all their distances equal to the single-linkage distances, and it gives a lower bound for the sum of the differences. The single-linkage distances need not be equal to each other. The reason is that the centered Gram matrix of an ultrametric on $m$ points has the full rank $m-1$, whereas the centered Gram matrix of points in $\R^d$ has rank at most $d$. The proof of Theorem~\ref{ranknew} uses the same two facts in a weighted form.

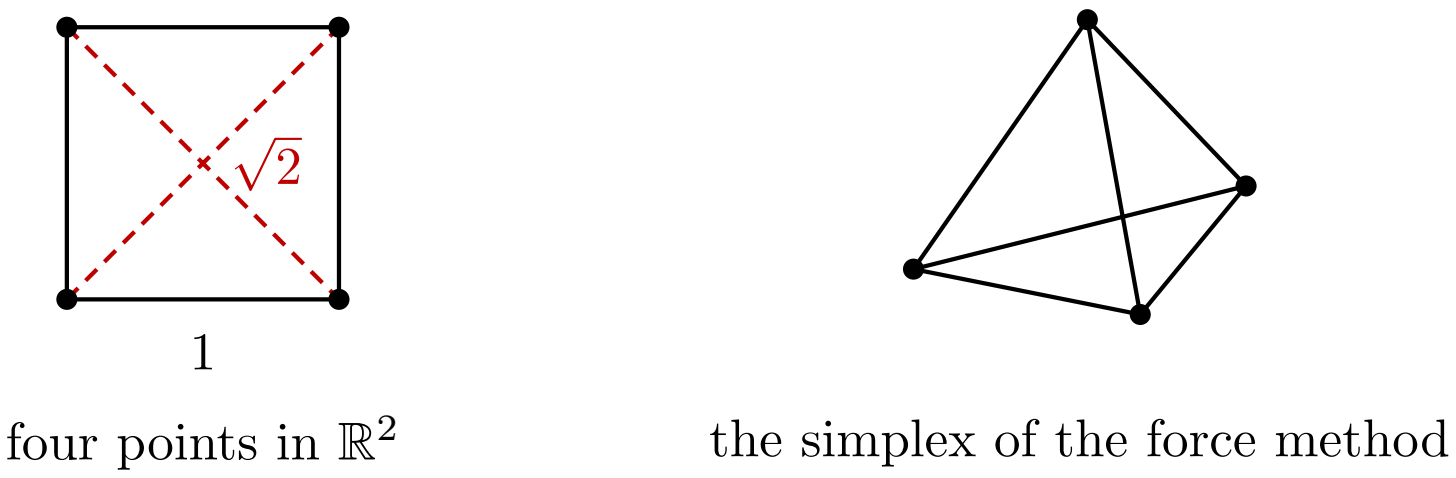
\begin{figure}[htbp]\centering
\begin{tikzpicture}[scale=1.0]
 \begin{scope}
  \draw[thick] (0,0) rectangle (1.8,1.8); \draw[densely dashed,red!75!black,thick] (0,0)--(1.8,1.8) (0,1.8)--(1.8,0);
  \foreach \x in {0,1.8}\foreach \y in {0,1.8}{\node[term] at (\x,\y) {};}
  \node at (0.9,-0.35) {\small $1$}; \node[red!75!black] at (1.32,0.9) {\small $\sqrt2$};
  \node at (0.9,-0.95) {\small four points in $\R^2$};
 \end{scope}
 \begin{scope}[xshift=5.6cm]
  \draw[thick] (0,0.2)--(1.5,-0.1)--(2.2,0.75)--cycle (0,0.2)--(1.15,1.85)--(1.5,-0.1) (1.15,1.85)--(2.2,0.75);
  \foreach \x/\y in {0/0.2,1.5/-0.1,2.2/0.75,1.15/1.85}{\node[term] at (\x,\y) {};}
  \node at (1.1,-0.95) {\small the simplex of the force method};
 \end{scope}
\end{tikzpicture}
\caption{Slack for $d=2$ and $m=4$. For the four vertices of a square all single-linkage distances are $1$, but the diagonals have length $\sqrt2$. The slack is $2-1=1$ for each diagonal, together $2$, and Lemma~\ref{lem:rankslack} guarantees at least $(m-d-1)t^2=1$. The force method places the points at the vertices of a regular simplex, which does not exist in $\R^2$. So it does not use that some distances in $P$ are larger, and there is room to enlarge distances in the simplex.}\label{fig:slack}
\end{figure}

\begin{lemma}[Rank slack]\label{lem:rankslack}
Let $p_1,\dots,p_m\in\R^d$ and let $\delta$ be an ultrametric on $\{1,\dots,m\}$ with $t\le\delta_{ij}\le\abs{p_i-p_j}$ for $i\ne j$, where $t>0$. Then
\[
 \sum_{i<j}\bigl(\abs{p_i-p_j}^2-\delta_{ij}^2\bigr)\ge(m-d-1)t^2 .
\]
\end{lemma}
\begin{proof}
\emph{Idea.} Suppose first that $\abs{p_i-p_j}=\delta_{ij}$ for all $i,j$. Then the centered Gram matrix of the points is the matrix $A_\delta$ below. By Step~1 it has rank $m-1$, but points in $\R^d$ have a centered Gram matrix of rank at most $d$. So $m\le d+1$. In general we test the difference of the two matrices on the space where the Gram matrix of the points vanishes. This space has dimension at least $m-1-d$, and there the difference has to be at least as large as $A_\delta$.

Let $\Delta$ be the matrix with entries $\Delta_{ij}=\abs{p_i-p_j}^2-\delta_{ij}^2\ge0$ for $i\ne j$ and $\Delta_{ii}=0$. Put
\[
 A=-\tfrac12J\bigl(\abs{p_i-p_j}^2\bigr)J,\qquad A_\delta=-\tfrac12J\bigl(\delta_{ij}^2\bigr)J .
\]
Then $A$ is the centered Gram matrix of the points, and its rank is at most $d$.

\emph{Step 1: $A_\delta\succeq\frac{t^2}2J$.} For $r\ge0$ the relation $\delta_{ij}\le r$ is an equivalence relation, because $\delta$ is an ultrametric. Let $\Omega_r$ be the matrix with entry $1$ if $\delta_{ij}\le r$ or $i=j$, and entry $0$ otherwise. It is positive semidefinite, since $y^{\mathsf T}\Omega_ry$ is the sum of the squares of the sums of $y$ over the classes. For $i\ne j$ we have $\delta_{ij}\ge t$, and $1-(\Omega_r)_{ij}$ is $1$ for $r<\delta_{ij}$ and $0$ for $r\ge\delta_{ij}$. So $\delta_{ij}^2-t^2=\int_t^\infty2r\,(1-(\Omega_r)_{ij})\,dr$. Hence the matrix with entries
$\delta_{ij}^2$ equals $t^2(\mathbf1\mathbf1^{\mathsf T}-I)+\int_t^{\infty}2r(\mathbf1\mathbf1^{\mathsf T}-\Omega_r)dr$, where the integrand vanishes for large $r$. Multiply by $J$ from both sides and use $J\mathbf1=0$. We get $A_\delta=\frac{t^2}2J+\int_t^{\infty}rJ\Omega_rJ\,dr$, where for large $r$ the integrand is zero. The last integral is positive semidefinite, since $r\ge0$ and each $J\Omega_rJ$ is positive semidefinite.

\emph{Step 2: a projection.} Let $\Pi$ be the orthogonal projection onto the intersection of $\mathbf1^\perp$ and the kernel of $A$. This space has dimension at least $m-1-d$, because $A$ has rank at most $d$. By the definitions $J\bigl(\abs{p_i-p_j}^2\bigr)J=-2A$ and $J\bigl(\delta_{ij}^2\bigr)J=-2A_\delta$, so $J\Delta J=2A_\delta-2A$. As $\Pi J=J\Pi=\Pi$ and $\Pi A=0$,
\[
 \operatorname{tr}(\Pi\Delta)=\operatorname{tr}(\Pi J\Delta J)=2\operatorname{tr}\bigl(\Pi(A_\delta-A)\bigr)=2\operatorname{tr}(\Pi A_\delta)\ge t^2\operatorname{tr}\Pi\ge(m-1-d)t^2 .
\]

\emph{Step 3: entries of $\Pi$.} For $i\ne j$ we have $2\Pi_{ij}\le1$. Indeed $\Pi\succeq0$ gives $(e_i-e_j)^{\mathsf T}\Pi(e_i-e_j)\ge0$, so $2\Pi_{ij}\le\Pi_{ii}+\Pi_{jj}$. And $I-\Pi\succeq0$ gives $(e_i+e_j)^{\mathsf T}(I-\Pi)(e_i+e_j)\ge0$, so $2\Pi_{ij}\le2-\Pi_{ii}-\Pi_{jj}$. The mean of the two right sides is $1$. Since $\Delta_{ij}\ge0$, we conclude
$\operatorname{tr}(\Pi\Delta)=\sum_{i<j}2\Pi_{ij}\Delta_{ij}\le\sum_{i<j}\Delta_{ij}$.
\end{proof}

\subsection{The theorem}
\begin{theorem}\label{ranknew}
Let $m_d$ be the least power of two at least $10(d+1)/17$. Write $b_d=0.489$ if $d=2$, $b_d=0.553$ if $3\le d<1000$, and $b_d=0.595$ if $d\ge1000$. Then for $d\ge2$,
\[
 \rho_d-\C\ge\frac{b_d}{1100\,m_d^{3/2}}>3.25\cdot10^{-4}d^{-3/2}.
\]
For $d\ge1000$ the last coefficient can be increased to $4.2\cdot10^{-4}$.
\end{theorem}
\begin{proof}
Use $m=m_d$ and the averaging width $h=1,1/2,1/20$ in the three dimension ranges, so that $m\ge2,4,1024$ respectively. Apply Lemma~\ref{countcut} with the cap $2m$, discard a full block whose labels are mixed, and test each full block of constant positive label for goodness. The proof has three main estimates, followed by integration and numerical bounds. We establish the weight loss inside a good block, the rank gain of a good block, and a single count of the colors that are missing.

\paragraph{Step 1: the weight loss in a good block.}
Attach to each color the diagonal weight
\[
 \theta=0.38,\qquad d_i=\min\{1,m\lambda_i/\theta\},\qquad D_w=\operatorname{diag}(d_i).
\]
Put $c=2.5\,\theta=0.95$. Since the halves have size $m$, the second part of~\eqref{exit} gives $\lambda_i\ge x_i/(2.5m)$, whence $d_i\ge\min(1,x_i/c)$; conversely $\lambda_i\ge\theta d_i/m$ in all cases. We claim
\begin{equation}\label{eq:clip}
 1-\min(1,x/c)^2\le\frac{(1-x)^2}{1-c^2}\qquad(x\ge0).
\end{equation}
For $x\ge c$ the left side vanishes. For $x<c$ multiply out: the claim is equivalent to $c^2(1-2x+x^2)\ge c^2(1-c^2)-x^2(1-c^2)$, that is, to $(x-c^2)^2\ge0$.

Applying~\eqref{eq:clip} to each color and then the first part of~\eqref{exit} separately to the two halves, and using $\eta_{L_i}\le0.148$ for a good block,
\begin{align}
 \sum_i(1-d_i^2)
 &\le\frac1{1-c^2}\sum_i(1-x_i)^2
 \le\frac{m\,(\eta_{L_1}^2+\eta_{L_2}^2)}{(1-c^2)(3/8-0.148^2)}
 \le47.25\,m^{3/2}F_U .\label{lossweights}
\end{align}
For the last step, $\eta_{L_i}^2\le a_{L_i}F_{L_i}$ by~\eqref{rowcut}, and $a_{L_i}\le\sqrt{2m}\,(1+0.148)$ by Lemma~\ref{lem:volume} restricted to the rows of $U$; the two row sets are disjoint, so both losses may be charged at the same rate, and $F_{L_1}+F_{L_2}\le F_U$. The resulting coefficient is $1.148\sqrt2/\bigl(0.0975\cdot(3/8-0.148^2)\bigr)<47.16$.

\paragraph{Step 2: rank and squared distances.}
Sample a leaf of each color independently, according to the law of its own half conditioned on that color, and write $X_i$ for its position.

First, on the subspace of vectors $z$ with $\sum_iz_i=0$ the negative squared ultrametric distance matrix dominates $t^2I$:
\[
 -\sum_{i,j}z_iz_j\delta_{ij}^2
 =\int_0^\infty2r\sum_{A\text{ a class at }r}\Bigl(\sum_{i\in A}z_i\Bigr)^2dr\ge t^2\norm z^2 ,
\]
which follows by integrating $2r(1-\one_{\delta_{ij}\le r})$ as in Step~1 of Lemma~\ref{lem:rankslack} and keeping only the contribution of $r<t$, where the classes are singletons.

Let $\Pi$ project orthogonally onto the set of $y$ for which $z=D_wy$ satisfies both $\sum_iz_i=0$ and $\sum_iz_iX_i=0$; its codimension is at most $d+1$. The squared Euclidean distance form vanishes on such $z$, so with $\mathcal D_{ij}=\abs{X_i-X_j}^2-\delta_{ij}^2\ge0$,
\begin{align*}
 \sum_{i<j}d_id_j\mathcal D_{ij}
 &\ge\tr(\Pi D_w\mathcal DD_w)
 \ge t^2\tr(\Pi D_w^2)
 \ge t^2\Bigl(\sum_id_i^2-d-1\Bigr)
 \ge t^2\bigl(0.3\,m-47.25\,m^{3/2}F_U\bigr).
\end{align*}
The first inequality holds because $\abs{\Pi_{ij}}\le1/2$ for $i\ne j$, by testing $\Pi\succeq0$ and $I-\Pi\succeq0$ on $e_i\pm e_j$ as in Step~3 of Lemma~\ref{lem:rankslack}, and $\mathcal D_{ij}\ge0$. For the second inequality take an orthonormal basis $y_l$ of the image of $\Pi$. For $z_l=D_wy_l$, expansion of squared Euclidean distances gives
\[
 \sum_{i,j}(z_l)_i(z_l)_j\abs{X_i-X_j}^2
 =-2\Big\|\sum_i(z_l)_iX_i\Big\|^2=0 .
\]
The ultrametric estimate gives $z_l^{\mathsf T}\mathcal D z_l\ge t^2\norm{z_l}^2$. Sum over $l$ to get the trace bound. For the third inequality,
\[
 \tr((I-\Pi)D_w^2)\le\tr(I-\Pi)\le d+1 .
\]
This argument requires no inverse of $D_w$. The projection may depend on the sample, since we take expectations only after eliminating it from the inequality. The fourth uses~\eqref{lossweights}, the presence of $2m$ colors and $d+1\le1.7\,m$, which is the definition of $m_d$.

Let $S_U$ be the part of $S_t$ coming from pairs of distinct colors of $U$; all such pairs have $t<\delta_{ij}\le2.5t$, so they are indeed counted by $S_t$. The conditional product law of two leaves $\alpha,\gamma$ of the colors $i,j$ has the weights $\lambda_\alpha\lambda_\gamma/(\lambda_i\lambda_j)$, so by~\eqref{pi} with $a=m$ and $\lambda_i\ge\theta d_i/m$,
\[
 S_U\ge\frac{\sqrt m}{11.5\,t^2}\sum_{i<j}\lambda_i\lambda_j\,\mathbb E\mathcal D_{ij}
 \ge\frac{\theta^2}{11.5\,m^{3/2}t^2}\sum_{i<j}d_id_j\,\mathbb E\mathcal D_{ij}
 \ge\frac{\theta^2}{11.5}\Bigl(\frac{0.3}{\sqrt m}-47.25\,F_U\Bigr).
\]
Multiplying by $2/0.3$ and using $47.25\cdot2/0.3=315$ and $11.5\cdot2/(0.3\,\theta^2)<532$,
\begin{equation}\label{eq:blockgain}
 2m\le m^{3/2}\bigl(315\,F_U+532\,S_U\bigr).
\end{equation}
By~\eqref{lost} the same bound covers a block that failed the goodness test, since $150<315$.

\paragraph{Step 3: a single count of the missing colors.}
A mixed full block has a minimal mixed split $\mathcal P$, of some size $a$; charge only one such split per block. In units of $m^{3/2}$ colors the whole block costs $2/\sqrt m$. If $a=2$ this is at most $(2/\sqrt m)(27F_e+d_e)$ by the cherry form of~\eqref{minimal}. If $a\ge4$, multiplying~\eqref{minimal} by $2\sqrt{a/m}$ bounds the cost by
\[
 32\sqrt2\,F_{\mathcal P}+\frac5{\sqrt m}\,w ,
\]
where $w$ is the cross weight of the split; its positively labelled child supplies an orientation counted by $J_*$. All the selected splits and all the tested blocks are disjoint, so their charges to $F$ use at most the largest multiplier, namely $315$. Collecting the three parts and applying Lemma~\ref{countcut}, with $G(t)$ the sum of the angle gains at $t$ and zero when there is one color,
\[
 \frac N{m^{3/2}}\le2\,\one_{n(t)>0}+1100\,G(t)+780\,H_2+315\,F+532\,S_t
 +\frac{2D_p+5J_*}{\sqrt m}.
\]

\paragraph{Step 4: integration.}
Put $\varepsilon_m=1/(h\sqrt m)$. Averaging over $s$ and integrating in $t$, the last term adds at most
\[
 \frac{\varepsilon_m}l\,(600\,I_2+20\,T_0)+184\,\varepsilon_m\,V
\]
by~\eqref{boundary}. In the three ranges, respectively, $\varepsilon_m\le1/\sqrt2,1,5/8$ and $l=3/2,2,49/20$. Thus $\varepsilon_m\le1$ and $\varepsilon_m/l\le1/2$. Integrating the first three terms of the preceding count gives $2T_0+1100\int G(t)\dd+780I_2$. Adding the averaged boundary cost, the coefficient of $T_0$ is $2+20\varepsilon_m/l\le12$, and that of $I_2$ is $780+600\varepsilon_m/l\le1080$. Equation~\eqref{rotcost} gives $I_1\ge\int G(t)\dd+(1-\C)T_0$. Since $12<1100(1-\C)$, the sum of these three terms is at most $1100I_1+1080I_2\le1100I$. The remaining terms are $315\int F\dd+184V+532\int S_t\dd$. Finally~\eqref{joint} gives
\[
 315\int F\dd+184V+532\int S_t\dd\le499\bigl(2(D-I)-S_0\bigr)+532S_0\le1064\,(D-I),
\]
using $\int S_t\dd\le S_0$ and $532-499<1064-998$. Adding the two displays and applying~\eqref{mass},
\[
 b_d\M\le1100\,m^{3/2}\bigl(L-\C\M+\zeta\abs{E(T)}\bigr).
\]
Letting $\zeta\downarrow0$ on the fixed topology and taking the infimum over finite sets gives $\rho_d-\C\ge b_d/(1100\,m_d^{3/2})$.

\paragraph{Step 5: the numerical form.}
For $d=2$ we have $m=2$. For $3\le d\le7$ the values of $m_d$ are $4,4,4,8,8$, and for $d\ge8$ we have $m<20(d+1)/17\le4d/3$. Hence $0.553/\bigl[1100(4/3)^{3/2}\bigr]>3.25\cdot10^{-4}$ suffices for all $d\ge3$, and a direct check covers $d=2$. For $d\ge1000$ use $m<20(d+1)/17\le1.178\,d$ and $0.595/\bigl[1100(1.178)^{3/2}\bigr]>4.2\cdot10^{-4}$.
\end{proof}

\paragraph{Transition to the cubic estimate.}
The rank theorem uses the force partition, the two energy estimates and a projection onto the kernel of a weighted configuration. We next use many blocks together to improve the exponent.

\paragraph{Checks on the constants.}
The angle choice in \eqref{angle} yields the sum of gains \eqref{rotcost} with no division into levels. In \eqref{amort} the closest case is a pair of perfect children whose heights differ by one. The available coefficient $2750\cdot0.0281(3-2\sqrt2)^2$ exceeds $2.274$, whereas $1+3.6/(2\sqrt2)<2.273$. The deletion argument and the trace over crossing walks cost at most $(5\cdot30+6.25\cdot14\cdot18.5)H_2<1800H_2$.

In Lemma~\ref{countcut} the cost of a complete piece depends on the cutoff. The closest two-height comparison at $y=1$ costs less than $2.18$ with more than $2.19$ available. Charging only the affected rows in \eqref{rowcut} lets each failed test and each weight loss use the same error budget. The integrated cost of $1100D$ gives a uniform coefficient $3.25$ times the preceding draft's $10^{-4}$.

The supplementary numerical tests are described in Appendix~\ref{app:audit}.

\section{Connecting the tops in large dimensions}\label{sec:connect}
This section and the two that follow improve the exponent from $3/2$ to $4/3$ when $d$ is large. We first dispose of the small dimensions.

\begin{lemma}[Small dimensions]\label{lem:smalld}
For $2\le d<1.65\cdot10^{12}$ we have $\rho_d-\C\ge3.85\cdot10^{-6}d^{-4/3}$.
\end{lemma}
\begin{proof}
By Theorem~\ref{ranknew}, it suffices that $3.85d^{1/6}\le325$ below $1000$ and $3.85d^{1/6}\le420$ thereafter up to $1.65\cdot10^{12}$. Both follow by raising to the sixth power, since $3.85^6\cdot1000<325^6$ and $3.85^6\cdot1.65\cdot10^{12}<420^6$.
\end{proof}

\paragraph{Plan.} For the rest of Sections~\ref{sec:connect}--\ref{sec:cubic} we assume that $d\ge1.65\cdot10^{12}$ and that the bound fails for some finite set, and we derive a contradiction. The idea is this. The rank argument of Section~\ref{sec:ranknew} already gives a gain of the order $m^{-3/2}$ per color, where $m$ is the size cap of the blocks. If we choose $m$ of the order $d^{8/9}$ rather than of the order $d$, that gain is of the order $d^{-4/3}$, which is what we want; but then a block has eventually fewer than $d+1$ colors, and the rank argument of Section~\ref{sec:ranknew} no longer applies inside a single block. The way out is to use many blocks at once. Either the accumulated cost of the small blocks, the failed tests and the omitted colors is large, in which case we are done, or a positive fraction of the colors sit in \emph{good} blocks whose tops are joined by a \emph{short} tree. A short tree can be covered by few balls of radius $0.324\beta$ with $\beta=d^{-1/3}$, so one ball contains many blocks, and Sections~\ref{sec:geometry} and~\ref{sec:cubic} extract from them a configuration that $\R^d$ cannot contain.

The section has five steps: fixing the parameters, choosing one pair of thresholds that serves all the tests at once, keeping the blocks of the two largest sizes, bounding the length of the tree through the tops, and covering the tops by balls.

\subsection{The parameters}
\begin{definition}[Standing hypothesis]\label{def:standing}
Let $d\ge1.65\cdot10^{12}$ and suppose that some finite $P\subset\R^d$ satisfies $\Smt(P)<(\C+3.85\cdot10^{-6}d^{-4/3})\M(P)$. Use the full tree and realization constructed from a reduced minimal tree in the proof of Lemma~\ref{lem:fullreal}. Choose $\zeta>0$ so small that, with $D=L-\C M+\zeta\abs{E(T)}$ as in Section~\ref{sec:energy2},
\[
 D<3.85\cdot10^{-6}Md^{-4/3},\qquad
 \zeta\abs{E(T)}\le2^{-100}d^{-2}\delta_{\min},\qquad
 \delta_{\min}=\min_{i\ne j}\delta_{ij} .
\]
Put $\beta=d^{-1/3}$, let $m$ be the least power of two with $m\ge17.6^{2/3}d^{8/9}$, and put $Y=m^{3/2}d^{-4/3}$.
\end{definition}

\begin{lemma}[Range of the parameters]\label{lem:param}
Under Definition~\ref{def:standing},
\[
 17.6\le Y<49.79,\qquad\beta<1/10000,\qquad \tfrac12\,17.6^{2/3}d^{2/9}>1743.
\]
\end{lemma}
\begin{proof}
Dyadic rounding multiplies $Y$ by less than $2^{3/2}$, and $8(17.6)^2<(49.79)^2$. The remaining bounds follow from $d>10000^3$ and the exact integer comparison (after clearing the decimal denominator) 
\[
 5^6(2\cdot1743)^9<88^6(1650000000000)^2.
\]
Both sides are positive, so taking ninth roots proves the scale inequality at $d_0$, and monotonicity proves it for larger $d$. The rank-range comparison in Lemma~\ref{lem:smalld} ensures that increasing the internal threshold has not weakened the all-dimension theorem.
\end{proof}

\subsection{One pair of thresholds for all tests}
Three different costs have to be small at the same threshold: the cost $Z_1$ of~\eqref{choice}, which controls the small blocks and the omitted colors; a cost that controls the goodness tests on the two largest block sizes; and a cost that controls the tree through the tops. We combine them into one functional.

\begin{definition}[The combined cost]\label{def:combined}
With $h=3/4$ in the averaging window of~\eqref{mass},
\begin{align}
 Z_2&=150F+448(V_t+S_t)+1.314\,W(t),\notag\\
 Z_3&=0.51J_*+8.16H+92F,\qquad c_Y=\max\{0.283Y+0.75\cdot21.35,21.777001\},\notag\\
 \mathcal A&=c_Y Z_1+0.8Y Z_2+21.35Z_3 .\label{combined}
\end{align}
\end{definition}

\begin{lemma}[The combined cost is small on average]\label{lem:averages}
Define $A(Y)=\max\{A_1(Y),A_2(Y),A_3(Y)\}$ by the three formulas below. Then $\int\mathbb E_s\mathcal A\,dt\le A(Y)D$.
\end{lemma}
\begin{proof}
We bound the three parts separately, in terms of $I_1,I_2$ and $D-I$.

For $Z_1$, inequality~\eqref{total} and the two separate bounds in~\eqref{joint} give
\[
 122\int F\,dt+470V\le592\bigl(2(D-I)-S_0\bigr)\le1184(D-I).
\]
Hence
$\int\mathbb E_sZ_1\dd\le2940I_1+2830I_2+1184(D-I)$.

For $Z_2$ use Lemma~\ref{time}. The coefficients on $I_1,I_2$ are $1.314(16,120)\le(21.03,157.68)$ componentwise. The other terms are at most $(150+27\cdot1.314)\int F\,dt+(448+18\cdot1.314)V+448S_0$. For clarity, write $a_F=150+27\cdot1.314$ and $a_V=448+18\cdot1.314$. By~\eqref{joint} their contribution is bounded by
\begin{align*}
 a_F\int F\,dt+a_V V+448S_0
 &\le2(a_F+a_V)(D-I)+(448-a_F-a_V)S_0\\
 &\le2(598+45\cdot1.314)(D-I)\le1315(D-I).
\end{align*}
The second inequality uses $S_0\ge0$ and $448-a_F-a_V<0$. No estimate of the form $V+\int F\,dt\le2(D-I)$ is used.
Hence $\int Z_2\dd\le21.03I_1+157.68I_2+1315(D-I)$.

For $Z_3$ use \eqref{boundary} with $h=3/4$. Both $V$ and $\int F\dd$ are at most $2(D-I)$ by \eqref{joint}. Hence
\begin{align*}
 \int\mathbb E_sZ_3\dd
 &\le 8.16 I+\frac{0.51\cdot18.7}{3/4}V+92\int F\dd\\
 &\le 8.16 I+2\left(\frac{0.51\cdot18.7}{3/4}+92\right)(D-I)
 \le9I+212(D-I).
\end{align*}

The three inequalities are summarized by the coefficient table below. Each
row bounds $\int\mathbb E_s Z_j\,dt$ (the expectation is redundant for $Z_2$)
by the indicated linear combination of the three nonnegative budgets.
\[
\begin{array}{c|rrr}
 & I_1&I_2&D-I\\\hline
Z_1&2940&2830&1184\\
Z_2&21.03&157.68&1315\\
Z_3&9&9&212
\end{array}
\]
Multiplying by the weights of~\eqref{combined}, the coefficients of $I_1$, $I_2$ and $D-I$ in $\int\mathbb E_s\mathcal A\dd$ are at most
\begin{align*}
 A_1(Y)&=2940c_Y+0.8Y\cdot21.03+21.35\cdot9,\\
 A_2(Y)&=2830c_Y+0.8Y\cdot157.68+21.35\cdot9,\\
 A_3(Y)&=1184c_Y+0.8Y\cdot1315+21.35\cdot212 .
\end{align*}
Since $I_1,I_2,D-I$ are nonnegative and sum to $D$, taking $A(Y)=\max_j A_j(Y)$ proves the result. This is a convex function of $Y$ since $c_Y$ is convex and every coefficient multiplying it is positive.

\end{proof}

\begin{lemma}[A good pair of thresholds]\label{lem:goodthreshold}
There are $t\ge\delta_{\min}/1024$ and $s\in[1.75\,t,2.5\,t]$ with $N=N(t,s)>0$ and
\begin{equation}\label{small}
 \mathcal A\le L_Y X_0,\qquad L_Y=\frac{3.85 A(Y)}{522000}<0.69,\qquad X_0=N d^{-4/3}.
\end{equation}
Moreover $X_0>28000$.
\end{lemma}
\begin{proof}
By~\eqref{mass} with $h=3/4$ we have $\int\mathbb E_sN\dd\ge\mu_{3/4}M>0.524M$. Since $N\le2n(t)$ and $\int_0^{\delta_{\min}/1024}n(t)\dd\le M/1024$ by Lemma~\ref{lem:kruskal}, the part of that integral coming from $t<\delta_{\min}/1024$ is at most $2M/1024$, so the rest exceeds $0.522M$. Restrict to the remaining pairs with $N>0$. This removes zero $N$-mass and cannot increase the integral of the nonnegative cost $\mathcal A$. If every such pair had $\mathcal A>L_Y N d^{-4/3}$, integration would give a value above $0.522M L_Y d^{-4/3}=3.85\cdot10^{-6}A(Y)Md^{-4/3}$, contradicting Lemma~\ref{lem:averages}. Direct substitution gives $L_{17.6}<0.475812$ and $L_{49.79}<0.682581$, so convexity gives the claimed upper bound. Finally $\mathcal A\ge c_Y2800(1-\C)$ by~\eqref{choice} and~\eqref{rotcost}, giving $X_0>21.777001\cdot2800\cdot0.33/0.69>28000$.

\end{proof}

From now on $t$ and $s$ are this pair, and all counts refer to it.

\subsection{Keeping the two largest block sizes}
Start with Lemma~\ref{partition} at cap $2m$, then carry out the mixed splits of Subsection~\ref{sec:blocksize} until the label is constant. Form $\mathcal B$ and $O$ as in Subsection~\ref{sec:counting}. Test precisely the members of $\mathcal B$ of sizes $2m$ and $m$ for goodness. In particular, if splitting a mixed block of size $2m$ creates a positive constant-label child of size $m$, that child is tested. Costs of such splits are already included in $Z_1$ by Lemma~\ref{lem:choice}. For such a block $U$ write $2a=\abs U$, so that
\begin{equation}\label{scale}
 a\ge m/2>10^6,\qquad a\beta^2\ge\tfrac12\,17.6^{2/3}d^{2/9}>1743,
\end{equation}
by Lemma~\ref{lem:param}. Let $v_U$ and $s^*_U$ be the contributions to $V_t$ and $S_t$ of the pairs of leaves of $U$ with distinct colors, and $W_U$ the contribution of the cherries of $U$ to $W(t)$. Call a good block \emph{kept} if it satisfies the additional test
\begin{equation}\label{good}
 224(v_U+s^*_U)+0.657\,W_U\le a^{-1/2} .
\end{equation}

\begin{lemma}[Enough colors are kept]\label{lem:kept}
Let $N_g$ be the number of colors in kept blocks. Then
\begin{equation}\label{kept}
 N_g\ge N-O-(m/2)^{3/2}P_{<}-m^{3/2}Z_2 ,
\end{equation}
and $N_g>0.137\,N$. In particular at least three blocks are kept.
\end{lemma}
\begin{proof}
A positively labelled color fails to lie in a kept block only in one of four ways. It may be omitted or lie in a singleton block, and these cost $O$ in total. A block smaller than both tested sizes has $\abs U\le m/2$ by dyadicity, so $\abs U\le(m/2)^{3/2}\abs U^{-1/2}$. These blocks cost at most $(m/2)^{3/2}P_{<}$. It may lie in a block that fails the goodness test, and by~\eqref{lost} these cost at most $150m^{3/2}\sum_UF_U\le150m^{3/2}F$ colors. Finally it may lie in a block that is good but fails~\eqref{good}; such a block has $2a$ colors and its left side in~\eqref{good} exceeds $a^{-1/2}$, so the number of these colors is at most $2m^{3/2}$ times the sum of the left sides, which is at most $m^{3/2}(448(V_t+S_t)+1.314W(t))$. Adding the two last items gives at most $m^{3/2}Z_2$ and proves~\eqref{kept}.

All four cases in this count are disjoint categories of positively labelled colors. In the last two cases the blocks are disjoint, so a row of $R$, an unordered leaf pair, or a cherry is counted in at most one block for its respective cost. These are separate kinds of costs; the combined estimate does not require their underlying errors to be independent.

For the second statement, divide~\eqref{kept} by $N$ and use $m^{3/2}/N=Y/X_0$ and $P_{<}+O\le Z_1$ from~\eqref{cost}:
\[
 0.8\,\frac{N-N_g}N\le\frac{0.8\,O+0.8(m/2)^{3/2}P_{<}+0.8\,m^{3/2}Z_2}{N}
 \le\frac{c_YZ_1+0.8YZ_2}{X_0}\le\frac{\mathcal A}{X_0},
\]
because $0.8Y/2^{3/2}<c_Y$ and $0.8\,d^{-4/3}<c_Y$. By~\eqref{small} the right side is less than $0.69$, so $N-N_g<0.863N$ and $N_g>0.137N$. Since $N>28000\,d^{4/3}$ by Lemma~\ref{lem:goodthreshold} and a block holds at most $2m<30\,d^{8/9}$ colors, the kept colors fill more than three blocks.
\end{proof}

\paragraph{Weights leaving a label.}
Call a block \emph{retained} if it belongs to $\mathcal B$, including the blocks that are too small or failed a test, and call its colors retained as well; a kept block is in particular retained. Let $W_0$ be the total $A$-weight of the unordered pairs that join a retained color to an omitted one, or two retained blocks with different labels. A retained color belongs to a cherry with $\tau_i\le s$, so for two different labels a retained endpoint satisfies $\tau_i\le s<\delta_{ij}$ and the pair is counted by $J_*$. A retained color and a zero-labelled color necessarily have different labels, so their pair is also charged to $J_*$. Every other pair counted here meets one of the $O$ omitted positive colors. Hence, by~\eqref{bad},
\begin{equation}\label{leak}
 W_0\le J_*+2O+16(H+F).
\end{equation}

\subsection{A compressed energy inequality}
For this argument $P$ denotes the matrix with columns $e_U$ for $U\in\mathcal B$. Put $A_c=P^{\mathsf T}AP$ and $G_c=P^{\mathsf T}G$. The rows of $G_c$ are sums of forces. In $PZ$ each retained color takes the row of its block, and every other color takes value zero. Thus $A_c$ is a \emph{grounded} Laplacian. With $\omega_{UV}=-e_U^{\mathsf T}Ae_V$ for disjoint sets and $D_0$ the set of all unretained colors,
\[
 \tr(Z^{\mathsf T}A_cZ)=
 \sum_{U<V}\omega_{UV}\norm{Z_U-Z_V}^2+
 \sum_U\omega_{U D_0}\norm{Z_U}^2 .
\]
Here $U<V$ uses any fixed ordering. The row sum at $U$ is $\omega_{U D_0}$ and can be positive. Keeping this second sum is essential in the tree estimate below. In particular $A_c$ need not annihilate constants. It is positive semidefinite because it is a compression of $A$, even if no color is omitted and some constant vector is in its kernel. The left-hand force matrix is not generally the force matrix of a full tree. The next two lemmas use only the quadratic form and then compare the force matrices entrywise, without asserting an order of the Gram matrices in the positive-semidefinite sense.

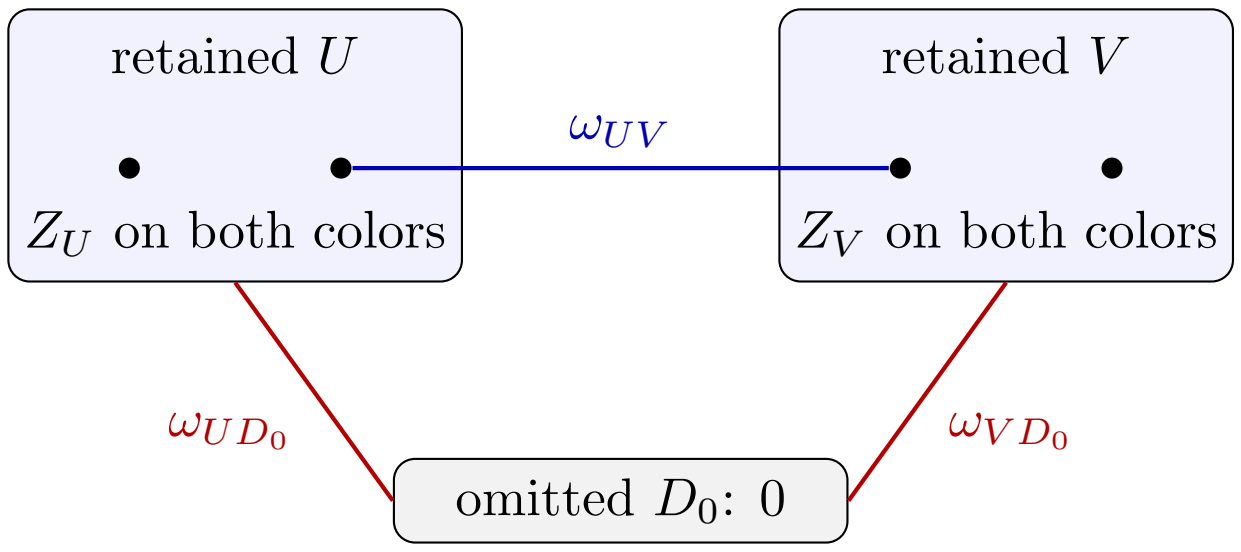
\begin{figure}[htbp]\centering
\begin{tikzpicture}[font=\small,>=Stealth]
\node[draw,rounded corners,minimum width=3cm,minimum height=1.8cm,fill=blue!5] (a) at (0,0) {};
\node[draw,rounded corners,minimum width=3cm,minimum height=1.8cm,fill=blue!5] (b) at (5.1,0) {};
\node at (0,.6) {retained $U$}; \node at (5.1,.6) {retained $V$};
\node[term] (a1) at (-.7,-.15) {}; \node[term] (a2) at (.7,-.15) {};
\node[term] (b1) at (4.4,-.15) {}; \node[term] (b2) at (5.8,-.15) {};
\node at (0,-.58) {$Z_U$ on both colors}; \node at (5.1,-.58) {$Z_V$ on both colors};
\draw[blue!70!black,thick] (a2)--node[above] {$\omega_{UV}$} (b1);
\node[draw,rounded corners,fill=gray!10,minimum width=3cm] (d) at (2.55,-2.35) {omitted $D_0$: $0$};
\draw[red!70!black,thick] (a.south)--node[below left] {$\omega_{UD_0}$} (d.west);
\draw[red!70!black,thick] (b.south)--node[below right] {$\omega_{VD_0}$} (d.east);
\end{tikzpicture}
\caption{Grounded compression. The blue connection contributes a difference of the two block values. The connections to the omitted colors remain in the energy as squared block values, because the omitted data are set to zero. Internal pairs of one block contribute zero.}\label{fig:groundedcompression}
\end{figure}

\begin{lemma}[Compressed energy inequality]\label{lem:comp}
Put $B_*=0.75P_*+1.02\,O+Z_3$. For every matrix $Z$ with one row for each retained block and as many columns as $G$,
\begin{equation}\label{comp}
 \abs{\tr(G_c^{\mathsf T}Z)}^2\le B_*\,\tr(Z^{\mathsf T}A_cZ).
\end{equation}
\end{lemma}
\begin{proof}
Write $G=(uA+R)Q$, which is the definition of the residual $R$ in~\eqref{resid} together with $G=BQ$, so that $G_c=P^{\mathsf T}(uA+R)Q$.

\emph{The residual term.} Pairing $(A^+)^{1/2}RQ$ with $A^{1/2}PZ$ in the Frobenius inner product gives
$\abs{\tr(Q^{\mathsf T}R^{\mathsf T}PZ)}\le\norm{(A^+)^{1/2}RQ}_F\norm{A^{1/2}PZ}_F\le\sqrt F\sqrt{\tr(Z^{\mathsf T}A_cZ)}$,
because $R\one=0$ and $\norm Q\le1$.

\emph{The main term.} Let $\Pi$ project onto the row space of $G_c$. Replace $Z$ by $Z\Pi$ throughout the pairing, since $G_c\Pi=G_c$ and $\norm{A_c^{1/2}Z\Pi}_F\le\norm{A_c^{1/2}Z}_F$. This pairs the main term with $Q\Pi$. In $Q\Pi$ the rows inside one retained block are equal: the difference modes of a perfect branch are eigenvectors of $K$ and of $B$ and are orthogonal to all the indicators, so $(Q_i-Q_j)G_c^{\mathsf T}=(e_i-e_j)^{\mathsf T}BP=0$ for $i,j$ in one block. More explicitly, $QG_c^{\mathsf T}=QQ^{\mathsf T}BP=JBP=BP$. All within-block difference vectors are orthogonal to its columns as just shown. Hence $Q_i-Q_j$ is orthogonal to the row space of $G_c$ and $(Q_i-Q_j)\Pi=0$. The common projected row on $U$ is $(e_U/\abs U)^{\mathsf T}Q\Pi$, whose norm is at most $\abs U^{-1/2}$ because $\norm{Q\Pi}\le1$. An omitted row is $e_i^{\mathsf T}Q\Pi$ and has norm at most one.

\emph{The energy of the projected $Q$.} In the Laplacian pairing with $PZ$ only the edges with at least one endpoint in a retained block matter. For two retained blocks the squared row difference is at most $1/\abs U+1/\abs V$, by applying the contraction to $e_U/\abs U-e_V/\abs V$; for an omitted endpoint use its own singleton indicator. Hence the energy is at most
\[
 \sum_{U\in\mathcal B}\frac{a_U}{\abs U}+W_0\le1.45\,P_*+64F+W_0 ,
\]
To see the first bound, a pair joining two retained blocks contributes at most its weight times the sum of the reciprocal block sizes. Each such reciprocal term is counted once in the appropriate $a_U/\abs U$. A pair from a retained block to an omitted color contributes at most its weight times $1/\abs U+1$; the extra unit is covered by $W_0$. Pairs within a block or entirely among omitted colors have zero test difference. The last inequality follows from~\eqref{volume} (every retained block is a genuine side) and $\sum_U r_U^2/a_U\le2F$ by~\eqref{cuts}.

\emph{Combination.} Apply Cauchy--Schwarz to the weighted differences and combine the two contributions by $(x+y)^2\le1.02x^2+51y^2$. The resulting multiplier of $\tr(Z^{\mathsf T}A_cZ)$ is at most
\[
 0.51\bigl(1.45P_*+64F+W_0\bigr)+51F\le0.75P_*+1.02\,O+Z_3=B_* ,
\]
where we used~\eqref{leak} and $0.51\cdot80+51=91.8<92$, the coefficient of $F$ in $Z_3$.
\end{proof}

\subsection{The tree through the tops}
Join the tops of the retained blocks by their minimal subtree in the original tree and suppress the vertices of degree two, adding the resistances along each suppressed path. By Lemma~\ref{lem:kept} there are at least three tops, and they are the leaves of the resulting full tree. Let $\widetilde G$ be its canonical force matrix.

\begin{lemma}[The forces may be replaced]\label{lem:replaceforces}
Inequality~\eqref{comp} remains true with $\widetilde G$ in place of $G_c$.
\end{lemma}
\begin{proof}
\emph{Step 1. Compare the two Gram matrices.}
Contract each retained branch to a leaf at its top, leaving the other leaves in place. The resulting forces on the retained leaves have Gram matrix $G_cG_c^{\mathsf T}$ by conservation of force at each fork. In this intermediate full tree let $d_0(U,V)$ count edges between retained leaves. Passing to their minimal subtree and suppressing degree-two vertices gives a new distance $d_1(U,V)\le d_0(U,V)$. These are combinatorial distances, independent of all resistances. For $U\ne V$,
\[
 (G_cG_c^{\mathsf T})_{UV}=-2^{1-d_0(U,V)}
 \ge -2^{1-d_1(U,V)}=(\widetilde G\widetilde G^{\mathsf T})_{UV}.
\]
Both diagonals are one. Figure~\ref{fig:forcechange} illustrates this entrywise comparison. The force vectors themselves can live in different spaces.

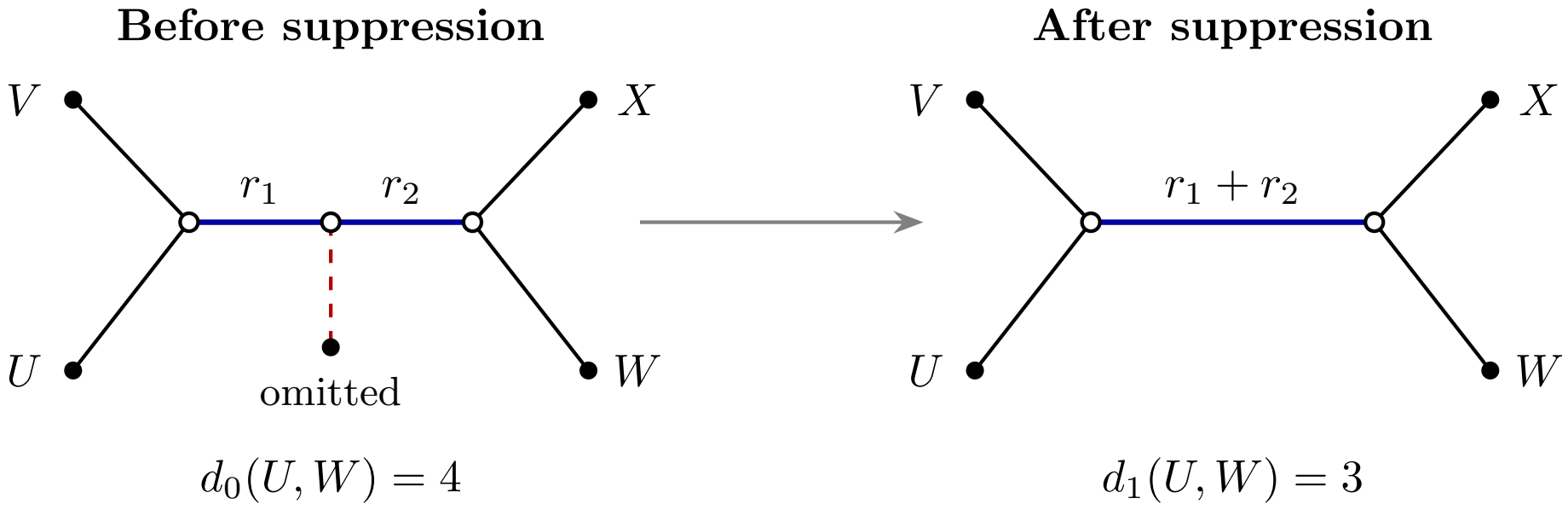
\begin{figure}[htbp]\centering
\begin{tikzpicture}[font=\small,thick]
\foreach \x/\name in {0/{Before suppression},7/{After suppression}}{
\begin{scope}[xshift=\x cm]
\node[font=\small\bfseries] at (0,2.65) {\name};
\draw (-2,0)--(-1.1,1.15)--(-2,2.1) (2,0)--(1.1,1.15)--(2,2.1);
\draw[blue!65!black,very thick] (-1.1,1.15)--(1.1,1.15);
\foreach \a/\b/\c in {-2/0/U,-2/2.1/V,2/0/W,2/2.1/X}{\node[term] at (\a,\b) {};\node at (1.19*\a,\b) {$\c$};}
\foreach \a in {-1.1,1.1}{\node[stp] at (\a,1.15) {};}
\end{scope}}
\draw[dashed,red!70!black] (0,1.15)--(0,.18);
\node[term,label=below:{\footnotesize omitted}] at (0,.18) {};
\node[stp] at (0,1.15) {};
\node[above] at (-.55,1.15) {$r_1$};\node[above] at (.55,1.15) {$r_2$};
\node[above] at (7,1.15) {$r_1+r_2$};
\draw[-{Stealth},gray] (2.4,1.15)--(4.6,1.15);
\node at (0,-.85) {$d_0(U,W)=4$};
\node at (7,-.85) {$d_1(U,W)=3$};
\end{tikzpicture}
\caption{The middle fork disappears when the omitted leaf is removed. The resistance between the two surviving forks is unchanged. The force inner product between $U$ and $W$ decreases from $-1/8$ to $-1/4$. The energy matrix $A_c$ remains fixed throughout the comparison.}\label{fig:forcechange}
\end{figure}

\emph{Step 2. Choose a nonnegative pairing.}
For $\eta>0$ write $H_\eta=A_c+\eta I$ and $M_\eta=H_\eta^{-1}$. Since $A_c=P^{\mathsf T}AP\succeq0$, the inverse exists and is symmetric positive definite. The weights $\omega_{UV},\omega_{UD_0}$ are nonnegative because the blocks and the omitted set are disjoint. These three facts also cover the case in which there are no omitted colors and $A_c$ is singular. If $H_\eta x\ge0$ entrywise, a negative minimum $x_U$ would give
\[
 (H_\eta x)_U=(\eta+\omega_{U D_0})x_U+
 \sum_{V\ne U}\omega_{UV}(x_U-x_V)<0 .
\]
Applying this to each column of the inverse proves $M_\eta\ge0$ entrywise. Consequently
\[
 \tr(\widetilde G^{\mathsf T}M_\eta\widetilde G)
 \le\tr(G_c^{\mathsf T}M_\eta G_c)=:p_\eta .
\]
Indeed, for symmetric matrices the difference of the two traces is
\[
 \sum_{U,V}(M_\eta)_{UV}\bigl[(G_cG_c^{\mathsf T})_{UV}-(\widetilde G\widetilde G^{\mathsf T})_{UV}\bigr]\ge0.
\]
The diagonal terms vanish and the other terms are nonnegative by Step~1 and the minimum principle. This argument compares Gram matrices of row vectors of possibly different dimensions, so no identification of their ambient spaces is needed.

\emph{Step 3. Return to arbitrary test matrices.}
Use $Z=M_\eta G_c$ in \eqref{comp}. Then
\[
 p_\eta^2\le B_*\tr(Z^{\mathsf T}A_cZ)
 \le B_*\tr(Z^{\mathsf T}H_\eta Z)=B_*p_\eta .
\]
Hence $0\le p_\eta\le B_*$. Now take any $Z$ with the same dimensions as $\widetilde G$. Frobenius Cauchy--Schwarz gives
\[
 \abs{\tr(\widetilde G^{\mathsf T}Z)}^2
 \le\norm{H_\eta^{-1/2}\widetilde G}_F^2\norm{H_\eta^{1/2}Z}_F^2
 \le B_*\bigl(\tr(Z^{\mathsf T}A_cZ)+\eta\norm Z_F^2\bigr).
\]
Let $\eta$ tend to zero with $Z$ fixed. The right-hand side tends to $B_*\tr(Z^{\mathsf T}A_cZ)$, which proves the assertion even when $A_c$ has a kernel. No convergence of the inverse matrices is required. In particular this conclusion establishes that every zero-energy test has zero work for the replacement forces.
\end{proof}

\begin{lemma}[The tree is short]\label{lem:short}
Write $\ell_e$ for the resistance of a compressed edge divided by $t$, put $h_e=\min(\ell_e,\beta)$ and $T_*=\sum_eh_e$. Then $T_*\le2.56\,B_*$.
\end{lemma}
\begin{proof}
\emph{A bounded test map.} Root the compressed tree at an internal vertex and give it the value $Z=0$. For an edge $e$ from a parent to a child let $\Phi^*_e$ be the total canonical force of the leaves below $e$, a unit vector, and define
\[
 Z_{\rm child}=\Bigl(1-\frac{h_e}{256\beta}\Bigr)Z_{\rm parent}+h_e\Phi^*_e .
\]
If $e'$ is the ancestor edge $j$ steps above $e$, then $\ip{\Phi^*_{e'}}{\Phi^*_e}=2^{-j}$, by rooting the canonical construction at $e'$. Since $Z_{\rm parent}$ is a combination of the vectors $\Phi^*_{e'}$ over the ancestors $e'$ with coefficients in $[0,h_{e'}]\subseteq[0,\beta]$,
\[
 0\le\ip{Z_{\rm parent}}{\Phi^*_e}\le\sum_{j\ge1}\beta2^{-j}=\beta .
\]
Writing $\kappa=h_e/(256\beta)\le1/256$ and using $h_e\le\beta$,
\[
 \abs{Z_{\rm child}}^2=(1-\kappa)^2\abs{Z_{\rm parent}}^2+2(1-\kappa)h_e\ip{Z_{\rm parent}}{\Phi^*_e}+h_e^2
 \le(1-\kappa)\abs{Z_{\rm parent}}^2+3h_e\beta .
\]
By induction $\abs Z^2\le768\beta^2$ everywhere: if $\abs{Z_{\rm parent}}^2\le768\beta^2$, the right side is at most $768\beta^2-3h_e\beta+3h_e\beta=768\beta^2$.

\emph{Work and energy of the test map.} The increment along $e$ is $h_e(\Phi^*_e-Z_{\rm parent}/(256\beta))$. Its inner product with $\Phi^*_e$ is at least $h_e(1-1/256)$, and its squared length is at most $h_e^2(1+768/256^2)$, by the two displays above. Summation by parts gives the leaf work
\[
 \tr(\widetilde G^{\mathsf T}Z)=\sum_eh_e\ip{\Phi^*_e}{\Phi^*_e-Z_{\rm parent}/(256\beta)}\ge\frac{255}{256}T_* .
\]
\emph{Claim (two boundary data sets).} For the above map $Z$, there exist leaf data $X$ and $X^0$ agreeing on retained leaves, with $X^0$ zero on omitted leaves, such that $\E(X)\le(1+768/256^2)T_*/t$ and the same-label retained part of the compressed form at $Z$ is at most $\tfrac52t\E(X)$.\par\emph{Proof of the claim.}
For a compressed edge $e$, the resistances on its original path sum to $t\ell_e$. Interpolate with increments proportional to these resistances. An edge of resistance $r$ on the path then contributes $r\norm{\Delta Z_e}^2/(t\ell_e)^2$, where $\Delta Z_e$ is the entire increment. Summing on the path gives
\[
 \frac{\norm{\Delta Z_e}^2}{t\ell_e}
 \le (1+768/256^2)\frac{h_e^2}{t\ell_e}
 \le (1+768/256^2)\frac{h_e}{t}.
\]
Extend constantly from each attachment vertex to every hanging branch, including the retained blocks. The minimal subtree connecting retained tops cannot enter the interior of a retained block, since the other retained tops lie outside it. Thus every leaf of a retained block receives its top value $Z_U$. Each original edge outside the joining subtree has zero increment, and each original edge on that subtree belongs to exactly one compressed path. The resistances on every compressed path are positive, including paths that have zero realized length. Write $X$ for the resulting leaf data. By minimization over extensions,
\[
 \E(X)\le(1+768/256^2)T_*/t.
\]

The compressed form uses different leaf data $X^0$. These equal $Z_U$ on each retained block $U$ and zero at all omitted leaves. The data $X$ and $X^0$ agree on retained leaves only. Let $\mathcal S$ consist of unordered pairs of leaves in different retained blocks with the same label. For these pairs $\delta_{ij}\le 5t/2$. By Lemma~\ref{lem:cond},
\begin{align*}
 \sum_{\{i,j\}\in\mathcal S} c_{ij}\delta_{ij}\norm{X_i^0-X_j^0}^2
 &\le \tfrac52 t\sum_{\{i,j\}\in\mathcal S}c_{ij}\norm{X_i-X_j}^2\\
 &\le\tfrac52 t\,\E(X)<2.53T_* .
\end{align*}
The first inequality uses agreement on the retained leaves and $\delta_{ij}\le5t/2$; the second adds nonnegative terms of the energy of $X$, not of $X^0$. This proves the claim. No upper bound on $\E(X^0)$ is needed.

Every remaining nonzero term of the compressed form joins different retained labels or a retained color to an omitted one. Their total weight is at most $W_0$. Using $X^0$ again, each squared difference is at most $(2\sqrt{768}\beta)^2=3072\beta^2$. Hence, by Lemma~\ref{lem:replaceforces},
\[
 \Bigl(\frac{255}{256}\Bigr)^2T_*^2\le B_*\bigl(2.53\,T_*+3072\beta^2W_0\bigr).
\]

\emph{Conclusion.} There is at least one retained block by Lemma~\ref{lem:kept}, so $P_*>0$ and $B_*>0$. Suppose $T_*>2.56B_*$. From~\eqref{leak} and the definition of $Z_3$ we get $0.51W_0\le0.51J_*+1.02O+8.16H+8.16F\le B_*$, so $W_0\le B_*/0.51<2.56B_*<T_*$. Dividing the last display by $B_*T_*$ would give
\[
 2.56\Bigl(\frac{255}{256}\Bigr)^2\le2.53+3072\beta^2 ,
\]
that is $2.5400\le2.5301$, since $\beta\le1/10000$. This is false, so $T_*\le2.56B_*$.
\end{proof}

\subsection{Covering the tops by balls}
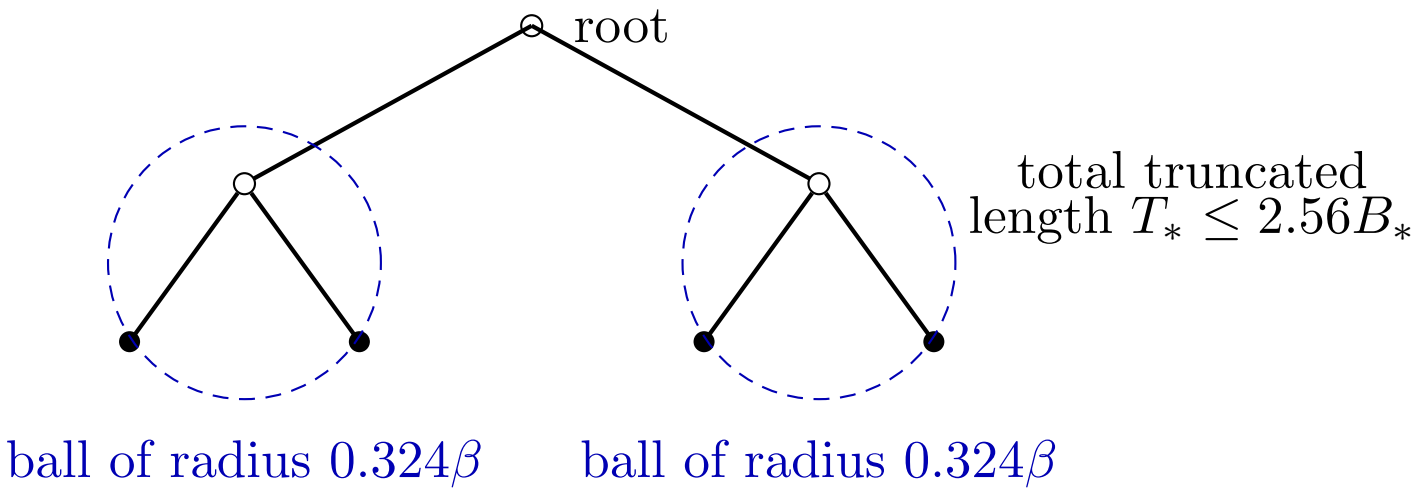
\begin{figure}[htbp]\centering
\begin{tikzpicture}[scale=0.95]
 \coordinate (r) at (0,2.6);
 \node[stp] at (r) {};
 \draw[thick] (r)--(-2.0,1.5); \draw[thick] (r)--(2.0,1.5);
 \node[stp] (a) at (-2.0,1.5) {}; \node[stp] (b) at (2.0,1.5) {};
 \draw[thick] (a)--(-2.8,0.4); \draw[thick] (a)--(-1.2,0.4);
 \draw[thick] (b)--(1.2,0.4); \draw[thick] (b)--(2.8,0.4);
 \foreach \x in {-2.8,-1.2,1.2,2.8}{\node[term] at (\x,0.4) {};}
 \draw[densely dashed,blue!70!black] (-2.0,0.95) circle (0.95);
 \draw[densely dashed,blue!70!black] (2.0,0.95) circle (0.95);
 \node[blue!70!black] at (-2.0,-0.45) {\small ball of radius $0.324\beta$};
 \node[blue!70!black] at (2.0,-0.45) {\small ball of radius $0.324\beta$};
 \node[right] at (0.15,2.6) {\small root};
 \node at (4.6,1.6) {\small total truncated};
 \node at (4.6,1.25) {\small length $T_*\le2.56B_*$};
\end{tikzpicture}
\caption{Covering the tops (black dots) in the compressed tree, measured with the truncated lengths $h_e$. A deepest remaining top is moved toward the root by the radius; the ball there covers all tops of that subtree, which is then pruned, and the pruning removes at least the radius from the total length. Hence $1+T_*/(0.324\beta)$ balls suffice.}\label{fig:covering}
\end{figure}

\begin{lemma}[Few groups]\label{lem:groups}
For the remaining count write $k=\lceil2.7d\rceil\le2.701d$, distinct from the earlier threshold count $k(t)$. After dividing the realized coordinates by $t$, the tops of the retained blocks can be covered by $G_*\le1+T_*/(0.324\beta)$ Euclidean balls of radius $0.324\beta$, and
\begin{equation}\label{groups}
 \frac{kG_*}N\le\frac{k}N+21.35\Bigl(\frac{0.266}Y+\frac{0.75P_{<}+1.02\,O+Z_3}{X_0}\Bigr).
\end{equation}
\end{lemma}
\begin{proof}
\emph{The covering.} Work first in the tree metric given by the truncated lengths $h_e$. Take a deepest remaining top and move toward the root by the distance $0.324\beta$; the ball of that radius around the resulting point contains every top of the subtree below it. Prune that subtree; the pruning removes at least $0.324\beta$ of length. Repeating, and using the root once when the remaining depth is below the radius, we need at most $1+T_*/(0.324\beta)$ balls.

For the covering algorithm, choose a leaf of maximal remaining distance from the root. If that distance is greater than the covering radius, the point at that radius toward the root cuts off a subtree of depth at most the radius: all descendants have depth from the original root at most that of the selected leaf. The removed segment to that leaf has precisely the radius as length. The resulting rooted remainder is again a tree. Pruned segments have disjoint interiors, so the cost bound does not count any length twice.

If a center falls inside an edge that was shortened, that is, with $\ell_e>\beta=h_e$, then it can reach tops through one endpoint only, so we may move it to that endpoint, which only decreases the relevant distances. Afterwards no path inside a ball to a covered top traverses a shortened edge, so on those paths the truncated length agrees with $\ell_e$, and linear interpolation along the original paths shows that the same radius works for the original positions, in units of $t$.

\emph{The count.} By Lemma~\ref{lem:short}, $T_*/(0.324\beta)\le2.56B_*/(0.324\beta)$, so
\[
 kG_*\le k+\frac{2.701\cdot2.56}{0.324}\cdot\frac d\beta\,B_*\le k+21.35\,d^{4/3}B_* ,
\]
since $d/\beta=d^{4/3}$ and $2.701\cdot2.56/0.324<21.35$. Divide by $N$ and use $X_0=Nd^{-4/3}$ and, from~\eqref{cost}, $P_*\le N/(2m)^{3/2}+P_{<}$, which gives $0.75P_*/X_0\le0.75/(2^{3/2}Y)+0.75P_{<}/X_0$ and $0.75/2^{3/2}<0.266$.
\end{proof}

\section{Representatives near a common center}\label{sec:geometry}
The previous section produced groups of kept blocks whose tops lie in a ball of radius $0.324\beta$. The purpose of this section is to choose, in almost every color of a kept block, one terminal that lies close to the center of the ball, in the precise sense of~\eqref{target}. These terminals are the representatives used in Section~\ref{sec:cubic}.

\paragraph{Plan.} All distances in this section are measured in units of $t$. Fix a kept block $U$ of size $2a$. The difficulty is that a color is a set of terminals, not a point, and that the blocks of a group are different blocks, so nothing forces a \emph{single} terminal of a color to be near the center. We proceed in four steps.
\begin{enumerate}
\item We introduce three probability laws on the leaves of $U$: the exit law $\pi$, its conditional law inside one color, and a clipped law $\nu$ supported on a prescribed set of at least one fifth of the colors (Subsection~\ref{sec:threelaws}). The clipping is what lets us argue about an arbitrary large set of colors without a lower bound on the individual probabilities.
\item We show that the $\pi$-mean of the terminals is close to the top of the block, hence close to the center of the group (Lemma~\ref{lem:exitmean}).
\item We bound the \emph{excess}, the mean amount by which the squared distance of two terminals of different colors exceeds the squared first merge distance of the first one (Lemma~\ref{lem:excess}). This is where the conductance estimate~\eqref{pi} and the tests~\eqref{good} enter.
\item Pairs of terminals of the \emph{same} color are not controlled by the excess. We bound their contribution separately (Lemma~\ref{lem:diagonal}) and then combine everything into the selection statement (Proposition~\ref{prop:select}).
\end{enumerate}

Throughout, for colors $i,j$ of $U$ we write
\[
 d_{ij}=\delta_{ij}/t,\qquad T_i=\tau_i/t,\qquad s_i=\sigma_i/t,\qquad R_i=s_i^2 ,
\]
so that $s_i$ is the normalized distance at which the color $i$ first merges with another color and $T_i$ the one at which its cherry closes. Every bottom cherry lies in $U$, and $1\le s_i\le T_i\le5/2$.

\subsection{Three laws on the leaves of a block}\label{sec:threelaws}
Recall from Subsection~\ref{sec:halves} that each half $L$ of $U$ carries the exit probabilities $\lambda_\alpha$ of its leaves, with $\sum_{\alpha\in L}\lambda_\alpha=1$, that $\lambda_i$ denotes the total probability of the color $i$, and that $x_i=b_i/\bar b$ are the normalized weights of~\eqref{exit}.

\begin{lemma}[The weights of a half]\label{lem:weights}
For each half $L$ of a kept block with $a>10^6$ as in \eqref{scale},
\begin{equation}\label{weights}
 \sum_{i\in L}(x_i-1)^2\le\frac a{16},\qquad
 \sum_{i\in L}\lambda_i^2\le\frac{3.5}a,\qquad
 \max_{i\in L}\lambda_i\le\frac{0.63}{\sqrt a} .
\end{equation}
\end{lemma}
\begin{proof}
The mean of the $x_i$ over the $a$ colors of $L$ is one, by the definition $x_i=b_i/\bar b$.

\emph{First bound.} By~\eqref{exit} and the goodness test $\eta_L\le0.148$,
\[
 \frac1a\sum_{i\in L}(x_i-1)^2\le\frac{\eta_L^2}{3/8-\eta_L^2}\le\frac{0.148^2}{3/8-0.148^2}<\frac1{16} .
\]

\emph{Third bound.} From the first bound, $(x_i-1)^2\le a/16$ for every single $i$, so $x_i\le1+\sqrt a/4$. By the second part of~\eqref{exit},
\[
 \lambda_i\le\frac{2.5x_i}a\le\frac{2.5}a+\frac{0.625}{\sqrt a}\le\frac{0.63}{\sqrt a},
\]
because $2.5/a\le0.005/\sqrt a$ for $a\ge250000$, and $a>10^6$ by~\eqref{scale}.

\emph{Second bound.} Put $p_i=a\lambda_i$ and $z=a^{-1}\sum_{i\in L}p_i^2$. Both $p_i$ and $x_i$ have mean one on $L$, since $\sum_{i\in L}\lambda_i=1$ and $\abs L=a$. From $p_i\le2.5x_i$, which is~\eqref{exit} again, and $\sum_{i\in L}(x_i-1)=0$,
\[
 \sum_ip_i^2\le2.5\sum_ip_ix_i=2.5\sum_ip_i\bigl(1+(x_i-1)\bigr)
 =2.5\Bigl(a+\sum_i(p_i-1)(x_i-1)\Bigr).
\]
By Cauchy--Schwarz, the first bound and $\sum_i(p_i-1)^2=a(z-1)$,
\[
 \frac1a\sum_i(p_i-1)(x_i-1)\le\frac1a\sqrt{a(z-1)}\sqrt{\frac a{16}}=\frac{\sqrt{z-1}}4 ,
\]
so $z\le g(z):=2.5\bigl(1+\sqrt{z-1}/4\bigr)$. Now $g(3.5)=2.5(1+\sqrt{2.5}/4)<3.489<3.5$ and $g'(z)=2.5/(8\sqrt{z-1})<1$ for $z\ge3.5$, so $g(z)<z$ for all $z\ge3.5$. Hence $z<3.5$, and $\sum_i\lambda_i^2=z/a\le3.5/a$.
\end{proof}

\begin{definition}[The three laws]\label{def:threelaws}
Let $U$ be a kept block with halves $L_1,L_2$ and top $y_U$. Assign each retained block to one covering ball containing its top, using a fixed order to break ties. Blocks assigned to the same ball form a group.
\begin{enumerate}
\item The \emph{exit law} $\pi$ on the leaves of $U$ is obtained by grounding all leaves of $U$, disconnecting the exterior, and putting the voltage $1/h$ at the top, where $h$ is the total downward conductance at the top; $\pi(\alpha)$ is the current that leaves at the leaf $\alpha$, and the total current is one. We write $\pi_i=\sum_{\alpha\in i}\pi(\alpha)$ for the mass of the color $i$.
\item The \emph{conditional law in the color $i$} is $\pi(\,\cdot\mid i)$, that is, $\pi(\alpha)/\pi_i$ for the leaves $\alpha$ of the color $i$. It coincides with the conditional law of the exit law of the half that contains $i$.
\item Let $\mathcal J$ be a set of at least $0.4a$ colors of $U$. Put $q_i=\min(x_i,1)$ for $i\in \mathcal J$ and $q_i=0$ otherwise, and $Q_0=\sum_iq_i$. The \emph{clipped law} $\nu=\nu_{\mathcal J}$ gives the color $i$ the mass $\nu_i=q_i/Q_0$ and, inside a color, uses the conditional law of $\pi$.
\end{enumerate}
\end{definition}

Every probability here is defined on the finite set of original leaves, not on the abstract contracted vertices. Because all resistances are positive and the network is a connected tree, each leaf receives a positive fraction of the injected current. Thus every conditional law on a color is well-defined even when the current fraction in its half is very small. For the clipped law the normalizing constant is strictly positive because $x_i>0$ for every color and $\mathcal J$ is nonempty.

The law $\pi$ factorizes over the halves: if $\theta_1,\theta_2$ are the fractions of the current that enter $L_1$ and $L_2$, then $\pi(\alpha)=\theta_j\lambda_\alpha$ for $\alpha\in L_j$, by linearity of the grounded network on that half. In detail, eliminating its internal vertices except its top gives conductances $h_\alpha$ from the top to its leaves. At any top voltage the current fractions are $h_\alpha/\sum_\gamma h_\gamma$. Eliminating that top against an external connection gives exactly these same fractions in the cross conductances, by the star--mesh formula. Since $\theta_1+\theta_2=1$ and $\theta_1^2+\theta_2^2\le1$, Lemma~\ref{lem:weights} gives
\begin{equation}\label{pimax}
 \max_i\pi_i\le\frac{0.63}{\sqrt a}<0.001,\qquad
 \sum_i\pi_i^2\le\frac{3.5}a ,
\end{equation}
where the first inequality uses $a>10^6$.

\begin{lemma}[The clipped law]\label{lem:clipped}
With the notation of Definition~\ref{def:threelaws}(3), $Q_0\ge a/5$ and
\begin{equation}\label{clipped}
 \max_i\nu_i\le\frac5a,\qquad \nu_i\le12.5\lambda_i,\qquad \nu(\alpha)\le12.5\lambda_\alpha .
\end{equation}
\end{lemma}
\begin{proof}
Let $l=|\mathcal J|\ge0.4a$ and $H'=\{i\in\mathcal J:x_i<1\}$, $h'=|H'|$. Over both halves the vector $(1-x_i)_i$ sums to zero and its squared norm is at most $a/8$. Subtracting the mean of the indicator of $H'$ and using Cauchy--Schwarz gives
\[
 l-Q_0=\sum_{i\in H'}(1-x_i)\le\sqrt{(a/8)h'(1-h'/(2a))}.
\]
The function $h'\mapsto h'(1-h'/(2a))$ has maximum $a/2$ at $h'=a$. If $l\ge a$, the loss is therefore at most $a/4$, giving $Q_0\ge3a/4$. For $l<a$, use $h'\le l$ and monotonicity up to $a$. With $z=l/a\in[0.4,1]$, we have $(z-0.2)^2-z(1-z/2)/8=(z-0.4)(1.0625z-0.1)\ge0$. Hence $Q_0\ge0.2a$. This gives $\nu_i\le5/a$ and $\nu_i\le5x_i/a\le12.5\lambda_i$ by~\eqref{exit}. For a leaf $\alpha$ of color $i$, both laws use the same distribution conditional on $i$. In particular
\[
 \nu(\alpha)=\nu_i\,\frac{\lambda_\alpha}{\lambda_i}
 \le 12.5\lambda_\alpha .
\]
All $\lambda_i$ are positive by Lemma~\ref{lem:cond}. The bound is independent of how little current enters either half.

\end{proof}

\subsection{The exit mean and the top}
\begin{lemma}[The mean is near the top]\label{lem:exitmean}
Let $U$ be a kept block with top at the normalized position $y_U$, let $\mu$ be the mean normalized position of a leaf drawn from $\pi$, and let $y$ be the center of the group to which $U$ is assigned. Then
\begin{equation}\label{root}
 \abs{\mu-y_U}\le\bigl(1/h+\zeta\abs{E(T)}\bigr)/t\le0.069\,\beta,
\end{equation}
and consequently
\begin{equation}\label{centerdist}
 \abs{y-\mu}\le(0.324+0.069)\beta=0.393\,\beta .
\end{equation}
\end{lemma}
\begin{proof}
\emph{Balance at zero-length edges.}
For each oriented edge $vw$ we need a vector $n_{vw}$ with
\[
 n_{wv}=-n_{vw},\qquad \norm{n_{vw}}\le1,\qquad
 x_w-x_v=\ell(vw)n_{vw},\qquad \sum_{w\sim v} n_{vw}=0
 \quad\text{at every fork }v .
\]
These are vectors in the realization space $\R^d$, distinct from the canonical forces of Section~\ref{sec:spectral}. Use the ordinary unit directions on all positive edges. They balance at the original Steiner points by Proposition~\ref{prop:structure}. We check both modifications of Lemma~\ref{lem:fullreal}.

\begin{itemize}
\item At a terminal of degree two let $a_1,a_2$ be the outgoing unit directions. Assign $-(a_1+a_2)$ to the new zero edge from the fork to the terminal. Its squared norm is $2+2\ip{a_1}{a_2}\le1$ by the angle bound in Step~3 of Proposition~\ref{prop:structure}.
\item At a terminal of degree three the outgoing directions satisfy $a_1+a_2+a_3=0$. If the first new fork carries $a_1,a_2$, assign $a_3$ to the zero edge from it to the second fork. At the second fork the incoming edge, read outwards, contributes $-a_3$, cancelling the third original edge. Assign zero to the final edge to the terminal.
\end{itemize}
These choices change no positive edge and agree at both ends of every new edge. Thus all fork balances hold simultaneously.

\emph{Averaging the paths.} Inject a unit current at the top of $U$ and ground the leaves; let $p_e$ be the current through the edge $e$, which is exactly the $\pi$-probability of the leaves below $e$. Averaging the displacement along the path from the top to a leaf gives
\[
 t(\mu-y_U)=\sum_ep_e\ell_en_e ,
\]
the sum running over the edges of $U$ oriented from the parent to the child, where $\ell_e$ is the length of $e$. Replacing $\ell_e$ by the resistance $r_e=\ell_e+\zeta$ changes the right side by at most $\zeta\abs{E(T)}$ in norm. Now $p_er_e$ is the voltage drop across $e$, so, writing $V_w$ for the voltage at the vertex $w$,
\[
 \sum_ep_er_en_e=\sum_e(V_{\text{parent}}-V_{\text{child}})n_e=\sum_wV_w\!\!\sum_{e\ni w}\!\pm n_e ,
\]
and the internal sums vanish by balance except at the top. Grounded leaves have zero voltage. At the top the two outgoing directions sum to the negative of the direction towards the exterior, of norm at most one. Thus the surviving term has norm at most $1/h$.

\emph{The numbers.} At the end of the proof of~\eqref{pi} we saw that the total downward conductance at the top is at least $4\sqrt a/(\chi t)$ with $\chi=11.5$, so $1/(th)\le\chi/(4\sqrt a)=2.875/\sqrt a$. By~\eqref{scale} we have $a\beta^2\ge1743$, hence
\[
 \frac{2.875}{\sqrt a}=\frac{2.875\,\beta}{\sqrt{a\beta^2}}\le\frac{2.875}{\sqrt{1743}}\beta<0.0689\,\beta .
\]
The regularization contributes at most $\zeta\abs{E(T)}/t\le2^{-100}d^{-2}\delta_{\min}/t\le2^{-90}d^{-2}$, because $t\ge\delta_{\min}/1024$; this is far below $0.0001\beta$. Adding the two gives~\eqref{root}. Finally $y$ is the center of a ball of radius $0.324\beta$ that contains $y_U$, so~\eqref{centerdist} follows from the triangle inequality.
\end{proof}

\subsection{The oriented excess}
\begin{definition}[Oriented excess]\label{def:excess}
For an ordered pair $(P,Q)$ of laws on the leaves of $U$, draw independent leaves with positions $X,X'$ and colors $i,j$ from $P$ and $Q$ respectively, and put
\[
 E(P,Q)=\mathbb E_{P,Q}\bigl[\one_{i\ne j}\bigl(\abs{X-X'}^2-R_i\bigr)\bigr].
\]
\end{definition}
On distinct colors $\abs{X-X'}\ge d_{ij}\ge\max(s_i,s_j)$, so the integrand is nonnegative and $E(P,Q)\ge0$. Note that only the color of the \emph{first} sample enters the subtracted term.

\begin{lemma}[The excess is small in a kept block]\label{lem:excess}
For a kept block $U$ and for $(P,Q)$ equal to $(\pi,\pi)$, $(\nu,\pi)$ or $(\pi,\nu)$,
\begin{equation}\label{excess}
 E(P,Q)\le\frac{24}a .
\end{equation}
\end{lemma}
\begin{proof}
Put $J_0=1$ for $(\pi,\pi)$ and $J_0=12.5$ for the two mixed pairs; by~\eqref{clipped} we then have $P(\alpha)Q(\gamma)\le J_0\lambda_\alpha\lambda_\gamma$ for all leaves. By~\eqref{pi}, $\lambda_\alpha\lambda_\gamma\le\chi t\,c_{\alpha\gamma}/\sqrt a$ with $\chi=11.5$, so
\begin{equation}\label{eq:PQc}
 P(\alpha)Q(\gamma)\le\frac{11.5\,J_0\,t\,c_{\alpha\gamma}}{\sqrt a}\qquad(\alpha\ne\gamma).
\end{equation}
Split the integrand on distinct colors into three parts, using $s_i\le T_i\le5/2$ and $d_{ij}\le5/2$:
\[
 \abs{X-X'}^2-R_i=\bigl(\abs{X-X'}^2-d_{ij}^2\bigr)+\bigl(d_{ij}^2-s_i^2\bigr),
 \qquad d_{ij}^2-s_i^2\le5\bigl(d_{ij}-s_i\bigr)\le5(d_{ij}-T_i)_++5(T_i-s_i).
\]

\emph{First part.} By~\eqref{eq:PQc} and the definition of $s^*_U$ as the contribution of pairs of distinct colors of $U$ to $S_t$,
\[
 \mathbb E\bigl[\one_{i\ne j}(\abs{X-X'}^2-d_{ij}^2)\bigr]
 \le\frac{11.5J_0t}{\sqrt a}\sum_{\substack{\alpha,\gamma\in U\\ C_t(\alpha)\ne C_t(\gamma)}}c_{\alpha\gamma}\frac{\Delta_{\alpha\gamma}}{t^2}
 \le\frac{23\,J_0\,s^*_U}{\sqrt a},
\]
the factor two allowing both orientations of each unordered pair.

\emph{Second part.} The cherry-axis argument used for the second inequality of~\eqref{boundary} charges at least $(2-\sqrt3)c_{\alpha\gamma}t(d_{ij}-T_i)_+$ to $V_t$, so the same computation with $23/(2-\sqrt3)<85.84$ gives
$\mathbb E[\one_{i\ne j}(d_{ij}-T_i)_+]\le85.84\,J_0v_U/\sqrt a$.

\emph{Third part.} For each bottom cherry $e=\{i,j\}$ the sum $(T_i-s_i)+(T_j-s_j)$ is at most twice $T_i$ times its relative duration, and $T_i\le5/2$, so $\sum_i(T_i-s_i)\le5W_U$. Since $\max_iP_i\le0.63/\sqrt a$ for either law by~\eqref{pimax} and~\eqref{clipped},
$\mathbb E[T_i-s_i]\le(0.63/\sqrt a)\cdot5W_U$.

\emph{Together.} Multiplying the second and third parts by $5$ and adding,
\[
 E(P,Q)\le\frac{23J_0s^*_U+429.2J_0v_U+15.75\,W_U}{\sqrt a}
 \le\frac{287.5\,s^*_U+5365\,v_U+15.75\,W_U}{\sqrt a},
\]
using $J_0\le12.5$. Finally $5365/224<24$ and $15.75/0.657<24$, so the numerator is at most $24\bigl(224(v_U+s^*_U)+0.657W_U\bigr)\le24a^{-1/2}$ by the test~\eqref{good}, which kept blocks pass.
\end{proof}

\subsection{Pairs of the same color}
The excess says nothing about two terminals of one color, which may be far apart. The next lemma shows that this costs little on average. Write
\[
 b=\sum_i\pi_iR_i,\qquad b_\nu=\sum_i\nu_iR_i,\qquad v=\mathbb E_\pi\abs{X-\mu}^2,
\]
and note $b,b_\nu\ge1$ because $R_i=s_i^2\ge1$.

\begin{lemma}[Diagonal control]\label{lem:diagonal}
Let $X_i$ have the conditional law of the color $i$, put $v_i=\mathbb E\abs{X_i-\mathbb EX_i}^2$ and $D_i=2v_i-R_i$, and let $B_0=\sum_i\pi_i^2R_i$. Then
\[
 \abs{b-b_\nu}\le\frac{24}a,\qquad
 B_0\le\frac{3.53\,b}a,\qquad
 2v\ge b-B_0,\qquad
 \sum_i\pi_i(D_i)_+\le\frac{75.7\,b}a .
\]
\end{lemma}
\begin{proof}
\emph{First.} Symmetry of squared distance gives $E(\pi,\nu)-E(\nu,\pi)=b_\nu-b$, since the difference of the radii vanishes on equal colors. Both excesses lie in $[0,24/a]$.

\emph{Second.} For two independent $\pi$-draws, $\abs{X-X'}^2-R_i\ge(R_j-R_i)_+$ on distinct colors, so Lemma~\ref{lem:excess} gives $\mathbb E[\one_{i\ne j}(R_i-R_j)_+]\le24/a$ after exchanging the roles. By Jensen, $(R_i-b)_+=\bigl(\mathbb E_j[R_i-R_j]\bigr)_+\le\mathbb E_j[(R_i-R_j)_+]$, hence
\[
 \sum_i\pi_i(R_i-b)_+\le\mathbb E\bigl[\one_{i\ne j}(R_i-R_j)_+\bigr]\le\frac{24}a .
\]
Therefore, by~\eqref{pimax} and $b\ge1$,
\[
 B_0=\sum_i\pi_i^2(R_i-b)+b\sum_i\pi_i^2
 \le\max_i\pi_i\sum_i\pi_i(R_i-b)_++\frac{3.5\,b}a
 \le\frac{0.001\cdot24}a+\frac{3.5\,b}a\le\frac{3.53\,b}a .
\]

\emph{Third.} For two independent $\pi$-draws, $2v=\mathbb E\abs{X-X'}^2\ge\mathbb E[\one_{i\ne j}R_i]=\sum_i\pi_iR_i(1-\pi_i)=b-B_0$.

\emph{Fourth.} Let $X'$ be an independent $\pi$-draw and $U_i=\mathbb E\abs{X_i-X'}^2$. Splitting according to the color of $X'$,
\[
 U_i-R_i=e_i+\pi_iD_i,\qquad e_i=\sum_{j\ne i}\pi_j\bigl(\mathbb E\abs{X_i-X_j}^2-R_i\bigr)\ge0,
\]
since the term $j=i$ contributes $\pi_i(2v_i-R_i)$. The variance decomposition gives $U_i=v_i+\abs{\mathbb EX_i-\mu}^2+v\ge v_i+v$, so $v_i\le U_i-v$ and
\[
 D_i=2v_i-R_i\le2U_i-2v-R_i=R_i+2e_i+2\pi_iD_i-2v\le R_i-b+B_0+2e_i+2\pi_iD_i ,
\]
using the third part. Hence $(1-2\pi_i)D_i\le R_i-b+B_0+2e_i$, and $1-2\pi_i\ge0.998$ by~\eqref{pimax}. Taking positive parts, summing against $\pi_i$, and using $\sum_i\pi_ie_i=E(\pi,\pi)\le24/a$ and the second part,
\[
 \sum_i\pi_i(D_i)_+\le\frac1{0.998}\Bigl(\frac{24}a+\frac{3.53b}a+\frac{2\cdot24}a\Bigr)
 \le\frac{75.7\,b}a ,
\]
where we used $b\ge1$ in the last step.
\end{proof}

\subsection{Selecting the representatives}
\begin{proposition}[Selection]\label{prop:select}
Let $U$ be a kept block of size $2a$ and let $y$ be the center of its group. Then more than $1.6a$ of the colors of $U$ contain a terminal $x^*_i$ with
\begin{equation}\label{target}
 \abs{x^*_i-y}^2\le\Bigl(\frac12+0.27\beta^2\Bigr)s_i^2 .
\end{equation}
\end{proposition}
\begin{proof}
Suppose not, and let $\mathcal J$ be the set of colors that contain no such terminal, so that $\abs{\mathcal J}\ge2a-1.6a=0.4a$. Let $\nu=\nu_{\mathcal J}$ be the clipped law of Definition~\ref{def:threelaws}(3) and $\mu_\nu$ its mean position. We show that $\nu$ satisfies the strict inequality
\begin{equation}\label{eq:selgoal}
 \mathbb E_\nu\abs{X-y}^2-\frac{b_\nu}2<0.27b_\nu\beta^2 ,
\end{equation}
which is a contradiction: \eqref{eq:selgoal} says $\sum_i\nu_i\,\mathbb E\abs{X_i-y}^2<\sum_i\nu_i(\frac12+0.27\beta^2)s_i^2$, so some color $i$ with $\nu_i>0$, hence $i\in \mathcal J$, has $\mathbb E\abs{X_i-y}^2<(\frac12+0.27\beta^2)s_i^2$ and therefore contains a terminal satisfying~\eqref{target}.

\emph{Step 1: the mixed variance.} Put $A_\nu=\mathbb E_\nu\abs{X-\mu}^2-b_\nu/2$. For $X\sim\nu$ and $X'\sim\pi$ independent, $\mathbb E\abs{X-X'}^2=\mathbb E_\nu\abs{X-\mu}^2+v$, because $\mathbb EX'=\mu$. Splitting the same expectation according to whether the two colors agree,
\[
 \mathbb E\abs{X-X'}^2=E(\nu,\pi)+\sum_{i\ne j}\nu_i\pi_jR_i+\sum_i\nu_i\pi_i\cdot2v_i
 =E(\nu,\pi)+b_\nu+\sum_i\nu_i\pi_iD_i ,
\]
since $\sum_{i\ne j}\nu_i\pi_jR_i=b_\nu-\sum_i\nu_i\pi_iR_i$. Subtracting $v$ and then $b_\nu/2$, and replacing $b_\nu/2$ by $b/2+\frac12(E(\pi,\nu)-E(\nu,\pi))$ with the first part of Lemma~\ref{lem:diagonal},
\[
 A_\nu=\tfrac12\bigl(E(\nu,\pi)+E(\pi,\nu)\bigr)+\sum_i\nu_i\pi_iD_i+\frac b2-v .
\]
By Lemma~\ref{lem:excess} the first term is at most $24/a$; by $\nu_i\le5/a$ and Lemma~\ref{lem:diagonal} the second is at most $(5/a)\cdot75.7b/a=378.5b/a^2$; and the third is at most $B_0/2\le1.765b/a$ by the third part of Lemma~\ref{lem:diagonal}. Using $b\le b_\nu+24/a$, $b_\nu\ge1$ and $a>10^6$,
\begin{equation}\label{eq:Anu}
 A_\nu\le\frac{24}a+\frac{378.5\,b}{a^2}+\frac{1.765\,b}a\le\frac{25.8\,b_\nu}a .
\end{equation}

\emph{Step 2: the two means are close.} Two independent $\nu$-draws satisfy
$\mathbb E\abs{X-X''}^2\ge\sum_{i\ne j}\nu_i\nu_jR_i=b_\nu-\sum_i\nu_i^2R_i\ge b_\nu(1-5/a)$ by~\eqref{clipped}. Since $\mathbb E_\nu\abs{X-\mu_\nu}^2=\frac12\mathbb E\abs{X-X''}^2$,
\[
 \abs{\mu_\nu-\mu}^2=\mathbb E_\nu\abs{X-\mu}^2-\mathbb E_\nu\abs{X-\mu_\nu}^2
 \le\Bigl(A_\nu+\frac{b_\nu}2\Bigr)-\frac{b_\nu}2\Bigl(1-\frac5a\Bigr)
 =A_\nu+\frac{2.5b_\nu}a\le\frac{28.3\,b_\nu}a .
\]

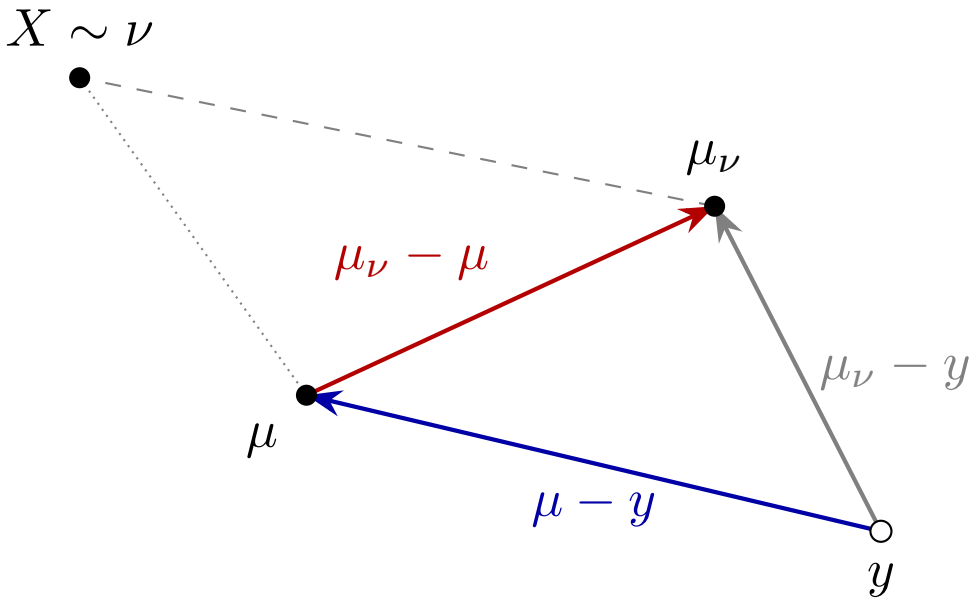
\begin{figure}[htbp]\centering
\begin{tikzpicture}[font=\small,>=Stealth]
\coordinate (m) at (0,0); \coordinate (n) at (2.7,1.25); \coordinate (y) at (3.8,-.9); \coordinate (x) at (-1.5,2.1);
\draw[gray,densely dotted] (m)--(x); \draw[gray,dashed] (n)--(x);
\draw[blue!65!black,thick,->] (y)--node[below] {$\mu-y$} (m);
\draw[red!70!black,thick,->] (m)--node[midway,above left] {$\mu_\nu-\mu$} (n);
\draw[gray,thick,->] (y)--node[right] {$\mu_\nu-y$} (n);
\node[term,label=below left:{$\mu$}] at (m) {}; \node[term,label=above:{$\mu_\nu$}] at (n) {};
\node[stp,label=below:{$y$}] at (y) {}; \node[term,label=above:{$X\sim\nu$}] at (x) {};
\end{tikzpicture}
\caption{The change of center in the selection proof. The mean shift $\mu_\nu-\mu$ is controlled by Step~2, while $\mu-y$ is controlled by the short-tree covering and exit-mean estimate. The remaining cross term is bounded by the product of those two lengths; the drawing is schematic and not to scale.}\label{fig:selectioncenters}
\end{figure}

\emph{Step 3: moving the center to $y$.} Expanding around $\mu$ and using $\mathbb E_\nu(X-\mu)=\mu_\nu-\mu$,
\[
 \mathbb E_\nu\abs{X-y}^2=\mathbb E_\nu\abs{X-\mu}^2+\abs{\mu-y}^2+2\ip{\mu_\nu-\mu}{\mu-y}
 \le\frac{b_\nu}2+A_\nu+\abs{\mu-y}^2+2\abs{\mu_\nu-\mu}\abs{\mu-y}.
\]
Divide by $b_\nu\beta^2$ and use $\abs{\mu-y}\le0.393\beta$ from~\eqref{centerdist}, Step~2, $b_\nu\ge1$ and $a\beta^2\ge1743$ from~\eqref{scale}:
\[
 \frac{\mathbb E_\nu\abs{X-y}^2-b_\nu/2}{b_\nu\beta^2}
 \le\frac{25.8}{a\beta^2}+0.393^2+2\cdot0.393\sqrt{\frac{28.3}{a\beta^2}}
 \le\frac{25.8}{1743}+0.393^2+2\cdot0.393\cdot0.1275<0.27 .
\]
This is~\eqref{eq:selgoal}, the desired contradiction.
\end{proof}

From now on $x_i$ denotes the chosen representative of color $i$.

\section{The cubic obstruction}\label{sec:cubic}
We derive an upper bound on the number of representatives in each group and compare it with the total obtained from Proposition~\ref{prop:select}.

\begin{figure}[htbp]\centering
\begin{tikzpicture}[scale=1.25]
 \node[stp,label=below right:{$y$}] (y) at (0,0) {};
 \draw[densely dashed,gray] (0,0) circle (1.25);
 \node[gray] at (1.05,-1.05) {\small radius $\approx r\,s$};
 \node[term,label=above:{$x_i$}] (xi) at (-1.0,0.6) {};
 \node[term,label=right:{$x_j$}] (xj) at (0.95,0.75) {};
 \draw[thick] (y)--(xi) node[midway,above left]{\small $\le rs_i$};
 \draw[thick] (y)--(xj) node[midway,below right]{\small $\le rs_j$};
 \draw[thick,densely dotted] (xi)--(xj) node[midway,above]{\small $\ge\max(s_i,s_j)$};
 \draw (-0.22,0.13) arc (150:38:0.26);
 \node at (0.02,0.44) {\small $\theta$};
\end{tikzpicture}
\caption{Why the directions are almost orthogonal (Lemma~\ref{lem:almostorth}). Both representatives lie within $r$ times their own first merge distance from the center $y$, with $r^2=\frac12+0.27\beta^2$ slightly above $\frac12$, while their mutual distance is at least the larger of the two merge distances. By the cosine formula this forces $\cos\theta\le0.54\beta^2$.}\label{fig:almostorth}
\end{figure}
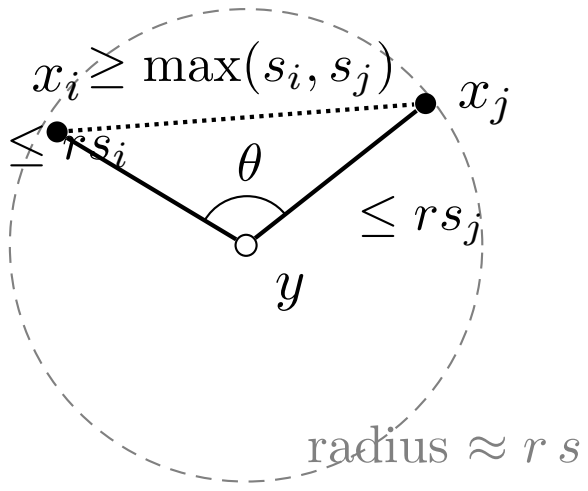

\begin{lemma}[Almost orthogonal directions]\label{lem:almostorth}
Let $y,x_i,x_j$ be points of a Euclidean space and let $s_i,s_j>0$ and $0<r<1$ satisfy
\[
 \abs{x_i-y}\le r\,s_i,\qquad \abs{x_j-y}\le r\,s_j,\qquad
 \abs{x_i-x_j}\ge\max(s_i,s_j).
\]
Then $x_i\ne y$ and $x_j\ne y$, and the unit vectors $v_i=(x_i-y)/\abs{x_i-y}$ and $v_j=(x_j-y)/\abs{x_j-y}$ satisfy
\[
 \ip{v_i}{v_j}\le\frac{2r^2-1}{2r^2} .
\]
\end{lemma}
\begin{proof}
Write $s=\max(s_i,s_j)$ and put
\[
 \alpha=\frac{\abs{x_i-y}}s,\qquad \alpha'=\frac{\abs{x_j-y}}s,\qquad \ell=\frac{\abs{x_i-x_j}}s\ \ (\ge1).
\]
First, $\alpha>0$: if $x_i=y$, then $\ell=\alpha'\le rs_j/s\le r<1$, contradicting $\ell\ge1$. Likewise $\alpha'>0$. Next $\alpha\le rs_i/s\le r$ and $\alpha'\le r$, because $s_i\le s$ and $s_j\le s$. The cosine formula at the vertex $y$, divided by $s^2$, gives
\[
 \ip{v_i}{v_j}=\frac{\alpha^2+\alpha'^2-\ell^2}{2\alpha\alpha'}\le\frac{\alpha^2+\alpha'^2-1}{2\alpha\alpha'}
 =:\varphi(\alpha,\alpha'),
\]
where we used $\ell\ge1$ and $\alpha\alpha'>0$. It remains to show that $\varphi$ is increasing in each variable on $(0,1]$, for then $\varphi(\alpha,\alpha')\le\varphi(r,r)=(2r^2-1)/(2r^2)$. Differentiating,
\[
 \frac{\partial\varphi}{\partial\alpha}
 =\frac{2\alpha\cdot2\alpha\alpha'-2\alpha'(\alpha^2+\alpha'^2-1)}{4\alpha^2\alpha'^2}
 =\frac{\alpha^2-\alpha'^2+1}{2\alpha^2\alpha'},
\]
which is positive because $\alpha'\le1$ gives $\alpha'^2\le1\le\alpha^2+1$. By symmetry the same holds in the second variable.
\end{proof}

With $r^2=\frac12+0.27\beta^2$, which is the value supplied by \eqref{target}, the bound of Lemma~\ref{lem:almostorth} becomes
\begin{equation}\label{eq:cosbeta}
 \frac{2r^2-1}{2r^2}=\frac{0.54\beta^2}{1+0.54\beta^2}\le0.54\beta^2 .
\end{equation}

\begin{lemma}[A cubic trace estimate]\label{lem:cubictrace}
For $d\ge1.65\cdot10^{12}$ and $k=\lceil2.7d\rceil$, there are no unit vectors $v_1,\dots,v_k$ in $\R^d$ satisfying
\[
 \ip{v_i}{v_j}\le0.54d^{-2/3}\qquad\text{for all }i\ne j .
\]
\end{lemma}
\begin{proof}
Suppose it exists. Let $G$ be the Gram matrix of the $v_i$, let
\[
 \epsilon=\max\bigl(0,\max_{i\ne j}\ip{v_i}{v_j}\bigr)\le0.54d^{-2/3},
\]
and put $D=I-G+\epsilon\one\one^{\mathsf T}$, a symmetric $k\times k$ matrix. We write $\lambda_1\ge\lambda_2\ge\dots\ge\lambda_k$ for its eigenvalues. The proof compares two estimates of $\tr D^3$.

\emph{Step 1: $D$ has nonnegative entries, so $\tr D^3\ge0$.} The diagonal entries are $1-1+\epsilon=\epsilon\ge0$ and the off-diagonal ones are $\epsilon-\ip{v_i}{v_j}\ge0$ by the definition of $\epsilon$. Now
$\tr D^3=\sum_{i,j,l}D_{ij}D_{jl}D_{li}$ is a sum of products of nonnegative numbers.

\emph{Step 2: the spectrum of $D$.} Put $k\epsilon=:\sigma$, so that $\tr D=k\epsilon=\sigma$, since the diagonal entries are $\epsilon$.
\begin{enumerate}
\item \emph{At least $k-d-1$ eigenvalues equal $1$.} The matrix $G$ has rank at most $d$, so its kernel has dimension at least $k-d$, and $V=\ker G\cap\one^\perp$ has dimension at least $k-d-1$. For $z\in V$ we get $Dz=z-Gz+\epsilon\one(\one^{\mathsf T}z)=z$.
\item \emph{All eigenvalues except the largest are at most $1$.} Since $G\succeq0$ we have $I-G\preceq I$, so every eigenvalue of $I-G$ is at most $1$. The matrix $\epsilon\one\one^{\mathsf T}$ has rank at most one, so Cauchy's interlacing theorem gives $\lambda_{i+1}\le\lambda_i(I-G)\le1$ for $i\ge1$.
\item \emph{$\lambda_1\le1+\sigma$.} Indeed $\lambda_1\le\lambda_1(I-G)+\lambda_1(\epsilon\one\one^{\mathsf T})\le1+\epsilon k$.
\item \emph{At most $d$ eigenvalues are negative.} The matrix $\epsilon\one\one^{\mathsf T}$ is positive semidefinite, so $\lambda_i\ge\lambda_i(I-G)$ for every $i$ by Weyl's inequality. At most $d$ eigenvalues of $I-G$ are different from $1$, namely those coming from the at most $d$ positive eigenvalues of $G$; all the others equal $1$. So at most $d$ eigenvalues of $I-G$, and hence at most $d$ of $D$, are negative.
\item \emph{The negative eigenvalues have absolute sum at least $k-d-1-\sigma$.} By (1) the positive eigenvalues sum to at least $k-d-1$, and the difference of the two sums is $\tr D=\sigma$.
\end{enumerate}

\emph{Step 3: keep the positive sum in both estimates.}
Let $p$ be the sum of positive eigenvalues and $p_0=k-d-1$. We have $p\ge p_0$. Each positive eigenvalue at most one contributes at most its value to the cubic trace. For the possible exception the excess of its cube over its value is at most $(1+\sigma)^3-(1+\sigma)$ since $x^3-x$ increases for $x\ge1$. Write $b_1,\ldots,b_d$ for the magnitudes of the negative eigenvalues, padding with zeros. Since the trace is $\sigma$, their sum is $p-\sigma$. Convexity of $x^3$ on $[0,\infty)$ gives
\[
 \sum_{j=1}^d b_j^3
 \ge d\left(\frac{p-\sigma}{d}\right)^3 .
\]
We must keep the same unknown $p$ in the positive and negative contributions. A lower bound on $p$ alone cannot bound the positive contribution from above. Combining the two estimates gives
\begin{equation}\label{eq:cubicbound}
 0\le\tr D^3\le(1+\sigma)^3-(1+\sigma)+p-(p-\sigma)^3/d^2 .
\end{equation}
\emph{Step 4: numerical contradiction.} With $\beta=d^{-1/3}<1/10000$, we have $\sigma\le1.459d^{1/3}$ and
\[
 (p_0-\sigma)/d\ge1.7-1/d-1.459\beta^2>1.6999 .
\]
The derivative $1-3(p-\sigma)^2/d^2$ is therefore negative for $p\ge p_0$. Substituting $p_0$ and dropping $-(1+\sigma)$ gives
\[
 0\le \tr D^3/d\le(1.459+0.0001)^3+1.701-1.6999^3<0 .
\]

This contradiction proves the lemma.
\end{proof}

\begin{theorem}[Lower bound with the exponent $4/3$]\label{thm:cubic}
For every $d\ge2$,
\[
 \rho_d\ \ge\ \C+3.85\cdot10^{-6}d^{-4/3} .
\]
Equivalently, every finite set $P\subset\R^d$ of at least two points satisfies $\Smt(P)\ge(\C+3.85\cdot10^{-6}d^{-4/3})\M(P)$.
\end{theorem}
\begin{proof}
For $d<1.65\cdot10^{12}$ the statement follows from Lemma~\ref{lem:smalld}. So let $d\ge1.65\cdot10^{12}$, suppose that some finite set violates the inequality, and keep the thresholds, the blocks, the groups and the representatives fixed in Sections~\ref{sec:connect} and~\ref{sec:geometry}. We show that one group contains at least $k$ representatives, and then contradict Lemma~\ref{lem:cubictrace}.

\emph{Step 1: one group has at least $k$ representatives.} Recall that $N$ is the number of positively labelled colors, $N_g$ the number of colors in kept blocks, $G_*$ the number of groups, and that every kept block of size $2a$ supplies representatives for more than $0.8\cdot2a$ of its colors by~\eqref{target}. So the number of representatives is more than $0.8N_g$, and it suffices to prove
\begin{equation}\label{eq:countgoal}
 0.8\,N_g>k\,G_* .
\end{equation}
By~\eqref{kept}, $N_g\ge N-O-(m/2)^{3/2}P_{<}-m^{3/2}Z_2$, and by~\eqref{groups},
\[
 kG_*\le k+21.35\Bigl(\frac{0.266}Y+\frac{0.75P_{<}+1.02\,O+Z_3}{X_0}\Bigr)N .
\]
Dividing by $N$ and using $X_0=Nd^{-4/3}$ and $Y=m^{3/2}d^{-4/3}$, so that $m^{3/2}/N=Y/X_0$,
\begin{align*}
 \frac{0.8N_g-kG_*}N
 &\ge 0.8-\frac{k}N-\frac{21.35\cdot0.266}Y
 -\frac{c_PP_{<}+c_OO+0.8Y Z_2+21.35\,Z_3}{X_0},\\
 c_P&=\frac{0.8\,Y}{2^{3/2}}+21.35\cdot0.75,\qquad
 c_O=0.8\,d^{-4/3}+21.35\cdot1.02 .
\end{align*}
Both coefficients are bounded by $c_Y$ since $0.8/2^{3/2}<0.283$ and $0.8d^{-4/3}<10^{-6}$. By~\eqref{cost}, $O+P_{<}\le Z_1$, and each of the nonnegative terms $P_{<},O,Z_2,Z_3$ is multiplied by its displayed nonnegative coefficient. Since $c_P,c_O\le c_Y$, the numerator is bounded by $c_YZ_1+0.8YZ_2+21.35Z_3=\mathcal A$. No separate choice of thresholds for any of the three costs is made. Also $k/N\le2.701\beta/X_0<10^{-6}$ by~\eqref{small}. Consequently
\[
 \frac{0.8N_g-kG_*}{N}\ge 0.8-10^{-6}-\frac{21.35\cdot0.266}{Y}-L_Y .
\]
Write $f(Y)$ for the right side. Both $-1/Y$ and $-L_Y$ are concave on the parameter interval. With $\theta=(Y-17.6)/(49.79-17.6)$ we therefore have
\[
 f(Y)\ge (1-\theta)f(17.6)+\theta f(49.79).
\]
The bounds in Lemma~\ref{lem:goodthreshold} yield
\begin{align*}
 f(17.6)&>0.8-10^{-6}-21.35(0.266)/17.6-0.475812>0.00151,\\
 f(49.79)&>0.8-10^{-6}-21.35(0.266)/49.79-0.682581>0.00335 .
\end{align*}
Thus \eqref{eq:countgoal} holds throughout the interval. Use the assignment of Definition~\ref{def:threelaws}. Choose one representative per successful color for that assigned center. As the blocks are disjoint, the sum of the group counts exceeds $0.8N_g$. By the pigeonhole principle some group supplies at least $k$ distinct colors.

\emph{Step 2: the representatives are almost orthogonal.} Fix such a group, let $y$ be its center and let $x_i$ be the representatives of $k=\lceil2.7d\rceil$ of its colors, all distances measured in units of $t$. Two different colors $i,j$ satisfy
\[
 \abs{x_i-x_j}\ \ge\ \delta_{ij}/t\ \ge\ \max(s_i,s_j),
\]
because $\delta_{ij}\le\abs{p_i-p_j}$ by Lemma~\ref{lem:kruskal}(3) and because $s_i=\sigma_i/t$ is the smallest normalized merge distance of the color $i$ with any other color, so $\delta_{ij}/t\ge s_i$ and likewise $\ge s_j$. This holds whether or not the two colors lie in the same block. By~\eqref{target} each representative satisfies $\abs{x_i-y}\le rs_i$ with $r=(\frac12+0.27\beta^2)^{1/2}<1$. Lemma~\ref{lem:almostorth} and~\eqref{eq:cosbeta} now give, for the unit vectors $v_i=(x_i-y)/\abs{x_i-y}$,
\[
 \ip{v_i}{v_j}\le0.54\beta^2=0.54d^{-2/3}\qquad(i\ne j).
\]

\emph{Step 3: the contradiction.} The vectors $v_1,\dots,v_{k}$ are unit vectors of $\R^d$ with pairwise inner products at most $0.54d^{-2/3}$. Lemma~\ref{lem:cubictrace} says that such a family does not exist. This contradiction proves the theorem.
\end{proof}

Together with Theorem~\ref{ranknew}, the preceding theorem proves the lower half of Theorem~\ref{thm:A}. The upper half follows from Theorems~\ref{rectgrid} and~\ref{thm:norm} and Corollary~\ref{cor:normlimsup}.

\section{Open problems}\label{sec:open}
The purpose of this section is to list some questions that remain open. They concern the true size of $\rho_d-\C$ for large $d$ and for small $d$.
\begin{enumerate}
\item The two sides of Theorem~\ref{thm:A} have the same exponent for $d\ge2$, but their constants differ by a factor of about $3.12\cdot10^5$. What is the true value of $\lim d^{4/3}(\rho_d-\C)$, if it exists? By~\cite{DS} sets that attain $\rho_d$ have exponentially many points, whereas our sets have only polynomially many, so better upper bounds may be possible.
\item Can one improve the uniform coefficient $3.85\cdot10^{-6}$ by reducing the covering cost or by using the distribution of representatives across several scales? Can a rank argument alone recover the exponent $4/3$?
\item How small can the leading coefficient at the exponent $4/3$ be? Subsection~\ref{sec:nosign} shows that the packing of Section~\ref{sec:normgraphs} requires larger offsets when all groups are signed in full. Is there a packing of $q^{5-o(1)}$ terminals in dimension $q^{3+o(1)}$ whose inner products are small in absolute value?
\item In dimensions three and four the lower estimate in Theorem~\ref{ranknew} is still below $6.29\cdot10^{-5}$. Is there an analytic proof of a numerically significant lower bound for $\rho_3-\C$? Is $\rho_4\ge0.67$? Is the sausage optimal in dimension three, as conjectured in \cite{SS}?
\end{enumerate}

\appendix
\section{Index of notation}\label{app:notation}
The purpose of this table is to help the reader to find the definitions of the symbols that are used in more than one place.
\begin{center}\small
\begin{tabular}{@{}p{0.23\linewidth}p{0.49\linewidth}p{0.2\linewidth}@{}}\toprule
Symbol & Meaning & Defined in\\\midrule
$\Smt(P)$, $\M(P)$ & Steiner minimal and minimum spanning tree length & Definition~\ref{def:smt}\\
$\rho_d$ & infimum of the ratio in $\R^d$ & Definition~\ref{def:ratio}\\
$\C$ & Chung--Gilbert constant $\sqrt3/(4-\sqrt2)$ & Section~\ref{sec:intro}\\
$k(t)$, $\delta(p,q)$ & number of components at threshold $t$; single-linkage distance & Definition~\ref{def:threshold}\\
$J$, $\norm\cdot$, $\norm\cdot_F$ & centering projection; operator and Frobenius norm & Section~\ref{sec:matrices}\\\midrule
$\mathcal H_k$, $\Lambda_k$ & dyadic network of a simplex with $2^k$ vertices; its length & Definition~\ref{def:haarnet}, Lemma~\ref{haar}\\
$u_G$, $\delta_G$, $s_G$ & centroids, differences and junctions (Section~\ref{sec:haar} only) & Definitions~\ref{def:dyadic}, \ref{def:haarnet}\\\midrule
$d_T(i,j)$, $w_{ij}$ & path distance of leaves; $w_{ij}=2^{1-d_T(i,j)}$ & Definitions~\ref{def:fulltree}, \ref{def:canonical}\\
$D$, $D_v$; $U,V$ & branches; children of a branch & Definition~\ref{def:branch}\\
$f_i$, $\Phi_D$, $\tau_v$ & canonical forces; force of a branch; axis at a fork of the canonical frame & Lemma~\ref{lem:forces}\\
$K$, $B$, $B^+$, $\Wk(K)$ & force matrix of a colored tree; $\sqrt K$; its inverse on $\mathbf1^\perp$; work $\frac1{\sqrt2}\operatorname{tr}\sqrt K$ & Definition~\ref{def:colored}, Lemma~\ref{lem:laplacian}\\
$T'$, $K'$, $B'$ & the same after deleting repeated colors & Lemma~\ref{lem:trace}\\
$u$, $q_D$ & $1/\sqrt2$; value of a branch & Definition~\ref{def:value}\\\midrule
$\mathcal E$, $c_{ij}$ & energy of a placement; conductances of the reduced network & Section~\ref{sec:energy2}\\
$\pi_a$, $\lambda_i$ & distribution on the leaves of a side; exit probability of a colour & Section~\ref{sec:energy2}, \eqref{exit}\\
$\varrho$ & leaf at which $T$ is rooted & Section~\ref{sec:refinedrank}\\
$n(t)$, $N$, $N_g$ & $k(t)-1$; positively labelled colours; colours in kept blocks & Section~\ref{sec:select}, \eqref{mass}, \eqref{kept}\\
$H_1$, $H_2$, $H$ & two contributions to excess work and their sum & Section~\ref{sec:refinedrank}\\
$g_v$, $q_D$ & gain of the rotation at a fork; value of a branch & \eqref{angle}, Definition~\ref{def:value}\\
$R$, $F(t)$, $F_U$ & matrix residual $B-uA$; its energy; its part on the rows of $U$ & \eqref{resid}, Section~\ref{sec:rows}\\
$m$, $a$ & cutoff parameter (cap $2m$ in the tests) and half-size & Sections~\ref{sec:part}, \ref{sec:select}\\
$\Delta_{ij}$ & slack $\abs{p_i-p_j}^2-\delta_{ij}^2$ & Definition~\ref{def:deficit}\\
$\beta$, $Y$, $X_0$ & $d^{-1/3}$; $m^{3/2}d^{-4/3}$; $Nd^{-4/3}$ & Section~\ref{sec:connect}\\
$Z_1,Z_2,Z_3$, $\mathcal A$ & the three cost functionals and their combination & \eqref{choice}, \eqref{combined}\\
$T_*$, $G_*$, $B_*$ & truncated length of the compressed tree; number of groups; test coefficient & Sections~\ref{sec:connect}\\
$\pi$, $\nu$, $s_i$ & exit law of a block; clipped law on a set of colours; first merge of colour $i$ & Section~\ref{sec:geometry}\\\bottomrule
\end{tabular}
\end{center}

\section{Numerical inequalities in the force method}\label{app:numeric}
The following inequalities are used in Sections~\ref{sec:spectral} and~\ref{sec:refinedrank}. Each line is an inequality between explicit numbers.
\begin{center}\small
\begin{tabular}{@{}p{0.27\linewidth}p{0.66\linewidth}@{}}\toprule
Used in & Inequality\\\midrule
Lemma~\ref{lem:tworot} & $\beta=\frac{\gamma^2}4>0.0020$, \ $\sqrt{3+\gamma^2}+\sqrt3<4$\\
Corollary~\ref{cor:baseline} & $1-\C>0.33$\\
\eqref{angle} & $\gamma^2/(\sqrt{\C^2+\gamma^2}+\C)>0.0281$ for $\gamma=(u\sqrt3-\C)/(2\sqrt2)$\\
\eqref{amort} & $2750\cdot0.0281(3-2\sqrt2)^2>2.274>1+3.6/(2\sqrt2)$\\
Kernel of a block & $(\sqrt3-1)2^{-3/2}>0.2588$\\
Deletion, two stages & $3/(8\sqrt{15/4})>4/21$, \ $21/u<30$\\
Crossing walks & $3(2\sqrt2-\sqrt3-1)/4>1/14$, \ $(2\sqrt2-1)/(1-u)<6.25$\\\bottomrule
\end{tabular}
\end{center}
Appendix~\ref{app:audit} details the endpoint checks for the lower bound.

\section{Audit of the constants and numerical margins}\label{app:audit}

\paragraph{Checks on small trees.}
For each unlabelled rooted binary shape with $2$ through $7$ leaves, attach a distinguished leaf above its root. Enumerating all partitions of the resulting leaves into at least two colors gives 51,511 cases across 24 shapes. In each case retain the first leaf in each color in a fixed traversal starting with the distinguished leaf. Numerical checks using the graph-distance formula and symmetric eigendecomposition found no violation of the nonside force bound, the order of the two principal matrices on side colors, \eqref{kappa}, the angle and partition estimates \eqref{angle} and \eqref{amort}, or $r\le30H_2$ (absolute tolerance $10^{-8}$). No diagonal in these small examples exceeded $15/4$. To exercise the first stage of deletion as well, we tested trees with $16,24,32,48$ leaves, each obtained by adding a root leaf above a recursively halved list. For $j=2,\dots,8$ we assigned colors by the index modulo $j$, including the root leaf at index zero. Both stage inequalities passed in these tests. These computations test local identities and inequalities only. The general proof does not rely on them.

\paragraph{An exact check of the exit distributions.}
A separate test used $816$ rational networks. We used a complete block of $4$ or $8$ colors and a single exterior leaf. Each color was either one leaf or a cherry of two leaves of that color. For each of the $2^4+2^8$ choices we used three resistance assignments. Number the block vertices in preorder from zero. For $j=0,1,2$ give a parent--child edge $(v,w)$ resistance $1+(j(13v+7w+j)\bmod17)$ and the exterior edge resistance $j+2$. Direct vertex elimination agreed with the exit laws calculated by series and parallel reduction. For each pair across the halves the conductance was exactly $w_{L_1L_2}\lambda_\alpha\lambda_\gamma$. Within each half the conductance for distinct leaves was at least $4w_{WW'}\lambda_\alpha\lambda_\gamma$ for its two children $W,W'$. All comparisons used rational arithmetic.

For the same $816$ networks, the mixed-variance identity defining $A_\nu$ also held exactly. With colors $i$ numbered from zero, assign leaf $w$ the position $((3(i+1)+j)\bmod7,(w+j)\bmod3,5i)$, take $R_i=(2+(i\bmod 2))^2/4$, and use a uniform choice from the even colors with the same conditional leaf laws. This tests the algebraic identity, independently of the geometric hypotheses used to bound it.

\paragraph{Checks of the cutoff and the full cut.}
For each of the 100,404 nonperfect unlabelled rooted full binary shapes with at most 18 leaves, we computed the maximal perfect pieces and the recursively chosen angles. Inequality~\eqref{cutpot} held numerically for $m=2,4,8,16,32$ in all 502,020 tests. On each of the 816 networks we also checked the probability comparison in \eqref{exit} exactly. We gave distinct colors distance $3/2$ within groups and $5/2$ across groups, with the exterior leaf at distance $17$. The two groupings used parity and consecutive pairs, numbering colors from zero. These tests check the effect of exterior weights on the full cut.
\begin{center}
\begin{tabular}{@{}p{.32\linewidth}p{.60\linewidth}@{}}
\toprule
Step & Check used in the proof\\
\midrule
Local angle choice & $2750\cdot0.0281(3-2\sqrt2)^2>2.274>1+3.6/(2\sqrt2)$.\\
Two stages of deletion & The first stage removes repetitions of the colors with diagonal above $15/4$. The second uses $3/(8\sqrt{15/4})>4/21$.\\
Repair of pieces & $5\cdot30+6.25\cdot14\cdot18.5<1800$.\\
Cutoff and rank & The tangent used to prove \eqref{cutpot} is positive on $[0.75,1.3]$. Disjoint rows in \eqref{rowcut} give cost $315F$ in the rank bound. Equation~\eqref{joint} gives total cost at most $1100D$.\\
Dimension ranges (floor) & $5^6(2\cdot1743)^9<88^6(1.65\cdot10^{12})^2$.\\
Dimension ranges (ceiling) & $3.85^6(1.65\cdot10^{12})<420^6$.\\
Representative selection & $28.3/1743<0.1275^2$ and $25.8/1743+0.393^2+2(0.393)(0.1275)<0.269467$.\\
Final count & At $Y=17.6,49.79$ the lower margins exceed $0.00151,0.00335$, respectively.\\
Cubic trace & $(1.459+0.0001)^3+1.701<1.6999^3$.\\

\bottomrule
\end{tabular}
\end{center}

The strengthened proofs have not been independently refereed or formally verified.

\paragraph{Endpoint arithmetic.}
All decimal inputs are rationals. For $Y=17.6$ and $Y=49.79$, respectively, $c_Y$ equals $21.777001$ and $30.10307$. Substituting into Lemma~\ref{lem:averages} gives $A(Y)<64512.64$ and $A(Y)<92547.32$. Multiplication by $3.85/522000$ gives the bounds in Lemma~\ref{lem:goodthreshold}. For the representative estimates use $5365<224\cdot24$, $15.75<0.657\cdot24$, $(72+3.53)/0.998<75.7$ and
\[
 24+(1.765+378.5/10^6)(1+24/10^6)<25.8 .
\]
These checks are sufficient at the stated parameters. No optimality of the constants is claimed.

The ancillary file \texttt{check\_d43\_chain.py} verifies the listed scalar inequalities in Sections~\ref{sec:connect}--\ref{sec:cubic} and supporting partition estimates using rational arithmetic (with exact comparisons or rational enclosures of radicals). Floating-point formatting of its output is for readability only. It is not a verification of every symbolic step or of the tree and geometric arguments. The accompanying \texttt{check\_constants.py} runs the current chain (63 comparisons), 16 supplemental checks, 45 additional lower-bound checks, 63 upper-bound analytic and table checks, the rectangular-grid and large-dimension upper endpoint checks, and the finite certificate; the old exploratory script is archived as \texttt{check\_constants\_legacy.py}. The internal transition threshold $d_0=1.65\cdot10^{12}$ lies strictly between the two exact constraints $(2\cdot1743)^9<17.6^6d_0^2$ and $3.85^6d_0<420^6$. It replaces $1.6\cdot10^{12}$ solely to leave a safety margin on both sides; the theorem for all dimensions and every coefficient remain unchanged. The selection sum of Proposition~\ref{prop:select} is still $0.26947<0.27$ using the conservative lower bound $1743$. This is a reason to retain explicit arithmetic checks.

The finite certificate for the upper bound below gives a largest coefficient below $1.19124$ for its list of constructions.
\section{Finite certificate for the upper bound}\label{app:cert}
Each tuple gives a starting dimension and a rational upper bound $x/y$ valid thereafter by embedding. The triangle and tetrahedron give $\sqrt3/2-\C<1/5$ and $H(4)/3-\C<0.15$. For \eqref{upperone} and \eqref{rectestimate} use $\C<66984/10^5$, $A_0<3728/10^5$ and round square roots up in units of $1/S$. The function \texttt{prefixes} returns leading binary parts and upper estimates for their binary sums scaled by $S$. Trial division tests prime powers. The order test uses doubling and the Paley construction.

For a running bound $a/b$ the comparison at $D$ is $(5a)^3D^4\le(6b)^3$. Testing immediately before every new starting dimension suffices by monotonicity. Repeated dimensions can only improve the running bound. The Python code with assertions enabled verifies all integer dimensions from $2$ through $39\,304\,000\,000$ with 1557 strict improvements; the last assertion checks the quoted bound $1.19124$ by integer arithmetic. Floating-point output is only a display of the resulting bound.
{\fontsize{8}{8.15}\selectfont
\begin{verbatim}
from math import isqrt
S = 10**10
def root(a,b=1):
    return 1+isqrt(a*S*S//b)
def prefixes(n):
    k = v = 0
    for j in range(n.bit_length()-1,-1,-1):
        if n >> j & 1:
            k += 1 << j
            v += root(1,1 << j)
            yield k,v
def primepower(q):
 j=2
 while j*j<=q and q%j:j+=1
 if j*j>q:return True
 while q%j==0:q//=j
 return q==1
def admissible(k):
 if k==1:return True
 if k%2==0 and admissible(k//2):return True
 if k%4==0 and primepower(k-1):return True
 return False
def bounds(qmax):
 yield 2,1,5,('triangle',)
 yield 3,15,100,('tetra',)
 for q in range(2,qmax+1):
  if not primepower(q):continue
  z=list(prefixes(q))[-1][1]
  L=1<<(q-1).bit_length()
  for l in (L,2*L,4*L,8*L):
   for n,v in prefixes(q**3):
    x=66984*S*S+3728*q*q*v*S
    x+=(root(l+q,l)+root(2,q))*(66984*q*S+3728*z)
    yield q**3-q*q+l*l+2*q-2,x,100000*S*S*(q*q*n-1),('norm',q,l,n)
  if q>1500:continue
  ks=(1,3,5,7,9,11,13,15,29)
  for k in sorted({i<<j for i in ks for j in range(q.bit_length())}):
   if k>q or k*4<q or not admissible(k):continue
   for r in sorted(set([2,4,8,q//2,q])):
    if r<2 or (q>100 and r<10) or r>q:continue
    w=list(prefixes(r))[-1][1]
    off=66984*r*S+3728*w
    if r==2:off=100000*S
    elif r==3:off=173206*S
    elif r==4:off=244320*S
    for n,v in prefixes(q*k):
     x=66984*S*S+root(1,k)*off+7456*r*v*S
     yield q*k+r-1,x,100000*S*S*(2*r*n-1),('signed',q,k,r,n)
def verify():
    target = 3400**3
    a,b,tag,record = 1,1,('init',),[]
    worst,wb = 0,1
    for d,x,y,t in sorted(bounds(3400)):
        if d>target:break
        if d>2:
            assert (5*a)**3*(d-1)**4 <= (6*b)**3,(d,tag)
            if a**3*(d-1)**4*wb>worst*b**3:worst,wb=a**3*(d-1)**4,b**3
        if x*b<a*y:
            a,b,tag=x,y,t
            record.append((d,tag))
    assert (5*a)**3*target**4 <= (6*b)**3
    if a**3*target**4*wb>worst*b**3:worst,wb=a**3*target**4,b**3
    assert worst*100000**3 < wb*119124**3
    print('Verified through',target,'with',len(record),'updates.')
    from decimal import Decimal,getcontext
    getcontext().prec=20
    print('largest certified coefficient:',
          round(float((Decimal(worst)/Decimal(wb))**(Decimal(1)/3)),5))
verify()
\end{verbatim}
}

\section*{Declaration on the Use of Artificial Intelligence}
OpenAI's ChatGPT and Anthropic's Claude were used to develop and check
mathematical arguments and proofs, to draft and edit the text, and to write
LaTeX, Lean and checking code.  AI-generated suggestions
and numerical tests do not, by themselves, establish the validity of a
mathematical proof.  The author
is responsible for the final mathematical statements, citations, and content
of the manuscript.

\end{document}